\documentclass[a4paper,11pt]{article}

\newcommand{\PaperTitle}{Structure of singular sets for mean convex mean curvature flows}
\newcommand{\PaperAuthors}{Hanbing Fang \qquad Yongheng Han \qquad Zhen Wang}
\newcommand{\PaperVersion}{V2} % PDF metadata only; never printed in the body.

\usepackage[
  a4paper,
  top=1.05in,bottom=1.05in,
  left=1.00in,right=1.00in
]{geometry}
\usepackage[T1]{fontenc}
\usepackage{amsmath,amsthm,mathtools}
\usepackage{newtxtext,newtxmath} % Required to preserve the chosen letter shapes.
\usepackage{microtype}
\microtypesetup{protrusion=true,expansion=true}
\allowdisplaybreaks[4]

\usepackage{enumitem}
\setlist[enumerate]{leftmargin=2.5em,itemsep=0.25em,topsep=0.35em}
\setlist[itemize]{leftmargin=2.2em,itemsep=0.25em,topsep=0.35em}
\usepackage{booktabs,array,longtable,multicol,graphicx}
\usepackage[dvipsnames]{xcolor}
\usepackage{tikz}

\usepackage{titlesec}
\titleformat{\section}{\normalfont\Large\bfseries}{\thesection}{0.75em}{}
\titleformat{\subsection}{\normalfont\large\bfseries}{\thesubsection}{0.75em}{}
\titlespacing*{\section}{0pt}{2.6ex plus 0.8ex minus 0.2ex}{1.2ex plus 0.2ex}
\titlespacing*{\subsection}{0pt}{2.0ex plus 0.6ex minus 0.2ex}{0.9ex plus 0.2ex}
\usepackage{fancyhdr}
\fancypagestyle{plain}{%
  \fancyhf{}%
  \fancyfoot[C]{\thepage}%
}

\definecolor{linkblue}{RGB}{20,67,128}
\definecolor{citegreen}{RGB}{25,105,80}
\definecolor{urlpurple}{RGB}{100,55,125}
\usepackage[
  colorlinks=true,
  linkcolor=linkblue,citecolor=citegreen,urlcolor=urlpurple,
  plainpages=false
]{hyperref}
\usepackage{bookmark}
\hypersetup{
  pdftitle={\PaperTitle\space(\PaperVersion)},
  pdfauthor={Hanbing Fang, Yongheng Han, Zhen Wang}
}

\numberwithin{equation}{section}
\theoremstyle{plain}
\newtheorem{theorem}{Theorem}[section]
\newtheorem{proposition}[theorem]{Proposition}
\newtheorem{lemma}[theorem]{Lemma}
\newtheorem{corollary}[theorem]{Corollary}
\theoremstyle{definition}

\theoremstyle{remark}
\newtheorem{remark}[theorem]{\textbf{Remark}}
\newtheorem*{unnumberedremark}{\textbf{Remark}}
\newcommand{\R}{\mathbb R}
\newcommand{\dd}{\,\mathrm{d}}

\DeclareMathOperator{\Tr}{tr}

\DeclarePairedDelimiterX{\ip}[2]{\langle}{\rangle}{#1,#2}
\let\originalthebibliography\thebibliography
\renewcommand{\thebibliography}[1]{\originalthebibliography{#1}%
  \setlength{\itemsep}{1.5pt}\setlength{\parsep}{0pt}}

\setlist[enumerate]{label=\textup{(\roman*)},ref=\roman*}
\DeclareMathOperator{\Real}{Re}
\DeclareMathOperator{\Imag}{Im}
\newcommand{\CC}{\mathbb C}
\newcommand{\Sph}{\mathbb S}
\newcommand{\LL}{\mathcal L}
\newcommand{\E}{\mathcal E}
\newcommand{\phase}{\mathcal T}
\newcommand{\av}[1]{\langle #1\rangle}
\newcommand{\Gnorm}[1]{\lVert #1\rVert_\gamma}
\newcommand{\Ql}{Q_E}
\newcommand{\Xang}{\mathbb X}
\newcommand{\Yang}{\mathbb Y}
\newcommand{\Ps}{P_{\ge 2}}
\newcommand{\arxiv}[1]{\href{https://arxiv.org/abs/#1}{\mbox{arXiv:#1}}}
\DeclareMathOperator{\dist}{dist}
\DeclareMathOperator{\Crit}{Crit}
\DeclareMathOperator{\pr}{pr}
\DeclareMathOperator{\spn}{span}

\title{\PaperTitle}
\author{\PaperAuthors}
\date{\today}

\begin{document}
\maketitle
\begin{abstract}
We consider mean curvature flow starting from a smooth, closed, embedded mean convex hypersurface in \(\R^{n+1}\). We prove that the arrival time satisfies a spatial \L{}ojasiewicz inequality near every spherical singularity and every cylindrical singularity with a one-dimensional axis. If every singularity is of one of these two types, we prove that the spatial singular set is a finite disjoint union of isolated points and embedded real analytic circles. Moreover, there are only finitely many singular times, and every limit flow is self-similar. In particular, these conclusions hold for all smooth closed embedded mean convex surfaces in \(\R^3\).
\end{abstract}
\begingroup\small\tableofcontents\endgroup

\section{Introduction}\label{inputs}
Let \(M_t\subset\R^{n+1}\), \(n\ge2\), be a smooth family of closed embedded hypersurfaces. We say that \(M_t\) evolves by \textbf{mean curvature flow} if it satisfies
\begin{equation}\label{intro:mcf}
 \partial_t X=-H\nu,
\end{equation}
where \(X\) denotes the position vector in a parametrization with normal velocity, \(\nu\) is the outward unit normal and \(H\) is the sum of the principal curvatures, taken to be positive on round spheres. By the avoidance principle, comparison with a shrinking sphere enclosing \(M_0\) shows that the flow must develop a singularity in finite time.

A \textbf{tangent flow} at a singularity \((p,T)\) is a limit of parabolic rescalings about \((p,T)\) as the length scale tends to zero. By Huisken's monotonicity formula \cite{Huisken} and its extension to Brakke flows \cite{Ilm}, every tangent flow evolves by homothetic shrinking for negative times. Its time \(-1\) slice is called a \textbf{self-shrinker}.

In their pioneering work on generic mean curvature flow, Colding and Minicozzi \cite{CMgeneric} introduced the \textbf{entropy} of a hypersurface as the supremum of its Gaussian areas over all centers and scales. They proved that the entropy of a smooth complete embedded self-shrinker with polynomial volume growth can be decreased by an arbitrarily small smooth perturbation unless the self-shrinker is a plane, a round sphere or a round cylinder \cite[Theorem~0.12]{CMgeneric}. Singularities modeled on multiplicity-one shrinking spheres and cylinders are called \textbf{generic singularities}. After a rotation, the tangent flow at such a singularity takes the form
\begin{equation}\label{intro:cylinder}
 \Sigma_s=\Sph^d(\sqrt{-2ds})\times\R^k,\qquad s<0,\qquad d:=n-k,\qquad 0\le k\le n-1 .
\end{equation}
Here \(\Sph^d(R)\) denotes the round \(d\)-sphere of radius \(R\), and \(\R^k\) is the axis. We call the singularity \textbf{spherical} if \(k=0\) and a \textbf{neck} if \(k=1\). Colding and Minicozzi \cite[Theorem~0.2]{CMunique} proved uniqueness of the tangent flow in \eqref{intro:cylinder}, including the direction of its axis.

Recent work on generic mean curvature flow has clarified the role of these models. The work of Chodosh, Choi, Mantoulidis, and Schulze \cite[Theorem~1.3]{CCMS} and Chodosh, Choi, and Schulze \cite[Theorem~9.2]{CCS}, together with the multiplicity-one theorem of Bamler and Kleiner \cite[Theorem~1.2 and Corollary~1.4]{BK}, shows that every smooth closed embedded surface in \(\R^3\) admits arbitrarily small \(C^\infty\) perturbations whose flows have only spherical singularities and necks.

Even when all singularities are generic, they need not be isolated. For example, a sufficiently thin mean convex torus of revolution in \(\R^3\) shrinks to a circle of necks \cite[Introduction]{CMreg}. Ilmanen \cite[Problem~9]{IlmProblems} asked whether a generic weak mean curvature flow has only point singularities. Sun and Xue \cite[Conjecture~1.1]{SX} formulated this question in terms of isolated singularities in spacetime. In a major advance on this question, Sz\'ekelyhidi \cite[Theorem~1]{Sze} proved that every smooth closed embedded surface in \(\R^3\) admits arbitrarily small \(C^2\) perturbations for which all singularities at the first singular time are spherical or nondegenerate necks. In particular, each of these singularities is isolated in spacetime \cite[Theorem~1.1(i)]{pass}. More recently, Daniels-Holgate, Hershkovits, and Sz\'ekelyhidi \cite[Theorem~1 and Corollary~2]{DHS} proved that the entire spacetime singular set is finite for generic initial surfaces in \(\R^3\) and for generic mean convex initial hypersurfaces in higher dimensions.

Many of the ideas underlying the modern asymptotic analysis of mean curvature flow near a shrinking cylinder were developed in the study of ancient solutions. Angenent \cite{Ang} derived formal matched asymptotic expansions for symmetric ancient ovals. Angenent, Daskalopoulos, and Sesum \cite{ADS1} rigorously established these asymptotics in the \(O(1)\times O(n)\)-symmetric case. In a landmark paper, Angenent, Daskalopoulos, and Sesum \cite{ADS2} subsequently proved that uniformly two-convex ancient ovals are unique up to translations in space and time and parabolic dilations, without any symmetry assumption. In the noncompact case, Brendle and Choi \cite{BC1,BC2} proved the complementary result that every strictly convex noncollapsed uniformly two-convex ancient solution is a translating bowl. Another major advance came with the work of Choi, Haslhofer, and Hershkovits \cite{CHHlow} in \(\R^3\) and Choi, Haslhofer, Hershkovits, and White \cite{CHHW} in higher dimensions. They classified ancient asymptotically cylindrical flows with one-dimensional axes without assuming convexity or noncollapsing. This classification enabled them to resolve the mean convex neighborhood conjecture for neck singularities in all dimensions. For cylinders with higher-dimensional axes, Du and Haslhofer \cite{DH} established a spectral quantization theorem for ancient noncollapsed flows in \(\R^4\) asymptotic to \(\Sph^1\times\R^2\) backwards in time. Du and Zhu \cite{DZ} subsequently extended this result to ancient asymptotically cylindrical flows in arbitrary dimension. In a recent breakthrough, Bamler and Lai \cite{BL,BLneighborhood} introduced the PDE--ODI principle and obtained a complete classification of ancient asymptotically cylindrical flows, resolving the mean convex neighborhood conjecture in all dimensions. For further results on ancient ovals, translating solitons, and the asymptotic analysis and classification of ancient flows, we refer respectively to \cite{WhiteNature,HH,DH1,CDDHSS,CDZ1,CDZ2}, \cite{CSS,Wang,Has,SprX,Her,HIMW,Zhu1,Zhu2,CHH1,CHH3,CHH4,CHH5}, and \cite{HSancient,Lynch,BLL,DH2,DH3,CHH2,ADS3,CH1,CH2,CH3}, as well as the references therein.

The tangent cylinder alone does not determine whether a singularity is isolated. To resolve this question, we need to understand how the rescaled flow approaches the cylinder. For singularities modeled on \(\Sph^3\times\R\), Gang \cite[Theorems~2.1 and~2.2]{Gan} obtained asymptotic expansions in the nondegenerate case and, under a Type~I assumption, in the degenerate case. Sun and Xue \cite[Theorems~1.2 and~1.3]{SX} obtained asymptotic normal forms for cylindrical singularities in arbitrary dimension. In their formulation, a cylindrical singularity is nondegenerate precisely when the leading term is quadratic in the axial variables and has full rank \cite[Definition~1.6]{SX}. Sun and Xue \cite[Theorem~1.3]{SXII} further proved that nondegenerate cylindrical singularities persist under small \(C^2\) perturbations of the initial hypersurface. Sun, Wang, and Xue \cite[Theorem~1.1]{pass} described how the flow passes through a nondegenerate cylindrical singularity. Their asymptotic expansions for general cylindrical singularities \cite[Theorem~1.4]{SWX} form the basis of our analysis.

We now fix the initial hypersurface and ask how singularities can accumulate when the flow is mean convex. Let \(K_0\subset\R^{n+1}\) be a compact domain with smooth \textbf{mean convex} boundary \(M_0:=\partial K_0\), i.e., \(H\ge0\) on \(M_0\). We use the level set flow \(K_t\) of \(K_0\) to continue the evolution through singularities and write \(M_t:=\partial K_t\) \cite{CGG,ES}.

White's work on the size and structure of the singular set marked a breakthrough in the study of mean convex mean curvature flow. He proved that the spacetime singular set has parabolic Hausdorff dimension at most \(n-1\) \cite{White} and that every tangent flow at a singular point is a multiplicity-one shrinking sphere or cylinder as in \eqref{intro:cylinder}. He established the latter result first for \(n\le6\) and up to the first singular time in arbitrary dimension \cite[Theorem~1]{WhiteNature}, and subsequently for all singular times in every dimension \cite{WhiteSubsequent}. Haslhofer and Kleiner \cite[Theorems~1.8, 1.9 and~1.10]{HK} established curvature and convexity estimates and a compactness theorem for noncollapsed flows, from which the same classification follows \cite[Corollary~4.9]{HK}. Colding and Minicozzi \cite[Theorem~1.1]{CMset} further showed that, apart from a set of parabolic Hausdorff dimension at most \(n-2\), the spacetime singular set is contained in finitely many Lipschitz submanifolds of dimension at most \(n-1\).

Since \(K_t\subset\operatorname{Int}K_s\) for \(0\le s<t\) \cite{White}, we can describe the flow by the \textbf{arrival time} \(u:K_0\to[0,\infty)\),
\begin{equation}\label{intro:arrival}
 u(X):=\sup\{t\ge0:X\in K_t\},\qquad K_t=\{u\ge t\},\qquad M_t=\{u=t\}.
\end{equation}
At a regular point of \(M_t\) with \(t>0\), the gradient \(\nabla u\) is normal to \(M_t\). Differentiating \(u(X(t))=t\) along a trajectory \(X(t)\in M_t\) moving in the normal direction, we obtain from \eqref{intro:mcf} and \eqref{intro:arrival}
\[
 1=\ip{\nabla u}{\frac{\mathrm d X}{\mathrm d t}}=-H\ip{\nabla u}{\nu},\qquad \nabla u=-\frac{\nu}{H}.
\]
Since \(H=\operatorname{div}\nu\), we obtain the \textbf{arrival time equation}
\begin{equation}\label{intro:pde}
 -1=|\nabla u|\operatorname{div}\left(\frac{\nabla u}{|\nabla u|}\right)
 =\Delta u-\frac{D^2u(\nabla u,\nabla u)}{|\nabla u|^2}.
\end{equation}
Colding and Minicozzi \cite[Theorem~1.1 and Corollary~2.2]{CMu} proved that \(u\) is twice differentiable in \(\operatorname{Int}K_0\). Its critical set is precisely the \textbf{spatial singular set}
\[
 S:=\{X\in\operatorname{Int}K_0:\nabla u(X)=0\}.
\]
Thus the spacetime singular set is \(\{(p,u(p)):p\in S\}\) and the set of singular times is \(u(S)\).

At a critical point of \(u\), the direction \(\nabla u/|\nabla u|\) in \eqref{intro:pde} is undefined. As Ilmanen's dumbbell example shows, \(u\) need not be \(C^2\) near such a point. See \cite[Introduction and Theorem~1.1]{CMreg} for this example and a characterization of \(C^2\) regularity. Colding and Minicozzi \cite{CMgrad} proposed a general principle that guides our approach to \eqref{intro:pde}. Even when solutions of a degenerate elliptic equation have limited regularity, their behavior near critical points may resemble that of real analytic functions.

A first major step in this direction was the proof of the Arnold--Thom gradient conjecture for \(C^2\) arrival times by Colding and Minicozzi \cite[Theorem~1.3]{CMgrad}. More precisely, if a gradient flow line of \(u\) has a limit point, then it converges to a single point and its unit tangent also converges. Lee and Zhu \cite[Theorem~1.3]{LZ} removed the \(C^2\) assumption for all smooth closed mean convex surfaces in \(\R^3\). In arbitrary dimension, they proved the same conclusion whenever a gradient flow line has a neck as a limit point \cite[Theorem~3.16]{LZ}. Together with the spherical case, this proves the conjecture for mean convex flows whose singularities are all spherical points or necks.

We study another property of real analytic functions near their critical points. Colding and Minicozzi \cite[Conjecture~1.4]{CMgrad} conjectured that the arrival time satisfies the following \textbf{spatial \L{}ojasiewicz inequality}. For each \(p\in S\) there exist \(C,r>0\) and \(0<\theta<1\) such that
\begin{equation}\label{goal}
 |u(X)-u(p)|^\theta\le C|\nabla u(X)|\qquad (X\in B_r(p)).
\end{equation}
Here \(B_r(p)\) denotes the open Euclidean ball of radius \(r\) centered at \(p\).
For \(C^2\) arrival times, Colding and Minicozzi \cite[Theorem~2.1]{CMgrad} proved \eqref{goal} with \(\theta=1/2\). More precisely, if the tangent flow at \(p\) is given by \eqref{intro:cylinder}, then
\begin{equation}\label{intro:CM-gradient}
 \lim_{\substack{X\to p\\ u(X)\ne u(p)}}\frac{|\nabla u(X)|^2}{|u(X)-u(p)|}=\frac{2}{n-k}.
\end{equation}
By \eqref{intro:CM-gradient}, for \(\theta=1/2\) we may take any \(C>\sqrt{(n-k)/2}\) in \eqref{goal} by choosing \(r\) sufficiently small. When all singularities are spherical points or necks, Guo \cite[Theorem~1.4]{Guo} proved that \eqref{goal} holds at \(p\) with \(\theta=1/2\) if and only if \(u\) is \(C^2\) near \(p\). Equivalently, either \(p\) is spherical or \(S\) is a \(C^1\) embedded curve near \(p\). Thus, under these hypotheses, any admissible exponent at an isolated neck must exceed \(1/2\). The rotationally symmetric examples of Angenent and Vel\'azquez \cite[p.~16, item~3]{AV} illustrate how the geometry of a degenerate neckpinch constrains the exponent. At a tip \(X(t)\) approaching the singular point \(p\) at time \(T\), their curvature estimate gives \(H(X(t),t)\ge c(T-t)^{-(1-1/m)}\) for some \(c>0\) and an integer \(m\ge3\). Since \(u(X(t))=t\) and \(u(p)=T\), \eqref{goal} would imply
\[
 (T-t)^\theta\le C|\nabla u(X(t))|=\frac{C}{H(X(t),t)}\le\frac{C}{c}(T-t)^{1-1/m}.
\]
Letting \(t\nearrow T\), we obtain \(\theta\ge 1-1/m\).

\paragraph{Main results.}
Our first theorem establishes \eqref{goal} at every spherical singularity and every neck. Fix \(p\in S\) and translate \((p,u(p))\) to \((0,0)\). Rotate the coordinates so that the tangent flow is given by \eqref{intro:cylinder}. We continue to write \(u\) and \(S\) for the translated arrival time \(X\mapsto u(p+X)-u(p)\) and the translated critical set \(S-p\), respectively. Write \(X=(x,z)\in\R^{d+1}\times\R^k\), where \(x\) is transverse to the axis and \(z\) lies along it. By the Hessian formula of Colding and Minicozzi \cite[Proposition~3.1]{CMu}, we have
\begin{equation}\label{intro:taylor}
 u(X)=-\frac{|x|^2}{2d}+o(|X|^2),\qquad \nabla u(X)=-\frac1d(x,0)+o(|X|).
\end{equation}
For any fixed \(c>0\), \eqref{intro:taylor} implies \(|u(X)|^{1/2}\le C_c|\nabla u(X)|\) whenever \(|x|\ge c|X|\) and \(|X|\) is sufficiently small. This proves \eqref{goal} at a spherical singularity. At a neck, the Hessian vanishes in the axial direction, and the estimate leaves open the case \(|x|=o(|z|)\). To measure the variation of \(u\) along the axis, we fix a small \(r_0>0\) and consider the \textbf{maximal arrival time} on each transverse disk,
\[
 \Phi(z):=\max_{|x|\le r_0}u(x,z).
\]
Colding and Minicozzi \cite[proof of Lemma~2.3]{CMreg} first used this maximization to find a point on each transverse plane where \(\nabla_x u=0\). Guo \cite[(3.16)]{Guo} denoted the maximal value by \(u_{\max}(z)\) and derived a one-sided monotonicity property in the course of a contradiction argument \cite[Proposition~3.19]{Guo}.

To distinguish the two types of necks, consider the rescaled hypersurfaces \((-t)^{-1/2}M_t\) as \(\tau:=-\log(-t)\to\infty\). By Sun, Wang, and Xue \cite[Theorem~1.4]{SWX}, either the leading term of the height over the tangent cylinder is quadratic in \(y:=z/\sqrt{-t}\) and of order \(\tau^{-1}\), as in \eqref{swx}, or the height decays exponentially in \(\tau\) on compact sets, as in \eqref{fast}. We call the neck \textbf{nondegenerate} in the first case and \textbf{degenerate} in the second.

\begin{theorem}[Spatial \L{}ojasiewicz inequality]\label{main}
At every spherical singularity or neck \(p\), the spatial \L{}ojasiewicz inequality \eqref{goal} holds for some \(C,r>0\) and \(\theta\in[1/2,1)\).
At a spherical point, we can take \(\theta=1/2\). At a neck, exactly one of the following
alternatives holds locally in the translated coordinates.
\begin{enumerate}
\item The neck is nonisolated. The critical set is a real analytic arc on which \(u=0\), and
\begin{equation}\label{eq:arc-gradient}
 \dist(X,S)+|u(X)|^{1/2}\le C|\nabla u(X)|.
\end{equation}
\item The neck is nondegenerate and isolated in \(S\). With the logarithmic factor \(\Lambda(s):=\log(1/s)\) for \(0<s<1\)
and both quotients extended continuously at zero, we have
\begin{equation}\label{log}
 \frac{|X|}{\Lambda(|X|)}
   +\sqrt{\frac{|u(X)|}{\Lambda(|u(X)|)}}\le C|\nabla u(X)|.
\end{equation}
In particular, \eqref{goal} holds for every \(\theta\in(1/2,1)\).
\item The neck is degenerate and isolated in \(S\). For some integer \(m_*\ge3\),
\(\kappa\ne0\) and sufficiently small fixed \(r_0>0\),
\begin{subequations}
\begin{gather}
 \Phi(z)=\kappa z^{m_*}+o(|z|^{m_*}),\label{poly:a}\\*
 |X|^{m_*-1}+|u(X)|^{1-1/m_*}\le C|\nabla u(X)|.\label{poly:b}
\end{gather}
\end{subequations}
Neither exponent in \eqref{poly:b} can be decreased.
\end{enumerate}
\end{theorem}

Sun and Xue \cite[Theorem~1.7]{SX} proved that, under their hypotheses, a nondegenerate neck is isolated up to and including the singular time. Sun, Wang, and Xue \cite[Theorem~1.1(i)]{pass} proved isolation in a full spacetime neighborhood. At such a neck, \eqref{log} gives a logarithmic correction to the estimate with exponent \(1/2\). For degenerate necks, Sun, Wang, and Xue \cite[Theorem~1.1(iii)]{SWX} proved that the set of these necks is locally contained in a \(C^{2,\alpha}\) curve in spacetime for \(0<\alpha<\min\{1,2/d\}\). Under mean convexity, Theorem~\ref{main} gives a dichotomy. Near a nonisolated neck the entire singular set coincides with a real analytic arc in a single time slice. At an isolated degenerate neck, \(\Phi\) vanishes to finite order \(m_*\), and the smallest admissible exponent in \eqref{goal} is \(1-1/m_*\). For higher-dimensional axes, Proposition~\ref{regimes} gives directional versions of \eqref{log} and \eqref{poly:b}.

To state our global result, recall that a \textbf{limit flow} at \(p\in S\) is a subsequential limit of the parabolic rescalings in \eqref{eq:scaling:a} with centers \((X_i,u(X_i))\to(p,u(p))\) and scales \(r_i\searrow0\). We call a flow \textbf{self-similar} if its slices are dilations or translations of a fixed hypersurface, including the case of a static flow. Since the centers may vary, Huisken's monotonicity formula alone does not imply self-similarity of a limit flow.

If every singularity is a spherical point or a neck, the spatial \L{}ojasiewicz inequality immediately implies the finiteness of singular times. The more precise local description of the critical set in Theorem~\ref{main}, together with the asymptotic estimates established in its proof, yields the following structure theorem.

\begin{theorem}[Structure of the singular set]\label{global}
If all singularities are spherical points or necks, then
\begin{equation}\label{eq:components}
 S=\{p_1,\dots,p_a\}\sqcup\bigsqcup_{j=1}^b\Gamma_j,
 \qquad \Gamma_j\simeq\Sph^1,\qquad u|_{\Gamma_j}=T_j,\qquad a,b<\infty .
\end{equation}
Here \(p_1,\ldots,p_a\) are isolated points and each \(\Gamma_j\) is an embedded real analytic circle. As \(t\nearrow T_j\), a connected component of \(M_t\) diffeomorphic to \(\Sph^1\times\Sph^{n-1}\) collapses onto \(\Gamma_j\). There are finitely many singular times and every limit flow is self-similar. For \(n=2\) the hypothesis holds automatically and the collapsing components along the circles are tori.
\end{theorem}

For closed mean convex surfaces in \(\R^3\), Theorem~\ref{global} establishes the finiteness of singular times and describes how components collapse to curves, as conjectured by White \cite[p.~533]{WhiteICM}. In this setting, it also resolves Ilmanen's conjecture on optimal partial regularity \cite[Problem~11]{IlmProblems}. Theorem~\ref{global} further answers Ilmanen's question on the self-similarity of blow-up limits \cite[Problem~6]{IlmProblems} and proves White's conjecture \cite[Conjectures~1 and~3]{WhiteNature} in the formulation of Choi, Haslhofer, and Hershkovits \cite[Conjecture~1.1]{CHH}.

Colding and Minicozzi \cite[Conjecture~1.6]{CMset} conjectured that the spacetime singular set has finitely many connected components. Under the hypotheses of Theorem~\ref{global}, this follows from \eqref{eq:components} since \(u\) is constant on each \(\Gamma_j\). For the level set flow of a closed connected two-convex hypersurface, Guo \cite[Theorem~1.2]{GuoTwo} proved that if there are only finitely many singular times, then the singular set is a finite disjoint union of points and compact \(C^1\) embedded curves. For flows with cylindrical singularities of arbitrary axis dimension, Zeng \cite[Theorem~1.4]{Zeng} obtained a conditional finiteness result under topological assumptions on the singular strata.

The real analyticity of the curves \(\Gamma_j\) in \eqref{eq:components} has a counterpart in the theory of minimal submanifolds. Under the closeness, no-holes and integrability hypotheses of Simon's cylindrical theory, Halavati and Spolaor \cite[Theorem~A]{HSanalytic} proved that the singular set near a multiplicity-one cylindrical tangent cone is locally a real analytic submanifold.

For surfaces of genus zero, Theorem~\ref{global} has the following consequence.
\begin{corollary}\label{cor:genus-zero}
Let \(M_0\subset\R^3\) be a smooth closed embedded mean convex surface. If every connected component of \(M_0\) has genus zero, then the singular set consists of finitely many isolated points.
\end{corollary}
\begin{proof}
Suppose that the singular set contains a circle \(\Gamma_j\) as in \eqref{eq:components}. By Theorem~\ref{global}, a component of \(M_t\) is a torus for all \(t<T_j\) sufficiently close to \(T_j\). Since there are only finitely many singular times, we may choose such a \(t\) to be regular. This contradicts White's result \cite[Theorem~1 and p.~319]{WhiteTopology} that the total genus of the components cannot increase between regular times. Hence \eqref{eq:components} gives the assertion.
\end{proof}

The Euclidean background metric plays a crucial role in proving that near each nonisolated neck the singular set is a real analytic arc, as asserted in Theorem~\ref{main}. For any nonempty closed set \(F\subset\R\), Tsiamis \cite[Theorem~1.1]{Tsiamis} constructed a noncompact mean convex ancient flow in \(\R\times\R^2\) whose singular set at the first singular time is \(F\times\{0\}\). The smooth ambient metric can be chosen arbitrarily close to the Euclidean metric in \(C^\infty_{\rm loc}\). Taking \(F\) to be a Cantor set shows that even the local conclusion about nonisolated points can fail for such metrics.

We use two properties of Euclidean space in the proof. First, if \(\Sigma_t\subset\R^{d+1}\) evolves by mean curvature flow, then \(\Sigma_t\times\R^k\) and all its fixed rotations also evolve by mean curvature flow. In Section~\ref{clocksec} we compare the evolution of each transverse section with that of the corresponding product solution. The error terms in \eqref{eq:axial-source} all vanish when the slope and the normalized support function are independent of the axial variable \(z\). Second, the support function equation \eqref{support} has no explicit dependence on \(z\). This allows us to vary the axial translation in \eqref{eq:translation} holomorphically and to prove the holomorphic extension in Proposition~\ref{step}, which is crucial for the dichotomy in Proposition~\ref{dich}. For a merely smooth ambient metric, the metric coefficients evaluated at the translated points need not depend analytically on the translation parameter.

\paragraph{Outline of the proof of Theorem~\ref{main}.}
We give the argument at a neck and translate the singularity to \((0,0)\). By \eqref{intro:taylor}, it suffices to consider sequences \(X=(x,z)\to0\) with \(|x|=o(|z|)\). Along such sequences, the quadratic approximation to \(u\) gives no control in the axial direction, since the tangent cylinder is invariant under translations along its axis.

The link between the geometry of the flow and the gradient estimate is the curvature at the moving center \((X,u(X))\). For \(X\notin S\) we seek a scale \(\rho\) at which the rescaled mean curvature is uniformly bounded. Indeed, by \eqref{eq:velocity} and \eqref{eq:scaling:b},
\[
 H^{X,u(X),\rho}(0,0)=\rho H(X,u(X))\le C
 \quad\Longrightarrow\quad
 |\nabla u(X)|=\frac1{H(X,u(X))}\ge\frac{\rho}{C}.
\]
We first examine the flow rescaled about the fixed singularity. Write \(v(\omega,y,\tau)\) for its height over the cylinder of radius \(\varrho:=\sqrt{2d}\), where \(\omega\in\Sph^d\), \(y=z/\sqrt{-t}\) and \(\tau=-\log(-t)\). As in \eqref{eq:measure}, we use the Gaussian measure \(\dd\gamma:=e^{-y^2/4}\dd y\dd\omega\) on \(\Sph^d\times\R\). At a nondegenerate neck, the convergence is polynomial in \(\tau\). By \eqref{swx},
\[
 v(\omega,y,\tau)=\frac{\varrho}{4\tau}(y^2-2)+o_{L^2_\gamma}(\tau^{-1}).
\]
At a degenerate neck, the convergence is exponential. More precisely, by \eqref{fast}, for some \(\mu>0\), every compact subset \(K\) of the cylinder and every integer \(h\ge0\), we have
\[
 \|v\|_{C^h(K)}\le C_{K,h}e^{-\mu\tau/2}.
\]

Parts~A and~B give a criterion for finding \(\rho\) in terms of the constant and linear terms of the graph recentered at \((X,u(X))\). At a nondegenerate neck, translating the quadratic term in \eqref{swx} produces the required linear term. This completes the argument in Part~B. At a degenerate neck the quadratic term is absent, and \eqref{fast} alone gives no lower bound for \(\rho\). In Part~C we use the extinction times of a family of product solutions to distinguish an isolated neck from a real analytic arc of necks. In the isolated case, Part~D recovers the linear term from the axial variation of these extinction times.

\paragraph{A. Controlling the error in the linearized equation.}
To track the growth of the constant and linear terms as the scale decreases, we need an error estimate relative to their size. The change in shape of a transverse section may be much larger than either term. We therefore compare the flow with a product solution obtained by translating a single evolving section along a fixed axis. Our aim is to bound the error in the linearized equation by the size of the difference between the two flows times a factor that tends to zero.

For the flow rescaled about \((X,u(X))\), we again denote the height over the cylinder by \(v(\omega,y,s)\), where \(s\) is logarithmic time relative to the new center. Since the graph need only be defined on part of the cylinder, we localize \(v\) using the cutoff in \eqref{eq:cutoff}, which depends on \(v\) and its first two derivatives. Let \(f\) be the difference between this localized height and the height of the product solution. Where the cutoff equals one, the error is quadratic by \eqref{eq:quadratic}. To control the derivatives of the cutoff, we show that if the graph first reaches the cutoff threshold at a given axial distance, then the Gaussian norm of \(f\) cannot be too small relative to the Gaussian weight at that distance.

More precisely, let \(\LL\) and \(\LL+\mathcal B_s\) denote the linearizations at the round cylinder and at the product solution, respectively. With the Gaussian norm of \eqref{eq:measure}, Proposition~\ref{gain} gives
\[
 \|\partial_s f-(\LL+\mathcal B_s)f\|_\gamma
 \le \frac{C\|f\|_\gamma}{\log^2(1/\|f\|_\gamma^2)} .
\]
The power two in the denominator allows us to integrate the relative error over the entire time interval during which the constant and linear terms grow.

\paragraph{B. From the constant and linear terms to a gradient bound.}
Suppose the constant and linear terms of \(f\) dominate the remaining terms at scale \(r\). We show that if their Gaussian norm is \(p_0\), then \(|\nabla u(X)|\ge c r p_0\).

Normalize the logarithmic time \(s\) so that \(s=0\) at \(t=u(X)-r^2\). By \eqref{eq:spectrum}, the positive eigenspaces of \(\LL\) are spanned by \(1,y,\omega_1,\ldots,\omega_{d+1}\). Let \(\Pi\) be the Gaussian orthogonal projection onto their sum and put \(p(s):=\|\Pi f(s)\|_\gamma\), so that \(p_0=p(0)\). Suppose that \(p(0)>0\) and \(\|(1-\Pi)f(0)\|_\gamma\le p(0)/4\). By Lemma~\ref{lem:gap} and \eqref{eq:growth:b}, this dominance persists until \(p(s)\) first reaches a small fixed number \(\delta_1\), at a time \(s_*\). The smallest positive eigenvalue is \(1/2\). Integrating the growth estimate \eqref{eq:growth:a} and using \eqref{eq:integrated:a} to control the accumulated error, we obtain as in \eqref{eq:integrated:b} and \eqref{scaleexit}
\[
 \log\frac{\delta_1}{p(0)}\ge\frac{s_*}{2}-C,\qquad
 \rho:=re^{-s_*/2}\ge c r p(0).
\]
We next show that \(|\nabla u(X)|\ge c\rho\). To this end, we rescale the flow about \((X,u(X))\) by the factor \(\rho^{-1}\) and study the resulting ancient limits. Since the axis of the backward cylinder is one-dimensional, each such limit is a shrinking round cylinder, a translating bowl or an ancient oval. This classification is due to Choi, Haslhofer, and Hershkovits \cite[Theorem~1.2]{CHHlow} for \(n=2\) and to Choi, Haslhofer, Hershkovits, and White \cite[Theorem~1.5]{CHHW} for \(n\ge3\).

To rule out the ancient oval, we use the rate of convergence to the backward cylinder. By \eqref{scaleexit}, \eqref{eq:past-jet:b} and \eqref{eq:interp}, the rescaled ancient limit converges exponentially to the cylinder as logarithmic time tends to \(-\infty\). Thus the convergence is fast in the sense of Choi and Haslhofer \cite{CH3}. By \cite[Theorem~1.3]{CH3}, the limit is either a shrinking round cylinder or a translating bowl. See also the earlier work of Bamler and Lai \cite[Theorem~1.5]{BL}.

The translating bowl is smooth at every time. If the origin were singular, the limit would therefore be a shrinking cylinder becoming extinct at time zero with its axis passing through the origin. The direction of its axis agrees with that of the backward cylinder, so its time \(-1\) slice coincides with the reference cylinder. By \eqref{eq:exit-slices} and the dominated convergence theorem, we obtain along the sequence
\[
 \delta_1=p(s_*)\le\|f(s_*)\|_\gamma\longrightarrow0,
\]
a contradiction. Thus smooth convergence near the origin gives \(\rho H(X,u(X))\le C\) by \eqref{eq:scaling:b}. Hence by \eqref{eq:velocity} and \eqref{scaleexit},
\[
 |\nabla u(X)|=\frac{1}{H(X,u(X))}\ge c\rho\ge c' r p(0).
\]
This proves the desired gradient estimate in Proposition~\ref{exit}.

At a nondegenerate neck, choose \(q:=|z|/B\) for a large fixed \(B\) and take \(r^2:=q^2+u(X)\), so that the initial slice is \(M_{-q^2}\). In the variables of \eqref{eq:time}, the leading term in \eqref{swx} is \(\varrho(y^2-2)/(4\tau)\), where \(\tau:=-2\log q\). Translating by \(\xi:=z/q\) gives
\[
 (y+\xi)^2-2=(y^2-2)+2\xi y+\xi^2 .
\]
Since \(|\xi|=B\), the linear term dominates the quadratic term even if the time translation cancels the constant term. Combining the constant, axial and transverse terms in \eqref{shifted}, we obtain from \eqref{eq:control} and \eqref{eq:grad}
\[
 |\nabla u(X)|\ge c r p(0)\ge c'\left(\frac q\tau+\sqrt{\frac{|u(X)|}{\tau}}\right).
\]
This gives \eqref{log} in Proposition~\ref{prop:quadratic}, and hence \eqref{goal} for every \(\theta\in(1/2,1)\), since \(s^\theta=o(\sqrt{s/\log(1/s)})\) as \(s\searrow0\).

\paragraph{C. Finding the first axial variation of the arrival time.}
At a degenerate neck the quadratic term in \eqref{swx} is absent. Our goal is to show that either \(\Phi\) vanishes identically near the origin or \(\Phi(z)=\kappa z^{m_*}+o(|z|^{m_*})\) for some \(m_*\ge3\) and \(\kappa\ne0\). The difficulty is that \(\Phi\) is defined by a maximization over transverse disks. We approximate it by functions of \(z\) for which we can control both the evolution and the axial derivatives.

At time \(-q^2\), let \(b(z)\) be the center of the transverse section at height \(z\) and \(g\) its normalized support function, as in \eqref{eq:section-data}. Translating the section along the tangent line to \(z\mapsto(b(z),z)\) gives a product hypersurface with slope \(a:=D_zb\). The remaining lifetime of the product solution in units of \(q^2\) is \(\phase(a,g)\) from Proposition~\ref{clock}. Its extinction time in the original time coordinate and the corresponding normalized quantity are
\[
 T_{\rm ext}:=-q^2+q^2\phase(a,g),\qquad U:=\phase(a,g)-1=\frac{T_{\rm ext}}{q^2}.
\]
Along the product solution \(T_{\rm ext}\) is fixed. Denoting the values of \(q\) and \(U\) after a logarithmic time interval of length \(L\) by \(q_+\) and \(U_+\), respectively, we obtain from \eqref{eq:clock-map}
\[
 q_+^2=e^{-L}q^2,\qquad q_+^2 U_+=q^2U,\qquad U_+=e^L U .
\]
For the actual flow we repeat this construction at times \(\tau_j:=\tau_0+jL\). Put \(q_j:=e^{-\tau_j/2}\) and \(U_j(z):=U(z,\tau_j)\). The axial derivatives in \eqref{eq:axial-source} now contribute an error \(E_j:=U_{j+1}-e^LU_j\). Thus
\[
 q_{j+1}^2U_{j+1}-q_j^2U_j=q_{j+1}^2E_j .
\]

The quantitative holomorphic extension in Section~\ref{complex} provides the analytic foundation for estimating \(E_j\). By Proposition~\ref{step}, if the section data satisfy the required smallness and separation conditions on an axial domain of radius \(D\), we can continue their holomorphic extension for a logarithmic time interval of length \(L\) on a domain of radius \((1-\rho)D\). The margin \(\rho D\) allows us to estimate axial derivatives by Cauchy's formula. Combining \eqref{loss:b} with the bound \(C_Lq_j/(\rho D)\) in \eqref{eq:continuation}, we obtain the summable error estimate \eqref{rec:a} for a suitable choice of the successive radii.

The core of the exponential decay argument is the dichotomy proved in Section~\ref{radii}. Let \(D_j\) be the decreasing radii of the complex axial domains on which we keep \(U_j\) small, chosen by \eqref{eq:max-radius}. If \(D_j\) decays exponentially along a subsequence, Proposition~\ref{lem:order} shows that \(q_j^2U_j\) has a nonzero homogeneous leading term whose degree determines the decay rate of the entire sequence.

The main difficulty is to rule out \(D_j\to0\) with subexponential decay. Forward iteration amplifies the error at step \(j\) by a factor of \(e^L\) at each subsequent step. We therefore prescribe \(U\) at a later time and solve its equation backwards, while evolving the slope and shape of the sections forwards. The holomorphic interpolation estimate of Lemma~\ref{interp} and the approximation in Lemma~\ref{twoends} then give \(\|U_j\|_{D_{j+1}}\to0\) along a subsequence for which the maximality of \(D_{j+1}\) gives a uniform positive lower bound in \eqref{mark}.

This yields the two alternatives in Proposition~\ref{dich}. If \(\inf_jD_j>0\), the section centers converge on a fixed domain and their limit parametrizes a real analytic arc of singular points with \(u=0\). The normal estimates \eqref{normal} in Proposition~\ref{prop:sheet} then give \eqref{eq:arc-gradient} and hence \eqref{goal} with \(\theta=1/2\). If \(D_j\to0\), then by \eqref{degree:a} and \eqref{degree:b} there are an integer \(m_*\ge3\) and a constant \(\kappa\ne0\) such that
\[
 D_j\asymp q_j^{2/m_*},\qquad q_j^2 U_j(z)=\kappa z^{m_*}+o(D_j^{m_*})
 \quad (|z|\le c_1D_j).
\]
Here \(\asymp\) denotes two-sided bounds up to positive constants independent of \(j\). Comparing the rescaled sections with shrinking round cylinders, we obtain \(\Phi(z)=\kappa z^{m_*}+o(|z|^{m_*})\) in Proposition~\ref{prop:arrival}.

\paragraph{D. Recovering the sharp gradient estimate.}
In the isolated case we must pass from the order \(m_*\) of \(\Phi\) to a lower bound of order \(m_*-1\) for \(|\nabla u|\) near the section centers. We cannot simply differentiate the remainder in \eqref{poly:a}. Instead, we differentiate the holomorphic functions \(U_j\) and recover the axial linear term needed in Part~B.

By \eqref{degree:b} of Proposition~\ref{dich}, the section centers \(b_j(z)\) are approximated by a single polynomial \(\beta(z)\). For \(X=(x,z)\ne0\) near the origin, choose \(j\) as in \eqref{choose} so that
\[
 q_j^2\asymp |z|^{m_*}+|x-\beta(z)|^2 .
\]
Since \(|b_j(z)-\beta(z)|=o(q_j)\) by \eqref{degree:b}, we have \(|x-b_j(z)|=O(q_j)\). After passing to a subsequence, we distinguish two cases. If \(|x-b_j(z)|\asymp q_j\), smooth convergence at a regular point of the limiting cylinder gives \(|\nabla u(X)|\ge c q_j\) by \eqref{eq:nonzero}. Otherwise \(|x-b_j(z)|=o(q_j)\), and \(|z|\asymp D_j\) by \eqref{eq:axial-scale:b}. The derivative estimate in \eqref{degree:b} then gives
\[
 q_j^2 U_j'(z)=m_*\kappa z^{m_*-1}+o(D_j^{m_*-1}).
\]
The most delicate geometric application of the estimates in Section~\ref{radii} is Proposition~\ref{lem:linear-mode}. We must show that the axial variation of the lifetime produces a linear term in the radial graph of the flow recentered at \(X\), with an error small enough to apply Proposition~\ref{exit}. To this end, we rotate the axis of the product solution, recenter its normal section at the extinction point and estimate the error in passing from the support function to the radial graph. The coefficient \(L_j\) of \(y\) in \eqref{positive} is the derivative of the radius of the round cylinder with the prescribed lifetime. Thus
\[
 L_j:=\frac{\dd}{\dd z}\left(\varrho q_j\sqrt{1+U_j(z)}\right)=\frac{\varrho q_j}{2\sqrt{1+U_j(z)}}U_j'(z),\qquad
 q_j|L_j|\asymp D_j^{m_*-1}.
\]
By \eqref{eq:positive-norm}, \eqref{eq:exit-data:b} and \eqref{eq:exit-data:c}, the positive modes dominate at a scale comparable to \(q_j\). Proposition~\ref{exit} gives \(|\nabla u(X)|\ge c q_j|L_j|\). Combining this bound with \eqref{eq:arrival-scale:a}, we obtain
\[
 |\nabla u(X)|\ge cD_j^{m_*-1},\qquad |X|\le CD_j,\qquad |u(X)|\le CD_j^{m_*} .
\]
Since \(m_*>2\), we also have \(q_j\asymp D_j^{m_*/2}\ge D_j^{m_*-1}\) for large \(j\). Thus both cases give \eqref{poly:b} and hence \eqref{goal} with \(\theta=1-1/m_*\). To see sharpness, we maximize \(u(x,z)-Ar^{m_*-2}|z-rv|^2\) as in \eqref{eq:penalty}, where \(v\) is a unit axial vector and \(A\) is a sufficiently large constant. At the maximizing points \(X_r\), \eqref{eq:critical:b} and \eqref{eq:critical:c} give
\[
 |X_r|\ge cr,\qquad |u(X_r)|\ge cr^{m_*},\qquad |\nabla u(X_r)|\le Cr^{m_*-1}.
\]
Hence neither exponent in \eqref{poly:b} can be decreased.

\paragraph{Outline of the proof of Theorem~\ref{global}.}
As observed by Colding and Minicozzi \cite[after Conjecture~1.4]{CMgrad}, the spatial \L{}ojasiewicz inequality implies the finiteness of singular times. Indeed, for each \(p\in S\), \eqref{goal} gives
\[
 X\in S\cap B_r(p)\quad\Longrightarrow\quad
 |u(X)-u(p)|^\theta\le C|\nabla u(X)|=0,
\]
and hence \(u\) is constant on \(S\cap B_r(p)\). Since \(S\) is compact, finitely many such balls cover \(S\), so \(u(S)\) is finite.

To determine the geometry of each singular time slice, we use the local alternatives in Theorem~\ref{main}. By \eqref{intro:taylor}, \eqref{log} and \eqref{poly:b}, spherical points and the necks in the last two alternatives are isolated. Near every other neck, Proposition~\ref{prop:sheet} identifies \(S\) with a real analytic arc. Compactness gives a finite cover by such arcs and isolated points. Each nonsingleton component is therefore a compact connected real analytic curve without boundary, hence a circle. To prove self-similarity, we compare the scales of the moving centers with those used in the local analysis. At a spherical point we obtain a shrinking sphere or a static plane by \eqref{eq:sphere-shift} and smooth convergence away from the extinction point. At a neck, Propositions~\ref{prop:quadratic}, \ref{prop:sheet} and~\ref{prop:power} give shrinking cylinders at the comparison scale and at larger scales. At smaller scales we use smooth convergence near regular points or apply Proposition~\ref{exit} as in Parts~B and~D. Finally, near a singular circle \(\Gamma\) of time \(T\), \eqref{eq:radial} gives \(\partial_\rho u=-\rho/(n-1)+o(\rho)\) uniformly at normal distance \(\rho\) from \(\Gamma\). Thus as \(t\nearrow T\), \(M_t\) meets each short normal ray exactly once at distance comparable to \(\sqrt{T-t}\). By \eqref{eq:tube-component:a}, these intersections form a component diffeomorphic to the unit normal bundle of \(\Gamma\), hence to \(\Sph^1\times\Sph^{n-1}\) since the normal bundle is orientable and therefore trivial \cite[p.~74]{Hat}.

After completing this manuscript, we learned from Professor Ao Sun that he and his collaborators Zhihan Wang and Jinxin Xue had independently proved a structure theorem for one-axis cylindrical singularities closely related to Theorem~\ref{global}.

\paragraph{Organization.}
Section~\ref{geometry} collects the geometric estimates and describes the two rates of convergence to a cylinder. In Sections~\ref{freq} and~\ref{sec:exit} we prove the Gaussian error estimate and the gradient bound after recentering, and apply them to nondegenerate necks. Section~\ref{clocksec} introduces the remaining lifetime of a product solution. In Section~\ref{complex} we extend the section data holomorphically in the axial variables. We use this extension in Section~\ref{radii} to prove the dichotomy for the axial radii. Section~\ref{polysec} converts the two alternatives into estimates for the arrival time and its gradient. We complete the proofs of Theorems~\ref{main} and~\ref{global} in Section~\ref{sing}.

\paragraph{Acknowledgement.} Hanbing Fang is supported by Hong Kong RGC grants No.~14300623 and No.~14304225. Yongheng Han is supported by the Project of Stable Support for Youth Team in Basic Research Field, Chinese Academy of Sciences (YSBR-001). Zhen Wang is supported by NSFC-12471058.

\paragraph{AI statement.}
As Ph.D. students, the authors first learned about the \L{}ojasiewicz inequality in a reading seminar on the work of Colding and Minicozzi. In early 2026, the authors tried to prove the \L{}ojasiewicz inequality for the arrival time using the asymptotic expansions of Sun and Xue \cite{SX} and Sun, Wang, and Xue \cite{pass,SWX}. They sought to relate the decay rate of the leading term in the expansion of the rescaled flow to the optimal exponent in \eqref{goal}. These initial attempts were unsuccessful.

In September 2026, the authors began using ChatGPT to explore this approach. At their direction, ChatGPT used asymptotic expansions to derive the inequality in the polynomial decay case and in the exponential decay case when the leading term has nonzero spherical average. ChatGPT also obtained several partial reductions when this average vanishes. With the assistance of ChatGPT, the authors subsequently completed the proof of the inequality at all spherical singularities and necks and established the structure theorem for the singular set. ChatGPT generated an initial draft of the manuscript, which the authors read and revised. The authors take full responsibility for the correctness of the arguments and results presented in this paper.

\section{Preliminaries on mean convex flows}\label{geometry}
Throughout the paper, \(K_t\subset\R^{n+1}\) denotes the evolving region, \(M_t:=\partial K_t\) its boundary, \(u\) the arrival time and \(S:=\Crit u\) the spatial singular set. On the regular part of \(M_t\) we write \(\nu\) for the outward unit normal, \(A\) for the second fundamental form and \(H:=\operatorname{tr}A\) for the mean curvature. With this convention \(H>0\) on round spheres. Along a regular trajectory \(X(t)\) moving in the normal direction at positive times, \eqref{intro:mcf} and \eqref{intro:arrival} give
\begin{equation}\label{eq:velocity}
 \frac{\mathrm d X}{\mathrm d t}=-H\nu,\qquad u(X(t))=t,\qquad \nabla u(X(t))=-\frac{\nu}{H}.
\end{equation}
We write \(B_r(P)\) for the open Euclidean ball of radius \(r\) centered at \(P\), and \(B_r:=B_r(0)\). For a spacetime point \((P,T)\) and a length \(r>0\), the \textbf{parabolic rescaling} about \((P,T)\) uses the coordinates \(Y:=(X-P)/r\) and \(s:=(t-T)/r^2\). In these coordinates we have
\begin{subequations}
\begin{gather}
 K^{P,T,r}_s:=r^{-1}(K_{T+r^2s}-P),\qquad u^{P,T,r}(Y):=\frac{u(P+rY)-T}{r^2},\label{eq:scaling:a}\\*
 \nabla u^{P,T,r}(Y)=r^{-1}\nabla u(P+rY),\qquad H^{P,T,r}(Y,s)=rH(P+rY,T+r^2s).\label{eq:scaling:b}
\end{gather}
\end{subequations}
Here \(K^{P,T,r}_s=\{Y:u^{P,T,r}(Y)\ge s\}\) within the rescaled
initial domain. We always rescale at times bounded away from the
initial time.

When studying a singular point \(p\), we translate \((p,u(p))\) to \((0,0)\) and keep the notation \(K_t,M_t,u\) for the translated objects. If the tangent flow has a \(k\)-dimensional axis, put \(d:=n-k\) and \(\varrho:=\sqrt{2d}\). After a rotation, the tangent flow and the corresponding splitting of the ambient space are
\[
 \Sph^d(\varrho\sqrt{-t})\times\R^k,\qquad
 X=(x,z)\in\R^{d+1}\times\R^k,\qquad t<0 .
\]
We use \(t\) for the mean curvature flow time, \(\tau\) for logarithmic time and \(q\) for the length scale. For a field \(V(X,t)\) we write \(\partial_t V\) for differentiation at fixed spatial coordinates. For a function \(a(t)\) of time alone we write \(\frac{\mathrm d a}{\mathrm d t}\). We use the same convention for the logarithmic time variables \(\tau\) and \(s\). The \textbf{axial coordinate} \(z\) and the \textbf{rescaled axial coordinate} \(y\) are related by
\begin{equation}\label{eq:time}
 \tau:=-\log(-t),\qquad q:=\sqrt{-t}=e^{-\tau/2},\qquad
 y:=\frac zq,\qquad \frac{\dd t}{\dd\tau}=q^2 .
\end{equation}
For a function \(f(z,t)\), put \(\widetilde f(y,\tau):=f(qy,-q^2)\). Using \eqref{eq:time} and differentiating at fixed \(y\) gives
\[
 \nabla_y\widetilde f=q\nabla_z f,\qquad
 \left(\partial_\tau+\tfrac12 y\cdot\nabla_y\right)\widetilde f
 =q^2\partial_t f .
\]

We parametrize the cylinder at time \(-1\) by \((\omega,y)\mapsto(\varrho\omega,y)\) on \(\mathcal C:=\Sph^d\times\R^k\). Let \(g_S\) be the standard metric on the unit sphere \(\Sph^d\), \(\dd\omega\) its volume measure and \(g_E\) the Euclidean metric on \(\R^k\). On the parameter domain, \(D\) denotes covariant differentiation with respect to \(g_S\oplus g_E\). We write \(\nabla_\omega\) and \(\nabla_y\) for differentiation in the two factors. Gaussian projections use the measure
\begin{equation}\label{eq:measure}
 \dd\gamma:=e^{-|y|^2/4}\dd y\dd\omega,\qquad
 \ip{f}{g}_\gamma:=\int_{\mathcal C}fg\,\dd\gamma,\qquad
 \Gnorm f^2:=\ip{f}{f}_\gamma .
\end{equation}
By \eqref{eq:measure}, \(\gamma(\mathcal C)=|\Sph^d|(4\pi)^{k/2}\). Rotational symmetry and integration by parts give, for \(1\le\alpha,\beta\le d+1\) and \(1\le i,j\le k\),
\begin{equation}\label{eq:moments}
 \frac{1}{|\Sph^d|}\int_{\Sph^d}\omega_\alpha\omega_\beta\,\dd\omega =\frac{\delta_{\alpha\beta}}{d+1},\qquad \frac{1}{\gamma(\mathcal C)}\int_{\mathcal C} y_i y_j\,\dd\gamma =2\delta_{ij}.
\end{equation}
Here \(\delta_{ij}\) denotes the Kronecker delta. The \textbf{spherical average} \(\av f:=|\Sph^d|^{-1}\int_{\Sph^d}f\,\dd\omega\) is taken at fixed axial coordinate and time.

We use \(\lfloor r\rfloor\) and \(\lceil r\rceil\) for the greatest integer at most \(r\) and the least integer at least \(r\), respectively. Positive constants \(c,C\) may change from line to line. Subscripts indicate dependence on additional parameters. For nonnegative quantities \(a,b\), we write \(a\lesssim b\) if \(a\le Cb\), and \(a\asymp b\) if \(cb\le a\le Cb\), uniformly over the indicated range. For \(b>0\), \(a\sim b\) means \(a/b\to1\). For a fixed compact set \(K\subset\mathcal C\) and \(m\ge0\), the notation
\[
 f=o_{C^m(K)}(b)\quad\text{means}\quad
 \frac{\|f\|_{C^m(K)}}{b}\longrightarrow0 .
\]
We use the same convention for \(L^2_\gamma\) and write \(O\) in place of \(o\) when the quotient stays bounded.

We may assume that \(H>0\) on the initial hypersurface. Indeed, on the initial interval of smooth existence, the mean curvature satisfies
\begin{equation}\label{eq:mean-evolution}
 (\partial_t-\Delta_{M_t})H=|A|^2H,\qquad H(\cdot,0)\ge0,
\end{equation}
where \(\Delta_{M_t}\) is the Laplacian of the induced metric on \(M_t\). By the strong maximum principle applied to \eqref{eq:mean-evolution}, if \(H\) vanishes at a positive time, then \(H(\cdot,0)\) vanishes identically on the corresponding component of \(M_0\) \cite[Sections~2.1 and~2.3]{Man}. This is impossible, since on such a component the position vector would satisfy
\[
 \Delta_{M_0}X=-H\nu=0,
\]
and hence each coordinate function would be constant by compactness. Thus \(H>0\) on \(M_{t_0}\) for every sufficiently small \(t_0>0\). Taking \(M_{t_0}\) as the initial hypersurface replaces \(u\) by \(u-t_0\) on \(K_{t_0}\) and leaves both \(\nabla u\) and \(u(X)-u(p)\) unchanged.

By Colding and Minicozzi \cite[Theorem~0.2]{CMunique}, \cite[Corollary~2.2 and Proposition~3.1]{CMu},
\(u\in C^{1,1}_{\rm loc}\), \(S\) is the spatial singular set and
the Hessian at a singularity is determined by its unique tangent flow.
Convergence to the tangent flow is smooth on compact sets at negative
rescaled times. In the splitting \(X=(x,z)\in\R^{d+1}\times\R^k\),
\begin{equation}\label{eq:hessian}
 u(0)=0,\qquad \nabla u(0)=0,\qquad
 D^2u(0)=-\frac1d
   \begin{pmatrix} I_{d+1}&0\\0&0_k\end{pmatrix}.
\end{equation}
Taylor expansion at the origin using \eqref{eq:hessian} gives
\begin{equation}\label{Hess}
 u(X)=-\frac{|x|^2}{2d}+o(|X|^2),\qquad \nabla u(X)=(-x/d,0)+o(|X|).
\end{equation}
Given \(0<\varepsilon\le1\), choose \(r_\varepsilon>0\) by \eqref{Hess} so that for \(0<|X|<r_\varepsilon\),
\begin{equation}\label{eq:Taylor-origin}
 \left|u(X)+\frac{|x|^2}{2d}\right|\le\frac{\varepsilon^2|X|^2}{4d},\qquad \left|\nabla u(X)+(x/d,0)\right|\le\frac{\varepsilon|X|}{2d}.
\end{equation}
If in addition \(|x|\ge\varepsilon|X|\), it follows from \eqref{eq:Taylor-origin} that
\begin{equation}\label{eq:cone}
 |\nabla u(X)|\ge\frac{|x|}{d}-\frac{\varepsilon |X|}{2d} \ge\frac{\varepsilon |X|}{2d},\qquad \frac{\varepsilon^2|X|^2}{4d}\le -u(X)\le\frac{|X|^2}{d}.
\end{equation}
On the other hand, if \(S\ni X_i=(x_i,z_i)\to0\) and \(X_i\ne0\), then \(\nabla u(X_i)=0\). By \eqref{Hess},
\[
 \frac{|x_i|}{d}=\left|\nabla u(X_i)+(x_i/d,0)\right|=o(|X_i|),
 \qquad |z_i|\sim |X_i|,\qquad u(X_i)=o(|z_i|^2).
\]
In particular, no such sequence exists if \(k=0\).

Next, we recall Haslhofer and Kleiner's estimates
\cite[Theorems~1.8, 1.10, 1.11 and Corollaries~4.6, 4.9]{HK}.
Fix \(t_0>0\) as above. Since \(M_{t_0}\) is compact and \(H>0\) on \(M_{t_0}\), it admits a noncollapsing constant \(\alpha_0>0\). Sheng and Wang \cite[Theorem~1.2]{ShengWang} proved interior noncollapsing up to the first singular time. Andrews \cite[Theorem~3 and Remark~(3)]{And} proved that the smooth flow preserves the two-sided estimate. By Haslhofer and Kleiner \cite[Theorem~1.5]{HK}, the same constant works for the level set flow for all \(t\ge t_0\). More precisely, at any regular point \((P,t)\) with \(t\ge t_0\),
put \(r_*:=\alpha_0/H(P,t)\). The interior and exterior tangent balls give
\begin{subequations}
\begin{gather}
 B_{r_*}(P-r_*\nu)\subset K_t,\qquad B_{r_*}(P+r_*\nu)\subset\R^{n+1}\setminus K_t ,\label{eq:balls:a}\\*
 Q\in M_t \quad\Longrightarrow\quad |Q-P\mp r_*\nu|^2\ge r_*^2 \quad\Longrightarrow\quad |\ip{Q-P}{\nu}|\le |Q-P|^2/(2r_*).\label{eq:balls:b}
\end{gather}
\end{subequations}
On the \textbf{backward parabolic cylinder} \(\mathcal P(P,t,r):=B_r(P)\times(t-r^2,t]\), the local estimate is
\begin{equation}\label{eq:curvature}
 H(P,t)\le r^{-1}\quad\Longrightarrow\quad
 \sup_{\mathcal P(P,t,c r)} r^{j+1}|\nabla^j A|\le C_j,\qquad j\ge0,
\end{equation}
provided the flow is defined on \(\mathcal P(P,t,r)\). By \cite[Theorem~1.8]{HK}, we may take \(c=c(n,\alpha_0)\in(0,1)\) and \(C_j=C_j(n,\alpha_0)\), independently of \(P,t,r\). At a boundary point
with an interior tangent ball of radius \(b\), the viscosity mean curvature
is at most \(n/b\), so \eqref{eq:curvature} at \(r\le b/n\) gives regularity.

Let \((P_i,T_i)\) be spacetime points with \(T_i\) bounded away from the initial time, and let \(r_i>0\) tend to zero. We write \(K^i_s:=K_s^{P_i,T_i,r_i}\) for the rescaled regions in \eqref{eq:scaling:a}. Passing to a subsequence, we may assume that the closed spacetime tracks of \(K^i_s\) converge locally in the Hausdorff sense to a closed set with time slices \(K_s^\infty\). By Haslhofer and Kleiner \cite[Proposition~4.3 and Corollary~4.6]{HK}, the boundaries converge locally in the Hausdorff sense to the boundary of the limiting track, and each compact subset of its interior lies in the interior of the approximating tracks for large \(i\).
For a nonempty ancient limit, let
\[
 T_\infty:=\sup\{s:K_s^\infty\ne\varnothing\}
\]
be its \textbf{extinction time}. By \cite[Theorem~1.10 and Corollary~4.9]{HK}, we have
\begin{equation}\label{eq:limit-slices}
 s<T_\infty\quad\Longrightarrow\quad
 K^\infty_s\ \text{is convex},\qquad
 \partial K^i_s\longrightarrow\partial K_s^\infty
 \quad\text{smoothly locally in spacetime}.
\end{equation}
By \cite[Theorem~1.11(4)]{HK}, if \(T_\infty<\infty\), then \(\dim K^\infty_{T_\infty}\le n-1\).
A static halfspace is allowed when the extinction time is infinite.

\begin{lemma}\label{lem:terminal-area}
Suppose \(T_\infty<\infty\). For \(s<T_\infty\) let \(\mu_s^\infty\) be the area measure of the smooth limiting hypersurface in \eqref{eq:limit-slices}, that is,
\[
 \mu_s^\infty(E):=\mathcal H^n(E\cap\partial K_s^\infty)
\]
for each Borel set \(E\subset\R^{n+1}\), where \(\mathcal H^n\) denotes \(n\)-dimensional Hausdorff measure. Then the area in each fixed ball \(B_A=B_A(0)\), \(A>0\), satisfies
\begin{equation}\label{eq:terminal-area}
 \lim_{s\nearrow T_\infty}\mu_s^\infty(B_A)=0.
\end{equation}
Moreover, for every \textbf{terminal point} \(P\in K_{T_\infty}^\infty\), the \textbf{Gaussian density} at \((P,T_\infty)\) satisfies
\begin{equation}\label{eq:terminal-density}
 \Theta^\infty(P,T_\infty):=
 \lim_{s\nearrow T_\infty}\int_{\R^{n+1}}
 \frac{e^{-|Y-P|^2/(4(T_\infty-s))}}{(4\pi(T_\infty-s))^{n/2}}
 \,\dd\mu_s^\infty(Y)>1 .
\end{equation}
\end{lemma}
\begin{proof}
We first prove \eqref{eq:terminal-area}. The level set flow with mean convex initial data has the Brakke measure
of the reduced boundary, with equality in the evolution formula
\cite[Theorem~1.1]{MS}. The associated modulo-two chain has zero
boundary since it is itself a boundary. The regular set has multiplicity
one, and the singular tangents are multiplicity-one round shrinkers
\cite{White}, \cite[Corollary~4.9]{HK}, \cite[Theorem~0.2]{CMunique}. In particular the flow is \textbf{unit-regular}, that is, every spacetime point of Gaussian density one is regular.
Let \(\mu_s^i\) denote the corresponding area measure of the \(i\)-th rescaled flow. By Huisken's monotonicity formula for Brakke flows \cite{Huisken,Ilm}, for each ball \(B_r(P)\) we have
\begin{equation}\label{eq:area}
 \mu_s^i(B_r(P))
 \le e^{1/4}(4\pi r^2)^{n/2}
 \int (4\pi r^2)^{-n/2}e^{-|Y-P|^2/(4r^2)}\dd\mu_s^i(Y)
 \le C r^n .
\end{equation}
Here \(C\) depends only on the entropy of the initial hypersurface, which is finite by smoothness and compactness. By \eqref{eq:limit-slices}, the bound \eqref{eq:area} passes to \(\mu_s^\infty\) for every \(s<T_\infty\).

Fix \(A>0\) and \(\epsilon>0\). Since \(\dim K^\infty_{T_\infty}\le n-1\), we have \(\mathcal H^n(K^\infty_{T_\infty})=0\). By compactness we can cover \(K^\infty_{T_\infty}\cap\overline B_A\) by finitely many open balls \(B_{r_l}(P_l)\) with \(\sum_l r_l^n<\epsilon\). For \(s\) sufficiently close to \(T_\infty\), these balls also cover \(K^\infty_s\cap\overline B_A\). Otherwise there would be \(s_j\nearrow T_\infty\) and points
\[
 Y_j\in (K^\infty_{s_j}\cap\overline B_A)\setminus\bigcup_l B_{r_l}(P_l).
\]
By closedness of the track, any limit point of \(Y_j\) would belong to \(K^\infty_{T_\infty}\cap\overline B_A\) and lie outside the cover. Hence by \eqref{eq:area},
\[
 K^\infty_s\cap\overline B_A\subset\bigcup_l B_{r_l}(P_l),
 \qquad
 \mu_s^\infty(B_A)\le C\sum_l r_l^n<C\epsilon .
\]
Thus we prove \eqref{eq:terminal-area} by letting \(\epsilon\downarrow0\). In particular, if we set \(\mu_s^\infty:=0\) for \(s\ge T_\infty\), then \(\mu_s^\infty\rightharpoonup0\) as \(s\nearrow T_\infty\).

We next prove \eqref{eq:terminal-density}. Fix \(P\in K^\infty_{T_\infty}\). By Huisken's monotonicity formula \cite{Huisken,Ilm}, the limit in \eqref{eq:terminal-density} exists and equals the Gaussian area of the time \(-1\) slice of any tangent flow at \((P,T_\infty)\). The tangent flow is backward self-similar. To rule out a halfspace at time \(-1\), suppose that the rescalings about \((P,T_\infty)\) at scales \(\lambda_j\downarrow0\) converge to such a halfspace. Choose a closed ball \(\overline B_b(Z)\) in its interior with \(b>\sqrt{2n}\). By smooth convergence at time \(-1\), this ball lies inside the rescaled regions for all large \(j\). Shrinking-ball comparison gives, for \(0<t<b^2/(2n)-1\),
\[
 \varnothing\ne\overline B_{\sqrt{b^2-2n(1+t)}}(Z)\subset\lambda_j^{-1}(K^\infty_{T_\infty+\lambda_j^2t}-P)=\varnothing .
\]
This contradicts the definition of \(T_\infty\). Thus by \cite[Theorem~1.11]{HK}, the time \(-1\) slice of the tangent hypersurface is a round sphere or cylinder. Up to rotation this slice is \(\Sph^m(\sqrt{2m})\times\R^{n-m}\), where \(1\le m\le n\) is the dimension of the spherical factor. Integration over the Euclidean factor gives
\[
 \Theta^\infty(P,T_\infty)
 =(4\pi)^{-m/2}|\Sph^m|(2m)^{m/2}e^{-m/2}>1 .
\]
To see the last strict inequality, write \(\Sigma_t\) for the tangent hypersurface at time \(t<0\) and fix \(Q\in\Sigma_{-1}\). For \(t<-1\) put
\[
 I(t):=\int_{\Sigma_t}\frac{e^{-|Y-Q|^2/(4(-1-t))}}{(4\pi(-1-t))^{n/2}}\,\dd\mathcal H^n(Y).
\]
Since \(\Sigma_t=\sqrt{-t}\,\Sigma_{-1}\), changing variables by \(Y=\sqrt{-t}\,Z\) gives \(\lim_{t\to-\infty}I(t)=\Theta^\infty(P,T_\infty)\). On the other hand, \((Q,-1)\) is regular, so \(\lim_{t\nearrow-1}I(t)=1\). Equality in Huisken's monotonicity formula on the whole interval would imply that \(\Sigma_t\) shrinks about \((Q,-1)\), whereas its spherical factor has radius \(\sqrt{2m}\) at time \(-1\). The monotonicity is therefore strict between the two limits, which proves \eqref{eq:terminal-density}.
\end{proof}

\begin{proposition}\label{round}
Let \(\overline B_a^{\,d+1}\) denote the closed ball of radius \(a\) centered at the origin in the transverse space \(\R^{d+1}\). Rescale about \((P_i,T_i)\) in units \(r_i\to0\), with \(T_i\)
bounded away from the initial time. Suppose at time \(-1\) we have local convergence
of the closed regions and their boundaries to
\(\overline B_a^{\,d+1}\times\R^k\) and its boundary, \(a>0\).
Write \(T_*:=-1+a^2/(2d)\). Then the limiting regions satisfy
\begin{equation}\label{eq:round-limit}
 K_s^\infty=\overline B_{\sqrt{2d(T_*-s)}}^{\,d+1}\times\R^k
       \quad(-1\le s\le T_*),
\end{equation}
and \(K_s^\infty=\varnothing\) for \(s>T_*\). In particular, if
\(Y_i:=(X_i-P_i)/r_i\to(B,Z)\) with \(B\in\R^{d+1}\), \(Z\in\R^k\) and \(|B|<a\), then
\begin{equation}\label{roundtime}
 \frac{u(X_i)-T_i}{r_i^2}\longrightarrow T_*-\frac{|B|^2}{2d}.
\end{equation}
For \(B\ne0\) the points are eventually regular and
\(r_i^{-1}|\nabla u(X_i)|\to |B|/d\).
\end{proposition}
\begin{proof}
Write \(K_s^i:=K_s^{P_i,T_i,r_i}\). By the compactness results of Haslhofer and Kleiner \cite[Proposition~4.3 and Corollaries~4.6 and~4.9]{HK}, after passing to a subsequence we obtain an ancient limit \(K^\infty\) with the convergence in \eqref{eq:limit-slices} for \(s<T_\infty\). We first claim that \(T_\infty>-1\), so that the assumed convergence at time \(-1\) is smooth.
For \(Z\in\R^k\) and \(0<b<a\), the closed ball
\(\overline B_b((0,Z))\) misses the boundaries at time \(-1\)
and intersects the regions for large \(i\). Thus it is contained
in \(K^i_{-1}\). Shrinking-ball comparison yields
\begin{equation}\label{eq:ball-flow}
 \overline B_{\sqrt{b^2-2n(s+1)}}((0,Z))\subset K^i_s,\qquad
 0\le s+1<b^2/(2n).
\end{equation}
By \eqref{eq:ball-flow} and convergence of the spacetime tracks, \(T_\infty\ge-1+b^2/(2n)>-1\). Hence \eqref{eq:limit-slices} gives
\[
 K^\infty_{-1}=\overline B_a^{\,d+1}\times\R^k,\qquad
 \partial K^i_{-1}\longrightarrow \Sph^d(a)\times\R^k
 \quad\text{smoothly on compact sets}.
\]
Letting \(b\uparrow a\) in \eqref{eq:ball-flow} after taking \(i\to\infty\), we obtain \(L:=\{0\}\times\R^k\subset K^\infty_s\) for \(0\le s+1<a^2/(2n)\). For any closed convex \(C\supset L\),
\[
 Y\in C,\ W\in L
 \quad\Longrightarrow\quad
 (1-j^{-1})Y+j^{-1}(jW)\in C
 \quad\Longrightarrow\quad Y+W\in C .
\]
Thus \(K^\infty_s=C_s\times\R^k\), with \(C_s\subset\overline B_a\)
by nesting. We now show that this splitting persists up to the extinction time of the round factor. On the interval just obtained, the slice at each interior time is smooth since a later slice is nonempty. If \(X(\omega,s)\) parametrizes \(\partial C_s\), the product parametrization \((X(\omega,s),y)\) has normal \((\nu_{C_s},0)\) and second fundamental form \(A_{\partial C_s}\oplus0_k\). Hence
\[
 \ip{\partial_sX}{\nu_{C_s}}=-H_{\partial C_s}.
\]
By uniqueness for the smooth compact flow starting at \(\partial B_a\), the factor remains round. Its radius satisfies
\begin{equation}\label{eq:radii}
 \frac{\mathrm d a}{\mathrm d s}=-\frac d{a(s)},\qquad
 a(s)^2=a^2-2d(s+1).
\end{equation}
Put \(s_0:=-1\), \(a_j:=a(s_j)\) and \(s_{j+1}:=s_j+a_j^2/(4n)\). At \(s_j\) every ball of radius \(b<a_j\) centered on \(L\) is strictly inside the cylinder. Applying the comparison in \eqref{eq:ball-flow} at \(s_j\) and letting \(b\uparrow a_j\) gives the splitting for \(0\le s-s_j<a_j^2/(2n)\). In particular \(s_{j+1}\) is an interior time of this interval, and \eqref{eq:radii} gives
\begin{equation}\label{eq:recurrence}
 a_{j+1}^2=a_j^2-2d(s_{j+1}-s_j)
          =\left(1-\frac d{2n}\right)a_j^2 .
\end{equation}
It follows from \eqref{eq:recurrence} that
\[
 a_j^2=a^2(1-d/(2n))^j,\qquad
 \lim_j s_j=-1+\frac{a^2}{4n}\sum_{j\ge0}(1-d/(2n))^j=T_*.
\]
Thus the intervals \([s_j,s_{j+1}]\) cover \([-1,T_*)\), and the splitting in \eqref{eq:round-limit} persists up to the extinction time of the round factor.
Closedness and nesting give \(L\subset K^\infty_{T_*}
\subset\bigcap_jK^\infty_{s_j}=L\). A nonempty later slice would
force \(K^\infty_{T_*}\) to have interior. The argument includes
\(k=0\), with \(L=\{0\}\). Thus we prove \eqref{eq:round-limit}, including the extinction slice.

To prove \eqref{roundtime}, put \(s_B:=T_*-|B|^2/(2d)\). Take \(0<\epsilon<s_B+1\).
If \(B\ne0\) also take \(\epsilon<|B|^2/(2d)\). Then
\[
 2d(T_*-s_B+\epsilon)=|B|^2+2d\epsilon>|B|^2,
 \qquad 2d(T_*-s_B-\epsilon)=|B|^2-2d\epsilon<|B|^2.
\]
For \(B=0\) the later slice is empty. To see the two inclusions for the approximating flows, put \(Y:=(B,Z)\). At \(s_B-\epsilon\) a closed ball about \(Y\) of sufficiently small positive radius lies strictly inside the limiting cylinder. Smooth convergence of the boundaries excludes the approximating boundaries from this ball for large \(i\), and convergence of the regions gives a point of \(K^i_{s_B-\epsilon}\) in its interior. Thus the entire ball lies in \(K^i_{s_B-\epsilon}\). For the other inclusion, if \(Y_i\in K^i_{s_B+\epsilon}\) along a subsequence, local Hausdorff convergence of the spacetime tracks gives \(Y\in K^\infty_{s_B+\epsilon}\), a contradiction. This last argument also applies when \(s_B+\epsilon>T_*\).
Nesting and \eqref{eq:scaling:a} give
\[
 Y_i\in\operatorname{Int}K^i_{s_B-\epsilon}\setminus K^i_{s_B+\epsilon}
 \quad\Longrightarrow\quad
 s_B-\epsilon\le (u(X_i)-T_i)/r_i^2\le s_B+\epsilon .
\]
Letting \(\epsilon\downarrow0\) proves \eqref{roundtime}. For \(B\ne0\) the convergence is smooth
around the crossing at \(s_B<T_*\), so \eqref{eq:velocity} and \eqref{eq:scaling:b} give
\[
 r_i H(X_i,u(X_i))\longrightarrow d/|B|,
 \qquad r_i^{-1}|\nabla u(X_i)|\longrightarrow |B|/d .
\]
Since the limiting flow in \eqref{eq:round-limit} is unique, the arrival times in \eqref{roundtime} and the rescaled gradients converge along the full sequence. This proves Proposition~\ref{round}.
\end{proof}

\begin{corollary}\label{cor:recognition}
Let \(K_s^\infty\) be a subsequential limit with \(0\in\partial K_0^\infty\). Suppose that for every integer \(A\ge1\) we can pass to a further subsequence to identify a regular round cylindrical slice of this limit at some time \(s_A\le-A\), of radius \(a_A\) and axis \(L_A\).
Then the entire limit is a shrinking round cylinder with a fixed axis and extinction time.
\end{corollary}
\begin{proof}
By \eqref{eq:round-limit} after scaling and translation,
\begin{equation}\label{common-slice}
 T_A:=s_A+\frac{a_A^2}{2d},\qquad
 K_s^\infty=\{Y:\dist(Y,L_A)^2\le 2d(T_A-s)\}\quad(s_A\le s\le T_A).
\end{equation}
Since the origin lies on the boundary track at time zero, \(T_A\ge0\) for every \(A\). Fix \(A,B\) and choose \(\max\{s_A,s_B\}<s<0\). By \eqref{common-slice}, the same region \(K_s^\infty\) is a round cylinder about both \(L_A\) and \(L_B\). Its axis consists precisely of the points in \(K_s^\infty\) farthest from \(\partial K_s^\infty\). Hence \(L_A=L_B\), and for any \(Y\in\partial K_s^\infty\) we have
\[
 2d(T_A-s)=\dist(Y,L_A)^2=\dist(Y,L_B)^2=2d(T_B-s).
\]
Thus \(T_A=T_B\). Since \(s_A\to-\infty\), \eqref{common-slice} determines the entire flow.
This proves the corollary.
\end{proof}

Next we recall the asymptotic expansion of Sun, Wang, and Xue \cite[Theorem~1.4]{SWX} at a cylindrical singularity. Suppose that the singularity is at \((0,0)\) and that the axis is \(\{0\}\times\R^k\), where \(1\le k<n\). As in \eqref{eq:time}, we write
\[
 \tau=-\log(-t),\qquad q=\sqrt{-t}=e^{-\tau/2},\qquad y=z/q .
\]
For large \(\tau\), we write \(q^{-1}M_{-q^2}\) locally as a normal graph over \(\Sph^d(\varrho)\times\R^k\), where \(d=n-k\) and \(\varrho=\sqrt{2d}\). We denote the graph function by \(v\), so that the graph is parametrized by
\[
 (\omega,y)\longmapsto\bigl((\varrho+v(\omega,y,\tau))\omega,y\bigr),
 \qquad \omega\in\Sph^d .
\]
When taking the Gaussian norm in \eqref{eq:measure}, we extend \(v\) by zero outside its domain.

In case \textup{(i)} of \cite[Theorem~1.4]{SWX}, the graph is defined for \(|y|\le c\sqrt{\tau}\) for some \(c>0\). There is a nonzero subspace \(E\subseteq\R^k\) such that
\begin{equation}\label{swx}
 v=\frac{\varrho}{4\tau}\Ql+o_{L^2_\gamma}(\tau^{-1}),\qquad
 \Ql(y):=|\pr_E y|^2-2\dim E .
\end{equation}
Here \(\pr_E\) is the orthogonal projection onto \(E\).

In cases \textup{(ii)} and \textup{(iii)} of \cite[Theorem~1.4]{SWX}, we put \(\mu:=\tfrac12\min\{1,2/d\}\). For every compact \(K\subset\Sph^d\times\R^k\) and integer \(h\ge0\) we have
\begin{equation}\label{fast}
 \|v\|_{C^h(K)}\le C_{K,h}e^{-\mu\tau/2}.
\end{equation}
To see \eqref{fast}, recall that the auxiliary product solution in \cite[Theorem~1.4(ii), (iii) and the paragraph following it]{SWX} has height \(O(e^{-\tau/d})\) for \(d\ge2\) and height zero for \(d=1\). In case \textup{(ii)} the remaining leading term decays at least as fast as \(e^{-\tau/2}\). Thus in both cases \(\Gnorm v\le Ce^{-\mu\tau}\). Choose a compact cylinder \(K'\) containing \(K\) in its interior and an integer \(j>h+n/2\). By Sobolev embedding, interpolation and smooth local convergence, we have
\[
 \|v\|_{C^h(K)}\le C_{K,j}\|v\|_{L^2(K')}^{1/2}\|v\|_{H^{2j}(K')}^{1/2}
 \le C_{K,j}\Gnorm v^{1/2}.
\]
This proves \eqref{fast}. The proofs of Theorems~\ref{main} and~\ref{global} use only this estimate in cases \textup{(ii)} and \textup{(iii)}.

\section{Gaussian estimates for the localized graph}\label{freq}
In this section, we compare the rescaled flow with a product solution near a shrinking cylinder.
In Proposition~\ref{gain} we estimate the error in the linearized equation in terms of the Gaussian norm of the difference of the two graph functions.
We then derive differential inequalities for the spectral projections of this difference in Lemma~\ref{lem:gap}.

Fix \(1\le k<n\). As in Section~\ref{geometry}, we write \(d=n-k\), \(\varrho=\sqrt{2d}\) and \(\mathcal C=\Sph^d\times\R^k\) for the parameter domain of the cylinder of radius \(\varrho\).
We use the measure \(\dd\gamma=e^{-|y|^2/4}\dd y\dd\omega\) and the norm \(\Gnorm{\cdot}\) in \eqref{eq:measure}.
We allow both the center and the initial scale of the rescaling to vary.
For a center \((X_0,T_0)\) and an initial length \(r_0>0\), put
\begin{equation}\label{eq:local-rescaling}
 q_s:=r_0e^{-s/2},\qquad
 \widetilde M_s:=q_s^{-1}\bigl(M_{T_0-q_s^2}-X_0\bigr).
\end{equation}
When \((X_0,T_0,r_0)=(0,0,1)\), the time \(s\) in \eqref{eq:local-rescaling} agrees with \(\tau\) in \eqref{eq:time}.

Suppose that a portion of \(\widetilde M_s\) is given by the radial graph \(X(\omega,y,s):=(r(\omega,y,s)\omega,y)\), where \(r:=\varrho+v\). Here \(v\) is the radial height in the coordinates of \eqref{eq:local-rescaling}.
Recall that \(D\) denotes covariant differentiation with respect to \(g_S\oplus g_E\) on \(\mathcal C\).
By Sun, Wang, and Xue \cite[Lemma~B.2, equation~(B.1)]{pass}, wherever \(v\) is sufficiently small in \(C^2\), we have
\begin{equation}\label{eq:graph}
 \partial_s v=\LL v+\mathcal Q(v,Dv,D^2v),\qquad
 \LL:=\Delta_y-\tfrac12 y\cdot\nabla_y+\tfrac1{2d}\Delta_\omega+1 .
\end{equation}
Here \(\Delta_y\) and \(\Delta_\omega\) are the Laplacians of \(g_E\) and \(g_S\), respectively, and \(\mathcal Q\) is smooth, independent of \(y\), and vanishes to second order at the origin. We abbreviate \(\mathcal Q(v,Dv,D^2v)\) by \(\mathcal Q(v)\).

We compare \(v\) with a solution \(\psi(\omega,s)\) of \eqref{eq:graph} independent of \(y\), following Sun, Wang, and Xue \cite[proof of Lemma~4.4, equation~(4.19)]{SWX}.
The corresponding product solution has radial function \(\rho:=\varrho+\psi\). We assume that \(\|\psi(\cdot,s)\|_{C^4(\Sph^d)}\le\eta e^{-as}\) for some \(a>0\) and sufficiently small \(\eta>0\).
We claim that the linearization of \(\mathcal Q\) at \(\psi\) involves only angular derivatives. In fact, let \(G\) denote the induced metric on the graph pulled back by \(X\). By differentiating \(X\), we obtain
\begin{equation}\label{eq:metric}
 G=(r^2g_S\oplus g_E)+\mathrm dr\otimes\mathrm dr,\qquad \nu=\pm\frac{(\omega-r^{-1}\nabla_\omega r,-\nabla_y r)} {\sqrt{1+r^{-2}|\nabla_\omega r|^2+|\nabla_y r|^2}} .
\end{equation}
By \eqref{eq:velocity} and \eqref{eq:local-rescaling}, the normal velocity satisfies
\[
 \ip{(\omega,0)}{\nu}\,\partial_s r
 =\ip{\partial_s X}{\nu}
 =\ip{\operatorname{tr}_G D^2X+\tfrac12 X}{\nu}.
\]
Here we may use \(D\) in place of the connection of \(G\) since the difference contributes a tangential vector.
The only term in \(D^2X\) containing second derivatives of \(r\) is \((\omega,0)D^2r\). Since \(\ip{(\omega,0)}{\nu}\ne0\) by \eqref{eq:metric}, division by this factor shows that the principal part of \eqref{eq:graph} is \(\operatorname{tr}_G D^2r\).
At \(r=\rho\), we have \(\nabla_y\rho=0\), so \eqref{eq:metric} gives
\begin{equation}\label{eq:angular}
 G^{-1}=A_s\oplus g_E^{-1},\qquad
 A_s:=\bigl(\rho^2g_S+\mathrm d_\omega\rho\otimes\mathrm d_\omega\rho\bigr)^{-1}.
\end{equation}
For a variation \(v=\psi+\varepsilon h\), write \(\mathcal Q'(\psi)h:=\left.\partial_\varepsilon\mathcal Q(\psi+\varepsilon h)\right|_{\varepsilon=0}\).
Since \(G\) depends only on \(r\) and \(Dr\), the principal part of the linearization of the right-hand side of \eqref{eq:graph} is, by \eqref{eq:angular},
\[
 \operatorname{tr}_{G}D^2h=A_s^{\alpha\beta}(\nabla_\omega^2h)_{\alpha\beta}+\Delta_y h ,
\]
where Greek indices refer to the sphere and repeated indices are summed. We write \(\nabla_\alpha\) for covariant differentiation in the corresponding angular direction. Subtracting the principal part of \(\LL h\) in \eqref{eq:graph}, we see that all axial second derivatives cancel in \(\mathcal Q'(\psi)h\).
Moreover, \(\mathcal Q\) commutes with the reflection \(y\mapsto-y\) and \(\psi\) is fixed by this reflection. Hence the coefficients of \(\nabla_y h\) in \(\mathcal Q'(\psi)h\) are odd in \(y\). Since they are independent of \(y\), they vanish.
Thus, writing \(g_S^{\alpha\beta}\) for the entries of the inverse spherical metric, we obtain
\begin{equation}\label{eq:linear}
 \mathcal B_s h:=\mathcal Q'(\psi)h
 =\left(A_s^{\alpha\beta}-\tfrac1{2d}g_S^{\alpha\beta}\right)
  (\nabla_\omega^2h)_{\alpha\beta}+b_s^\alpha\nabla_\alpha h+c_s h .
\end{equation}
Here \(b_s\) is an angular vector field and \(c_s\) is a scalar function. This proves the claim.

The coefficients of \(\mathcal B_s\), denoted collectively by \(\operatorname{coeff}\mathcal B_s\), depend smoothly on \(\psi,\nabla_\omega\psi,\nabla_\omega^2\psi\) and vanish at \(\psi=0\).
Using \eqref{eq:graph} for \(\psi\) and differentiating \eqref{eq:angular} in \(s\), we obtain from \eqref{eq:linear}
\begin{equation}\label{eq:coeff}
 \|\operatorname{coeff}\mathcal B_s\|_{C^2}
   +\|\partial_s \psi\|_{C^2}+\|\partial_s A_s\|_{C^0}
 \le C\|\psi\|_{C^4}\le C\eta e^{-as}
\end{equation}
whenever \(\psi\) is sufficiently small in \(C^4\).

For the localization argument we also need bounds for the spatial derivatives of \(\psi\) through order \(2n+20\). These follow from \eqref{eq:coeff} and parabolic regularity for large \(s\).
On \([s-1,s]\) the bounds for \(\|\psi\|_{C^4}\) and \(\|\partial_s\psi\|_{C^2}\) give uniform parabolic H\"older bounds for the angular derivatives of \(\psi\) through order two.
In local coordinates, differentiating \eqref{eq:graph} in an angular direction gives a linear equation for the corresponding derivative of \(\psi\). The principal coefficient is \(A_s\) by \eqref{eq:angular} and \eqref{eq:linear}. It is uniformly elliptic, and all coefficients are H\"older continuous.
Applying the interior Schauder estimates of Lieberman \cite[Theorem~4.9]{Lieberman} successively on smaller intervals ending at \(s\), we obtain \(\|\psi(\cdot,s)\|_{C^{2n+20}}\le C\).

The graph function \(v\) need not be defined on all of \(\mathcal C\). To compare it with \(\psi\) in \(L^2_\gamma\), we first claim that the local graphs which are sufficiently close to the cylinder agree on their common domain.
For a scalar function \(h\) on \(\mathcal C\), put
\begin{equation}\label{eq:jet-size}
 Jh:=\bigl(h^2+|Dh|^2+|D^2h|^2\bigr)^{1/2}.
\end{equation}
We write \(Jv<\delta\) on a set if a radial graph with this bound exists over the entire set.
By \eqref{eq:metric} and \eqref{eq:jet-size}, on any chart with \(Jv<3\delta\) we have
\begin{subequations}
\begin{gather}
 |\ip{\nu}{(\omega,0)}|=(1+r^{-2}|\nabla_\omega r|^2+|\nabla_y r|^2)^{-1/2}>\tfrac12,\label{eq:transverse:a}\\*
 |H|=|\ip{\operatorname{tr}_G D^2X}{\nu}|\le C .\label{eq:transverse:b}
\end{gather}
\end{subequations}
These bounds hold for all small \(\delta>0\), with \(C\) fixed.
By \eqref{eq:balls:a} and \eqref{eq:transverse:b}, both tangent balls have radii at least
\(r_*:=\alpha_0/C\) in the rescaled units. Fix \(\delta\) so that
\(6\delta<r_*\) and \(3\delta<\varrho/2\). Suppose two such graphs take distinct values at \((\omega,y)\), giving points \(P,Q\in\widetilde M_s\).
Then \(Q-P\) is parallel to \((\omega,0)\) and its length is less than \(6\delta\). By \eqref{eq:balls:b} and \eqref{eq:transverse:a},
\[
 \tfrac12|Q-P|<|\ip{Q-P}{\nu(P)}|
       \le \frac{|Q-P|^2}{2r_*},\qquad
 0<|Q-P|<6\delta<r_* .
\]
This contradicts \(|Q-P|<r_*\). Thus the local graph functions agree wherever their domains overlap.

We next check that the graph extends smoothly across each limit point of the region \(Jv\le2\delta\).
The interior tangent balls in \eqref{eq:balls:a} give a tangent ball of radius \(r_*\) at the limiting point, so the mean curvature there is at most \(n/r_*\) in the viscosity sense. Taking \(r=r_*/n\) in \eqref{eq:curvature}, we obtain regularity at this point.
By \eqref{eq:transverse:a}, the restriction of \((x,y)\mapsto(x/|x|,y)\) to the hypersurface has a smooth local inverse there.
Consequently the limiting graph satisfies \(Jv\le2\delta\) and extends to a neighborhood on which \(Jv<3\delta\).
Moreover, the curvature estimates \eqref{eq:curvature} and the lower bound in \eqref{eq:transverse:a} give uniform bounds for each fixed spatial derivative of \(v\) on these charts.
We work on sufficiently late slices so that the backward parabolic cylinders required in \eqref{eq:curvature} are available. These bounds are independent of the center and scale under the same hypotheses.

Take a smooth \(\chi\) with \(0\le\chi\le1\), equal to one on
\([0,1]\) and zero on \([4,\infty)\). Define the \textbf{localized height}
\begin{equation}\label{eq:cutoff}
 w:=\chi\bigl((Jv/\delta)^2\bigr)v
 \quad\text{on the charts with }Jv<3\delta
\end{equation}
and set \(w:=0\) elsewhere. Since every limit point of \(\{w\ne0\}\) lies in a chart with \(Jv<3\delta\), the function \(w\) is smooth on the whole cylinder in space and time.
By \eqref{eq:jet-size} and the \(C^4\) bound on \(\psi\), we may take \(\eta\) sufficiently small that \(J\psi\le\delta/2\). To estimate the error in the equation linearized at \(\psi\), put
\begin{equation}\label{eq:linear-error}
 f:=w-\psi,\qquad
 F:=\partial_s f-(\LL+\mathcal B_s)f,\qquad
 E_f:=\Gnorm f^2,\qquad \ell:=\log(1/E_f)\quad(E_f>0).
\end{equation}

Where \(Jv<\delta\), the cutoff in \eqref{eq:cutoff} equals one, so \(f=v-\psi\). Subtracting \eqref{eq:graph} for \(\psi\) from the equation for \(v\) and using \eqref{eq:linear} and \eqref{eq:linear-error}, we obtain by Taylor's formula
\begin{equation}\label{eq:quadratic}
 F=\mathcal Q(\psi+f)-\mathcal Q(\psi)-\mathcal Q'(\psi)f,\qquad |F|\le C(Jf)^2 .
\end{equation}

To estimate \(F\) where the cutoff varies, put \(\mathcal V:=\partial_s+\tfrac12 y\cdot\nabla_y\).
Since \(\mathcal V\) commutes with angular derivatives and \([\mathcal V,\partial_{y_j}]=-\tfrac12\partial_{y_j}\), it follows from \eqref{eq:graph} that
\begin{equation}\label{eq:commute}
 \mathcal V(\nabla_\omega^i\nabla_y^jv)
 =\nabla_\omega^i\nabla_y^j\bigl(\Delta_y v+\tfrac1{2d}\Delta_\omega v+v+\mathcal Q(v)\bigr)
     -\tfrac j2\nabla_\omega^i\nabla_y^jv .
\end{equation}
For \(i+j\le2\), the right-hand side of \eqref{eq:commute} involves at most four spatial derivatives of \(v\).
Applying the chain rule to \eqref{eq:cutoff} therefore gives \(|\mathcal V w|\le C\), including where \(\delta\le Jv\le2\delta\).
Since \(\mathcal V\psi=\partial_s\psi\), we have \(|\mathcal V f|\le C\) on the whole cylinder by \eqref{eq:coeff}. By \eqref{eq:graph} and \eqref{eq:linear-error}, we have
\[
 F=\mathcal V f-\Delta_y f-\tfrac1{2d}\Delta_\omega f-f-\mathcal B_s f .
\]
By \eqref{eq:curvature} and \eqref{eq:transverse:a}, the spatial derivatives of \(v\) through order \(2n+20\) are uniformly bounded on the charts in \eqref{eq:cutoff}. Thus \eqref{eq:cutoff} and \eqref{eq:linear-error} give the spatial bounds below. Applying \eqref{eq:commute} also for \(i+j=3\) bounds \(D\mathcal V w\). Since \(\partial_s f=\mathcal V f-\tfrac12 y\cdot\nabla_y f\), we obtain from \eqref{eq:linear} and \eqref{eq:coeff}
\begin{equation}\label{eq:global}
 |F|\le C,\qquad \sum_{j=0}^{2n+18}|D^j f|\le C,\qquad |\partial_s f|+|D\partial_s f|\le C(1+|y|).
\end{equation}

Related estimates for graphical functions over expanding cylindrical regions were obtained by Bamler and Lai \cite[Theorem~4.17 and Proposition~5.13]{BL} and Sun, Wang, and Xue \cite[Lemmas~4.3 and~4.4]{SWX}. Here we need an estimate for the difference from a time-dependent product solution in terms of the Gaussian norm of the difference itself. In particular, we prove that the error in the linearized equation is bounded by \(C\ell^{-2}\Gnorm f\).

Proposition~\ref{gain} is the key to estimating the growth of the positive modes of \(f\). The factor \(\ell^{-2}\) in \eqref{eq:gain} allows us to integrate the relative error even when the initial Gaussian norm of \(f\) is arbitrarily small. The difficulty is that the quadratic estimate \eqref{eq:quadratic} need not hold where the cutoff in \eqref{eq:cutoff} varies. Let \(D_0\) be the smallest value of \(|y|\) at which \(Jv=\delta\). By moving the ball of integration slightly toward \(y=0\), we obtain \(E_f\ge c e^{-D_0^2/4+cD_0}\) in \eqref{eq:loss-point}. The extra factor \(e^{cD_0}\) allows us to control the contribution of \(|y|\ge D_0\) relative to \(E_f\) using only the uniform bound for \(F\) in \eqref{eq:global}.

\begin{proposition}\label{gain}
Fix a time \(s\) at which \(\widetilde M_s\) is a radial graph of height \(v\) in a neighborhood of \(\Sph^d\times\{0\}\) and \(Jv(\omega,0,s)<\delta\) for every \(\omega\in\Sph^d\).
Then \(E_f(s)>0\) and, for \(\ell(s)\) sufficiently large,
\begin{equation}\label{eq:gain}
 \Gnorm F\le C\ell^{-2}\Gnorm f .
\end{equation}
Moreover, for each \(A_0>0\) there exists \(\varepsilon(A_0)>0\) with the following property. If \(Jv<\delta\) on \(\Sph^d\times\overline B_{A_0}\) at time \(s_0\) and
\(E_f(s)<\varepsilon(A_0)\) for all \(s\in[s_0,s_1]\), then \(Jv<\delta\) on
\(\Sph^d\times\overline B_{A_0}\) throughout \([s_0,s_1]\).
\end{proposition}
\begin{proof}
We first bound the Gaussian integral \(E_f=\int_{\mathcal C} f^2\,\dd\gamma\) in \eqref{eq:linear-error} from below in terms of \(Jf\) in \eqref{eq:jet-size} at one point.
Then we move the integration ball toward \(y=0\) to increase the Gaussian weight on the ball.

Fix \(s\) and a point \((\omega,y)\) with \(A:=Jf(\omega,y)>0\).
We claim that
\begin{equation}\label{mass}
 E_f\ge c A^{2+(n+4)/(2n+16)}\exp(-|y|^2/4+c|y|A^{1/(2n+16)}).
\end{equation}
Let \(h:=\varepsilon A^{1/(2n+16)}\), with \(\varepsilon>0\) small
enough that \(h\le1\) and the ball of radius \(3h\) lies in
product normal coordinates at \((\omega,y)\). Write
\(e:=(0,y/|y|)\), choosing any axial unit vector at \(y=0\), and set
\[
 B:=B_1(-2e)\subset\R^n,\qquad hB=B_h(-2he).
\]
Let \(P\) be the Taylor polynomial of degree \(2n+17\) of \(f\) at
the coordinate origin. In the space of polynomials of this degree
the \(L^2(B)\) norm controls every coefficient, uniformly in \(e\)
by rotation. Applying this observation to \(P(h\,\cdot)\) and using \eqref{eq:jet-size}, we obtain
\begin{equation}\label{eq:Taylor-coeff}
 \|P(h\,\cdot)\|_{L^2(B)}^2 \ge c\bigl(|f|^2+h^2|Df|^2+h^4|D^2f|^2\bigr)(\omega,y) \ge c h^4 A^2.
\end{equation}
With the bound for \(D^{2n+18}f\) in \eqref{eq:global}, we rescale \eqref{eq:Taylor-coeff} and apply Taylor's formula to obtain
\begin{equation}\label{eq:Taylor}
 \|P\|_{L^2(hB)}\ge c h^{n/2+2}A,\qquad \|f-P\|_{L^2(hB)} \le C h^{5n/2+18} =C\varepsilon^{2n+16} h^{n/2+2}A .
\end{equation}
These norms use coordinate volume, uniformly comparable to product
volume. Decrease \(\varepsilon\) so that \(C\varepsilon^{2n+16}<c/2\).
For every axial coordinate \(y'\) in the displaced ball, we know
\begin{equation}\label{eq:displaced}
 y\cdot(y'-y)\le-h|y|,\qquad
 |y'-y|\le3h,\qquad |y'|^2\le |y|^2-2h|y|+9h^2 .
\end{equation}
Restricting the integral in \eqref{eq:measure} to \(hB\) and using \eqref{eq:Taylor} and \eqref{eq:displaced}, we obtain
\[
 E_f\ge c e^{-|y|^2/4+h|y|/2-9h^2/4}\,h^{n+4}A^2 .
\]
Substitution of \(h=\varepsilon A^{1/(2n+16)}\) proves \eqref{mass}.

Let \(D_0\) be the supremum of the radii \(r\) such that \(Jv<\delta\)
on \(\Sph^d\times\overline B_r\). The central graph and compactness
of the rescaled hypersurface give \(0<D_0<\infty\), using \(k\ge1\).
By \eqref{eq:curvature} and \eqref{eq:transverse:a}, the graph extends to \(\Sph^d\times\overline B_{D_0}\). If \(Jv<\delta\) everywhere there, compactness
would extend the strict bound to a larger ball. Thus \(Jv=\delta\)
at some \(|y|=D_0\). Since \(\chi(1)=1\) and
\(\chi'(1)=\chi''(1)=0\), \(D^jw=D^jv\) for \(0\le j\le2\) at this point by \eqref{eq:cutoff}. Since \(J\psi\le\delta/2\), we obtain from \eqref{eq:linear-error} and \eqref{mass}
\begin{equation}\label{eq:loss-point}
 Jf\ge Jv-J\psi\ge\delta/2,\qquad E_f\ge c e^{-D_0^2/4+cD_0}>0,\qquad \ell\le D_0^2/4-cD_0+C .
\end{equation}
If \(Jv<\delta\) first fails on a fixed closed ball, \eqref{eq:curvature} and \eqref{eq:transverse:a} again give \(Jv=\delta\) somewhere on that ball at the first such time.
There \eqref{mass} implies \(E_f\ge c e^{-A_0^2/4}\), proving
persistence.

It remains to prove \eqref{eq:gain}. By \eqref{eq:loss-point}, \(D_0\ge\sqrt{\ell}\) for large \(\ell\).
Using \eqref{eq:global} in the Gaussian integral \eqref{eq:measure} and then applying \eqref{eq:loss-point}, we obtain
\begin{equation}\label{eq:outer}
 \int_{|y|\ge D_0}|F|^2\dd\gamma \le C\int_{D_0}^\infty r^{k-1}e^{-r^2/4}\dd r \le C(1+D_0)^k e^{-D_0^2/4} \le C E_f (1+D_0)^k e^{-cD_0} \le C E_f\ell^{-4}.
\end{equation}
The second inequality follows by writing \(r=D_0+t\) and using
\(r^2\ge D_0^2+t^2\). For \(|y|<D_0\), \eqref{eq:quadratic}
and \eqref{mass} give, with \(A:=Jf(\omega,y)\),
\begin{equation}\label{eq:weighted}
 |F|^2 e^{-|y|^2/4}
 \le C A^4 e^{-|y|^2/4}
 \le C E_f A^{(3n+28)/(2n+16)} e^{-c|y|A^{1/(2n+16)}} .
\end{equation}
On \(|y|\le\sqrt{\ell}\), the identity \(E_f=e^{-\ell}\) in \eqref{eq:linear-error} and the estimate \eqref{mass} give
\(A^{2+(n+4)/(2n+16)}\le C E_f e^{|y|^2/4}\le C e^{-3\ell/4}\).
Since \(2+(n+4)/(2n+16)<5/2\), we obtain from \eqref{eq:weighted}
\begin{equation}\label{eq:inner}
 \int_{|y|\le\sqrt{\ell}}|F|^2\dd\gamma
 \le C E_f\ell^{k/2}e^{-c\ell}
 \le C E_f\ell^{-4}.
\end{equation}
On the remaining annulus put \(t:=|y|A^{1/(2n+16)}\).
Since \(t^{3n+28}e^{-ct}\) is bounded and \(3n+28>k+8\), we obtain from \eqref{eq:weighted}
\begin{subequations}
\begin{gather}
 A^{(3n+28)/(2n+16)}e^{-c|y|A^{1/(2n+16)}} =|y|^{-(3n+28)}t^{3n+28}e^{-ct}\le C|y|^{-(3n+28)},\\*
 \int_{\sqrt{\ell}<|y|<D_0}|F|^2\dd\gamma \le C E_f\int_{\sqrt{\ell}}^\infty r^{k-1-(3n+28)}\dd r \le C E_f\ell^{(k-3n-28)/2}\le C E_f\ell^{-4}.\label{eq:annulus:b}
\end{gather}
\end{subequations}
Adding \eqref{eq:outer}, \eqref{eq:inner} and \eqref{eq:annulus:b} and taking square roots proves \eqref{eq:gain}.
\end{proof}

We now use \eqref{eq:gain} of Proposition~\ref{gain} to estimate the projections of \(f\) onto the eigenspaces of \(\LL\).
Writing \(L_y:=\Delta_y-\tfrac12 y\cdot\nabla_y\), we have \(\LL=1+L_y+(2d)^{-1}\Delta_\omega\) by \eqref{eq:graph}.
For a multi-index \(\alpha=(\alpha_1,\ldots,\alpha_k)\), write \(|\alpha|:=\sum_{i=1}^k\alpha_i\) and let \(\mathsf H_\alpha(y):=\prod_{i=1}^k(y_i-2\partial_{y_i})^{\alpha_i}1\) be the \textbf{monic Hermite polynomial}. For each integer \(l\ge0\), let \(Y_l\) be the restriction to \(\Sph^d\) of a homogeneous harmonic polynomial of degree \(l\) on \(\R^{d+1}\).
By \cite[Section~2.1, equation~(2.2)]{pass}, with the sign convention for \(\LL\) in \eqref{eq:graph}, we have
\begin{equation}\label{eq:spectrum}
L_y\mathsf H_\alpha=-\tfrac12|\alpha|\mathsf H_\alpha,\quad
 \Delta_\omega Y_l=-l(l+d-1)Y_l,
 \quad \LL(\mathsf H_\alpha Y_l)
 =\left(1-\tfrac{|\alpha|}2-\tfrac{l(l+d-1)}{2d}\right)\mathsf H_\alpha Y_l .
\end{equation}
For each \(l\), choose an orthonormal basis of the eigenspace of \(-\Delta_\omega\) with eigenvalue \(l(l+d-1)\). As \(Y_l\) ranges over these bases and \(\alpha\) over all multi-indices, the products in \eqref{eq:spectrum} form a complete orthogonal system in \(L^2_\gamma\). Integrating by parts with respect to the Gaussian measure in \eqref{eq:measure} and using the expression for \(\LL\) in \eqref{eq:graph}, we obtain
\begin{equation}\label{eq:energy}
 \ip{h}{\LL h}_\gamma
 =\Gnorm h^2-\Gnorm{\nabla_y h}^2-\tfrac1{2d}\Gnorm{\nabla_\omega h}^2 .
\end{equation}
All integrations below follow first with compact axial cutoffs
and then by dominated convergence, using the derivative bounds
in \eqref{eq:global} and polynomial growth of the individual modes.

\begin{lemma}\label{lem:gap}
Fix adjacent eigenvalues \(\lambda_+>\lambda_-\) of \(\LL\) in \eqref{eq:spectrum}. Denote by \(P_+\)
and \(P_-\) the Gaussian orthogonal projections onto the sums of the eigenspaces with eigenvalues
\(\ge\lambda_+\) and \(\le\lambda_-\), respectively. Set
\[
 w_\pm:=P_\pm f,\qquad p:=\Gnorm{w_+},\quad m:=\Gnorm{w_-},\qquad
 \varepsilon_s:=C(\eta e^{-as}+\ell^{-2}).
\]
For large \(\ell\) and small \(\eta e^{-as}\), under the central
graph hypothesis of Proposition~\ref{gain}, we have
\begin{equation}\label{split}
 \lambda_+p-\varepsilon_s\Gnorm f\le \frac{\mathrm d p}{\mathrm d s}\le p+\varepsilon_s\Gnorm f,\qquad \frac{\mathrm d m}{\mathrm d s}\le\lambda_-m+\varepsilon_s\Gnorm f .
\end{equation}
The constant \(C\) may depend on the fixed gap. At a zero of either
norm take its right derivative.
\end{lemma}
\begin{proof}
Since \(P_\pm\) are spectral projections, they commute with \(\LL\). Applying them to \eqref{eq:linear-error} gives
\begin{equation}\label{eq:projected-evolution}
 \partial_s w_\pm=\LL w_\pm+P_\pm(\mathcal B_s f+F).
\end{equation}
By \eqref{eq:spectrum}, \(\operatorname{im}P_+\) is finite dimensional. Let \(e_1,\ldots,e_J\) be an orthonormal basis of this space. Using \eqref{eq:linear} and \eqref{eq:coeff} and integrating the angular derivatives onto
the modes and coefficients gives
\begin{subequations}
\begin{gather}
 \Gnorm{P_+\mathcal B_s f}^2 =\sum_{j=1}^J|\ip{f}{\mathcal B_s^*e_j}_\gamma|^2 \le \Gnorm f^2\sum_{j=1}^J\Gnorm{\mathcal B_s^*e_j}^2 \le C\eta^2 e^{-2as}\Gnorm f^2,\label{eq:perturbation:a}\\*
 \Gnorm{\mathcal B_s w_+} \le p\left(\sum_{j=1}^J\Gnorm{\mathcal B_s e_j}^2\right)^{1/2} \le C\eta e^{-as}p .\label{eq:perturbation:b}
\end{gather}
\end{subequations}
Here \(\mathcal B_s^*\) denotes the adjoint with respect to \eqref{eq:measure}. By \eqref{eq:linear}, it involves at most two angular derivatives of the coefficients. Using \eqref{eq:spectrum} and taking the Gaussian inner product of \eqref{eq:projected-evolution} with \(w_+\), we obtain
\begin{equation}\label{eq:upper-projected}
 p\frac{\mathrm d p}{\mathrm d s}=\ip{w_+}{\LL w_+}_\gamma+
       \ip{w_+}{P_+(\mathcal B_s f+F)}_\gamma,\qquad
 \lambda_+p^2\le\ip{w_+}{\LL w_+}_\gamma\le p^2 .
\end{equation}
For \(p>0\), the Cauchy--Schwarz inequality, \eqref{eq:gain} of Proposition~\ref{gain} and \eqref{eq:perturbation:a} give
\[
 \frac{|\ip{w_+}{P_+(\mathcal B_s f+F)}_\gamma|}{p}
 \le \Gnorm{P_+\mathcal B_s f}+\Gnorm F\le\varepsilon_s\Gnorm f .
\]
Substituting this estimate into \eqref{eq:upper-projected} gives both bounds for \(\mathrm d p/\mathrm d s\) in \eqref{split}.

Put \(I_-:=\ip{w_-}{\LL w_-}_\gamma\). Integrating by parts once in the second-order term of \eqref{eq:linear} and using \eqref{eq:coeff} gives \eqref{eq:lower-form:a} below. The next two inequalities follow from the energy identity \eqref{eq:energy} and the spectral bound for \(\LL\) on \(\operatorname{im}P_-\), respectively.
\begin{subequations}
\begin{gather}
 |\ip{w_-}{\mathcal B_s w_-}_\gamma| \le C\eta e^{-as}\bigl(m^2+\Gnorm{\nabla_\omega w_-}^2\bigr),\label{eq:lower-form:a}\\*
 \tfrac1{2d}\Gnorm{\nabla_\omega w_-}^2 \le m^2-I_-,\label{eq:lower-form:b}\\*
 I_-\le\lambda_-m^2 .\label{eq:lower-form:c}
\end{gather}
\end{subequations}
Choose \(\delta_s:=C_0\eta e^{-as}<1\) with \(C_0\) large enough.
Combining \eqref{eq:lower-form:a} with \eqref{eq:lower-form:b} and then applying \eqref{eq:lower-form:c}, we obtain
\begin{equation}\label{eq:lower-projected}
 I_-+\ip{w_-}{\mathcal B_s w_-}_\gamma
 \le (1-\delta_s)I_-+C\delta_s m^2
 \le(\lambda_-+C_{\lambda_-}\delta_s)m^2.
\end{equation}
Taking the Gaussian inner product of \eqref{eq:projected-evolution} with \(w_-\), writing \(f=w_-+w_+\) and using \eqref{eq:gain}, \eqref{eq:perturbation:b} and \eqref{eq:lower-projected}, we obtain
\begin{align*}
 m\frac{\mathrm d m}{\mathrm d s}
 &\le(\lambda_-+C_{\lambda_-}\delta_s)m^2
     +m\bigl(\Gnorm{\mathcal B_s w_+}+\Gnorm F\bigr)
 \le\lambda_-m^2+\varepsilon_s m\Gnorm f .
\end{align*}
Thus we prove the bound for \(\mathrm d m/\mathrm d s\) in \eqref{split} for \(m>0\). Finally, if \(w_\pm(s)=0\), then by \eqref{eq:projected-evolution} the right derivative of \(\Gnorm{w_\pm}\) at \(s\) equals \(\Gnorm{P_\pm(\mathcal B_s f+F)}\). For \(w_+=0\) we use \eqref{eq:perturbation:a}. For \(w_-=0\) we have \(f=w_+\), so \eqref{eq:perturbation:b} applies. In both cases \eqref{eq:gain} bounds the contribution of \(F\). This proves \eqref{split} also at the zeros of \(p\) or \(m\).
\end{proof}

\section{Recentering and the logarithmic gradient estimate}\label{sec:exit}
In this section, we will derive a lower bound for \(|\nabla u|\) from the positive modes of the recentered graph. The criterion in Proposition~\ref{exit} applies in both \eqref{swx} and \eqref{fast}. In the quadratic case we apply this criterion in Proposition~\ref{prop:quadratic} to prove \eqref{log} on \(\{(x,z):|\pr_E z|\ge c|z|\}\) for each \(c>0\) and to establish self-similarity of all limit flows with centers in this set.
Recall from \eqref{swx} that
\[
 v=\frac{\varrho}{4\tau}\Ql+o_{L^2_\gamma}(\tau^{-1}),\qquad
 \Ql(y)=|\pr_E y|^2-2\dim E,
\]
where \(\pr_E\) denotes the orthogonal projection onto the subspace \(E\) of the axis.

Let \(X_i\to0\), \(t_i:=u(X_i)\) and \(r_i\downarrow0\). We use a
fixed rotation for each \(i\), suppressing it in the notation. For
a length \(\rho>0\), abbreviate the rescaling \(K_t^{X_i,t_i,\rho}\) in \eqref{eq:scaling:a} and its boundary by
\begin{equation}\label{eq:rescale}
 \mathcal K_i^\rho(t):=\rho^{-1}(K_{t_i+\rho^2t}-X_i),\qquad
 \mathcal M_i^\rho(t):=\partial\mathcal K_i^\rho(t).
\end{equation}
Taking \((X_0,T_0,r_0)=(X_i,t_i,r_i)\) in \eqref{eq:local-rescaling}, we write the rescaled hypersurface at logarithmic time \(s\) in terms of \eqref{eq:rescale} as
\begin{equation}\label{eq:slices}
 N_i(s):=e^{s/2}\mathcal M_i^{r_i}(-e^{-s})
       =r_i^{-1}e^{s/2}\bigl(M_{t_i-r_i^2e^{-s}}-X_i\bigr).
\end{equation}
Define \(f_i\) by \eqref{eq:cutoff} and \eqref{eq:linear-error} for this rescaling. Let
\(\Pi\) be the Gaussian orthogonal projection onto the positive spectral subspace
of \(\LL\) in \eqref{eq:graph}. By \eqref{eq:spectrum} and \cite[Table~1]{pass}, we have
\begin{equation}\label{eq:eigen}
 \LL 1=1,\qquad \LL y_j=\tfrac12 y_j,\qquad
 \LL\omega_l=\tfrac12\omega_l,\qquad
 \operatorname{im}\Pi=\spn\{1,y_1,\ldots,y_k,\omega_1,\ldots,\omega_{d+1}\}.
\end{equation}

The argument is related to the analysis of blow-up limits near nondegenerate cylindrical singularities by Sun, Wang, and Xue \cite[Theorem~4.2 and Claim~4.5]{pass}. We formulate a criterion in terms of the positive spectral projection of the difference from a product solution. The comparison with a product solution allows us to remove the change in shape of the transverse section before taking the projection.

\begin{proposition}\label{exit}
Suppose at \(s=0\) the rescaled domains converge to the solid round
cylinder of radius \(\varrho\), with smooth local convergence of \(N_i(0)\).
Take solutions \(\psi_i(\omega,s)\) of \eqref{eq:graph} independent of \(y\) and satisfying \(\|\psi_i(s)\|_{C^4}\le\eta_i e^{-as}\) for some fixed \(a>0\), with \(\eta_i\to0\)
and uniform \(C^{2n+20}\) bounds. If
\begin{equation}\label{eq:dominant}
 p_i:=\Gnorm{\Pi f_i(0)}>0,\qquad \Gnorm{(1-\Pi)f_i(0)}\le p_i/4,
\end{equation}
then
\begin{equation}\label{eq:exit-gradient}
 \liminf_{i\to\infty}\frac{|\nabla u(X_i)|}{r_i p_i}>0.
\end{equation}
Moreover, every limit flow based at \((X_i,t_i)\) on scales \(o(r_i)\) is self-similar.
\end{proposition}
\begin{proof}
We aim to find a scale \(Z_i\ge c r_i p_i\) at which every subsequential limit is regular at the origin. By \eqref{eq:velocity} and \eqref{eq:scaling:b}, a uniform bound for \(Z_iH(X_i,t_i)\) will then give \eqref{eq:exit-gradient}. Finally we compare an arbitrary scale \(\lambda_i=o(r_i)\) with \(Z_i\).

\smallskip\noindent\textbf{Step 1. Choose the scale \(Z_i\).}
We follow the positive spectral projection until its norm reaches a fixed small number \(\delta_1>0\).
Suppressing the index \(i\), we write \(p:=\Gnorm{\Pi f}\) and \(m:=\Gnorm{(1-\Pi)f}\) as in Lemma~\ref{lem:gap}.

By \eqref{eq:cutoff} and \eqref{eq:linear-error}, \(f_i(0)\) is uniformly bounded. Since \(f_i(0)\to0\) locally
uniformly, dominated convergence with respect to the Gaussian measure in \eqref{eq:measure} gives \(p_i\le\Gnorm{f_i(0)}\to0\).
In the region \(0<p\le\delta_1\), \(m\le p/4\), orthogonality and \eqref{eq:linear-error} give
\begin{equation}\label{eq:mode-cone}
 p^2\le E_f=p^2+m^2\le\tfrac{17}{16}p^2,\qquad 2\log(1/p)-\log(17/16)\le\ell\le2\log(1/p).
\end{equation}
Choose \(\delta_1>0\) so small that \(17\delta_1^2/16\) is below the
persistence threshold of Proposition~\ref{gain} for the unit axial ball.
Decreasing \(\delta_1\) if necessary and then taking \(i\) large, we have
\[
 \ell\ge\log(1/p),\qquad
 \varepsilon_s=C(\eta_i e^{-as}+\ell^{-2})\le 1/40
 \qquad(s\ge0)
\]
in this region. Initially the graph is small on the unit axial ball
by smooth convergence. By \eqref{eq:dominant}, we start in this region. As long as the inequalities defining the
region hold, Proposition~\ref{gain} ensures that the graph persists there. By \eqref{eq:spectrum}, we may apply \eqref{split} of Lemma~\ref{lem:gap}
with \((\lambda_+,\lambda_-)=(1/2,0)\). By \eqref{eq:eigen} and \eqref{eq:mode-cone},
\begin{subequations}
\begin{gather}
 \tfrac14p\le(\tfrac12-2\varepsilon_s)p\le \frac{\mathrm d p}{\mathrm d s} \le(1+2\varepsilon_s)p\le2p,\label{eq:growth:a}\\*
 \frac{\mathrm d}{\mathrm d s}(m-p/4)\le\varepsilon_s\Gnorm f -\tfrac14(\tfrac12p-\varepsilon_s\Gnorm f) \le(-\tfrac18+\tfrac52\varepsilon_s)p\le-p/16 \qquad (m=p/4).\label{eq:growth:b}
\end{gather}
\end{subequations}
Inequality \eqref{eq:growth:b} prevents a crossing of \(m=p/4\), including when
equality holds initially. Integrating \eqref{eq:growth:a} gives
\(p_i e^{s/4}\le p(s)\le p_i e^{2s}\) until \(p=\delta_1\). Hence
the first time \(S_i\) of equality is finite and satisfies
\begin{equation}\label{eq:exit-time}
 p(S_i)=\delta_1,\qquad \tfrac12\log(\delta_1/p_i)\le S_i\le4\log(\delta_1/p_i).
\end{equation}
In particular \(S_i\to\infty\).

To bound \(Z_i:=r_i e^{-S_i/2}\) from below by a multiple of \(r_i p_i\), we need the sharper estimate \(S_i/2\le\log(\delta_1/p_i)+O(1)\).
By \eqref{eq:mode-cone} and \eqref{eq:growth:a}, we have \(\ell\ge\log(1/p)\) and \(\dd s\le4\,\mathrm dp/p\). These inequalities give a bound for the integral of \(\varepsilon_s\) independent of \(p_i\). Integrating the lower bound for \(\mathrm d\log p/\mathrm d s\) in \eqref{eq:growth:a} and using \eqref{eq:exit-time}, we obtain
\begin{subequations}
\begin{gather}
 \int_0^{S_i}\varepsilon_s\dd s \le C\eta_i/a+4C\int_{p_i}^{\delta_1} \frac{\mathrm dp}{p\log^2(1/p)}=C\eta_i/a+4C\left(\frac1{\log(1/\delta_1)} -\frac1{\log(1/p_i)}\right)\le C_0,\label{eq:integrated:a}\\*
 \log\frac{\delta_1}{p_i} =\int_0^{S_i}\frac{\mathrm d}{\mathrm d s}\log p(s)\dd s \ge\int_0^{S_i}(\tfrac12-2\varepsilon_s)\dd s \ge S_i/2-2C_0 .\label{eq:integrated:b}
\end{gather}
\end{subequations}
By \eqref{eq:integrated:b}, \(e^{-S_i/2}\ge e^{-2C_0}p_i/\delta_1\). Integrating \eqref{eq:growth:a} from \(S_i+s\) to \(S_i\) also gives
\(\log(\delta_1/p(S_i+s))\ge-s/4\) for \(-S_i\le s\le0\).
Thus we obtain
\begin{equation}\label{scaleexit}
 Z_i=r_i e^{-S_i/2}\ge c r_i p_i,\qquad p(S_i+s)\le\delta_1 e^{s/4}\quad(-S_i\le s\le0).
\end{equation}

\smallskip\noindent\textbf{Step 2. Estimate the graph of the ancient limit.}
We now use the bound for \(p(S_i+s)\) in \eqref{scaleexit} to prove exponential convergence of the graph to the cylinder as \(s\to-\infty\).
By \cite[Proposition~4.3 and Corollaries~4.6 and~4.9]{HK}, we may take a convergent subsequence of the flows \(\mathcal K_i^{Z_i}\) in \eqref{eq:rescale}
and write \(\mathcal K(t)\), \(\mathcal M(t)\) for the limiting regions
and their boundaries. The boundary track contains \((0,0)\), since
\(t_i=u(X_i)\). Thus extinction cannot precede \(0\), and convergence
is smooth on compact subsets of \(t<0\) by \eqref{eq:limit-slices}.
To compare the two logarithmic time variables, we substitute \(Z_i^2=r_i^2e^{-S_i}\) from \eqref{scaleexit} into \eqref{eq:rescale}. By \eqref{eq:slices}, for \(-S_i\le s\le0\) we have
\begin{equation}\label{eq:exit-slices}
 e^{s/2}\mathcal M_i^{Z_i}(-e^{-s})
 =\frac{e^{s/2}}{Z_i}\bigl(M_{t_i-Z_i^2e^{-s}}-X_i\bigr)
 =\frac{e^{(S_i+s)/2}}{r_i}
             \bigl(M_{t_i-r_i^2e^{-(S_i+s)}}-X_i\bigr)
 =N_i(S_i+s).
\end{equation}
For each fixed \(s<0\), \eqref{eq:exit-time} gives \(0<S_i+s<S_i\) for all large \(i\), so \eqref{scaleexit} applies at this time.

Fix \(A>0\) and put \(\mathcal C_A:=\Sph^d\times\overline B_A\).
For \(-S_i\le s\le0\), \eqref{eq:mode-cone}, the monotonicity of \(p\) in \eqref{eq:growth:a} and \eqref{scaleexit} give
\begin{equation}\label{eq:past}
 \sup_{0\le s'\le S_i+s} E_{f_i}(s')
 \le\tfrac{17}{16}p(S_i+s)^2
 \le\tfrac{17}{16}\delta_1^2 e^{s/2}.
\end{equation}
Choose \(s_A<0\) so that the right-hand side of \eqref{eq:past} is below the persistence
threshold in Proposition~\ref{gain} for \(\mathcal C_{A+1}\) whenever \(s\le s_A\). The initial graph is
small there for large \(i\). Hence for each fixed \(s\le s_A\) and
large \(i\), the cutoff equals one on \(\mathcal C_{A+1}\) at \(S_i+s\).
Let \(v_i\) denote the radial height of \(N_i\). On \(\mathcal C_{A+1}\) we have \(v_i=f_i+\psi_i\) by \eqref{eq:cutoff} and \eqref{eq:linear-error}. Applying \eqref{mass} from the proof of Proposition~\ref{gain} together with \eqref{eq:past}, we obtain
\begin{subequations}
\begin{gather}
 (Jf_i)^{2+(n+4)/(2n+16)}(\cdot,S_i+s) \le C e^{(A+1)^2/4} E_{f_i}(S_i+s)\le C_A e^{s/2},\label{eq:past-jet:a}\\*
 Jv_i(\cdot,S_i+s)\le C_A e^{\beta_* s} +C\eta_i e^{-a(S_i+s)},\qquad \beta_*:=\frac{n+8}{5n+36}.\label{eq:past-jet:b}
\end{gather}
\end{subequations}
Indeed, using \(Jv_i\le Jf_i+J\psi_i\) from \eqref{eq:jet-size} and raising \eqref{eq:past-jet:a} to the power \(2\beta_*=(2+(n+4)/(2n+16))^{-1}\) gives \eqref{eq:past-jet:b}.
For fixed \(s\le s_A\), the term \(\eta_i e^{-a(S_i+s)}\) tends to zero. Thus, passing to the limit in \eqref{eq:past-jet:b}, we obtain a radial graph with height \(V(\omega,y,s)\)
on \(\mathcal C_{A+1}\) satisfying \(JV\le C_A e^{\beta_* s}\). The spatial
derivative bounds are uniform on these graphs by \eqref{eq:curvature} and \eqref{eq:transverse:a}.
Choose \(\chi_A\) supported in the interior of \(\mathcal C_{A+1}\) and equal to one on \(\mathcal C_A\). For any integers \(h\ge0\) and \(j>h+n/2\) we have
\begin{equation}\label{eq:sobolev}
 \|\chi_A V(s)\|_{L^2}\le C_A e^{\beta_*s},\qquad \|\chi_A V(s)\|_{H^{2j}}\le C_{A,j}.
\end{equation}
Applying the Sobolev embedding theorem and the Gagliardo--Nirenberg interpolation inequality \cite[p.~125]{Nir} in local coordinates to \eqref{eq:sobolev} gives
\begin{equation}\label{eq:interp}
\|V(s)\|_{C^h(\mathcal C_A)}
 \le C_{A,j}\|\chi_A V(s)\|_{H^j}
 \le C_{A,j}\|\chi_A V(s)\|_{L^2}^{1/2}
                 \|\chi_A V(s)\|_{H^{2j}}^{1/2}
 \le C_{A,j}e^{\beta_*s/2}.
\end{equation}

\smallskip\noindent\textbf{Step 3. Classify the ancient limit.}
The estimate \eqref{eq:interp} controls the part of the limiting hypersurface given by the radial graph. To apply the classification of ancient asymptotically cylindrical flows with fast convergence due to Choi and Haslhofer \cite[Theorem~1.3]{CH3}, we first use convexity to verify that this graph accounts for the entire boundary in each fixed axial slab for sufficiently negative \(s\).
By \eqref{eq:limit-slices}, each transverse section of the limiting region is convex. For \(s\le s_A\) and \(|y|\le A\), write
\[
 D_y:=\{x:(x,y)\in e^{s/2}\mathcal K(-e^{-s})\},\qquad
 X_y(\omega):=(\varrho+V(\omega,y,s))\omega .
\]
Write \(r_y(\omega):=\varrho+V(\omega,y,s)\). Since \(D_y\) contains
\(X_y(\omega)\) and \(X_y(-\omega)\), convexity gives
\[
 \{r\omega:0\le r\le r_y(\omega)\}\subset D_y.
\]
Conversely let \((\nu_x,\nu_y)\) be the outward unit normal to the
full limiting hypersurface at \((X_y(\omega),y)\). The supporting
half-space inequality gives
\[
 (x-X_y(\omega))\cdot\nu_x\le0\qquad(x\in D_y).
\]
Taking \(x=0\) shows that \(\omega\cdot\nu_x\ge0\), and radial
transversality in \eqref{eq:transverse:a} gives strict positivity. Hence for \(r\omega\in D_y\)
we have
\begin{equation}\label{eq:section-radius}
 (r-r_y(\omega))\,\omega\cdot\nu_x\le0,\qquad r\le r_y(\omega).
\end{equation}
Thus the radial graph bounds the full section, which is strictly
convex for \(s\) sufficiently negative by the \(C^2\) estimate in \eqref{eq:interp}.
In particular there can be no other boundary points in the open slab
\(|y|<A\), since the interior of these sections varies continuously
with \(y\) and is open in the slab.

Combining \eqref{eq:interp} with \eqref{eq:section-radius}, we conclude that on every compact set the backward rescalings converge
smoothly with multiplicity one to the cylinder of radius \(\varrho\).
For \(t<0\) put \(\hat s:=s-\log(-t)\). The identity
\[
 e^{s/2}\mathcal M(e^{-s}t)
   =\sqrt{-t}\, e^{\hat s/2}\mathcal M(-e^{-\hat s})
\]
gives the shrinking cylinder on compact negative time intervals,
since \(\hat s-s\) is bounded there. Time derivatives are controlled
by the graph equation \eqref{eq:graph} and the spatial derivative bounds.

For the classification of ancient asymptotically cylindrical flows when \(k=1\), see \cite[Theorem~1.2]{CHHlow} and \cite[Theorem~1.5]{CHHW}. For arbitrary \(k\), we use the classification in the fast convergence case of Choi and Haslhofer \cite[Theorem~1.3]{CH3}.
The ancient limit is convex and noncollapsed, with the multiplicity-one
convergence in \eqref{eq:limit-slices}. If the extinction time is finite, Lemma~\ref{lem:terminal-area} gives \eqref{eq:terminal-area} and \eqref{eq:terminal-density}.
In particular, the ancient limit defines a unit-regular integral Brakke flow. By \eqref{eq:interp},
\[
 \lim_{s\to-\infty}|s|\,\|V(s)\|_{C^2(\mathcal C_A)}
     \le\lim_{s\to-\infty} C_A |s|e^{\beta_* s/2}=0
 \qquad\text{for every }A.
\]
Hence the quadratic term in the backward asymptotic expansion \cite[(1.2)]{CH3} vanishes, and the convergence is fast.
If the limit is not itself a shrinking round cylinder, it follows from Choi and Haslhofer \cite[Theorem~1.3]{CH3} that it is a translating bowl times \(\R^{k-1}\). See also the earlier classification of Bamler and Lai \cite[Theorem~1.5]{BL}.

\smallskip\noindent\textbf{Step 4. Prove regularity at the origin and deduce \eqref{eq:exit-gradient}.}
We claim that \((0,0)\) is regular in both cases of Step~3. The key point is the normalization \(p(S_i)=\delta_1\) in \eqref{eq:exit-time}.
The translator is smooth at every time. If \((0,0)\) were singular,
the cylinder would have extinction time zero and its axis would
contain the origin. Its axis direction is that of the backward
cylinder, so \(\mathcal M(-1)=\Sph^d(\varrho)\times\R^k\).
By \eqref{eq:exit-slices} at \(s=0\), \(N_i(S_i)=\mathcal M_i^{Z_i}(-1)\). Smooth convergence in \eqref{eq:limit-slices} and \(\|\psi_i(S_i)\|_{C^4}\le\eta_i\to0\) imply
\(f_i(S_i)\to0\) uniformly on every \(\mathcal C_A\). Since \(|f_i|\le C\)
globally by \eqref{eq:cutoff} and \eqref{eq:linear-error}, we obtain from \eqref{eq:measure} and \eqref{eq:exit-time}
\[
 \delta_1^2=p(S_i)^2\le \Gnorm{f_i(S_i)}^2
 \le\gamma(\mathcal C_A)\sup_{\mathcal C_A}|f_i(S_i)|^2+C^2\gamma(\mathcal C_A^c).
\]
Letting \(i\to\infty\) and then \(A\to\infty\) gives \(\delta_1^2\le0\), a contradiction.
Thus the origin is regular in every such limit. Smooth convergence
near the origin gives eventual regularity of the approximating points
and \(Z_i H(X_i,t_i)\le C\). Indeed a subsequence of singular points
or a subsequence with rescaled curvature tending to infinity would
have a further convergent subsequence contradicting regularity of its
limit. By \eqref{eq:velocity}, \eqref{eq:scaling:b} and \eqref{scaleexit},
\[
 \frac{|\nabla u(X_i)|}{r_i p_i}
 =\frac{Z_i}{r_i p_i}\frac1{Z_i H(X_i,t_i)}\ge c/C.
\]
Thus we prove \eqref{eq:exit-gradient}.

\smallskip\noindent\textbf{Step 5. Identify the limit flows at scales \(o(r_i)\).}
At scales comparable to \(Z_i\) we use the classification in Step~3, and at smaller scales we use the regularity proved in Step~4. For scales much larger than \(Z_i\) we return to \eqref{scaleexit}.
Let \(\lambda_i=o(r_i)\) and suppose \(\mathcal K_i^{\lambda_i}\) converges. After passing to a further subsequence we have \(\mathcal K_i^{Z_i}\to\mathcal K\), where \(\partial\mathcal K\) is one of the two flows just identified, and \(a_i:=\lambda_i/Z_i\to a_*\in[0,\infty]\). By \eqref{eq:rescale},
\[
 \mathcal K_i^{\lambda_i}(t)=a_i^{-1}\mathcal K_i^{Z_i}(a_i^2 t).
\]
For \(0<a_*<\infty\) this gives a parabolic dilation of the same model.
For \(a_*=0\) use smooth convergence near the regular origin. In
coordinates tangent to the approximating slice there, the local
heights \(g_i\) satisfy \(g_i(0,0)=0\), \(Dg_i(0,0)=0\) and
\(|D^2g_i|+|\partial_tg_i|\le C\). Thus on bounded sets
\begin{equation}\label{eq:plane-zoom}
 a_i^{-1}|g_i(a_i x,a_i^2t)|
 \le C a_i(|x|^2+|t|)\longrightarrow0,
\end{equation}
giving a static plane after taking a limit of the tangent planes.

It remains to consider \(a_*=\infty\). In this case set \(s_i:=2\log(r_i/\lambda_i)\). Then
\(s_i\to\infty\) and \(S_i-s_i=2\log a_i\to\infty\). For each fixed
\(s\in\R\), eventually \(0<s_i+s<S_i\). Applying \eqref{eq:slices} at \(s_i+s\) and \eqref{eq:past} with \(s\) replaced by \(s_i+s-S_i\), we obtain
\begin{equation}\label{eq:intermediate}
 e^{s/2}\mathcal M_i^{\lambda_i}(-e^{-s})=N_i(s_i+s),\qquad \sup_{0\le s'\le s_i+s}E_{f_i}(s') \le\tfrac{17}{16}\delta_1^2 e^{(s_i+s-S_i)/2}\to0 .
\end{equation}
Fix \(A>0\). By \eqref{eq:intermediate} and Proposition~\ref{gain}, the cutoff equals one on \(\mathcal C_A\) at \(s_i+s\) for large \(i\).
Since \(2\beta_*=(2+(n+4)/(2n+16))^{-1}\) by \eqref{eq:past-jet:b}, we obtain from \eqref{mass} and \eqref{eq:intermediate}
\[
 \sup_{\mathcal C_A}Jv_i(\cdot,s_i+s)
 \le C_A E_{f_i}(s_i+s)^{2\beta_*}+C\eta_i e^{-a(s_i+s)}
 \le C_A\delta_1^{4\beta_*}e^{\beta_*s}a_i^{-2\beta_*}
              +C\eta_i e^{-a(s_i+s)}\longrightarrow0 .
\]
Here we used \(s_i-S_i=-2\log a_i\). As in Step~3, we apply \eqref{eq:section-radius} to the convex sections of the limit. Undoing the dilation in \eqref{eq:intermediate}, we obtain
\[
 \mathcal K_i^{\lambda_i}(-e^{-s})\longrightarrow
 \overline B^{\,d+1}_{\varrho e^{-s/2}}\times\R^k,\qquad
 -e^{-s}+\frac{\varrho^2e^{-s}}{2d}=0.
\]
As \(s\to-\infty\) these times tend to \(-\infty\). Corollary~\ref{cor:recognition} therefore identifies the entire limit with the shrinking cylinder becoming extinct at zero.
This finishes the proof.
\end{proof}

To apply Proposition~\ref{exit} after translating the center, we first deduce a Gaussian estimate from a local approximation.

\begin{lemma}\label{local}
Let \(P\) be the Gaussian orthogonal projection onto the sum of the eigenspaces of \(\LL\) with nonnegative eigenvalues. Fix
\(K:=\Sph^d\times B_A\) with \(A\) sufficiently large. Take \(\psi_i\equiv0\) on \([-T_i,0]\). Suppose that the graph satisfies the hypotheses of Proposition~\ref{gain} near \(y=0\) throughout this interval and that
\(\sup_s\Gnorm{f_i(s)}\to0\), \(d_i\to0^+\) and
\(\log(1/d_i)=o(T_i)\). If
\begin{equation}\label{eq:local-data}
 \sup_s\|f_i(s)\|_{L^2_\gamma(K)}=O(d_i),\qquad f_i(0)=P_i+o_{L^2_\gamma(K)}(d_i),\quad P_i\in\operatorname{im}P ,
\end{equation}
then \(\Gnorm{f_i(0)-P_i}=o(d_i)\).
\end{lemma}
\begin{proof}
We first control the nonnegative modes by their restriction to \(K\) and then use the spectral gap below zero to prove that the remaining modes have norm \(o(d_i)\) at \(s=0\).
By \eqref{eq:spectrum}, \(\operatorname{im}P\) is finite dimensional. For an orthonormal basis \(e_1,\dots,e_N\) of \(\operatorname{im}P\)
choose \(A\) so large that
\(\sum_{j=1}^N\|e_j\|_{L^2_\gamma(K^c)}^2\le 1/4\).
For \(W:=\sum_j c_j e_j\) the Cauchy--Schwarz inequality yields
\begin{equation}\label{eq:comparison}
 \|W\|_{L^2_\gamma(K^c)}^2
 \le\sum_j |c_j|^2\sum_j \|e_j\|_{L^2_\gamma(K^c)}^2
 \le\tfrac14\Gnorm W^2,\qquad
 \Gnorm W\le2\|W\|_{L^2_\gamma(K)}.
\end{equation}
With \(p:=\Gnorm{Pf_i}\), \(m:=\Gnorm{(1-P)f_i}\) we obtain from \eqref{eq:local-data} and \eqref{eq:comparison}
\begin{equation}\label{eq:small}
 p\le 2\|Pf_i\|_{L^2_\gamma(K)} \le2(Cd_i+m),\qquad \Gnorm{f_i}\le 2Cd_i+3m.
\end{equation}

It remains to estimate \(m(0)\). The bound \eqref{eq:small} allows us to express the error in \eqref{split} in terms of \(m\) and \(d_i\).
By \eqref{eq:spectrum} and \cite[Table~1]{pass}, the largest negative eigenvalue of \(\LL\) is \(-g\), where \(g:=\min\{1/2,1/d\}\). Since \(\psi_i\equiv0\) and \(\Gnorm{f_i}\to0\) uniformly on \([-T_i,0]\), Lemma~\ref{lem:gap} gives
\(\epsilon_i:=\sup_{[-T_i,0]}\varepsilon_s\to0\). Hence \eqref{split} with \((\lambda_+,\lambda_-)=(0,-g)\) and \eqref{eq:small} give for large \(i\)
\begin{subequations}
\begin{gather}
 \frac{\mathrm d m}{\mathrm d s}\le-gm+\epsilon_i(2Cd_i+3m) \le-\tfrac g2m+2C\epsilon_i d_i,\label{eq:negative:a}\\*
 m(0)\le e^{-gT_i/2}m(-T_i) +2C\epsilon_i d_i\int_{-T_i}^0 e^{gs/2}\dd s \le e^{-gT_i/2}m(-T_i)+(4C/g)\epsilon_i d_i=o(d_i).\label{eq:negative:b}
\end{gather}
\end{subequations}
To obtain \eqref{eq:negative:b}, we multiply \eqref{eq:negative:a} by \(e^{gs/2}\) and integrate from \(-T_i\) to \(0\). Since \(\log(1/d_i)=o(T_i)\), we have \(e^{-gT_i/2}/d_i=\exp(-gT_i/2+o(T_i))\to0\).
We now return to the nonnegative modes. Using \eqref{eq:local-data}, applying \eqref{eq:comparison} to \(Pf_i(0)-P_i\) and invoking \eqref{eq:negative:b}, we obtain
\[
 \Gnorm{f_i(0)-P_i}
 \le m(0)+\Gnorm{Pf_i(0)-P_i}
 \le 3m(0)+2\|f_i(0)-P_i\|_{L^2_\gamma(K)}=o(d_i).
\]
This proves the lemma.
\end{proof}

The effect of axial translations on the quadratic term has also been studied by Sun, Wang, and Xue \cite[Claim~4.5]{pass} and Sz\'ekelyhidi \cite[proof of Proposition~40]{SzeSurgery}. In particular, a translation in a nondegenerate axial direction produces a linear term in the rescaled graphical function. We estimate this term quantitatively and apply Proposition~\ref{exit} to obtain the logarithmic gradient estimate.

\begin{proposition}\label{prop:quadratic}
Assume \eqref{swx} and fix \(c>0\). Then \eqref{log} holds near the origin on
\[
 \{X=(x,z):|\pr_E z|\ge c|z|\}.
\]
Every limit flow based at centers in this set approaching the origin is self-similar.
\end{proposition}
\begin{proof}
We use Proposition~\ref{exit} to prove \eqref{log} on the given cone and to identify the limit flows.
To verify \eqref{eq:dominant}, we translate the quadratic term in \eqref{swx} along the axis. The resulting linear term will control the component in the kernel of \(\LL\).

\smallskip\noindent\textbf{Step 1. Reduce to centers approaching along the axis.}
Consider any sequence of nonzero
\(X_i=(x_i,z_i)\to0\) with \(|\pr_E z_i|\ge c|z_i|\). Pass to a
subsequence on which \(|x_i|/|X_i|\) converges. If the limit is
positive, say \(|x_i|\ge c_0|X_i|\), then \eqref{Hess} and \eqref{eq:cone} give
\begin{equation}\label{eq:off-axis-bound}
 |\nabla u(X_i)|\ge |x_i|/d-o(|X_i|)
       \ge \frac{c_0}{2d}|X_i|,\qquad |t_i|\le C|X_i|^2.
\end{equation}
Thus \eqref{log} holds along this subsequence since both logarithms
are at least one for small nonzero arguments.
It remains to prove the gradient estimate when \(x_i=o(|z_i|)\). We will return to both cases in Step~5 to identify the limit flows.

\smallskip\noindent\textbf{Step 2. Choose the new scale and compare the two graphs.}
We choose \(r_i\) so that the slice \(N_i(0)\) in \eqref{eq:slices} and the original rescaled graph at time \(\tau\) come from the same hypersurface \(M_{-q^2}\).
Fix a large \(B\), independent of \(i\), and put
\begin{equation}\label{eq:shift-data}
 \begin{gathered}
 q:=|z_i|/B,\qquad \tau:=-2\log q,\qquad
 \xi:=z_i/q,\qquad h:=t_i/q^2,\qquad b':=x_i/q,\\
 r_i:=q\sqrt{1+h},\qquad d_i:=\tau^{-1}+|h|+|b'|.
 \end{gathered}
\end{equation}
In particular, \(|\xi|=B\), \(|b'|\to0\), and \eqref{Hess} gives
\(h=-|b'|^2/(2d)+o(|X_i|^2/q^2)=o(1)\). Thus \(r_i/q\to1\) and \(t_i-r_i^2=-q^2\). With the original axes and \(\psi_i=0\), we claim that
\begin{equation}\label{shifted}
 f_i(0)=-\varrho h/2-b'\cdot\omega+
 \tfrac \varrho{4\tau}\big(\Ql(y)+2\pr_E\xi\cdot y+|\pr_E\xi|^2\big)
       +o_{L^2_\gamma}(d_i).
\end{equation}

We apply Lemma~\ref{local} to prove \eqref{shifted}. We first verify the uniform bound in \eqref{eq:local-data} on the entire time interval.
For \(-\tau/2\le s\le0\), let \(\widehat q_s:=\sqrt{r_i^2e^{-s}-t_i}\) be the length scale at the original center. At the same time the scale about \((X_i,t_i)\) is \(q_s=r_i e^{-s/2}\) by \eqref{eq:local-rescaling}.
Writing \(D_s:=1+h-he^s\), we obtain from \eqref{eq:shift-data}
\begin{equation}\label{eq:shift-scales}
 \begin{gathered}
 \widehat q_s=q e^{-s/2}\sqrt{D_s},\qquad
 \tau_s:=-2\log \widehat q_s=\tau+s-\log D_s\ge\tau/2-C|h|,\\
 \sigma_s:=\frac{q_s}{\widehat q_s}=\sqrt{\frac{1+h}{D_s}},\quad
 \zeta_s:=\frac{z_i}{\widehat q_s}=\frac{e^{s/2}\xi}{\sqrt{D_s}},\quad
 \widehat b_s:=\frac{x_i}{\widehat q_s}=\frac{e^{s/2}b'}{\sqrt{D_s}} .
 \end{gathered}
\end{equation}
Since \(|D_s-1|\le |h|\), \eqref{eq:shift-scales} gives the uniform bounds
\begin{equation}\label{eq:shift-bounds}
 |\sigma_s-1|=\frac{|h|e^s}{D_s(1+\sigma_s)}\le C|h|,\qquad
 |\zeta_s|\le 2B,\qquad |\widehat b_s|\le2|b'|.
\end{equation}
Thus the recentered axial coordinate \(y\) corresponds
to \(Y:=\zeta_s+\sigma_s y\). Each fixed ball \(|y|\le A\) maps into
\(|Y|\le2B+2A\). The original graphs converge to the round cylinder
smoothly there, uniformly for this range of \(s\) since
\(\inf_s\tau_s\to\infty\) by \eqref{eq:shift-scales}. By \eqref{eq:shift-bounds}, the shifted domains and their boundaries
therefore converge locally to the same solid cylinder and its boundary,
the latter smoothly. In particular on each fixed \(K:=\Sph^d\times B_A\)
the cutoff in \eqref{eq:cutoff} equals one throughout the interval for large \(i\).
By \eqref{eq:measure} and \eqref{eq:linear-error}, the uniform bound for \(f_i\) outside \(K\) gives
\[
 \sup_s\Gnorm{f_i(s)}^2
 \le \gamma(K)\sup_{K,s}|f_i(s)|^2+C^2\gamma(K^c).
\]
Sending \(i\to\infty\) and then \(A\to\infty\) shows that the left
side tends to zero.

To obtain the rate \(O(d_i)\) on \(K\), we also need to control the change of angular variables. Fix \(A\) as in Lemma~\ref{local}. For \((\omega,y)\in K\) set
\(\rho:=\varrho+f_i(\omega,y,s)\) and let \(\vartheta\) be the original angular variable.
Writing \(r_{\rm old}:=\varrho+v(\vartheta,Y,\tau_s)\), the transverse
coordinates in \eqref{eq:shift-scales} satisfy
\begin{equation}\label{eq:shift-angles}
 \widehat b_s+\sigma_s\rho\omega=r_{\rm old}\vartheta,\qquad
 \omega=\frac{r_{\rm old}\vartheta-\widehat b_s}{|r_{\rm old}\vartheta-\widehat b_s|}.
\end{equation}
For fixed \(Y\) the map in \eqref{eq:shift-angles} from \(\vartheta\) to \(\omega\)
is \(C^1\)-close to the identity uniformly on the sphere, since
\(r_{\rm old}\to \varrho\) in \(C^1\) and \(\widehat b_s\to0\). It is a local
diffeomorphism and, by the homotopy obtained by replacing \(\widehat b_s\)
by \(t \widehat b_s\), \(0\le t\le1\), has degree one. It is therefore a
diffeomorphism with uniformly bounded Jacobian and inverse Jacobian.
The full map \((\omega,y)\mapsto(\vartheta,Y)\) has block triangular
differential with axial block \(\sigma_s I\). As the Gaussian density
is bounded below on \(|Y|\le 2B+2A\), changing variables gives
\begin{equation}\label{eq:jac}
 \|G(\vartheta,Y)\|_{L^2_\gamma(K)}
 \le C_{A,B}\|G\|_{L^2_\gamma(\Sph^d\times B_{2B+2A})}.
\end{equation}
This estimate holds for any measurable \(G\) on the indicated set.

Taking squared lengths in the first identity of \eqref{eq:shift-angles} and solving for
the positive radius gives the exact formula
\[
 \sigma_s \rho=-\widehat b_s\cdot\omega+
       \sqrt{r_{\rm old}^2-|\widehat b_s|^2+(\widehat b_s\cdot\omega)^2}.
\]
The difference between the square root and \(r_{\rm old}\) has
absolute value at most \(2|\widehat b_s|^2/\varrho\), by rationalization and
\(r_{\rm old}\ge \varrho/2\). Consequently on \(K\)
\begin{equation}\label{eq:shift-error}
 f_i=\varrho(\sigma_s^{-1}-1)+\sigma_s^{-1}
           \big(v(\vartheta,Y,\tau_s)-\widehat b_s\cdot\omega\big)+O(|\widehat b_s|^2).
\end{equation}
By \eqref{swx} the original graph function has Gaussian norm \(O(\tau_s^{-1})\).
Using \eqref{eq:shift-scales}, \eqref{eq:shift-bounds}, \eqref{eq:jac} and \eqref{eq:shift-error}, we obtain
\begin{equation}\label{eq:local}
 \sup_{-\tau/2\le s\le0}\|f_i(s)\|_{L^2_\gamma(K)}
 \le C_{A,B}\bigl(|h|+|b'|+\sup_s\tau_s^{-1}\bigr)
 \le C_{A,B}d_i .
\end{equation}

\smallskip\noindent\textbf{Step 3. Prove the Gaussian expansion \eqref{shifted}.}
Estimate \eqref{eq:local} gives the uniform bound in \eqref{eq:local-data}. For the approximation at \(s=0\), we evaluate \eqref{eq:shift-error} at the final time and compute the leading term on \(K\).
At \(s=0\) \eqref{eq:shift-scales} gives \(D_0=1\), \(\sigma_0=\sqrt{1+h}\),
\(\widehat b_0=b'\), \(\zeta_0=\xi\) and \(\tau_0=\tau\). The change of
variables in \eqref{eq:jac} applied to the remainder of \eqref{swx} gives on \(K\)
\[
 v(\vartheta,Y,\tau)=\tfrac \varrho{4\tau}\Ql(\xi+\sigma_0 y)
                   +o_{L^2_\gamma(K)}(\tau^{-1}).
\]
Set \(e:=\pr_E\xi\). Expanding the quadratic polynomial in \eqref{swx},
\[
 \begin{aligned}
 \Ql(\xi+\sigma_0 y)
 &=\Ql(y)+2 e\cdot y+|e|^2
       +2(\sigma_0-1)e\cdot y+h|\pr_E y|^2,\\
 \sigma_0^{-1}\Ql(\xi+\sigma_0 y)
 &=\Ql(y)+2 e\cdot y+|e|^2+O_{A,B}(|h|).
 \end{aligned}
\]
Let \(P_i\) be the sum of the constant, linear and quadratic terms in \eqref{shifted}. Since \(\sigma_0^{-1}=1-h/2+O(h^2)\), we deduce from \eqref{eq:shift-data} and \eqref{eq:shift-error} that
\begin{equation}\label{eq:local-exp}
 \|f_i(0)-P_i\|_{L^2_\gamma(K)}
 \le C_{A,B}\big(h^2+|h||b'|+|b'|^2+|h|/\tau\big)
     +o(\tau^{-1})=o(d_i).
\end{equation}
By \eqref{eq:eigen}, the constant and linear terms of \(P_i\) have positive eigenvalues. The quadratic term lies in the kernel of \(\LL\), since by \eqref{eq:graph} we have
\begin{equation}\label{eq:quadratic-kernel}
 \LL\Ql=\Ql+2\dim E-|\pr_E y|^2=0 .
\end{equation}
Furthermore, by \eqref{eq:shift-data}, \(d_i\to0\) and
\(\log(1/d_i)\le\log\tau=o(\tau/2)\).
Thus \eqref{eq:local}, \eqref{eq:local-exp} and \eqref{eq:quadratic-kernel} verify \eqref{eq:local-data} with \(T_i=\tau/2\). Applying Lemma~\ref{local}, we obtain \(\Gnorm{f_i(0)-P_i}=o(d_i)\). This proves \eqref{shifted}.

\smallskip\noindent\textbf{Step 4. Estimate the positive projection and prove the gradient bound.}
We now choose \(B\) so that \eqref{eq:dominant} holds. The constant term in \eqref{shifted} may vanish. However, since \(|e|=|\pr_E z_i|/q\ge cB\), the linear term \(\varrho e\cdot y/(2\tau)\) alone will suffice to control the quadratic term.
By \eqref{eq:eigen} and \eqref{eq:quadratic-kernel}, the positive projection of the leading terms in \eqref{shifted} is
\begin{equation}\label{eq:positive-part}
 P_i^+:=\Pi P_i=a_{i,0}-b'\cdot\omega+\frac \varrho{2\tau}e\cdot y,\qquad
 a_{i,0}:=-\varrho h/2+\frac \varrho{4\tau}|e|^2.
\end{equation}
Let \(G_0:=\gamma(\mathcal C)\) and denote expectation with respect to \(\dd\gamma/G_0\) by \(\mathbb E\). By \eqref{eq:measure} and \eqref{eq:moments},
we have
\(\mathbb E(\omega_l\omega_m)=\delta_{lm}/(d+1)\), and the axial
coordinates are independent centered Gaussians of variance two.
We also have \(\mathbb E(y_j^4)=12\) and
\(\mathbb E((y_j^2-2)^2)=8\). Choosing an orthonormal axial basis
adapted to \(E\) and using orthogonality in \eqref{eq:positive-part}, we obtain
\begin{equation}\label{eq:norms}
 \Gnorm{P_i^+}^2 =G_0\left(a_{i,0}^2+\frac{|b'|^2}{d+1} +\frac{\varrho^2|e|^2}{2\tau^2}\right),\qquad \Gnorm{P_i-P_i^+}^2 =\frac{\varrho^2}{16\tau^2}\Gnorm{\Ql}^2 =\frac{\varrho^2G_0\dim E}{2\tau^2}.
\end{equation}
Since \(cB\le |e|\le B\), the identities in \eqref{eq:norms} imply
\begin{equation}\label{eq:control}
 \tau^{-1}\le \frac{\sqrt2}{\varrho\sqrt{G_0}\,cB}\Gnorm{P_i^+},\quad
 |b'|\le\sqrt{\frac{d+1}{G_0}}\Gnorm{P_i^+},
 \quad |h|\le\frac2\varrho|a_{i,0}|+\frac{|e|^2}{2\tau}
       \le\frac{2}{\varrho\sqrt{G_0}}\Gnorm{P_i^+}+\frac{B^2}{2\tau}.
\end{equation}
By \eqref{eq:shift-data} and \eqref{eq:control}, \(d_i\le C_{B,c}\Gnorm{P_i^+}\), even if \(a_{i,0}=0\). Using \eqref{eq:norms} again, we choose \(B\)
large enough that
\begin{equation}\label{eq:ratio}
 \frac{\Gnorm{P_i-P_i^+}}{\Gnorm{P_i^+}}
 \le\frac{\sqrt{\dim E}}{|e|}
 \le\frac{\sqrt{\dim E}}{cB}\le\tfrac18.
\end{equation}
For this fixed \(B\), \eqref{shifted} and the bound for \(d_i\) from \eqref{eq:control} give
\(\Gnorm{f_i(0)-P_i}\le \Gnorm{P_i^+}/16\) for all sufficiently large \(i\).
Combining this estimate with \eqref{eq:ratio}, we verify \eqref{eq:dominant}
\begin{equation}\label{eq:domination}
 p_i:=\Gnorm{\Pi f_i(0)}\ge\tfrac{15}{16}\Gnorm{P_i^+}>0,\qquad \Gnorm{(1-\Pi)f_i(0)} \le(\tfrac18+\tfrac1{16})\Gnorm{P_i^+}\le p_i/4.
\end{equation}

It remains to apply Proposition~\ref{exit}. At \(t_i-r_i^2=-q^2\), \eqref{eq:shift-data} gives \(x_i/q\to0\), \(|z_i|/q=B\) and \(r_i/q\to1\), so the recentered domains converge locally to the solid cylinder with smooth convergence of their boundaries. Thus \eqref{eq:domination} verifies the remaining hypothesis of Proposition~\ref{exit}. By
\eqref{eq:exit-gradient}, \eqref{eq:control}, \eqref{eq:domination} and the arithmetic--geometric mean
inequality, we obtain
\begin{equation}\label{eq:grad}
 |\nabla u(X_i)|
 \gtrsim r_i p_i\gtrsim_{B,c}q d_i
       \ge q(\tau^{-1}+|h|)
 \ge \frac q{2\tau} + q\sqrt{|h|/\tau}
       =\frac q{2\tau}+\sqrt{|t_i|/\tau}.
\end{equation}
For the last inequality we used half of the sum to bound \(1/(2\tau)\)
and applied the arithmetic--geometric mean inequality to the other
half. By \eqref{eq:shift-data}, \(|X_i|=q(B+o(1))\), and \(|t_i|=q^2|h|\le q^2\) eventually.
Thus by \eqref{eq:grad}, with \(\Lambda(s)=\log(1/s)\) we have
\[
 \begin{gathered}
 \Lambda(|X_i|)=\tau/2-\log(B+o(1))\ge\tau/4,\qquad \Lambda(|t_i|)\ge\tau\qquad(t_i\ne0),\\
 \frac{|X_i|}{\Lambda(|X_i|)} +\sqrt{\frac{|t_i|}{\Lambda(|t_i|)}} \le C_B\left(\frac q\tau+\sqrt{\frac{|t_i|}{\tau}}\right) \lesssim_{B,c}|\nabla u(X_i)|.
\end{gathered}
\]
At \(t_i=0\) the second summand is zero by continuity. Failure of a
uniform bound in \eqref{log} on the stated cone would produce nonzero
\(X_i\to0\) for which the left side exceeds \(i|\nabla u(X_i)|\).
Passing to a subsequence according to the limit of \(|x_i|/|X_i|\)
contradicts either \eqref{eq:off-axis-bound} or the estimate just obtained. Thus we prove \eqref{log}. Finally, for each
\(1/2<\theta<1\) the identity
\[
 s^\theta=\sqrt{s/\Lambda(s)}\,
          e^{-(\theta-1/2)\Lambda(s)}\sqrt{\Lambda(s)}
          =o\bigl(\sqrt{s/\Lambda(s)}\bigr)\qquad(s\downarrow0)
\]
gives \eqref{goal} on the same cone.

\smallskip\noindent\textbf{Step 5. Prove self-similarity of the limit flows.}
We compare the scale of convergence with the distance of the center from the origin. Fix a converging sequence of flows at scales \(\lambda_i\to0\).
For nonzero \(X_i\), pass to subsequences so that \(|x_i|/|X_i|\)
and \(\lambda_i/|X_i|\) have limits in \([0,\infty]\).
If \(\lambda_i=o(|X_i|)\) and \(x_i=o(|z_i|)\), then
\eqref{eq:shift-data} gives \(r_i\sim |X_i|/B\). Hence \(\lambda_i=o(r_i)\), and the second assertion of Proposition~\ref{exit} applies by \eqref{eq:domination}. If \(\lambda_i=o(|X_i|)\) and
\(|x_i|/|X_i|\to b_*>0\), take \(X_i/|X_i|\to(x_*,z_*)\).
Equation~\eqref{Hess} gives
\[
 |x_*|=b_*,\qquad \frac{t_i}{|X_i|^2}\to-\frac{b_*^2}{2d}<0 .
\]
This is a regular point of the tangent cylinder in \eqref{intro:cylinder} at scale \(|X_i|\).
Smooth convergence and the estimate \eqref{eq:plane-zoom} from the proof of Proposition~\ref{exit}
give a plane on every scale \(o(|X_i|)\).

In the remaining case \(|X_i|=O(\lambda_i)\), which includes centers
at the origin, take \(X_i/\lambda_i\to(\bar x,\bar z)\). By \eqref{Hess},
\[
 \frac{t_i}{\lambda_i^2}
 =-\frac{|x_i|^2}{2d\lambda_i^2}+o(1)
 \longrightarrow-\frac{|\bar x|^2}{2d}.
\]
At each fixed \(t<0\), the original time in units \(\lambda_i^2\)
tends to \(t-|\bar x|^2/(2d)<0\). By convergence to the tangent cylinder in \eqref{intro:cylinder} and the rescaling formula \eqref{eq:rescale},
\[
 \mathcal K_i^{\lambda_i}(t)\longrightarrow
 \{(x,z):|x+\bar x|^2\le |\bar x|^2-2dt\}.
\]
These solid round slices at arbitrarily early times determine the
entire translated shrinker by Corollary~\ref{cor:recognition}. This proves the
self-similarity assertion in all cases.
\end{proof}

\section{Transverse sections and the extinction time of product solutions}\label{clocksec}
In this section, we assume \eqref{fast}. At each axial position we compare the flow with the product solution obtained by translating the transverse section along the tangent plane to the graph of its centers.
In Proposition~\ref{clock} we prove that the extinction time of the product solution depends analytically on the initial section and the slope of this plane.
In Lemma~\ref{lem:normal-decay} we prove exponential convergence of the rescaled normal sections to a round sphere. Finally, in Lemma~\ref{lem:axial-error} we estimate the terms involving axial derivatives in the evolution of the sections.

\begin{figure}[!ht]
\centering
\definecolor{sectionink}{HTML}{233C54}
\definecolor{sectionteal}{HTML}{007D79}
\definecolor{sectiongold}{HTML}{B94C21}
\begin{tikzpicture}[font=\small,>=stealth,draw=sectionink,text=sectionink,
  line cap=round,line join=round]
% A local portion of the neck, with the plane of the section.
\begin{scope}[shift={(-3.85,0)},rotate=11]
  \filldraw[fill=sectionteal!6,draw=sectionteal!55]
    (-1.08,-1.05)--(-1.08,2.37)--(1.08,1.05)--(1.08,-2.37)--cycle;
  \def\neckpath{(-2.85,1.53) .. controls (-1.55,1.42) and (-1.4,1) .. (0,1)
    .. controls (1.4,1) and (1.85,1.27) .. (2.85,1.4)
    arc[start angle=90,end angle=-90,x radius=.67,y radius=1.4]
    .. controls (1.85,-1.27) and (1.4,-1) .. (0,-1)
    .. controls (-1.4,-1) and (-1.55,-1.42) .. (-2.85,-1.53)
    arc[start angle=-90,end angle=90,x radius=.68,y radius=1.53]}
  \shade[top color=sectionink!25,middle color=sectionink!4,bottom color=sectionink!34]
    \neckpath;
  \draw[thick] \neckpath;
  \fill[sectionink!7] (-2.85,0) ellipse (.68 and 1.53);
  \draw[sectionink,thick] (-2.85,-1.53) arc[start angle=-90,end angle=90,x radius=.68,y radius=1.53];
  \draw[sectionink!55,densely dashed] (-2.85,1.53)
    arc[start angle=90,end angle=270,x radius=.68,y radius=1.53];
  \filldraw[fill=sectionink!13,draw=sectionink,thick] (2.85,0) ellipse (.67 and 1.4);
  \foreach \t/\r in {-1.65/1.28,1.62/1.16}{
    \draw[sectionink!36] (\t,\r) arc[start angle=90,end angle=-90,x radius=.57,y radius=\r];}
  \fill[sectionteal!12,opacity=.55] (-1.08,-1.05)--(-1.08,2.37)--(1.08,1.05)--(1.08,-2.37)--cycle;
  \draw[sectionteal!65] (-1.08,-1.05)--(1.08,-2.37)--(1.08,1.05);
  \fill[sectionteal!33] (0,0) ellipse (.56 and 1);
  \draw[sectionteal,thick,dashed] (0,1) arc[start angle=90,end angle=270,x radius=.56,y radius=1];
  \draw[sectionteal,very thick] (0,1) arc[start angle=90,end angle=-90,x radius=.56,y radius=1];
  \draw[sectionink!72,dash pattern=on 3pt off 2pt,->] (-3.08,0)--(3.88,0) node[right] {\(z\)};
  \fill[sectionink] (0,0) circle (1.2pt);
  \node at (-1.83,.52) {\(K_t\)};
  \node at (-2.2,1.8) {\(M_t\)};
  \draw[sectionteal,thin] (.3,.55)--(.91,1.64)--(1.18,1.64)
    node[right,text=sectionteal] {\(C(z,t)\)};
  \fill[sectionteal] (.3,.55) circle (1.25pt);
\end{scope}
% Coordinates in the orthonormal frame (omega, tangent).
\begin{scope}[shift={(3.48,-.38)},rotate=26]
  \coordinate (origin) at (0,0);
  \coordinate (foot) at (2.15,0);
  \coordinate (contact) at (2.15,1.16);
  \filldraw[fill=sectionteal!10,draw=sectionteal,line width=1pt]
    plot[domain=0:360,samples=121,smooth cycle,variable=\t]
    ({.2+1.95*cos(\t)},{.47+.69*cos(\t)+1.53*sin(\t)});
  \node[text=sectionteal] at (-.49,.78) {\(C(z,t)\)};
  \draw[sectionink!80] (2.15,2.12)--(2.15,-2.30)
    node[below] {\(x'\cdot\omega=h\)};
  \draw[sectionink,thin] (1.99,0)--(1.99,.16)--(2.15,.16);
  \draw[sectionink,line width=.8pt] (origin)--(contact);
  \draw[sectiongold,line width=1.15pt,->] (origin)--(foot)
    node[pos=.41,below=4pt,text=sectiongold] {\(h\)};
  \draw[sectionteal,line width=1.05pt,->] (foot)--(contact)
    node[midway,right=3pt,text=sectionteal] {\(\nabla_\omega h\)};
  \draw[sectiongold,line width=1.15pt,->] (contact)--++(1.05,0)
    node[right,text=sectiongold] {\(\omega\)};
  \fill[sectionink] (origin) circle (1.45pt) node[below left] {\(0\)};
  \fill[sectiongold] (foot) circle (1.45pt) node[below right,xshift=4pt] {\(h\omega\)};
  \fill[sectionink] (contact) circle (1.7pt) node[above=4pt,xshift=4pt] {\(x\)};
\end{scope}
\end{tikzpicture}
\caption{The section \(C(z,t)\) and its supporting line for \(d=k=1\). The supporting line has outward unit normal \(\omega\) and meets \(\R\omega\) at \(h\omega\), where \(h=h(\omega,z,t)\) is given by \eqref{eq:transverse-support}.}
\label{fig:transverse-section}
\end{figure}
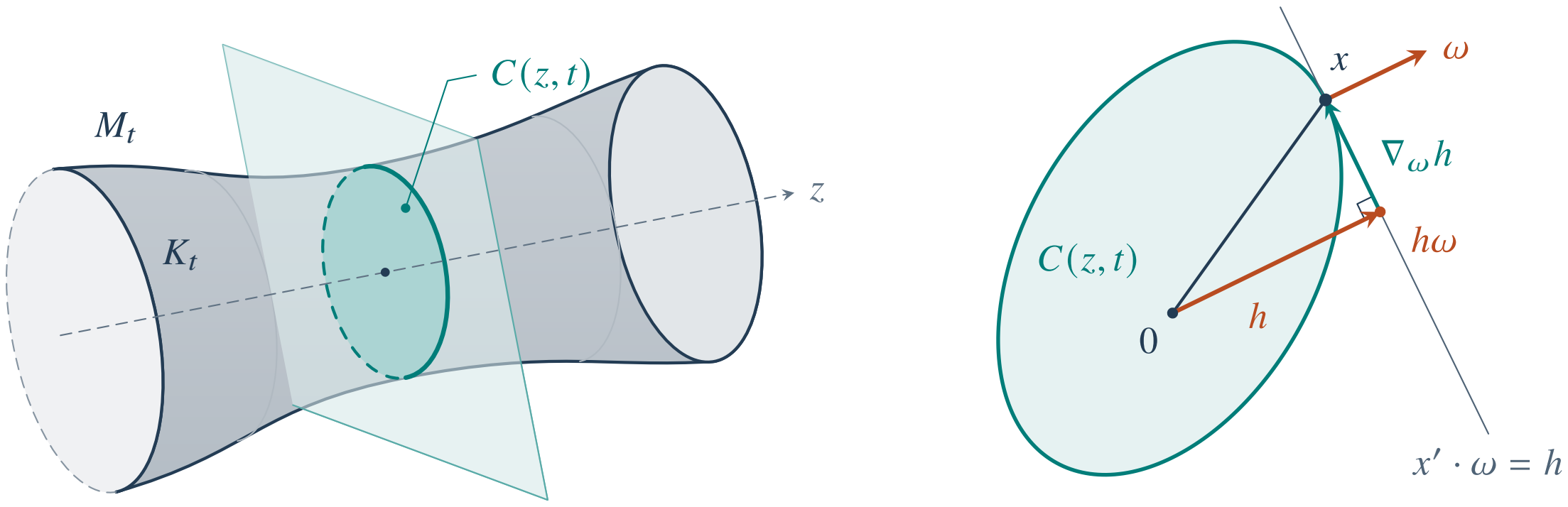

Recall that we write \(X=(x,z)\in\R^{d+1}\times\R^k\), where \(d=n-k\) and \(z\) is the axial variable. The cylinder at rescaled time \(-1\) has radius \(\varrho=\sqrt{2d}\). At time \(t<0\) we use \(q=\sqrt{-t}\) and \(\tau=-\log(-t)\) as in \eqref{eq:time}.
Fix a transverse disk \(B_*\subset\R^{d+1}\). At height \(z\) consider the section \(C(z,t):=\{x\in B_*:(x,z)\in K_t\}\), including its interior (see Figure~\ref{fig:transverse-section}). Suppose it is a smooth strictly convex body separated from \(\partial B_*\). For \(\omega\in\Sph^d\), its \textbf{support function} is given by
\begin{equation}\label{eq:transverse-support}
 h(\omega,z,t):=\max_{x\in C(z,t)}x\cdot\omega.
\end{equation}
\par
% The transverse slice and the decomposition of its support point.
The sections used below are \(C^2\)-close to spheres after rescaling and have positive principal curvatures. By the inverse Gauss map formula of Andrews and Wei \cite[Section~2.2]{AW} and differentiation in the direction \(e\in T_\omega\Sph^d\), the maximizing point \(x\) satisfies
\begin{equation}\label{eq:gauss-support}
 x=h\omega+\nabla_\omega h,\qquad D_e x=S_he,\qquad S_h:=\nabla_\omega^2h+hI .
\end{equation}
For any function \(f\) on the unit sphere we write \(S_f:=\nabla_\omega^2f+fI\), identifying the Hessian with an endomorphism of \(T_\omega\Sph^d\) by the round metric. In particular, \(S_h\) is the radius of curvature tensor of the section. To account for the variation of the sections with \(z\), put
\[
 p:=\nabla_z h,\qquad B:=\nabla_\omega p,\qquad D_p:=I+pp^\top .
\]
We regard \(p\) as a column vector in \(\R^k\). The \(j\)-th column of \(B:\R^k\to T_\omega\Sph^d\) is \(\nabla_\omega p_j\).
Let \(e_j\) denote the \(j\)-th coordinate vector in \(\R^k\). For \(X=(x,z)\) and the unnormalized normal \(N:=(\omega,-p)\), differentiating \eqref{eq:gauss-support} gives
\begin{equation}\label{eq:tangents}
 X_e=(S_he,0),\qquad X_{z_j}=(p_j\omega+Be_j,e_j),\qquad
 N\cdot X_e=N\cdot X_{z_j}=0 .
\end{equation}
By \eqref{eq:tangents}, in an orthonormal spherical frame the metric \(\mathfrak g\) and its
factorization are
\begin{equation}\label{eq:block}
 \mathfrak g=
 \begin{pmatrix}S_h^2&S_h B\\ B^\top S_h&D_p+B^\top B\end{pmatrix}
 =J^\top\begin{pmatrix}I&0\\0&D_p\end{pmatrix}J,\qquad
 J:=\begin{pmatrix}S_h&B\\0&I\end{pmatrix}.
\end{equation}
Let \(\mu,\nu\) index the spherical and axial coordinates, with summation over repeated indices. Differentiating \(N\cdot X_\nu=0\) in the \(\mu\)-direction gives
\(N\cdot X_{\mu\nu}=-N_\mu\cdot X_\nu\). By \eqref{eq:tangents} for tangent vectors \(e,f\in T_\omega\Sph^d\), we get
\begin{equation}\label{eq:normal-block}
 -N_e\cdot X_f=-e\cdot S_h f,\qquad -N_e\cdot X_{z_j}=-e\cdot Be_j+D_e p_j=0,\qquad -N_{z_i}\cdot X_{z_j}=\partial_{z_i}p_j .
\end{equation}
Put \(Q:=D_p^{-1}\). Combining \eqref{eq:block} and \eqref{eq:normal-block} gives
\begin{subequations}
\begin{gather}
 (N\cdot X_{\mu\nu})=\begin{pmatrix}-S_h&0\\0&D_z^2h\end{pmatrix},\label{eq:inverse:a}\\*
 \mathfrak g^{-1} =J^{-1}\begin{pmatrix}I&0\\0&Q\end{pmatrix}J^{-\top} =\begin{pmatrix} S_h^{-1}(I+BQB^\top)S_h^{-1}&-S_h^{-1}BQ\\ -QB^\top S_h^{-1}&Q \end{pmatrix}.\label{eq:inverse:b}
\end{gather}
\end{subequations}
The velocity in these coordinates can have a tangential part. By \eqref{intro:mcf} and \eqref{eq:gauss-support}, pairing the velocity
with \(N\) gives \(\partial_t h=N\cdot \partial_t X=-|N|H=\mathfrak g^{\mu\nu}N\cdot X_{\mu\nu}\).
Contracting \eqref{eq:inverse:a} with \eqref{eq:inverse:b} gives
\begin{equation}\label{support}
 \partial_t h=-\Tr\bigl((I+BD_p^{-1}B^\top)S_h^{-1}\bigr)
                  +\Tr(D_p^{-1}D_z^2h).
\end{equation}

We extend transposes and quadratic forms complex bilinearly.
Write
\[
 P_1f:=(d+1)\av{f\omega},\qquad P_*f:=f-(P_1f)\cdot\omega,\qquad
 \Ps f:=P_*f-\av f.
\]
Symmetry and \eqref{eq:moments} give \(\av\omega=0\) and \(\av{\omega\omega^\top}=I/(d+1)\). Hence \(P_1(c\cdot\omega)=c\) and \(P_1P_*f=0\). Thus \((P_1f)\cdot\omega\) is the projection of \(f\) onto the restrictions to \(\Sph^d\) of linear harmonic functions on \(\R^{d+1}\). The operator \(\Ps\) projects onto the modes of degree at least two. We define the \textbf{center of the section} \(b\), its \textbf{axial slope} \(a\), and the \textbf{normalized support function} \(g\) by
\begin{equation}\label{eq:section-data}
 b:=P_1h,\qquad a:=D_zb,\qquad g:=q^{-1}P_*h .
\end{equation}
Here \(a:\R^k\to\R^{d+1}\) is the linear map whose \(j\)-th column is \(\partial_{z_j}b\). By \eqref{eq:section-data}, at fixed \(z\) we have
\begin{subequations}
\begin{gather}
 h=b\cdot\omega+qg,\qquad S_h=qS_g,\qquad P_1g=0,\label{eq:change:a}\\*
 q^2 \partial_t h=\partial_\tau h=\partial_\tau b\cdot\omega+q(\partial_\tau g-g/2).\label{eq:change:b}
\end{gather}
\end{subequations}
The identity \(S_h=qS_g\) follows from \(\nabla_\omega^2(b\cdot\omega)=-(b\cdot\omega)I\). For \eqref{eq:change:b} we used
\(\frac{\mathrm d q}{\mathrm d \tau}=-q/2\) and \(\frac{\mathrm d t}{\mathrm d \tau}=q^2\) from \eqref{eq:time}. Substituting \eqref{eq:change:a} into \eqref{support}
and applying \(P_1\) and \(P_*\) to \eqref{eq:change:b}, we obtain
\begin{subequations}\label{system}
\begin{gather}
 p=a^\top\omega+q\nabla_z g,\qquad F:=q\partial_t h=-\Tr\bigl((I+BD_p^{-1}B^\top)S_g^{-1}\bigr) +q\Tr(D_p^{-1}D_zp),\label{system:a}\\*
 \partial_\tau b=qP_1F,\label{system:b}\\*
 \partial_\tau a=qD_zP_1F,\label{system:c}\\*
 \partial_\tau g=g/2+P_*F .\label{system:d}
\end{gather}
\end{subequations}

To obtain the product evolution, we take \(a\) and \(g\) independent of \(z\) in \eqref{system:a}, \eqref{system:c} and \eqref{system:d}.
Writing \(\Pi_\omega:=I-\omega\omega^\top\) for the orthogonal projection onto \(T_\omega\Sph^d\), we obtain
\begin{equation}\label{eq:product-speed}
 p_{\mathrm f}:=a^\top\omega,\quad B_{\mathrm f}:=\Pi_\omega a,\quad
 M_a:=I+B_{\mathrm f}(I+p_{\mathrm f}p_{\mathrm f}^\top)^{-1}B_{\mathrm f}^\top,
 \quad F_0(a,g):=-\Tr(M_a S_g^{-1}).
\end{equation}
Here \(p_{\mathrm f}\) and \(B_{\mathrm f}\) are the values of \(p\) and \(B\) for the product, and \(M_a\) acts on \(T_\omega\Sph^d\). Since \(F=F_0(a,g)\) is independent of \(z\), \eqref{system:c} and \eqref{system:d} reduce to
\[
 \partial_\tau a=0,\qquad \partial_\tau g=g/2+P_*F_0(a,g).
\]
For real data at a fixed height and time, the centered section \(C_g:=q^{-1}(C(z,t)-b(z,t))\) has support function \(g\) by \eqref{eq:change:a}. In these coordinates the product region is
\[
 (C_g\times\{0\})+L_a,\qquad L_a:=\{(ay,y):y\in\R^k\}.
\]
Writing \(\pi_a\) for orthogonal projection onto \(L_a^\perp\), we have
\[
 (C_g\times\{0\})+L_a=\pi_a(C_g\times\{0\})+L_a .
\]
In orthogonal product coordinates the second fundamental form has
the form \(\operatorname{diag}(A_{\partial\pi_a(C_g\times\{0\})},0)\).
Thus the \textbf{normal section} \(\pi_a(C_g\times\{0\})\) evolves by mean curvature flow in
\(L_a^\perp\), and the slope \(a\) stays fixed.

For a real slope \(a\), put \(R_a:=I+aa^\top\). This matrix is positive definite. The minimum of
\(|x-ay|^2+|y|^2\) occurs at \(y=(I+a^\top a)^{-1}a^\top x\), so
\begin{equation}\label{eq:distance}
 \dist((x,0),L_a)^2
 =x^\top\bigl(I-a(I+a^\top a)^{-1}a^\top\bigr)x
 =x^\top R_a^{-1}x .
\end{equation}
The transverse cut of the round product of radius \(\varrho\) is therefore
\(R_a^{1/2}\overline B_\varrho\). See Figure~\ref{fig:normal-projection}. By \eqref{eq:transverse-support} and \eqref{eq:distance}, its support function is
\begin{equation}\label{eq:round-support}
 G_a:=\varrho m_a,\qquad m_a(\omega):=(\omega^\top R_a\omega)^{1/2}
                  =(1+|a^\top\omega|^2)^{1/2}.
\end{equation}
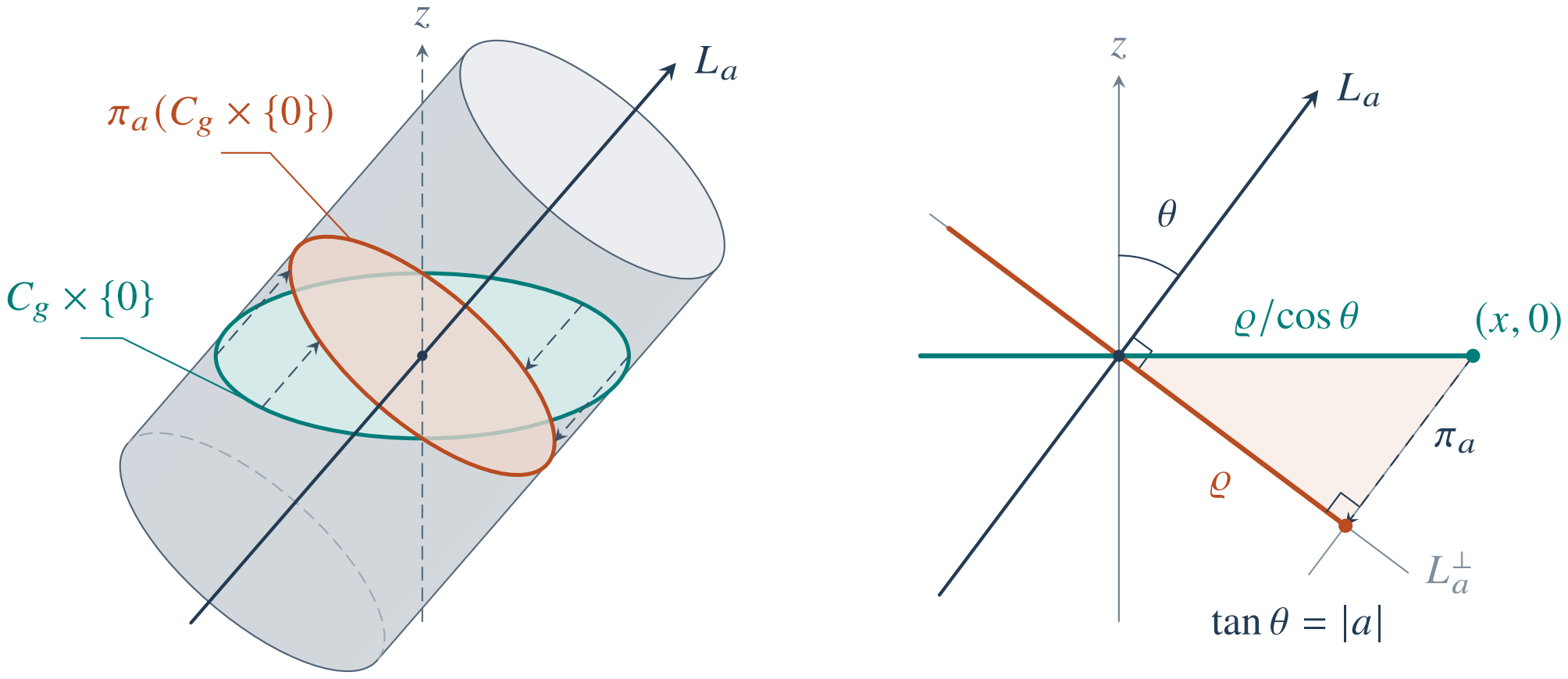
\begin{figure}[!ht]
\centering
\definecolor{sectionink}{HTML}{233C54}
\definecolor{sectionteal}{HTML}{007D79}
\definecolor{sectiongold}{HTML}{B94C21}
\begin{tikzpicture}[font=\small,>=stealth,draw=sectionink,text=sectionink,
  line cap=round,line join=round]
% Orthogonal view of a round cylinder with axis (3/5,0,4/5).
\begin{scope}[shift={(-3.65,0)}]
  \begin{scope}[cm={1.12,-.72746,0,.7,(0,0)}]
    \shade[left color=sectionink!21,middle color=sectionink!3,right color=sectionink!20,
      shading angle=49]
      (2.231,3.384)--(-.341,-4.039)
      arc[start angle=-19.1,end angle=-199.1,radius=1]
      --(.341,4.039)--cycle;
  \end{scope}
  \draw[sectionink!76] (-2.498,-.747)--(.382,2.579)
     (-.382,-2.579)--(2.498,.747);
  \begin{scope}[cm={1.12,-.72746,0,.7,(1.44,1.66277)}]
    \filldraw[fill=sectionink!9,draw=sectionink!80] (0,0) circle (1);
  \end{scope}
  \begin{scope}[cm={1.12,-.72746,0,.7,(-1.44,-1.66277)}]
    \draw[sectionink!45,densely dashed] (-19.1:1) arc (-19.1:160.9:1);
    \draw[sectionink!80] (-19.1:1) arc (-19.1:-199.1:1);
  \end{scope}
  \filldraw[fill=sectionteal!16,draw=sectionteal,line width=.95pt]
    (0,0) ellipse (1.75 and .7);
  \begin{scope}[cm={1.12,-.72746,0,.7,(0,0)}]
    \filldraw[fill=sectiongold!22,fill opacity=.75,draw=sectiongold,line width=.95pt]
      (0,0) circle (1);
  \end{scope}
  \draw[sectionink!76,dash pattern=on 3pt off 2pt,->]
    (0,-2.25)--(0,2.64) node[above]{\(z\)};
  \draw[sectionink,thick,->] (-1.96,-2.263)--(2.15,2.483) node[right]{\(L_a\)};
  \foreach \t in {0,39,180,219}{
    \draw[sectionink!88,densely dashed,->]
      ({1.75*cos(\t)},{.7*sin(\t)})--({1.12*cos(\t)},{-.72746*cos(\t)+.7*sin(\t)});}
  \fill[sectionink] (0,0) circle (1.25pt);
  \draw[sectionteal] (-1.44,-.398)--(-2.54,.15)--(-2.89,.15)
    node[above,text=sectionteal]{\(C_g\times\{0\}\)};
  \draw[sectiongold] (-.60,.98)--(-1.29,1.72)--(-1.7,1.72)
    node[above,text=sectiongold]{\(\pi_a(C_g\times\{0\})\)};
\end{scope}
% True lengths in the axial plane through the major axis of the ellipse.
\begin{scope}[shift={(2.25,0)}]
  \fill[sectiongold!9] (0,0)--(3,0)--(1.92,-1.44)--cycle;
  \draw[sectionink!65,->] (0,-2.25)--(0,2.38) node[above]{\(z\)};
  \draw[sectionink,thick,->] (-1.52,-2.027)--(1.69,2.253) node[right]{\(L_a\)};
  \draw[sectionink!58] (-1.6,1.2)--(2.45,-1.8375) node[right]{\(L_a^\perp\)};
  \draw[sectionink!55] (1.61,-1.853)--(3,0);
  \draw[sectionink] (0,.85) arc (90:53.13:.85);
  \node at (.41,1.21) {\(\theta\)};
  \draw[sectionink] (.12,.16)--(.28,.04)--(.16,-.12);
  \draw[sectionteal,line width=1.2pt] (-1.68,0)--(3,0);
  \draw[sectiongold,line width=1.2pt] (-1.44,1.08)--(1.92,-1.44)
    node[pos=.76,below left,text=sectiongold]{\(\varrho\)};
  \draw[sectionink,dashed,->] (3,0)--(1.92,-1.44)
    node[midway,right=2pt]{\(\pi_a\)};
  \draw[sectionink] (1.76,-1.32)--(1.88,-1.16)--(2.04,-1.28);
  \fill[sectionink] (0,0) circle (1.45pt);
  \fill[sectionteal] (3,0) circle (1.7pt) node[above right,text=sectionteal,xshift=-4pt]{\((x,0)\)};
  \fill[sectiongold] (1.92,-1.44) circle (1.7pt);
  \node[text=sectionteal] at (1.50,.32) {\(\varrho/\cos\theta\)};
  \node at (1.52,-2.27) {\(\tan\theta=|a|\)};
\end{scope}
\end{tikzpicture}
\caption{The round product for \(d=k=1\). On the left, projection along \(L_a\) maps the elliptical transverse section onto the normal disk. The right panel shows the plane containing the two axes. The major semiaxis of the ellipse has length \(\varrho/\cos\theta\), where \(\theta\) is the angle between \(L_a\) and the \(z\)-axis.}
\label{fig:normal-projection}
\end{figure}
For complex \(a\) the square denotes the bilinear continuation
\((a^\top\omega)\cdot(a^\top\omega)\), and we choose the branch for which \(m_a=1\) at \(a=0\).
To verify stationarity directly, we use \eqref{eq:round-support} and put \(\widetilde m_a(x):=(x^\top R_a x)^{1/2}\).
At \(\omega\in\Sph^d\) we have
\[
 D\widetilde m_a(\omega)=\frac{R_a\omega}{m_a}
   =m_a\omega+\nabla_\omega m_a,\qquad
 D_e(D\widetilde m_a)(\omega)=S_{m_a}e\quad(e\perp\omega).
\]
Restricting the Euclidean Hessian to the
tangent space gives
\begin{equation}\label{eq:ellipsoid}
 S_{m_a}
 =\frac{1}{m_a}\left(\Pi_\omega R_a\Pi_\omega
            -\frac{(\Pi_\omega R_a\omega)(\Pi_\omega R_a\omega)^\top}{m_a^2}\right)
 =\frac{1}{m_a}\left(I+B_{\mathrm f}\Big(I-\frac{p_{\mathrm f}p_{\mathrm f}^\top}{1+p_{\mathrm f}^\top p_{\mathrm f}}\Big)
           B_{\mathrm f}^\top\right)=\frac{M_a}{m_a}.
\end{equation}
Substituting \eqref{eq:ellipsoid} into \eqref{eq:product-speed}, we obtain for \(\lambda\) near one
\begin{equation}\label{eq:product-radius}
 F_0(a,\lambda G_a)=-\frac{d\,m_a}{\lambda \varrho}
 =-\frac{G_a}{2\lambda},\qquad P_1F_0(a,\lambda G_a)=0 .
\end{equation}
In particular \(G_a/2+P_*F_0(a,G_a)=0\).

Fix a H\"older exponent \(0<\alpha<1\) and use \(C^{2,\alpha}\) initial data for \(g\).
For an initial slice at logarithmic time \(\tau_{\mathrm{in}}\), put \(s:=\tau-\tau_{\mathrm{in}}\) and fix \(L>0\). On \(0\le s\le L\) we use \(\Xang\) for the solution pair \((a,g)\) and \(\Yang\) for the inhomogeneous terms \(e:=(e_a,e_g)\),
\[
 \Xang:=C^{1+\alpha/2}_s\times C^{2+\alpha,1+\alpha/2}_{\omega,s},
 \qquad \Yang:=C^{\alpha/2}_s\times C^{\alpha,\alpha/2}_{\omega,s}.
\]
The first factor is a space of matrix-valued functions on \([0,L]\). In the second factor the two exponents refer to the spherical and time variables on \(\Sph^d\times[0,L]\), respectively. We use the sum of the two norms on each product space. In both spaces we impose \(P_1=0\) on the second component. Take
suprema over the axial parameter when it is present. Consider
\begin{equation}\label{eq:section-evolution}
 \frac{\mathrm d a}{\mathrm d s}=e_a,\qquad \partial_s g=g/2+P_*F_0(a,g)+e_g,\qquad P_1e_g=0 .
\end{equation}
To solve \eqref{eq:section-evolution} with prescribed initial values, consider the map
\[
 (a,g)\longmapsto
 \Bigl(\Bigl(\frac{\mathrm d a}{\mathrm d s},\partial_s g-g/2-P_*F_0(a,g)\Bigr),(a(0),g(0))\Bigr).
\]
It is analytic near \((0,\varrho)\) into \(\Yang\) times the space of initial values \((a_0,g_0)\) with \(g_0\in C^{2,\alpha}(\Sph^d)\) and \(P_1g_0=0\).
Indeed, by \eqref{eq:gauss-support} and \eqref{eq:product-speed}, \(S_g^{-1}=\varrho^{-1}\sum_{m\ge0}(-S_{g-\varrho}/\varrho)^m\) there, with
convergence in the parabolic H\"older algebra, and the same argument
applies to \((I+p_{\mathrm f}p_{\mathrm f}^\top)^{-1}\). For variations \((a',w)\) of \((a,g)\), we denote the derivative in the second variable by \(D_g\) and the full derivative by \(D\). Since \(M_a-I=O(|a|^2)\),
\begin{subequations}
\begin{gather}
 D_gF_0(a,g)[w]=\Tr(S_g^{-1}M_aS_g^{-1}S_w),\label{eq:sphere-linear:a}\\*
 DF_0(0,\varrho)[a',w]=\varrho^{-2}\Tr S_w =\frac{\Delta_\omega w+dw}{2d},\\*
 w/2+P_*DF_0(0,\varrho)[a',w]=L_\omega w,\qquad L_\omega:=1+(2d)^{-1}\Delta_\omega .\label{eq:sphere-linear:c}
\end{gather}
\end{subequations}
In \eqref{eq:sphere-linear:c}, we used \(P_1w=0\) and \(P_1\Delta_\omega w=-dP_1w\), which follows by integration by parts and \eqref{eq:spectrum}.
Let \(e^{sL_\omega}\) denote the solution operator for \(\partial_s w=L_\omega w\). The linearized equations with source \(f:=(f_a,f_g)\in\Yang\) and initial values \((a'_0,w_0)\)
have the following solutions by \eqref{eq:sphere-linear:c}
\begin{equation}\label{eq:duhamel}
 a'(s)=a'_0+\int_0^s f_a(r)\dd r,\qquad w(s)=e^{sL_\omega}w_0+\int_0^s e^{(s-r)L_\omega}f_g(r)\dd r .
\end{equation}
The formula for \(w(s)\) in \eqref{eq:duhamel} preserves \(P_1w=0\). The parabolic Schauder
isomorphism on the sphere \cite[Chapter~IV]{LSU} gives
\[
 \|(a',w)\|_{\Xang}
 \le C_L\big(|a'_0|+\|w_0\|_{C^{2,\alpha}}+\|f\|_{\Yang}\big).
\]
Thus the analytic implicit function theorem gives a solution map and
an endpoint map analytic in the initial data and \(e\in\Yang\).
On smaller balls their first two derivatives are bounded by \(C_L\).

By \eqref{eq:spectrum}, the spectrum of \(L_\omega\) on \(\operatorname{im}\Ps\) is bounded above by \(-1/d\).
The time-one map \(e^{L_\omega}\) sends \(L^2\) boundedly into \(C^{2,\alpha}\) by \eqref{eq:spectrum} and the Sobolev embedding theorem, since \(\sup_{\mu\ge0}(1+\mu)^{b/2}e^{1-\mu/(2d)}<\infty\) for \(b>2+\alpha+d/2\). Thus for \(L>2\) and \(v=\Ps v\) we have
\begin{equation}\label{eq:smoothing}
 \|e^{LL_\omega}v\|_{C^{2,\alpha}}
 \le C\|e^{(L-1)L_\omega}v\|_{L^2}
 \le C e^{-(L-1)/d}\|v\|_{L^2}
 \le C' e^{-(L-1)/d}\|v\|_{C^{2,\alpha}}.
\end{equation}
By \eqref{eq:smoothing} we may choose \(L>2\) sufficiently large that
\(\mathcal A:=e^{LL_\omega}|_{\operatorname{im}\Ps}\)
has \(C^{2,\alpha}\) operator norm below \(1/4\).

The invariant manifolds of the rescaled mean curvature flow near a round sphere have been studied by Strehlke \cite[Theorem~2.1]{Str}. Sun, Wang, and Xue \cite[Lemmas~3.4 and~A.1]{SWX} constructed a family of spherical flows with prescribed leading asymptotics. Here we allow both the transverse section and the slope of the product solution to vary. We prove that the remaining lifetime depends analytically on these data and use it as a coordinate for the evolution.

For real data \((a,g)\), let \(\phase(a,g)\) denote the \textbf{remaining lifetime} of the product solution in units of the initial \(q^2\). Equivalently, \(\phase(a,g)\) is the extinction time of the mean curvature flow in \(L_a^\perp\) starting at time zero from \(\partial\pi_a(C_g\times\{0\})\), where \(C_g\) has support function \(g\). The key point of Proposition~\ref{clock} is that \(U:=\phase(a,g)-1\) satisfies \(U(L)=e^LU(0)\) exactly, even when the normal section is not round. Thus for the evolving sections, only the terms \(qD_zP_1F\) and \(P_*(F-F_0)\) in \eqref{system:c} and \eqref{system:d} contribute to the error in this identity. To prove analyticity, we first construct the family of initial sections for which the rescaled support function converges to \(G_a\). We then determine the unique dilation close to the identity that places a given section in this family.

\begin{proposition}\label{clock}
The remaining lifetime \(\phase(a,g)\) extends holomorphically to a neighborhood of \((0,\varrho)\) in the complexified space of slopes and \(C^{2,\alpha}\) support functions with \(P_1g=0\). To measure the deviation from the round product with the same slope and lifetime, we use the coordinates
\[
 W:=(a,U,V),\qquad U:=\phase(a,g)-1,\qquad V:=\Ps (g-\sqrt{1+U}\,G_a).
\]
Here \(V\) consists of the spherical harmonics of degree at least two in the difference of the two support functions. The time-\(L\) map for \(e_a=e_g=0\) has the form
\begin{equation}\label{map}
 W\longmapsto(a,e^LU,\mathcal A V+H_0(W)),\qquad H_0(a,U,0)=0,\quad DH_0(0)=0,
\end{equation}
where \(H_0\) denotes the nonlinear remainder.
\end{proposition}
\begin{proof}
\smallskip\noindent\textbf{Step 1. Construct the solutions converging to \(G_a\).}
Put \(w:=g-G_a\) and use the equivalent norm
\(\|w\|_* :=|\av w|+\|\Ps w\|_{C^{2,\alpha}}\) on \(P_1w=0\).
For \(e_a=e_g=0\) and fixed \(a\), the time-\(L\) map in the variable \(w\) is
\begin{equation}\label{eq:time-L}
 w\longmapsto e^L\av w+\mathcal A\Ps w+N_a(w).
\end{equation}
Here \(N_a\) denotes the remainder after subtracting the linearization at \((a,w)=(0,0)\). By \eqref{eq:product-radius} and \eqref{eq:section-evolution}, \(G_a\) is stationary. Thus \eqref{eq:time-L} gives \(N_a(0)=0\) for every \(a\). The linearization
in \eqref{eq:sphere-linear:c} and \eqref{eq:duhamel} gives \(D_wN_0(0)=0\). Integrating the second derivative along
the segment from \((0,0)\) to \((a,w)\) yields
\begin{equation}\label{eq:nonlinear}
 \|D_wN_a(w)\|\le C_L(|a|+\|w\|_*),\qquad \|N_a(w)\|_*\le C_L(|a|+\|w\|_*)\|w\|_* .
\end{equation}
For \(j\ge0\) put \(w_j:=w(jL)\) and \(m_j:=\av{w_j}\). Given \(v_*\in C^{2,\alpha}(\Sph^d)\) with \(\Ps v_*=v_*\), we prescribe \(\Ps w_0=v_*\) and determine \(m_0\) by requiring the iterates to remain bounded.
In \eqref{eq:time-L}, solving the recurrence for \(\Ps w_j\) forward and the scalar recurrence
\(m_{j+1}=e^Lm_j+\av{N_a(w_j)}\) backwards gives, for \(N>j\),
\begin{subequations}
\begin{gather}
 \Ps w_j=\mathcal A^jv_*+ \sum_{i=0}^{j-1}\mathcal A^{j-1-i}\Ps N_a(w_i),\label{eq:orbit:a}\\*
 m_j=e^{-L(N-j)}m_N- \sum_{i=j}^{N-1}e^{-L(i-j+1)}\av{N_a(w_i)} .\label{eq:orbit:b}
\end{gather}
\end{subequations}
For a bounded sequence of iterates, \(e^{-L(N-j)}m_N\to0\) in \eqref{eq:orbit:b} as \(N\to\infty\).
Let \(\mathcal K_{a,v_*}\) be the right-hand sides of \eqref{eq:orbit:a} and \eqref{eq:orbit:b} with \(N=\infty\),
combined into a function at each \(j\). Equip sequences with the norm
\(\|w\|_{\mathrm{seq}}:=\sup_{j\ge0}2^j\|w_j\|_*\).
On the ball of radius \(\delta\), put \(b_*:=C_L(|a|+\delta)\).
By \eqref{eq:nonlinear}, for two sequences in the ball the difference of the nonlinear terms
at \(i\) has norm at most \(b_*2^{-i}\|\Delta w\|_{\mathrm{seq}}\).
To estimate the two sums in \eqref{eq:orbit:a} and \eqref{eq:orbit:b}, we use \(\|\mathcal A\|<1/4\) from \eqref{eq:smoothing} and obtain
\begin{subequations}\label{eq:sums}
\begin{gather}
 2^j\sum_{i=0}^{j-1}\|\mathcal A\|^{j-1-i}2^{-i} \le 2\sum_{r\ge0}(2\|\mathcal A\|)^r=\frac{2}{1-2\|\mathcal A\|},\label{eq:sums:a}\\*
 2^j\sum_{i=j}^{\infty}e^{-L(i-j+1)}2^{-i} =e^{-L}\sum_{r\ge0}(e^{-L}/2)^r=\frac{e^{-L}}{1-e^{-L}/2}.\label{eq:sums:b}
\end{gather}
\end{subequations}
By \eqref{eq:sums:a} and \eqref{eq:sums:b}, we may choose \(\delta\) and \(|a|\) so small that
\[
 \|\mathcal K_{a,v_*}(w)-\mathcal K_{a,v_*}(\widetilde w)\|_{\mathrm{seq}}
 \le b_*\left(\frac{2}{1-2\|\mathcal A\|}+\frac{e^{-L}}{1-e^{-L}/2}\right)
 \|w-\widetilde w\|_{\mathrm{seq}}\le\tfrac12\|w-\widetilde w\|_{\mathrm{seq}}.
\]
Since \(\|\mathcal K_{a,v_*}(0)\|_{\mathrm{seq}}\le\|v_*\|_{C^{2,\alpha}}\), this is a contraction of the closed ball of radius \(\delta\) into itself whenever \(\|v_*\|_{C^{2,\alpha}}\le\delta/2\).
We verify analytic dependence in the sequence norm. Write \(N_a(w)=\sum_{h\ge1}N_{a,h}[w^h]\) on a smaller complex ball, where \(N_{a,h}:=D_w^hN_a(0)/h!\) and \([w^h]\) denotes evaluation on \(h\) copies of \(w\). The constant term vanishes by stationarity. For \(h\) sequences \(w^{(1)},\ldots,w^{(h)}\),
\[
 2^j\big\|N_{a,h}[w^{(1)}_j,\ldots,w^{(h)}_j]\big\|_*
 \le 2^{-(h-1)j}\|N_{a,h}\|
          \prod_{\ell=1}^h\|w^{(\ell)}\|_{\mathrm{seq}} .
\]
Thus the series converges normally on a sufficiently small ball in the sequence space, uniformly for \(a\) in a smaller neighborhood of zero. The two sums defining \(\mathcal K_{a,v_*}\) are bounded linear operators on this space by \eqref{eq:sums}. In particular the iterates \(w^{(l)}:=\mathcal K_{a,v_*}^l(0)\) are holomorphic in \((a,v_*)\), and
\[
 \|w^{(l+1)}-w^{(l)}\|_{\mathrm{seq}}
 \le 2^{-l}\|\mathcal K_{a,v_*}(0)\|_{\mathrm{seq}}
 \le 2^{-l}\|v_*\|_{C^{2,\alpha}} .
\]
Their locally uniform limit is a holomorphic fixed point \(w\) satisfying \(\|w\|_{\mathrm{seq}}\le2\|v_*\|_{C^{2,\alpha}}\).
Subtracting the identities for consecutive indices in \eqref{eq:orbit:a} and the limit of \eqref{eq:orbit:b} as \(N\to\infty\), we obtain
\[
 \Ps w_{j+1}-\mathcal A\Ps w_j=\Ps N_a(w_j),\qquad
 m_{j+1}-e^Lm_j=\av{N_a(w_j)}.
\]
Hence \(w_{j+1}\) is the image of \(w_j\) under \eqref{eq:time-L}. By \eqref{eq:nonlinear} and \eqref{eq:orbit:b} with \(j=0\), the initial mean
\(\chi_0(a,v_*):=m_0\) satisfies
\begin{equation}\label{eq:initial-mean}
 |\chi_0(a,v_*)|
 \le C_L\big(|a|+\|v_*\|_{C^{2,\alpha}}\big)\|v_*\|_{C^{2,\alpha}},
 \qquad \chi_0(a,0)=0,\qquad D\chi_0(0,0)=0.
\end{equation}
On each interval \(I_j:=[jL,(j+1)L]\) compare the solution with \(G_a\)
using the solution map for \eqref{eq:section-evolution}. With \(\sigma:=(\log2)/L\),
\begin{subequations}\label{eq:orbit-decay}
\begin{gather}
 \|w\|_{C^{2+\alpha,1+\alpha/2}(\Sph^d\times I_j)} \le C_L\|w_j\|_* \le 2C_L2^{-j}\|v_*\|_{C^{2,\alpha}},\label{eq:orbit-decay:a}\\*
 2^{-j}\le 2e^{-\sigma s}\quad(s\in I_j).
\end{gather}
\end{subequations}
Thus the solution with initial value \(G_a+v_*+\chi_0(a,v_*)\) converges to \(G_a\) at the rate in \eqref{eq:orbit-decay}.

\smallskip\noindent\textbf{Step 2. Determine the dilation of the initial section.}
For \(T\) near one put
\begin{equation}\label{eq:clock}
 \mathcal D(a,g,T):=\av{g/\sqrt T-G_a}
       -\chi_0\big(a,\Ps(g/\sqrt T-G_a)\big).
\end{equation}
By \eqref{eq:round-support}, \(D_aG_0=0\). Thus \eqref{eq:initial-mean} and \eqref{eq:clock} give at \((0,\varrho,1)\)
\begin{equation}\label{eq:implicit}
 \mathcal D=0,\qquad \partial_T\mathcal D=-\varrho/2,\qquad
 D_{a,g}\mathcal D[a',g']=\av{g'}.
\end{equation}
By \eqref{eq:implicit} and the implicit function theorem, the equation \(\mathcal D=0\) in \eqref{eq:clock} determines an analytic \(T=T(a,g)\) with
\begin{equation}\label{eq:lifetime:derivative}
 DT(0,\varrho)[a',g']=-\left.\frac{D_{a,g}\mathcal D[a',g']}{\partial_T\mathcal D}\right|_{(0,\varrho,1)}
 =\frac{2}{\varrho}\av{g'}.
\end{equation}
For \(U:=T-1\), \(\lambda:=\sqrt{1+U}\) and \(V:=\Ps(g-\lambda G_a)\),
\eqref{eq:clock} gives \(\av{g-\lambda G_a}=\lambda\chi_0(a,V/\lambda)\).
Since \(P_1g=P_1G_a=0\), decomposing \(g-\lambda G_a\) into its average and its components of degree at least two gives
\begin{equation}\label{eq:coordinate}
 g(a,U,V):=\lambda G_a+V+\lambda\chi_0(a,V/\lambda).
\end{equation}
By \eqref{eq:initial-mean} and \eqref{eq:coordinate}, \(g(a,U,0)=\lambda G_a\) and
\begin{equation}\label{eq:partial}
 \partial_Ug=\frac{G_a+\chi_0(a,v)-D_v\chi_0(a,v)[v]}{2\lambda},
 \qquad v:=V/\lambda .
\end{equation}
Since \(G_a-\varrho=O_{C^{2,\alpha}}(|a|^2)\) and
\(\chi_0(a,v)=\int_0^1D_v\chi_0(a,tv)[v]\dd t\), bounded second
derivatives of \(\chi_0\) and \eqref{eq:partial} give
\begin{equation}\label{eq:gU}
 \left\|\partial_Ug-\frac{\varrho}{2\lambda}\right\|_{C^{2,\alpha}}
   \le C_L\big(|a|^2+\|V\|_{C^{2,\alpha}}^2\big).
\end{equation}

\smallskip\noindent\textbf{Step 3. Identify \(T\) with the extinction time.}
For real data solve \eqref{eq:section-evolution} with \(e_a=e_g=0\) and \(g(0)=g/\sqrt T\). By \eqref{eq:coordinate},
\(v_*=V/\sqrt T\). Set \(r(s):=e^{-s/2}\), \(t(s):=1-e^{-s}\), and
recover the translation from \eqref{system:b} and \eqref{eq:product-speed} by solving
\begin{equation}\label{eq:center}
 c(0)=0,\qquad \frac{\mathrm d c}{\mathrm d s}=r(s)P_1F_0(a,g(s)).
\end{equation}
The support function at axial position \(y\) in these normalized
units is
\[
 \widehat h(\omega,y,t(s)):=(ay+c(s))\cdot\omega+r(s)g(\omega,s).
\]
Indeed \(S_{\widehat h}=r S_g\), \(D_y^2\widehat h=0\), and
\begin{equation}\label{eq:support-time}
 \partial_t\widehat h
 =r^{-2}\Big(\frac{\mathrm d c}{\mathrm d s}\cdot\omega+r(\partial_s g-g/2)\Big)
 =r^{-1}\big((P_1F_0)\cdot\omega+P_*F_0\big)=r^{-1}F_0 .
\end{equation}
By \eqref{eq:center}, the identity \eqref{eq:support-time} is precisely \eqref{support}. By \eqref{eq:orbit-decay:a}, smallness of \(w\) gives
\(S_g\ge (\varrho/2)I\) for all \(s\), so the solution is regular for
\(0\le t<1\). Uniqueness of the smooth flow of the compact normal
section identifies it with the mean curvature flow of the prescribed product.
Since \(P_1F_0(a,G_a)=0\) by \eqref{eq:product-radius}, we obtain from \eqref{eq:orbit-decay} and \eqref{eq:center}
\begin{subequations}
\begin{gather}
 \left|\frac{\mathrm d c}{\mathrm d s}\right|\le C r(s)\|g(s)-G_a\|_{C^{2,\alpha}} \le C_L\|v_*\|_{C^{2,\alpha}}e^{-(1/2+\sigma)s},\label{eq:drift:a}\\*
 |c(\infty)-c(s)|\le \int_s^\infty \left|\frac{\mathrm d c}{\mathrm d u}\right|\dd u \le C_L\|v_*\|_{C^{2,\alpha}}e^{-(1/2+\sigma)s}.\label{eq:drift:b}
\end{gather}
\end{subequations}
By \eqref{eq:drift:b}, the supports in the plane \(y=0\) satisfy
\begin{equation}\label{eq:diameter}
 \|\widehat h(\cdot,0,t(s))-c(\infty)\cdot\omega\|_\infty
 \le |c(s)-c(\infty)|+r(s)\|g(s)\|_\infty\le C r(s).
\end{equation}
By \eqref{eq:diameter}, the normal section lies in the ball of radius \(Cr(s)\) about \(\pi_a(c(\infty),0)\) in \(L_a^\perp\). Comparing with the shrinking sphere bounding this ball, we obtain for the normalized extinction time \(t_{\mathrm{ext}}\)
\[
 1-e^{-s}\le t_{\mathrm{ext}}\le 1-e^{-s}+\frac{C^2e^{-s}}{2d}
 \quad\Longrightarrow\quad t_{\mathrm{ext}}=1 .
\]
To return to the prescribed initial section, dilate space by \(\sqrt T\) and time by \(T\). Under this dilation the support becomes
\[
 h_T(\omega,y,t):=\sqrt T\,\widehat h(\omega,y/\sqrt T,t/T),
 \qquad h_T(\omega,y,0)=(ay)\cdot\omega+g(\omega).
\]
In particular the slope is still \(a\). The extinction time is \(T\) and the extinction point in the normal plane is \(\sqrt T\,\pi_a(c(\infty),0)\). Since \(v_*=V/\sqrt T\), \eqref{eq:drift:a} also gives
\begin{equation}\label{eq:product-center}
 \big|\sqrt T\,\pi_a(c(\infty),0)\big|
 \le\sqrt T\int_0^\infty \left|\frac{\mathrm d c}{\mathrm d s}\right|\dd s
 \le C_L\|V\|_{C^{2,\alpha}} .
\end{equation}
This proves that the analytic function \(T\) determined by \(\mathcal D(a,g,T)=0\) in \eqref{eq:clock} agrees with the remaining lifetime \(\phase(a,g)\) for real initial data.

\smallskip\noindent\textbf{Step 4. Prove \eqref{map}.}
For the product solution starting at the original \(g\), the elapsed
time is \(t(L)=1-e^{-L}\). At time \(L\) the square of the length scale is \(e^{-L}\). Expressing the remaining lifetime in these units gives
\begin{equation}\label{eq:clock-map}
 1+U(L)=\frac{1+U(0)-(1-e^{-L})}{e^{-L}}
       =1+e^L U(0).
\end{equation}
Equation \eqref{eq:clock-map} extends to complex data by analyticity. If \(V=0\)
the solution is \(g(s)=\lambda(s)G_a\), since \eqref{eq:product-radius} gives
\[
 \frac{\mathrm d \lambda}{\mathrm d s}=\lambda/2-1/(2\lambda),\qquad
 \frac{\mathrm d}{\mathrm d s}(\lambda^2-1)=\lambda^2-1,\qquad
 \lambda(s)^2=1+e^s U(0).
\]
By \eqref{eq:coordinate} and \eqref{eq:clock-map}, \(V(L)=0\) for these data. By \eqref{eq:lifetime:derivative}, at the base point the
coordinate differential is
\[
 (a',g')\longmapsto (a',2\av{g'}/\varrho,\Ps g').
\]
By \eqref{eq:duhamel}, this differential conjugates \((a',g')\mapsto(a',e^{LL_\omega}g')\) to
\(\operatorname{diag}(I,e^L,\mathcal A)\). Defining
\(H_0(W):=V(L)-\mathcal A V\) now proves \eqref{map}. In particular,
on a sufficiently small ball, with \(\|W\|:=|a|+|U|+\|V\|_{C^{2,\alpha}}\)
and the \(C^{2,\alpha}\) norm for \(H_0\), we have
\begin{equation}\label{eq:nonlinear-map}
 \|DH_0(W)\|\le C_L\|W\|,\qquad
 \|H_0(W)\|\le \int_0^1\|D_VH_0(a,U,tV)\|\|V\|\dd t
           \le C_L\|W\|\|V\|.
\end{equation}
Thus we conclude the proof of Proposition~\ref{clock}.
\end{proof}

\begin{unnumberedremark}
When \(n=2\) and \(k=1\), we can compute \(\phase(a,g)\) explicitly. Let \(A(t)\) denote the area enclosed by the evolving curve \(\gamma_t\) in \(L_a^\perp\), with \(\gamma_0=\partial\pi_a(C_g\times\{0\})\). By the Gauss--Bonnet theorem, under curve shortening flow we have
\[
 \frac{\mathrm d A}{\mathrm d t}=-\int_{\gamma_t}\kappa\,\mathrm d\ell=-2\pi,
 \qquad \phase(a,g)=\frac{A(0)}{2\pi},
\]
where \(\kappa\) is the curvature and \(\mathrm d\ell\) is the arclength element. By \eqref{eq:distance}, the area Jacobian of \(x\mapsto\pi_a(x,0)\) is \((\det R_a)^{-1/2}=(1+|a|^2)^{-1/2}\). Writing \(g(\varphi):=g(\cos\varphi,\sin\varphi)\), we obtain from \eqref{eq:gauss-support} and integration by parts
\[
 \phase(a,g)=\frac{\operatorname{Area}(C_g)}{2\pi\sqrt{1+|a|^2}}
 =\frac{1}{4\pi\sqrt{1+|a|^2}}\int_0^{2\pi}
 \bigl(g^2-(\partial_\varphi g)^2\bigr)\,\mathrm d\varphi .
\]
Thus in this case the analytic dependence of \(\phase\) on \((a,g)\) follows directly from the area formula.
\end{unnumberedremark}

We now use the estimate \eqref{eq:orbit-decay:a} in the proof of Proposition~\ref{clock} to show that, after normalizing the lifetime to one, the rescaled normal sections converge exponentially to the round sphere of radius \(\varrho\).

\begin{lemma}\label{lem:normal-decay}
Let \((a_i,g_i)\) be real data as in Proposition~\ref{clock}, with \(a_i\to0\) and \(g_i\to\varrho\) in \(C^\infty(\Sph^d)\). Project the \(i\)-th section to \(L_{a_i}^\perp\), scale the lifetime to one and translate the extinction point to the origin. For each fixed integer \(p\ge0\), write \(\varrho+\psi_i(\omega,s)\) for the radial function of the \(i\)-th rescaled normal section at logarithmic time \(s\). Then
\begin{equation}\label{ref}
 \|\psi_i(s)\|_{C^p}\le\eta_i e^{-\sigma s}\quad(s\ge0),\qquad
 \sigma:=\frac{\log 2}{L},\qquad \eta_i\to0 .
\end{equation}
\end{lemma}
\begin{proof}
Use the solution estimated in \eqref{eq:orbit-decay:a} from the proof of Proposition~\ref{clock} and write \(w:=g(s)-G_a\), suppressing
the index \(i\). Subtracting the stationary equation for \(G_a\) in \eqref{eq:product-radius} from \eqref{eq:section-evolution}, we obtain
\begin{subequations}
\begin{gather}
 \partial_s w=\mathcal F_a(\omega,J^2w)-\ell_1(s)\cdot\omega,\label{eq:angular-flow:a}\\*
 \begin{aligned}\mathcal F_a(\omega,J^2w) &:=w/2+F_0(a,G_a+w)-F_0(a,G_a),\\ \ell_1(s)&:=P_1\big(F_0(a,G_a+w)-F_0(a,G_a)\big),\end{aligned}\label{eq:angular-flow:b}
\end{gather}
\end{subequations}
where \(J^2w\) denotes the angular derivatives through order two,
including \(w\). On \(I:=[s_0,s_0+2]\), \(s_0\ge0\), \eqref{eq:orbit-decay} and \eqref{eq:angular-flow:b} give
\begin{equation}\label{eq:ell}
 \|\ell_1\|_{C^{\alpha/2}(I)}
 \le C\|w\|_{C^{2+\alpha,1+\alpha/2}(\Sph^d\times I)}
 \le C_L e^{-\sigma s_0}\|v_*\|_{C^{2,\alpha}}.
\end{equation}
Here we split time differences at the common endpoint if \(I\) meets two consecutive intervals \(I_j\).
By \eqref{eq:sphere-linear:a}, the principal coefficient of the linearization in \eqref{eq:angular-flow:a} is \(S_g^{-1}M_aS_g^{-1}\). It is uniformly elliptic with bounded parabolic \(\alpha\)-H\"older norm.
Since \(\mathcal F_a(\omega,0)=0\), differentiating \eqref{eq:angular-flow:a} \(m\) times in space leaves, apart from the principal term, only derivatives of \(w\) through order \(m+1\) and the term \(-\ell_1(s)\cdot\partial^m\omega\).
We apply the interior Schauder estimates \cite[Theorem~4.9]{Lieberman} on nested coordinate patches and time intervals. For intervals containing \(s=0\), we use the Schauder estimates up to the initial time \cite[Chapter~IV]{LSU}. Together with \eqref{eq:ell}, these estimates give
\begin{subequations}\label{eq:schauder}
\begin{gather}
 \sup_{s_0+1\le s\le s_0+2}\|w(s)\|_{C^{m+2}} \le C_{m,L}e^{-\sigma s_0}\|v_*\|_{C^{2,\alpha}},\\*
 \sup_{0\le s\le1}\|w(s)\|_{C^{m+2}} \le C_{m,L}\big(\|w(0)\|_{C^{m+2,\alpha}}+\|v_*\|_{C^{2,\alpha}}\big).\label{eq:schauder:b}
\end{gather}
\end{subequations}
The constants are uniform for \(a\) near zero. Both initial norms in \eqref{eq:schauder:b} tend to zero along the given sequence.

To compute the projected support, identify \(L_a^\perp\) isometrically
with \(\R^{d+1}\) by \((\xi,-a^\top\xi)\mapsto R_a^{1/2}\xi\), using
\(|(\xi,-a^\top\xi)|^2=\xi^\top R_a\xi\). In direction
\(\vartheta:=R_a^{1/2}\omega/m_a(\omega)\), the support \({\mathfrak h}\) after
centering and rescaling is given by \eqref{eq:round-support} and \eqref{eq:center} as follows
\begin{equation}\label{eq:height}
 {\mathfrak h}(\vartheta,s)-\varrho=
 \frac{w(\omega,s)+e^{s/2}(c(s)-c(\infty))\cdot\omega}{m_a(\omega)}.
\end{equation}
The inverse change is
\(\omega=R_a^{-1/2}\vartheta/|R_a^{-1/2}\vartheta|\). Both changes have
uniform bounds in every fixed smooth norm. It follows from \eqref{eq:drift:b}, \eqref{eq:schauder} and \eqref{eq:height} that
\[
 \|{\mathfrak h}(\cdot,s)-\varrho\|_{C^{p+2}}
 \le C_p\big(\|w(s)\|_{C^{p+2}}+e^{s/2}|c(s)-c(\infty)|\big)
 \le o_i(1)e^{-\sigma s}.
\]
Finally, using \eqref{eq:gauss-support}, put \(Y_{\mathfrak h}:={\mathfrak h}\vartheta+\nabla_\vartheta {\mathfrak h}\) and
\(\Theta_{\mathfrak h}:=Y_{\mathfrak h}/|Y_{\mathfrak h}|\). The \(C^2\) closeness of \({\mathfrak h}\) to \(\varrho\) makes
\(\Theta_{\mathfrak h}\) a diffeomorphism close to the identity in \(C^1\).
The formula \(D\Theta_{\mathfrak h}^{-1}=(D\Theta_{\mathfrak h})^{-1}\circ\Theta_{\mathfrak h}^{-1}\)
and differentiation give uniform bounds for its inverse through
order \(p\). The radial height obeys
\[
 \psi_i(\Theta_{\mathfrak h}(\vartheta),s)
 =|Y_{\mathfrak h}|-\varrho
 =\frac{2\varrho({\mathfrak h}-\varrho)+({\mathfrak h}-\varrho)^2+|\nabla_\vartheta {\mathfrak h}|^2}{|Y_{\mathfrak h}|+\varrho}.
\]
Composition with \(\Theta_{\mathfrak h}^{-1}\) gives
\(\|\psi_i(s)\|_{C^p}\le C_p\|{\mathfrak h}(\cdot,s)-\varrho\|_{C^{p+2}}\), proving
\eqref{ref}.
\end{proof}

We now compare the evolution in \eqref{system} with the time-\(L\) map \eqref{map} of the product solution.
Recall from Proposition~\ref{clock} that \(W=(a,U,V)\) with \(a=D_zb\) and \(U=\phase(a,g)-1\).
For a product solution, \eqref{map} gives \(U(L)=e^LU(0)\).
Let \(q_j\) be the initial length and put \(q:=q_j e^{-s/2}\) for \(0\le s\le L\).
We distinguish the initial data \(W\) from the evolving pair
\(Z:=(a,g-\varrho)\), using the norms
\[
 \|W\|=|a|+|U|+\|V\|_{C^{2,\alpha}(\Sph^d)},\qquad
 \|Z\|_{\Xang}:=\|a\|_{C^{1+\alpha/2}_s}
      +\|g-\varrho\|_{C^{2+\alpha,1+\alpha/2}_{\omega,s}} .
\]
By \eqref{system:c} and \eqref{system:d} the pair of inhomogeneous terms in \eqref{eq:section-evolution} is
\begin{equation}\label{eq:axial-source}
 \E_j(Z):=(qD_zP_1F,P_*(F-F_0)).
\end{equation}
Let \(\mathcal S_j(W,Z)\) be the solution of \eqref{eq:section-evolution} with
initial coordinates \(W\) and inhomogeneous terms \(\E_j(Z)\), expressed as
\((a,g-\varrho)\). Let \(B_j(W,Z)\) be its endpoint in \(W\)-coordinates
minus the value given by \eqref{map}. In particular
\(\mathcal S_j(0,0)=0\) and \(B_j(W,0)=0\).

\begin{lemma}\label{lem:axial-error}
For holomorphic data we take the supremum of each norm over \(z\) in
a complex domain. A prime denotes restriction to a smaller domain
at Euclidean distance at least \(h>0\) from the boundary. Fix \(\eta_L>0\) sufficiently small, depending only on \(L\) and the fixed parameters, and assume \(q_j/h\le\eta_L\). For
two inputs in a small ball we write \(\Delta\) for the difference of the corresponding quantities. For example, \(\Delta B_j:=B_j(W_1,Z_1)-B_j(W_2,Z_2)\). Then
\begin{subequations}\label{loss}
\begin{gather}
 \|\Delta\E_j\|_{\Yang}'\le C_L(q_j/h)\|\Delta Z\|_{\Xang},\label{loss:a}\\*
 \|\Delta B_j\|'\le C_L(q_j/h)(\|\Delta W\|+\|\Delta Z\|_{\Xang}),\label{loss:b}\\*
 \|\Delta\mathcal S_j\|_{\Xang}'\le C_L(\|\Delta W\|'+(q_j/h)\|\Delta Z\|_{\Xang}).\label{loss:c}
\end{gather}
\end{subequations}
\end{lemma}
\begin{proof}
We first compute the terms involving axial derivatives. Write \(\mathfrak d:=qD_z\), \(\mathfrak d_\ell:=q\partial_{z_\ell}\),
\(Q:=(I+pp^\top)^{-1}\), \(Q_{\mathrm f}:=(I+p_{\mathrm f}p_{\mathrm f}^\top)^{-1}\), and
\(M:=I+BQB^\top\). The definition of \(S_g\) uses angular
derivatives alone.
By \eqref{system:a} and \eqref{eq:product-speed},
\begin{subequations}
\begin{gather}
 p-p_{\mathrm f}=\mathfrak d g,\qquad B-B_{\mathrm f}=\nabla_\omega\mathfrak d g,\qquad \mathfrak d_\ell p=(\mathfrak d_\ell a)^\top\omega+ \mathfrak d_\ell\mathfrak d g,\\*
 Q-Q_{\mathrm f}=-Q\big((p-p_{\mathrm f})p^\top+p_{\mathrm f}(p-p_{\mathrm f})^\top\big)Q_{\mathrm f},\\*
 M-M_a=(B-B_{\mathrm f})QB^\top+B_{\mathrm f}(Q-Q_{\mathrm f})B^\top+B_{\mathrm f}Q_{\mathrm f}(B-B_{\mathrm f})^\top,\\*
 F-F_0=-\Tr\big((M-M_a)S_g^{-1}\big)+\Tr(Q\,\mathfrak d p).\label{eq:axial-terms:d}
\end{gather}
\end{subequations}
To estimate the first component of \(\E_j\), we differentiate \(F\) in the axial direction \(z_\ell\).
Recall that \(\mathfrak d_\ell=q\partial_{z_\ell}\). By the product rule and the formula for the derivative of an inverse matrix, we have
\begin{subequations}
\begin{gather}
 \mathfrak d_\ell Q=-Q\bigl((\mathfrak d_\ell p)p^\top+p(\mathfrak d_\ell p)^\top\bigr)Q,\qquad \mathfrak d_\ell B=\nabla_\omega\mathfrak d_\ell p,\\*
 \mathfrak d_\ell M=(\mathfrak d_\ell B)QB^\top+B(\mathfrak d_\ell Q) B^\top+BQ(\mathfrak d_\ell B)^\top,\\*
 \mathfrak d_\ell F=-\Tr((\mathfrak d_\ell M) S_g^{-1}) +\Tr(M S_g^{-1}S_{\mathfrak d_\ell g}S_g^{-1}) +\Tr((\mathfrak d_\ell Q)\mathfrak d p)+\Tr(Q\,\mathfrak d\mathfrak d_\ell p).\label{eq:inverse-rules:c}
\end{gather}
\end{subequations}
The highest axial derivatives occur in
\[
 \mathfrak d_i\mathfrak d_\ell p
 =(\mathfrak d_i\mathfrak d_\ell a)^\top\omega
       +\mathfrak d_i\mathfrak d_\ell\mathfrak d g .
\]
Each term in the expansions of \(F-F_0\) and \(\mathfrak d_\ell F\) in \eqref{eq:axial-terms:d} and \eqref{eq:inverse-rules:c} has at
least one factor containing a positive number of axial derivatives.

Next, we estimate the inhomogeneous terms on the smaller domain. Set \(\varepsilon:=q_j/h\), \(Y:=C^{\alpha,\alpha/2}_{\omega,s}\),
and \(\mathcal J:=(\mathfrak d Z,\mathfrak d^2Z,\mathfrak d^3Z)\) with the sum
of the \(\Xang\) norms. At every point of the smaller domain the
polydisk of radius \(h/(2\sqrt k)\) in each variable lies in the
original domain. For \(|\beta|=r\in\{1,2,3\}\), Cauchy's integral formula and
\(q^r=q_j^r e^{-rs/2}\) imply
\begin{subequations}
\begin{gather}
 \|q^r\partial_z^\beta Z\|_{\Xang}' \le C_{r,L}q_j^r\|\partial_z^\beta Z\|_{\Xang}' \le C_{r,L}\beta!(2\sqrt k\,q_j/h)^r\|Z\|_{\Xang},\label{eq:cauchy:a}\\*
 \|{\mathcal J}\|'\le C_L\varepsilon\|Z\|_{\Xang},\qquad \|\Delta {\mathcal J}\|'\le C_L\varepsilon\|\Delta Z\|_{\Xang}.\label{eq:cauchy:b}
\end{gather}
\end{subequations}
The first inequality in \eqref{eq:cauchy:a} uses boundedness of multiplication by
\(e^{-rs/2}\) on both parabolic spaces. Cauchy's integral formula applies
directly to the Banach-valued \(Z\), hence also to its time and
angular H\"older differences.

Regard \(\mathcal R(Z,{\mathcal J}):=(\mathfrak d F,F-F_0)\) as the function of
independent arguments specified by \eqref{eq:axial-terms:d} and \eqref{eq:inverse-rules:c}. All
angular differentiations use at most two derivatives, so products
and inverses in \(Y\) give bounded first and second derivatives of
\(\mathcal R\) into \(Y\times Y\) on a small ball. Since
\(\mathcal R(Z,0)=0\) for every \(Z\), also \(D_Z\mathcal R(Z,0)=0\).
Consequently
\begin{subequations}
\begin{gather}
 \|D_Z\mathcal R(Z,{\mathcal J})\|\le \int_0^1\|D_{\mathcal J}D_Z\mathcal R(Z,t\mathcal J)\|\|{\mathcal J}\|\dd t\le C_L\|{\mathcal J}\|,\label{eq:difference:a}\\*
 \|\Delta\mathcal R\|'\le C_L\big(\|\Delta {\mathcal J}\|' +\max_{i=1,2}\|{\mathcal J}_i\|'\|\Delta Z\|_{\Xang}'\big) \le C_L\varepsilon\|\Delta Z\|_{\Xang}.\label{eq:difference:b}
\end{gather}
\end{subequations}
To obtain \eqref{eq:difference:b}, we integrate the derivative in \eqref{eq:difference:a} along the segment joining the two inputs.
Using \eqref{eq:cauchy:b} and projecting by \(P_1\) in the first component and \(P_*\) in the second
gives \eqref{loss:a} by \eqref{eq:axial-source}. We have also proved, before
projecting, that
\begin{equation}\label{eq:unprojected}
 \|F-F_0\|_Y'+\|\mathfrak d F\|_Y'
             \le C_L\varepsilon\|Z\|_{\Xang}.
\end{equation}

Finally, we use \eqref{loss:a} to compare the two solutions and their values at time \(L\). Write \(T(W,e)\) for the endpoint map of \eqref{eq:section-evolution} in the
coordinates of Proposition~\ref{clock} and \(\mathcal S(W,e)\) for its
solution in the \(Z\)-variables. Put \(e_i:=\E_j(Z_i)\). Then
\begin{equation}\label{eq:forcing-loss}
 \|e_i\|_{\Yang}'\le C_L\varepsilon\|Z_i\|_{\Xang},\qquad B_j(W_i,Z_i)=\int_0^1 D_eT(W_i,t e_i)[e_i]\dd t .
\end{equation}
Subtracting the integrals, first varying the vector on which the
derivative acts and then the derivative itself, gives, by \eqref{eq:forcing-loss},
\begin{equation}\label{eq:map-loss}
 \|\Delta B_j\|'
 \le C_L\|\Delta e\|_{\Yang}'
 +C_L\big(\|\Delta W\|'+\|\Delta e\|_{\Yang}'\big)\|e_2\|_{\Yang}'
 \le C_L\varepsilon\big(\|\Delta W\|'+\|\Delta Z\|_{\Xang}\big).
\end{equation}
In \eqref{eq:map-loss} the bounded second derivative of \(T\) supplies the factor
\(\|e_2\|_{\Yang}'\) in the estimate for the \(W\)-difference.
This proves \eqref{loss:b}. To prove \eqref{loss:c}, we estimate the solution on the whole time interval.
\[
 \|\Delta\mathcal S_j\|_{\Xang}'
 =\|\mathcal S(W_1,e_1)-\mathcal S(W_2,e_2)\|_{\Xang}'
 \le C_L\big(\|\Delta W\|'+\|\Delta e\|_{\Yang}'\big)
 \le C_L\big(\|\Delta W\|'+\varepsilon\|\Delta Z\|_{\Xang}\big),
\]
which proves \eqref{loss:c}.
\end{proof}

\section{Holomorphic extension in the axial variables}\label{complex}
In this section, we prove that the section data extend holomorphically in the axial variables. We only use the smooth local convergence to the shrinking cylinder and do not require the exponential decay estimate \eqref{fast}. Proposition~\ref{step} gives both the initial extension from the real flow and the estimate \eqref{eq:continuation} that allows us to continue this extension on a smaller domain over each logarithmic time interval of length \(L\).

Recall from \eqref{eq:section-data} and \eqref{eq:change:a} that the support function of the section at height \(z\) is given by
\[
 h(\omega,z,t)=b(z,t)\cdot\omega+qg(\omega,z,t),\qquad P_1g=0,\qquad q=\sqrt{-t}.
\]
Here \(b\) is the center of the section and \(g\) is its normalized support function. The slope \(a=D_zb\) and \(g\) evolve by \eqref{system:c} and \eqref{system:d}.

Fix \(A_0>1\) sufficiently large depending on \(L\). For \(z\in\CC^k\) and \(D>0\), regard \(\CC^k\) as a real vector space and define the weighted norm \(|\cdot|_A\) and its open ball \(\Omega(D)\) by
\begin{equation}\label{eq:axial-domain}
 |z|_A:=|\Real z|+A_0|\Imag z|,\qquad
 \Omega(D):=\{z\in\CC^k:|z|_A<D\},\qquad c_0:=(1+A_0^2)^{-1/2}.
\end{equation}
For \(0<h<D\), \(z\in\Omega(D-h)\) and \(|v|<c_0h\), the Cauchy--Schwarz inequality gives
\begin{equation}\label{eq:margin}
 |z+v|_A\le |z|_A+|\Real v|+A_0|\Imag v|
     \le |z|_A+c_0^{-1}|v|<D.
\end{equation}
Thus every point of \(\Omega(D-h)\) lies at Euclidean distance at least \(c_0h\) from \(\partial\Omega(D)\).

On an interval starting at time \(t=-q_*^2\), let \(s:=\tau+2\log q_*\) be the elapsed logarithmic time, so that \(q=q_*e^{-s/2}\). As in Proposition~\ref{clock}, \(W=(a,U,V)\) denotes the initial data in the lifetime coordinates.
\begin{proposition}\label{step}
Fix a sufficiently small \(\varepsilon>0\). At time \(-q_*^2\), suppose that for each real \(z\) with \(|z|<D\), the section in a fixed transverse disk is a smooth strictly convex body at distance at least \(K_*q_*\) from the boundary of the disk. Suppose \(b,g\)
extend holomorphically to \(\Omega(D)\) with \(\sup\|W\|\le\delta_{\mathrm{in}}\).
If \(0<\rho<1/4\) and \(\rho D\ge K_*q_*\), the sections persist for
\(0\le s\le L\) over \(|z|<(1-\rho)D\). The data extend holomorphically
to \(\Omega((1-\rho)D)\), where
\begin{equation}\label{eq:continuation}
 \|Z\|_{\Xang}\le\varepsilon,\qquad \|\E\|_{\Yang}\le C_Lq_*/(\rho D),\qquad |b(s)-b(0)|\le C_Lq_* .
\end{equation}
Here \(Z=(a,g-\varrho)\) and \(\E\) is the pair in \eqref{eq:axial-source} with initial scale \(q_*\). The bounds in \eqref{eq:continuation} are uniform in \(z\). We may choose \(K_*>1\) sufficiently large and \(\delta_{\mathrm{in}}>0\) sufficiently small
independently of \(D,\rho\), provided \(q_*\) is sufficiently small.
For each fixed \(K>0\), the section data of the actual flow at time \(-q_0^2\) extend holomorphically
to \(\Omega(Kq_0)\) with \(\sup\|W\|\to0\) as \(q_0\to0\).
\end{proposition}
We prove Proposition~\ref{step} at the end of Subsection~\ref{sec:holomorphic-extension}, after establishing the uniform inverse estimate in Lemma~\ref{lem:inverse}.

\subsection{Real sections and the translated equation}
In this subsection, we prove in Lemma~\ref{lem:realcontrol} that the normalized support functions converge to the constant \(\varrho\) on a real cylinder.
We then derive the equation \eqref{contour} satisfied by the support function under axial translations. For both assertions of Proposition~\ref{step}, we use the notation
\[
 \begin{gathered}
 q=q_*e^{-s/2},\qquad t=-q^2,\qquad \bar y:=z/q_*,\qquad D':=D/q_*,\\
 r_B:=(1-\rho/8)D',\qquad B:=B_{r_B}(0)\subset\R^k.
 \end{gathered}
\]
By \eqref{eq:time}, \(y=e^{s/2}\bar y\). Since \(q_*\) is fixed, differentiation at fixed \(\bar y\) is equivalent to differentiation at fixed \(z\).
For \(0\le s\le l\) use the spaces
\[
 Q_l:=\Sph^d\times\overline B\times[0,l],\qquad
 \mathcal X:=C^{2+\alpha,1+\alpha/2}(Q_l),\qquad
 \mathcal Y:=C^{\alpha,\alpha/2}(Q_l).
\]
We take \(l=1\) to obtain the initial holomorphic data and \(l=L\) to continue them. Unlike \(\Xang\) and \(\Yang\), the norms of \(\mathcal X\) and \(\mathcal Y\) also measure regularity in \(\bar y\). Subscripts zero on the section
data denote their values at \(s=0\).

\begin{lemma}\label{lem:realcontrol}
Let \(Y^{\mathrm r}\) denote the support function of the real section in units of \(q\), with the origin chosen as follows.

\smallskip\noindent\textup{(i)} Under the hypotheses of the first assertion of Proposition~\ref{step}, take \(l=L\). The sections persist over \(\overline B\) for \(0\le s\le L\). Measuring the support function from the initial center \(b_0(z)\), we have
\begin{equation}\label{realcontrol}
 Y^{\mathrm r}(\omega,\bar y,s)
 :=\frac{h(\omega,q_*\bar y,-q^2)-b_0(q_*\bar y)\cdot\omega}{q}
 \longrightarrow \varrho\quad\text{in }\mathcal X
\end{equation}
as \(q_*,\delta_{\mathrm{in}},K_*^{-1}\to0\).

\smallskip\noindent\textup{(ii)} For the initial interval of the actual flow, fix \(K>0\) and put
\[
 l:=1,\qquad q_*:=e^{1/2}q_0,\qquad \rho:=1/8,\qquad
 D':=4K+256,\qquad D:=q_*D'.
\]
For \(q_0\) sufficiently small, the sections in the transverse disk \(B^{d+1}_{(\varrho+2)q_*}(0)\) are smooth and strictly convex over \(\overline B\) for \(0\le s\le1\). In the original transverse coordinates we have
\begin{equation}\label{eq:initial-convergence}
 Y^{\mathrm r}(\omega,\bar y,s):=q^{-1}h(\omega,q_*\bar y,-q^2)
 \longrightarrow \varrho\quad\text{in }\mathcal X\quad\text{as }q_0\to0.
\end{equation}
\end{lemma}
\begin{proof}
We first prove \textup{(i)}. By \eqref{eq:coordinate} in the proof of Proposition~\ref{clock}, the inverse coordinate map has bounded derivative near the round section. Hence
\[
 \sup_{|z|<D}\bigl(|a_0(z)|+\|g_0(\cdot,z)-\varrho\|_{C^{2,\alpha}}\bigr)
       \le C\delta_{\mathrm{in}} .
\]
Only this real estimate and the geometric hypotheses are needed here.

Consider a sequence with \(q_{*,i},\delta_{\mathrm{in},i},K_{*,i}^{-1}\to0\). To obtain estimates uniform in the axial variable, choose arbitrary \(\bar y_i\in\overline B_i\).
Write \(q_i:=q_{*,i}\), \(z_i:=q_i \bar y_i\), \(c_i:=b_{0,i}(z_i)\).
Rescale by \(q_i\) about \((c_i,z_i)\) at \(t=0\). The
initial slice in rescaled time is \(-1\). For each fixed \(M\), eventually
\[
 D_i'-|\bar y_i|\ge\rho_iD_i'/8\ge K_{*,i}/8>M.
\]
At rescaled axial height \(\zeta:=(z-z_i)/q_i\) with \(|\zeta|\le M\), the support function \(h_i^{\rm sc}\) relative to \(c_i\) at
time \(-1\) is
\begin{subequations}
\begin{gather}
 h_i^{\rm sc}(\omega,\zeta,-1) :=g_{0,i}(\omega,z_i+q_i\zeta) +q_i^{-1}\bigl(b_{0,i}(z_i+q_i\zeta)-c_i\bigr)\cdot\omega,\label{eq:initial-support:a}\\*
 q_i^{-1}\bigl|b_{0,i}(z_i+q_i\zeta)-c_i\bigr| \le\int_0^1 |a_{0,i}(z_i+\theta q_i\zeta)|\,|\zeta|\dd\theta \le CM\delta_{\mathrm{in},i}.\label{eq:initial-support:b}
\end{gather}
\end{subequations}
Set \(\gamma_i:=C(1+M)\delta_{\mathrm{in},i}\), enlarging \(C\)
if necessary. For the filled transverse section \(C_i(\zeta)\)
in these coordinates, \eqref{eq:initial-support:a} and \eqref{eq:initial-support:b} give
\[
 \varrho-\gamma_i\le h_i^{\rm sc}(\cdot,\zeta,-1)\le \varrho+\gamma_i
 \quad\Longrightarrow\quad
 \overline B^{\,d+1}_{\varrho-\gamma_i}\subset C_i(\zeta)
 \subset\overline B^{\,d+1}_{\varrho+\gamma_i}.
\]
In particular \(c_i\) belongs to the original section at \(z_i\), so
the rescaled disk contains the transverse ball of radius \(K_{*,i}\).
The two inclusions place every boundary point in the intervening
annulus and give a boundary point on every ray. Thus both regions
and boundaries converge locally to the solid cylinder and its boundary.

Since \(-1+\varrho^2/(2d)=0\), Proposition~\ref{round} identifies the limiting flow by \eqref{eq:round-limit}. By \eqref{eq:limit-slices}, the convergence is smooth on \([-1,-e^{-L}]\). At rescaled
time \(-e^{-s}\) the limiting transverse radius and principal
curvatures are
\[
 r(s)=\varrho e^{-s/2}\ge \varrho e^{-L/2},\qquad
 \kappa_j(s)=r(s)^{-1}\ge \varrho^{-1}.
\]
The sectional normal map is a smooth perturbation of the identity
in radial coordinates. Its inverse gives smooth convergence of the
support functions to \(r(s)\) on smaller cylinders. Nesting confines
the later sections in the disk to \(\overline B_{\varrho+\gamma_i}^{\,d+1}\),
so the convergence on a ball of radius \(\varrho+2\) accounts for every
component. The interior remains filled by convergence of domains.
At the initial time we also have
\[
 P_1 h_i^{\rm sc}(\cdot,\zeta,-1)
     =q_i^{-1}\bigl(b_{0,i}(z_i+q_i\zeta)-c_i\bigr)
     \longrightarrow P_1\varrho=0
\]
smoothly in \(\zeta\). Consequently, we obtain
\[
 Y_i^{\mathrm r}(\omega,\bar y_i+\zeta,s)
 =e^{s/2}\bigl(h_i^{\rm sc}(\omega,\zeta,-e^{-s})
      -P_1 h_i^{\rm sc}(\cdot,\zeta,-1)\cdot\omega\bigr)
 \longrightarrow \varrho
\]
smoothly for \(|\zeta|\le 2\), taking \(M>3\). A failure of persistence
or of any local norm bound would select a sequence \(\bar y_i\) contradicting
this convergence. For the global seminorms use the parabolic distance
\(d_{\rm par}:=\dist_{\Sph^d}(\omega,\omega^{\prime})+|\bar y-\bar y'|+|s-s'|^{1/2}\) between two points.
Pairs with \(d_{\rm par}<1\) lie in one such cylinder, while for every
\(\beta>0\) and \(d_{\rm par}\ge1\),
\[
 |f(\omega,\bar y,s)-f(\omega',\bar y',s')|/d_{\rm par}^{\beta}
 \le 2\|f\|_\infty .
\]
Applying this estimate to each derivative in the norm, we obtain \eqref{realcontrol}.

To prove \textup{(ii)}, observe that \(B\) is fixed once \(K\) is fixed. In units of \(q_*\), the flow converges smoothly to the shrinking cylinder in \eqref{intro:cylinder} on the compact time interval \([-1,-e^{-1}]\). At time \(-e^{-s}\) the limiting section has radius \(\varrho e^{-s/2}\), so it lies strictly inside the transverse disk of radius \(\varrho+2\). Thus for small \(q_0\) the sections are smooth and strictly convex throughout \(Q_1\). Inverting the sectional normal map as in \textup{(i)}, we obtain
\[
 q_*^{-1}h(\omega,q_*\bar y,-q_*^2e^{-s})
 \longrightarrow \varrho e^{-s/2}\qquad\text{smoothly on }Q_1.
\]
Multiplying by \(e^{s/2}=q_*/q\) gives \eqref{eq:initial-convergence} and completes the proof.
\end{proof}

We use the method of parameter-dependent diffeomorphisms to establish analyticity in the axial variables. See Shao \cite[Introduction]{Sha} for the earlier work of Angenent and \cite[Theorems~1.1 and~6.5]{Sha} for the method and its application to mean curvature flow. For our purpose, we need quantitative control of the domain of holomorphic extension as the flow approaches a cylindrical singularity. In particular, we estimate the loss of the axial radius over each logarithmic time interval.

It suffices to prove holomorphic dependence of the translated support function on the translation parameter \(\xi\). On the initial interval we let the translation vanish at \(s=0\), so that the initial data remain unchanged and need only be smooth. On subsequent intervals the initial data already extend holomorphically, and we use a time-independent translation to obtain the extension at every time.

Accordingly, put \(\chi(s):=1\) for continuation and \(\chi(s):=s\) for the first
interval, so \(\chi(l)=1\) in both cases. In what follows \(C_\chi\)
denotes a constant of type \(C_L\) or \(C_K\), respectively. We may
assume \(\rho D'\ge32\). Set \(a_*:=(1-\rho/4)D'\), and let
\(\chi_1\ge0\) be a smooth function supported in the unit ball of
\(\R^k\) with integral one.
Write \(r_+:=\max\{r,0\}\) for \(r\in\R\) and denote convolution on \(\R^k\) by \(*\). The smooth cutoff \(\varphi:=A_0^{-1}\chi_1*(a_*-|\cdot|)_+\) satisfies
\begin{subequations}
\begin{gather}
 (a_*-|\bar y|-1)_+\le A_0\varphi(\bar y)\le (a_*-|\bar y|+1)_+,\label{eq:phi:a}\\*
 A_0\|D^m\varphi\|_\infty \le \|D^{m-1}\chi_1\|_{L^1}\|\nabla(a_*-|\cdot|)_+\|_\infty \le C_m \qquad(m\ge1).\label{eq:phi:b}
\end{gather}
\end{subequations}
Estimate \eqref{eq:phi:a} follows by bounding \(|\bar y-\zeta|\) between
\(|\bar y|-1\) and \(|\bar y|+1\) on the support of \(\chi_1\). Differentiating the convolution \(m-1\) times on \(\chi_1\) and once on the Lipschitz function \((a_*-|\cdot|)_+\) gives \eqref{eq:phi:b}. In particular,
\(r_B-a_*-1=\rho D'/8-1\ge3\), so \(\varphi=0\) on a collar of width
three. Define
\begin{equation}\label{eq:translation}
 \mathcal U:=\{\xi\in\CC^k:|\Real\xi|+|\Imag\xi|<1\},\qquad
 \Xi_\xi(\bar y,s):=\bar y+\chi(s)\xi\varphi(\bar y).
\end{equation}
For real \(\xi\in\mathcal U\) the equation \(\Xi_\xi(\bar y,s)=w\)
is \(\bar y=w-\chi(s)\xi\varphi(\bar y)\). The right side is a contraction
on \(\R^k\) with constant at most \(1/A_0\). Since \(\Xi_\xi\)
fixes the complement of \(B\) and has invertible derivative,
it restricts to a diffeomorphism of \(B\). For complex \(\xi\) we have
\[
 |\Xi_\xi(\bar y,s)|_A
 \le |\bar y|+\chi(s)(|\Real\xi|+A_0|\Imag\xi|)\varphi(\bar y)
 \le |\bar y|+(a_*-|\bar y|+1)_+
    =\max\{|\bar y|,a_*+1\}\le r_B.
\]
Conversely, if \(|w|_A<(1-\rho/2)D'\) and \(\bar y:=\Real w\), then by \eqref{eq:axial-domain} and \eqref{eq:phi:a}
\begin{equation}\label{eq:covering}
 A_0\varphi(\bar y)\ge a_*-|\bar y|-1
 >A_0|\Imag w|+\rho D'/4-1>A_0|\Imag w|.
\end{equation}
Thus in \eqref{eq:translation} the choice \(\xi:=\mathrm i\,\Imag w/\varphi(\bar y)\in\mathcal U\) gives
\(\Xi_\xi(\bar y,l)=w\), and for \(\chi=1\) gives this identity at every time.

Write \(J:=D_{\bar y}\Xi_\xi\) for the Jacobian matrix of the axial change of variables and \(N:=J^{-\top}\) for its inverse transpose. The gradient in the translated coordinates is
\(D_\xi:=N\nabla_{\bar y}\), so \(D_{\xi,j}:=\sum_i N_{ji}\partial_{\bar y_i}\). In particular, \(D_\xi\) differentiates in the translated spatial variables, with the parameter \(\xi\) fixed.
Let \(b_\circ:=b_0\) for continuation and \(b_\circ:=0\) on the first
interval. Set \(A_\xi:=(D_zb_\circ)(q_*\Xi_\xi)\).
For real parameters, write
\[
 Y(\omega,\bar y,s):=Y^{\mathrm r}(\omega,\Xi_\xi(\bar y,s),s),\qquad
 h(\omega,q_*\Xi_\xi,t)=b_\circ(q_*\Xi_\xi)\cdot\omega+qY.
\]
If \(f=f(z,s)\) and \(\widetilde f:=f(q_*\Xi_\xi(\bar y,s),s)\), then
\begin{equation}\label{eq:chain}
 \nabla_{\bar y}\widetilde f=q_*J^\top\nabla_z f,\qquad
 \partial_s\widetilde f=(\partial_s f)(q_*\Xi_\xi(\bar y,s),s)+\partial_s\Xi_\xi\cdot D_\xi\widetilde f .
\end{equation}
Here \(\partial_s f\) is taken at fixed \(z\). Since
\(\nabla_\omega^2(b_\circ\cdot\omega)=-(b_\circ\cdot\omega)I\),
the support tensor is \(S_h=qS_Y\). With \(\lambda:=e^{-s/2}\),
\begin{equation}\label{eq:coefficients}
 p=A_\xi^\top\omega+\lambda D_\xi Y,\qquad
 B_\omega:=\nabla_\omega p,\qquad D_p=I+pp^\top,\qquad
 D_z^2h=q_*^{-1}D_\xi p .
\end{equation}
Here \((D_\xi p)_{ij}=D_{\xi,i}p_j\), and \(B_\omega\) denotes the matrix \(B\) of Section~\ref{clocksec} in the translated coordinates.
By \eqref{eq:time} and \eqref{eq:chain}, differentiation at fixed \(\bar y\) gives
\[
 \partial_sY=\tfrac12Y+q\partial_t h+\partial_s\Xi_\xi\cdot D_\xi Y,
\]
where \(\partial_t h\) is taken at fixed \(z=q_*\Xi_\xi(\bar y,s)\). Substituting \eqref{support} and using \eqref{eq:coefficients}, we obtain
\begin{equation}\label{contour}
 \partial_s Y=Y/2-\Tr\bigl((I+B_\omega D_p^{-1}B_\omega^\top)S_Y^{-1}\bigr)
 +\lambda\Tr(D_p^{-1}D_\xi p)+\partial_s\Xi_\xi\cdot D_\xi Y .
\end{equation}
In particular the last term vanishes for continuation.

Denote the left side minus the right side of \eqref{contour} by
\(\mathcal F_\xi(Y)\). For complex \(\xi\) we use the same formula, taking the transpose without complex conjugation. Let the function \(H_\xi\)
prescribing the initial and lateral values be
\begin{equation}\label{eq:boundary-data}
 H_\xi:=
 \begin{cases}
 Y^{\mathrm r}+g_0(\omega,q_*\Xi_\xi)-g_0(\omega,q_*\bar y),&\chi=1,\\
 Y^{\mathrm r},&\chi(s)=s .
 \end{cases}
\end{equation}
In the first case \(Y^{\mathrm r}(\omega,\bar y,0)=g_0(\omega,q_*\bar y)\).
In the second \(\Xi_\xi(\bar y,0)=\bar y\). Both choices therefore have
the correct translated initial trace for real \(\xi\), and on the
collar \(H_\xi=Y^{\mathrm r}\) solves the unchanged real equation.

\subsection{The linearized Dirichlet problem and holomorphic extension}\label{sec:holomorphic-extension}
In this subsection, we prove a uniform estimate for the inverse of the linearized operator in Lemma~\ref{lem:inverse}. We use this estimate to solve \eqref{contour} by contraction. Holomorphic dependence on the translation parameter then gives the extension in Proposition~\ref{step}.
Recall from \eqref{eq:boundary-data} that \(H_\xi\) prescribes the initial and boundary values of the translated support function \(Y\). Thus we seek a solution of the form \(Y=H_\xi+v\), where \(v\) vanishes on the parabolic boundary.

We use the closed subspaces
\[
 \mathcal X_0:=\{v\in\mathcal X:v|_{s=0}=0,\quad
                       v|_{\Sph^d\times\partial B\times[0,l]}=0\},
 \qquad \mathcal Y_0:=\{f\in\mathcal Y:f|_{\Sph^d\times\partial B\times\{0\}}=0\}.
\]
For \(v\in\mathcal X_0\), all spatial derivatives through order two
vanish initially and \(\partial_s v=0\) on the lateral boundary. At \(s=0\) on the lateral boundary, these identities and the equation satisfied by \(H_\xi\) near the boundary imply
\(\mathcal F_\xi(H_\xi+v)=\mathcal F_\xi(H_\xi)=0\).
Thus \(\mathcal F_\xi(H_\xi+v)\in\mathcal Y_0\) for all sufficiently small \(v\in\mathcal X_0\) and data near the round cylinder.

At \(A_\xi=0,\ Y=\varrho\) we have \(S_Y=\varrho I\), \(p=B_\omega=0\) and
\(\mathcal F_\xi(\varrho)=-\varrho/2+d/\varrho=0\). In a direction \(v\), we have
\begin{equation}\label{eq:variation-contour}
 \delta S_Y^{-1}=-\varrho^{-2}S_v,\qquad
 \delta p=\lambda D_\xi v,\qquad
 \delta D_p^{-1}=0,\qquad
 \delta(B_\omega D_p^{-1}B_\omega^\top)=0.
\end{equation}
Since \(\varrho^2=2d\), the angular terms in \eqref{eq:variation-contour} give
\[
 v/2+\varrho^{-2}\Tr S_v
   =v/2+(2d)^{-1}(\Delta_\omega v+dv)=L_\omega v .
\]
By \eqref{eq:sphere-linear:c} and \eqref{eq:variation-contour}, the derivative of \(\mathcal F_\xi\) with respect to \(Y\) at \(A_\xi=0\), \(Y=\varrho\), acting on \(\mathcal X_0\), is
\begin{equation}\label{eq:translated-linear}
 \mathcal L_\xi:=\mathcal P_\xi-\mathcal H_\xi,\qquad
 \mathcal P_\xi:=\partial_s-L_\omega-e^{-s}\sum_jD_{\xi,j}^2,\qquad
 \mathcal H_\xi:=\partial_s\Xi_\xi\cdot D_\xi .
\end{equation}

\begin{lemma}\label{lem:inverse}
For both choices of \(\chi\), the map \(\mathcal L_\xi:\mathcal X_0\to\mathcal Y_0\) is invertible for \(\xi\in\mathcal U\). Its inverse is holomorphic in \(\xi\) and satisfies
\[
 \sup_{\xi\in\mathcal U}\|\mathcal L_\xi^{-1}\|_{\mathcal Y_0\to\mathcal X_0}\le C_\chi .
\]
\end{lemma}
\begin{proof}
We first consider the case \(\chi=1\). By \eqref{eq:translation} and \eqref{eq:translated-linear}, at \(\xi=0\) the translation is the identity and \(\mathcal P_0=\partial_s-L_\omega-e^{-s}\Delta_{\bar y}\). For \(v\in\mathcal X_0\) put \(f:=\mathcal P_0v\). Applying the maximum principle to \(|v|^2\) with the upper barrier \((e^{3s}-1)\|f\|_\infty^2/3\) and the Dirichlet Schauder estimate \cite[Chapter~IV, Theorem~5.2]{LSU}, we obtain
\begin{equation}\label{eq:lin-est}
 \|v\|_\infty^2\le (e^{3l}-1)\|f\|_\infty^2/3,\qquad \|v\|_{\mathcal X}\le C_L(\|v\|_\infty+\|f\|_{\mathcal Y}) \le C'_L\|f\|_{\mathcal Y}.
\end{equation}
The ellipticity constant is bounded below by \(\min\{(2d)^{-1},e^{-\max\{L,1\}}\}\). Since \(r_B\ge2\), the boundary of \(B\) admits unit charts with uniform \(C^{2,\alpha}\) bounds. Thus the local estimates in \eqref{eq:lin-est} are uniform in \(r_B\).
By \cite[Chapter~IV, Theorem~5.2]{LSU} applied to the real and imaginary parts, the compatibility condition \(f\in\mathcal Y_0\) gives a unique solution in \(\mathcal X_0\). On a shorter interval
\([0,t]\subset[0,l]\) extend \(f(s)\) by \(f(\min\{s,t\})\).
This does not increase its norm, and uniqueness gives the same inverse
bound by restriction.

Differentiating \eqref{eq:translation} and inverting the resulting rank-one perturbation of the identity gives
\[
 J=I+\chi\xi(\nabla\varphi)^\top,\qquad
 N=I-\frac{\chi\nabla\varphi\,\xi^\top}{1+\chi\xi\cdot\nabla\varphi},
 \qquad |1+\chi\xi\cdot\nabla\varphi|\ge1-A_0^{-1}.
\]
The bounds in \eqref{eq:phi:b} for \(1\le m\le3\) and \(|\chi'|\le1\)
give \(\|N-I\|_{\mathcal Y}+\|\nabla_{\bar y}N\|_{\mathcal Y}\le C/A_0\).
Indeed, for \(\partial\) equal to \(\partial_s\) or a spatial
derivative, differentiating \(J^\top N=I\) gives
\begin{equation}\label{eq:inverse-chain}
 \partial N=-N(\partial J)^\top N,\qquad
 \partial J=\chi\xi(\partial\nabla\varphi)^\top
                 +(\partial\chi)\xi(\nabla\varphi)^\top .
\end{equation}
By \eqref{eq:inverse-chain}, \(|\partial N|\le C/A_0\) and
\[
 |\partial\nabla_{\bar y} N|
 \le C\bigl(|\partial N||\nabla_{\bar y} J|+|\partial\nabla_{\bar y}J|\bigr)
 \le C(A_0^{-2}+A_0^{-1}).
\]
Bounds for first differences follow by integration over distances
below one and the supremum estimate otherwise. Thus, summing repeated
indices,
\begin{subequations}
\begin{gather}
 \sum_j D_{\xi,j}^2 v = (N^\top N)_{im}\partial_{\bar y_i \bar y_m}v +N_{ji}(\partial_{\bar y_i}N_{jm})\partial_{\bar y_m}v,\\*
 \|(\mathcal P_\xi-\mathcal P_0)v\|_{\mathcal Y} \le C_L\bigl(\|N^\top N-I\|_{\mathcal Y} +\|N\|_{\mathcal Y}\|\nabla_{\bar y}N\|_{\mathcal Y}\bigr) \|v\|_{\mathcal X} \le C_L A_0^{-1}\|v\|_{\mathcal X}.\label{eq:perturb:b}
\end{gather}
\end{subequations}
The perturbation vanishes on the collar. Choose \(A_0\) so that
\(C'_LC_L/A_0\le1/2\). By \eqref{eq:lin-est} and \eqref{eq:perturb:b}, on every initial subinterval the series
\begin{equation}\label{eq:principal-inverse}
 \mathcal P_\xi^{-1}
  =\sum_{m=0}^{\infty}
     \bigl[-\mathcal P_0^{-1}(\mathcal P_\xi-\mathcal P_0)\bigr]^m
     \mathcal P_0^{-1},\qquad
 \|\mathcal P_\xi^{-1}\|\le C'_L\sum_{m\ge0}2^{-m}=2C'_L
\end{equation}
converges in operator norm. This proves the desired inverse estimate
for \(\chi=1\).

We next consider the time-dependent translation \(\chi(s)=s\). By \eqref{eq:translation} and \eqref{eq:translated-linear}, \(\mathcal H_\xi v=\beta_\xi\cdot\nabla_{\bar y} v\)
with \(\beta_\xi:=N^\top\xi\varphi\). Since \(D'=4K+256\),
\begin{equation}\label{eq:beta}
 \|\beta_\xi\|_{\mathcal Y}
 \le C\|N\|_{\mathcal Y}(\|\varphi\|_\infty+\|\nabla\varphi\|_\infty)
 \le C(1+D')/A_0\le C_K .
\end{equation}
The support is contained in \(\{|\bar y|\le r_B-3\}\).
For \(0<s_1\le1\), denote the norms on \(Q_{s_1}\) by
\(\|\cdot\|_{\mathcal X_{s_1}},\|\cdot\|_{\mathcal Y_{s_1}}\), and put
\(\mathfrak X(s_1):=\|v\|_{\mathcal X_{s_1}}\), \(\mathfrak M(s_1):=\|v\|_{\infty,Q_{s_1}}\).
We use the parabolic interpolation inequality for the gradient on the support of \(\beta_\xi\), cf.~\cite[Proposition~4.2]{Lieberman}.
The interpolation constant is independent of \(s_1\). Indeed, on \(|\bar y|\le r_B-1\) spatial interpolation gives \(\|\nabla_{\bar y} v\|_\infty\le C(h\mathfrak X(s_1)+h^{-1}\mathfrak M(s_1))\) for \(0<h\le1\).
Splitting time differences at \(h^2\) and spatial differences at \(h\), we obtain from \eqref{eq:beta}
\begin{equation}\label{eq:transport}
 \|\mathcal H_\xi v\|_{\mathcal Y_{s_1}}
 \le C_K\bigl(h^{1-\alpha}\mathfrak X(s_1)+h^{-1-\alpha}\mathfrak M(s_1)\bigr).
\end{equation}
For \(0\le\theta\le1\) put \(f:=(\mathcal P_\xi-\theta\mathcal H_\xi)v\).
Choose \(h\) so that \(2C'_LC_K h^{1-\alpha}\le1/2\).
Using \(v(0)=0\) and \(\mathfrak M(s_1)\le\int_0^{s_1} \mathfrak X(r)\dd r\), we obtain from \eqref{eq:principal-inverse} and \eqref{eq:transport}
\begin{subequations}
\begin{gather}
 \mathfrak X(s_1)\le 2C'_L\bigl(\|f\|_{\mathcal Y_{s_1}} +\|\mathcal H_\xi v\|_{\mathcal Y_{s_1}}\bigr) \le \tfrac12\mathfrak X(s_1)+C_K\left(\|f\|_{\mathcal Y_1} +\int_0^{s_1} \mathfrak X(r)\dd r\right),\label{eq:gronwall:a}\\*
 \mathfrak X(1)\le 2C_K e^{2C_K}\|f\|_{\mathcal Y_1}.\label{eq:gronwall:b}
\end{gather}
\end{subequations}
Applying Gronwall's inequality to \eqref{eq:gronwall:a} gives \eqref{eq:gronwall:b}. Put \(M_K:=2C_K e^{2C_K}\). If \(\mathcal P_\xi-\theta\mathcal H_\xi\) is invertible, then
\[
 \big\|(\theta'-\theta)
   (\mathcal P_\xi-\theta\mathcal H_\xi)^{-1}\mathcal H_\xi\big\|
 \le |\theta'-\theta| M_K\|\mathcal H_\xi\|\le\tfrac12
\]
whenever \(|\theta'-\theta|\le(2M_K(1+\sup_{\xi\in\mathcal U}
\|\mathcal H_\xi\|))^{-1}\). The step size is positive and independent
of \(\theta,\xi\). Starting with \eqref{eq:principal-inverse} at
\(\theta=0\), we reach \(\theta=1\) in finitely many steps by the Neumann series. Thus in both cases \eqref{eq:translated-linear} gives
\begin{equation}\label{eq:lin-inv}
 \|\mathcal L_\xi^{-1}\|_{\mathcal Y_0\to\mathcal X_0}\le C_\chi .
\end{equation}
All coefficients are holomorphic in \(\xi\), and the inverse is
holomorphic by the local Neumann series at each \(\xi\in\mathcal U\).
This proves the lemma.
\end{proof}

\begin{proof}[Proof of Proposition~\ref{step}]
We first construct the holomorphic extension and prove \eqref{eq:continuation}. We then apply the same construction on the initial interval to obtain the data on \(\Omega(Kq_0)\).

\smallskip\noindent\textbf{Step 1. Estimate the initial and boundary data.}
For continuation, put
\[
 \widehat g(w):=g_0(\cdot,q_*w)-\varrho,\qquad
 \widehat a(w):=a_0(q_*w),\qquad
 \mathcal B:=C^{2,\alpha}(\Sph^d)\times\CC^{(d+1)\times k}.
\]
We equip \(\mathcal B\) with the sum norm and use the corresponding operator norm for the \(m\)-linear derivative \(D_w^m\).
The inverse coordinate map \eqref{eq:coordinate} in the proof of Proposition~\ref{clock} yields
\(\sup_{\Omega(D')}\|(\widehat g,\widehat a)\|_{\mathcal B}
\le C\delta_{\mathrm{in}}\). By \eqref{eq:margin}, for \(|w|_A\le r_B\), a Euclidean ball
of radius \(c_0\rho D'/8\) about \(w\) lies in \(\Omega(D')\).
Cauchy's integral formula on polydisks of coordinate radius
\(c_0\rho D'/(16\sqrt k)\) gives
\begin{equation}\label{eq:lift-deriv}
 \|D_w^m(\widehat g,\widehat a)(w)\|_{\mathcal B}
 \le C_{m,k}\left(\frac{16\sqrt k}{c_0\rho D'}\right)^m
                      \delta_{\mathrm{in}}\qquad(m\ge0).
\end{equation}
For either component \(f\), abbreviate \(\Xi:=\Xi_\xi\) and evaluate
the derivatives of \(f\) at \(\Xi\). The chain rule gives
\begin{equation}\label{eq:lift-chain}
\begin{gathered}
 D_{\bar y}(f\circ\Xi)=Df\,J,\qquad D_{\bar y}^2(f\circ\Xi)=D^2f[J,J]+Df\,D_{\bar y}^2\Xi,\\
 \|D_{\bar y}^3(f\circ\Xi)\| \le\|D^3f\|\|J\|^3+3\|D^2f\|\|J\|\|D_{\bar y}^2\Xi\| +\|Df\|\|D_{\bar y}^3\Xi\|.
\end{gathered}
\end{equation}
The positive order derivatives of \(\Xi\) here are uniformly bounded.
For a function \(f\) on \(B\), let \([f]_{\alpha,\bar y}\) denote its spatial H\"older seminorm of exponent \(\alpha\). The bound
\([f]_{\alpha,\bar y}\le\|D_{\bar y}f\|_\infty+2\|f\|_\infty\) follows by
splitting distances at one. Since \(\Xi\) is time independent in
this case, \eqref{eq:lift-deriv} and \eqref{eq:lift-chain} control the full norm of the lift.
With
\[
 \delta':=
 \begin{cases}
  \delta_{\mathrm{in}}+\|Y^{\mathrm r}-\varrho\|_{\mathcal X},&\chi=1,\\
  \|Y^{\mathrm r}-\varrho\|_{\mathcal X},&\chi(s)=s,
 \end{cases}
\]
we obtain from \eqref{eq:boundary-data}, \eqref{eq:lift-deriv} and \eqref{eq:lift-chain}
\begin{equation}\label{contlift}
 \|H_\xi-\varrho\|_{\mathcal X}
   +\|A_\xi\|_{\mathcal Y}+\|\nabla_{\bar y} A_\xi\|_{\mathcal Y}
 \le C_\chi\delta'.
\end{equation}
Indeed \(A_\xi=0\) and \(H_\xi=Y^{\mathrm r}\) on the first interval.
The same Cauchy estimates give holomorphy of the maps into these spaces.
More explicitly, for a parameter increment \(\eta\) expand
\(f(\Xi+\varphi\eta)\) in powers of \(\varphi\eta\).
For \(\|\varphi\|_\infty|\eta|<c_0\rho D'/32\) there is a further
uniform margin to the boundary, so the series with up to three
\(\bar y\)-derivatives converges locally uniformly by Cauchy's integral formula.

\smallskip\noindent\textbf{Step 2. Estimate the nonlinear terms.}
Write \(Y:=\varrho+\zeta\), \(M:=S_Y^{-1}\) and \(P:=D_p^{-1}\).
Let
\[
 m:=\|\zeta\|_{\mathcal X}+\|A_\xi\|_{\mathcal Y}
                          +\|\nabla_{\bar y} A_\xi\|_{\mathcal Y}.
\]
By \eqref{eq:coefficients} and \eqref{eq:inverse-chain}, we have
\[
 \|S_\zeta\|_{\mathcal Y}+\|p\|_{\mathcal Y}
     +\|B_\omega\|_{\mathcal Y}+\|D_\xi p\|_{\mathcal Y}\le C_Lm .
\]
For example
\(D_{\xi,i}p_j=D_{\xi,i}(A_\xi^\top\omega)_j
          +\lambda D_{\xi,i}D_{\xi,j}\zeta\).
For \(m\) small the inverse series for \(M,P\) converge in the
H\"older algebra. Multiplication by \(\varrho I+S_\zeta\) and \(I+pp^\top\)
respectively verifies
\begin{equation}\label{eq:expansion}
 M=\varrho^{-1}I-\varrho^{-2}S_\zeta+\varrho^{-2}S_\zeta^2M,\qquad P-I=-pp^\top P .
\end{equation}
Inserting \eqref{eq:expansion} in \eqref{contour} and using \eqref{eq:translated-linear}, we obtain
\begin{subequations}
\begin{gather}
 \mathcal F_\xi(\varrho+\zeta) =\mathcal L_\xi \zeta-\lambda\Tr\bigl(D_\xi(A_\xi^\top\omega)\bigr) +\mathcal R_\xi(\zeta),\label{eq:nonlin-exp:a}\\*
 \mathcal R_\xi(\zeta) :=\varrho^{-2}\Tr(S_\zeta^2 M)+\Tr(B_\omega P B_\omega^\top M) -\lambda\Tr\bigl((P-I)D_\xi p\bigr).\label{eq:nonlin-exp:b}
\end{gather}
\end{subequations}
The bounds \(\|M\|_{\mathcal Y}+\|P\|_{\mathcal Y}\le C\),
\(\|P-I\|_{\mathcal Y}\le C m^2\) give, by \eqref{eq:nonlin-exp:b},
\begin{equation}\label{eq:nonlin-bound}
 \|\mathcal R_\xi(\zeta)\|_{\mathcal Y}
 \le C_L(2m^2+m^3)\le C_L' m^2 .
\end{equation}
To differentiate in the direction \(w\), use
\[
 \delta S_\zeta=S_w,\quad \delta p=\lambda D_\xi w,\quad \delta B_\omega=\nabla_\omega\delta p,\quad \delta M=-M S_w M,\quad \delta P=-P\bigl(\delta p\,p^\top+p\,\delta p^\top\bigr)P .
\]
Thus \(\|\delta M\|_{\mathcal Y}\le C_L\|w\|_{\mathcal X}\)
and \(\|\delta P\|_{\mathcal Y}\le C_Lm\|w\|_{\mathcal X}\). The
three products in the remainder satisfy
\begin{subequations}\label{eq:nonlin-deriv}
\begin{gather}
 \|\delta(S_\zeta^2 M)\|_{\mathcal Y} \le C_L(2m+m^2)\|w\|_{\mathcal X},\qquad \|\delta(B_\omega P B_\omega^\top M)\|_{\mathcal Y} \le C_L(2m+m^3+m^2)\|w\|_{\mathcal X},\\*
 \|\delta((P-I)D_\xi p)\|_{\mathcal Y} \le 2C_Lm^2\|w\|_{\mathcal X}.
\end{gather}
\end{subequations}
For the first estimate below, set \(\zeta=H_\xi-\varrho\) in \eqref{eq:nonlin-exp:a} and use \eqref{eq:nonlin-bound}. For the second, set \(\zeta=H_\xi+v-\varrho\) and estimate the derivative of \eqref{eq:nonlin-exp:b} by \eqref{eq:nonlin-deriv}. In both cases we use \eqref{contlift} to bound \(H_\xi-\varrho\). Thus for \(v\) in a sufficiently small ball in \(\mathcal X_0\), we obtain
\begin{subequations}
\begin{gather}
 \|\mathcal F_\xi(H_\xi)\|_{\mathcal Y} \le C_\chi\bigl(\delta'+(\delta')^2\bigr)\le C'_\chi\delta',\label{eq:lift-error:a}\\*
 \|D_Y\mathcal F_\xi(H_\xi+v)-\mathcal L_\xi\|_{\mathcal X_0\to\mathcal Y_0} \le C_\chi\bigl(\delta'+\|v\|_{\mathcal X}\bigr).\label{eq:lift-error:b}
\end{gather}
\end{subequations}

\smallskip\noindent\textbf{Step 3. Solve the translated equation.}
Set
\begin{equation}\label{eq:iteration}
 \mathcal N_\xi(v):=v-\mathcal L_\xi^{-1}\mathcal F_\xi(H_\xi+v).
\end{equation}
By \eqref{eq:iteration}, we have
\[
 D\mathcal N_\xi(v)=\mathcal L_\xi^{-1}
 \bigl(\mathcal L_\xi-D_Y\mathcal F_\xi(H_\xi+v)\bigr).
\]
Applying \eqref{eq:lin-inv} of Lemma~\ref{lem:inverse} to \eqref{eq:lift-error:a} and \eqref{eq:lift-error:b}, respectively, we obtain
\begin{equation}\label{eq:contraction}
 \|\mathcal N_\xi(0)\|_{\mathcal X}\le C_\chi\delta',\qquad \|D\mathcal N_\xi(v)\|\le C_\chi(\delta'+\|v\|_{\mathcal X}).
\end{equation}
Choose \(r>0\) small and then \(\delta'\) small enough that
\(C_\chi(\delta'+r)\le1/2\) and \(C_\chi\delta'\le r/2\).
The closed ball of radius \(r\) in \(\mathcal X_0\) is invariant since \eqref{eq:contraction} gives
\[
 \|\mathcal N_\xi(v)\|_{\mathcal X}
 \le C_\chi\delta'+\tfrac12\|v\|_{\mathcal X}\le r .
\]
Put \(v^{(0)}:=0\) and \(v^{(j+1)}:=\mathcal N_\xi(v^{(j)})\). By \eqref{eq:contraction}, the Lipschitz constant on this ball is at most \(1/2\). Thus the iterates converge to a unique fixed point \(v_\xi\) in the ball. Summing the resulting geometric series, we obtain
\begin{equation}\label{eq:increments}
 \|v^{(j+1)}-v^{(j)}\|_{\mathcal X}\le2^{-j}C_\chi\delta',\qquad \|v_\xi\|_{\mathcal X}\le2C_\chi\delta'
\end{equation}
for all \(j\ge0\). The iterates are holomorphic in \(\xi\) by the
convergent inverse series, \eqref{contlift} and H\"older products.
Summing the bounds for the successive differences in \eqref{eq:increments} gives
\[
 \sup_{\xi\in\mathcal U}\|v_\xi-v^{(j)}\|_{\mathcal X}
 \le C_\chi\delta'\sum_{h=j}^\infty 2^{-h}
 =2^{1-j}C_\chi\delta'.
\]
Hence \(v_\xi\) is holomorphic with values in \(\mathcal X_0\). Passing to the limit in \eqref{eq:iteration} and using \eqref{eq:increments}, we obtain
\begin{subequations}
\begin{gather}
 \mathcal F_\xi(H_\xi+v_\xi)=\mathcal L_\xi\bigl(v_\xi-\mathcal N_\xi(v_\xi)\bigr)=0,\label{eq:translated-solution:a}\\*
 \|Y_\xi-\varrho\|_{\mathcal X}\le\|H_\xi-\varrho\|_{\mathcal X}+\|v_\xi\|_{\mathcal X}
 \le C_\chi\delta',\qquad Y_\xi:=H_\xi+v_\xi .\label{eq:translated-solution:b}
\end{gather}
\end{subequations}

\smallskip\noindent\textbf{Step 4. Identify the solution for real translations.}
For real \(\xi\), denote the actual translated function by
\(\widetilde Y:=Y^{\mathrm r}(\omega,\Xi_\xi(\bar y,s),s)\).
By \eqref{eq:translation} and \eqref{eq:boundary-data}, its initial and lateral traces agree with those of \(H_\xi\). For the axial and time derivatives, write \(\Xi:=\Xi_\xi(\bar y,s)\) and use subscripts \(i,j\) for differentiation in \(\bar y\). The chain rule gives
\begin{subequations}\label{eq:pullback}
\begin{gather}
 \partial_s\widetilde Y =(\partial_sY^{\mathrm r})\circ\Xi +\sum_l(\partial_lY^{\mathrm r})\circ\Xi\,\partial_s\Xi^l,\\*
 \partial_i\widetilde Y =\sum_l(\partial_lY^{\mathrm r})\circ\Xi\,\partial_i\Xi^l,\\*
 \partial_{ij}\widetilde Y =\sum_{l,m}(\partial_{lm}Y^{\mathrm r})\circ\Xi\, \partial_i\Xi^l\partial_j\Xi^m +\sum_l(\partial_lY^{\mathrm r})\circ\Xi\,\partial_{ij}\Xi^l .
\end{gather}
\end{subequations}
Since \(\Xi\) is independent of \(\omega\), angular differentiation commutes with composition.
The map \((\omega,\bar y,s)\mapsto(\omega,\Xi_\xi,s)\)
has parabolic Lipschitz constant at most
\(C(1+\|J\|_\infty+\sqrt l\|\partial_s\Xi_\xi\|_\infty)\le C_\chi\).
For the time H\"older seminorm \([\cdot]_{{\rm time},\beta}\) of the first spatial derivatives,
write \(G:=\nabla_{\omega,\bar y}Y^{\mathrm r}\), \(\beta:=(1+\alpha)/2\), suppressing the unchanged variable \(\omega\) in the composition with \(\Xi_\xi\).
Subtracting at fixed translated position before estimating the
change of position gives
\begin{subequations}
\begin{gather}
 |G(\Xi_\xi(\bar y,s),s)-G(\Xi_\xi(\bar y,s'),s')| \le [G]_{{\rm time},\beta}|s-s'|^\beta +\|\nabla_{\bar y}G\|_\infty\|\partial_s\Xi_\xi\|_\infty|s-s'|,\\*
 [G\circ\Xi_\xi]_{{\rm time},\beta} \le [G]_{{\rm time},\beta} +l^{1-\beta}\|\nabla_{\bar y}G\|_\infty\|\partial_s\Xi_\xi\|_\infty .\label{eq:composition:b}
\end{gather}
\end{subequations}
The same bound for \(J^\top(\nabla_{\bar y}Y^{\mathrm r}\circ\Xi_\xi)\)
follows from the product rule and \(\|\partial_sJ\|_\infty\le C/A_0\).
By \eqref{eq:pullback} and \eqref{eq:composition:b},
\[
 \|\widetilde Y-H_\xi\|_{\mathcal X}
 \le C_\chi\|Y^{\mathrm r}-\varrho\|_{\mathcal X}
        +\|H_\xi-\varrho\|_{\mathcal X}\le C'_\chi\delta'<r
\]
upon further decreasing \(\delta'\). By \eqref{contour} and \eqref{eq:iteration}, \(\widetilde Y-H_\xi\) is a fixed point of \(\mathcal N_\xi\) in this ball. By uniqueness from \eqref{eq:contraction} and \eqref{eq:translated-solution:a}, we conclude that \(\widetilde Y=Y_\xi\).

\smallskip\noindent\textbf{Step 5. Extend the section data holomorphically.}
For every \(\bar y\) with \(\varphi(\bar y)>0\) the affine map
\(\xi\mapsto w:=\bar y+\varphi(\bar y)\xi\) identifies \(\mathcal U\) with the
open convex set \(\mathcal O_{\bar y}:=\bar y+\varphi(\bar y)\mathcal U\).
For continuation define on \(\mathcal O_{\bar y}\)
\[
 \widehat Y(w):=Y_{(w-\bar y)/\varphi(\bar y)}(\cdot,\bar y,\cdot)
   \quad\text{in }C^{2+\alpha,1+\alpha/2}(\Sph^d\times[0,L]).
\]
For the first interval take the trace at \(s=1\) instead, with values
in \(C^{2,\alpha}(\Sph^d)\). These functions agree on real overlaps.
Every nonempty intersection contains a real ball, since with \(w\)
it contains \(\bar w\) and their midpoint \(\Real w\), and is open.
The identity theorem, applied successively in the complex coordinates
on a polydisk about the midpoint and then on the convex intersection,
proves agreement everywhere on the overlap. By
\eqref{eq:covering}, these local extensions define a single holomorphic function for \(|w|_A<(1-\rho/2)D'\).
Put \(Y^{\rm ext}(z):=\widehat Y(z/q_*)\) and
\(D_\theta:=(1-\theta\rho)D\) for \(0\le\theta\le1\). By \eqref{eq:translated-solution:b},
\begin{equation}\label{eq:extension}
 \sup_{\Omega(D_{1/2})}\|Y^{\rm ext}-\varrho\|\le C_\chi\delta'
\end{equation}
with the \(C^{2,\alpha}(\Sph^d)\) norm at the first endpoint and the \(C^{2+\alpha,1+\alpha/2}(\Sph^d\times[0,L])\) norm on each continuation interval.

\smallskip\noindent\textbf{Step 6. Prove the estimates on the smaller domain.}
For continuation, \eqref{eq:section-data} gives
\begin{equation}\label{eq:recover-section}
 g=P_*Y^{\rm ext},\qquad
 b=b_0+qP_1Y^{\rm ext},\qquad
 a=a_0+qD_zP_1Y^{\rm ext}.
\end{equation}
Indeed \(h=b_0\cdot\omega+qY^{\rm ext}\) on the real domain,
\(P_1(b_0\cdot\omega)=b_0\) and \(P_* (b_0\cdot\omega)=0\).
As \(P_1\varrho=0\), the angular norm controls the
\(C^{1+\alpha/2}_s\) norm of \(P_1Y^{\rm ext}\) by \(C_L\delta'\).
Using \(\|q\|_{C^{1+\alpha/2}_s}\le C_Lq_*\) and
\(D_{1/2}-D_{3/4}=\rho D/4\), \eqref{eq:margin}, \eqref{eq:extension} and \eqref{eq:recover-section} give
\begin{subequations}
\begin{gather}
 \sup_{\Omega(D_{1/2})}|b-b_0|\le C_Lq_*\delta',\label{eq:ext-data:a}\\*
 \sup_{\Omega(D_{3/4})}\|a-a_0\|_{C^{1+\alpha/2}_s} \le C_Lq_*\frac{4}{c_0\rho D}\delta',\\*
 \sup_{\Omega(D_{3/4})}\|Z\|_{\Xang} \le C_L\bigl(\delta_{\rm in}+(1+q_*/(\rho D))\delta'\bigr) \le C'_L\delta'.\label{eq:ext-data:c}
\end{gather}
\end{subequations}
On the remaining margin \(D_{3/4}-D_1=\rho D/4\), take
\(K_*\ge4/(c_0\eta_L)\), so that \(4q_*/(c_0\rho D)\le\eta_L\). The equations
\eqref{system} hold by holomorphic continuation from the real domain.
Since \(\E(0)=0\) by \eqref{eq:product-speed} and \eqref{eq:axial-source}, \eqref{loss:a} in Lemma~\ref{lem:axial-error} together with \eqref{eq:ext-data:c} yields
\begin{equation}\label{eq:continued-error}
 \sup_{\Omega(D_1)}\|\E(Z)\|_{\Yang}
 \le C_L\frac{4q_*}{c_0\rho D}
       \sup_{\Omega(D_{3/4})}\|Z\|_{\Xang}
 \le C'_L\frac{q_*}{\rho D}.
\end{equation}
By \eqref{realcontrol} of Lemma~\ref{lem:realcontrol} we can arrange \(C'_L\delta'\le\varepsilon\)
and all preceding smallness requirements by increasing \(K_*\)
and decreasing \(\delta_{\rm in},q_*\), uniformly in \(D,\rho\).
The bounds \eqref{eq:ext-data:a}, \eqref{eq:ext-data:c} and \eqref{eq:continued-error} prove the three estimates in \eqref{eq:continuation}.
On the first interval \(q(1)=q_0\), the subtracted center
was zero and
\[
 D_{1/2}-Kq_0
 =q_*\bigl((15/16)(4K+256)-Ke^{-1/2}\bigr)\ge q_*.
\]
At this endpoint \eqref{eq:section-data} gives \(g=P_*Y^{\rm ext}\), \(b=q_0P_1Y^{\rm ext}\).
Applying Cauchy's estimate with the margin in \eqref{eq:margin} and using \eqref{eq:initial-convergence} of Lemma~\ref{lem:realcontrol}, \eqref{eq:extension} and the coordinate map of Proposition~\ref{clock}, we obtain
\[
 \sup_{\Omega(Kq_0)}\|W\| \le C\sup_{\Omega(Kq_0)} \bigl(\|P_*(Y^{\rm ext}-\varrho)\|_{C^{2,\alpha}} +q_0|D_zP_1(Y^{\rm ext}-\varrho)|\bigr) \le C_K(1+q_0/(c_0q_*)) \|Y^{\mathrm r}-\varrho\|_{\mathcal X} \longrightarrow0 .
\]
This provides the initial holomorphic data without any analyticity
assumption on the earlier real slice.
This finishes the proof of Proposition~\ref{step}.
\end{proof}

\section{Axial radii and the leading term of the extinction time}\label{radii}
In this section, we assume \eqref{fast}. We iterate Proposition~\ref{step} to determine the axial scale on which the normalized lifetime remains close to one. In the proof of Lemma~\ref{lem:radii}, we use the exponential decay estimate \eqref{fast} to control \(U_j\) and its first two derivatives at the origin. These bounds are crucial for establishing the lower bound \(D_j\ge r_j\) for the axial radii in \eqref{eq:radius-bounds}.
In Proposition~\ref{dich} we prove that either the sections persist on a fixed axial ball or the variation of the extinction time is given to leading order by a nonzero homogeneous polynomial.

Choose \(\tau_0\) sufficiently large and, for integers \(j\ge0\), put \(\tau_j:=\tau_0+Lj\) and \(q_j:=e^{-\tau_j/2}\). For the section data, a subscript \(j\) denotes evaluation at \(\tau_j\). Thus \(g_j(\omega,z):=g(\omega,z,-q_j^2)\), and similarly for \(b_j\) and \(a_j\).
Recall from \eqref{eq:section-data} that \(b_j\) is the center of the section at time \(-q_j^2\) and \(a_j=D_zb_j\).
In the coordinates \(W_j:=(a_j,U_j,V_j)\) of Proposition~\ref{clock}, we have
\[
 U_j:=\phase(a_j,g_j)-1,\qquad -q_j^2+q_j^2\phase(a_j,g_j)=q_j^2U_j.
\]
Thus \(q_j^2U_j(z)\) is the extinction time of the product solution starting from the section at height \(z\) at time \(-q_j^2\).
We choose \(D_j\) so that the section data extend holomorphically to \(\Omega(D_j)\) in \eqref{eq:axial-domain} and \(U_j\) remains small there.

\begin{proposition}\label{dich}
There are decreasing radii \(D_j\) such that at time \(-q_j^2\)
the filled sections of Proposition~\ref{step} exist over real \(|z|<D_j\),
with holomorphic data on \(\Omega(D_j)\). The same statement holds
between \(\tau_j\) and \(\tau_{j+1}\) with radius \(D_{j+1}\).
Either \(\inf_j D_j>0\), or there is an integer \(m_*\ge3\) such that
\begin{subequations}\label{degree}
\begin{gather}
 D_j\asymp q_j^{2/m_*},\label{degree:a}\\*
 |U_j-q_j^{-2}P|+q_j^{-1}|b_j-\beta|+|a_j|+\|V_j\| \le C D_j^{\eta_0}\qquad (|z|\le c_1D_j).\label{degree:b}
\end{gather}
\end{subequations}
Here \(P:\R^k\to\R\) is a nonzero homogeneous polynomial of degree \(m_*\), and
\(\beta:\R^k\to\R^{d+1}\) is a vector polynomial of degree at most \(\lfloor m_*/2\rfloor\)
with \(\beta(0)=D\beta(0)=0\). In \eqref{degree:b}, \(\|V_j(z)\|\) denotes the \(C^{2,\alpha}(\Sph^d)\) norm in \(\omega\). The constant \(c_1>0\) fixes the smaller ball and \(\eta_0>0\) is the exponent in the error estimate,
with \(\eta_0<\min\{1/2,m_*/2-1\}\). The estimate persists under any fixed
number of scaled derivatives \(D_j\partial_z\) on smaller balls.
\end{proposition}
We divide the proof of Proposition~\ref{dich} according to the rate of decay of \(D_j\). We treat the case of exponential decay along a subsequence at the end of Subsection~\ref{sec:positive-rate}, after Proposition~\ref{lem:order}. We complete the proof in the remaining case at the end of Subsection~\ref{zeroslope}, after Lemma~\ref{twoends}.

\subsection{Construction of the radii and polynomial approximation}\label{sec:positive-rate}
In this subsection, we construct the radii \(D_j\) in Lemma~\ref{lem:radii} and use Proposition~\ref{lem:order} to prove \eqref{degree} when the radii decrease exponentially along a subsequence.
To measure the rate of decrease, put
\begin{equation}\label{eq:axial-rate}
 d_j:=\log(D_0/D_j),\qquad
 \lambda:=\limsup_{j\to\infty}\frac{d_j}{Lj}.
\end{equation}
After constructing \(D_j\), we prove the second alternative in Proposition~\ref{dich} under the assumption \(\lambda>0\).

For functions of \(z\) with values in a normed space, let
\(\|f\|_D:=\sup_{z\in\Omega(D)}\|f(z)\|\). For either angular space \(\mathcal H\in\{\Xang,\Yang\}\), we write \(\|Z\|_{\mathcal H,D}:=\sup_{z\in\Omega(D)}\|Z(z)\|_{\mathcal H}\). We use the operator norm of the symmetric \(h\)-linear derivative \(D_z^h f\). In particular,
for \(0<D'<D\), Cauchy's integral formula on polydisks of radius
\(c_0(D-D')/(2\sqrt{k})\) gives
\begin{equation}\label{eq:cauchy-radius}
 \|D_z^h f\|_{D'}\le C_{h,k}\bigl(c_0(D-D')\bigr)^{-h}\|f\|_D .
\end{equation}
Indeed, each such polydisk lies in the Euclidean ball of radius \(c_0(D-D')/2\) about its center and hence in \(\Omega(D)\) by \eqref{eq:margin}.
We use \eqref{eq:cauchy-radius} also for maps with values in the angular
H\"older spaces of Section~\ref{clocksec}.

Recall the decay exponent \(\mu=\tfrac12\min\{1,2/d\}\) from \eqref{fast}. Set
\begin{equation}\label{eq:decay-parameters}
 \eta:=\mu/8,\qquad \lambda_*:=\tfrac12-\eta>\tfrac13,\qquad
 c:=\eta L/2,\qquad \theta_3:=e^{(1-3\lambda_*)L}<1.
\end{equation}
Take \(L\) large enough for \eqref{map} with \(\|\mathcal A\|<1/4\)
and for \(e^{-\lambda_*L}<1/4\), and fix \(A_0\) as in
Section~\ref{complex}. Choose a small ball of radius \(\varepsilon\)
on which \eqref{loss} holds and, by \eqref{eq:nonlinear-map},
\begin{equation}\label{eq:DH}
 \|DH_0(W)\|\le C_L\|W\|\le 1/4 .
\end{equation}
We may further decrease \(\varepsilon\) depending only on \(L\) and the fixed parameters.
Use Proposition~\ref{step} with output tolerance \(\varepsilon/2\),
reduce its input tolerance to \(\delta_{\mathrm{in}}\le\varepsilon/2\),
and fix \(0<\delta<\min\{e^{-L}/2,\delta_{\mathrm{in}}/4\}\).
We will take \(K\) sufficiently large and then \(q_0\) sufficiently small.
Put
\begin{equation}\label{eq:trial-radii}
 D_0:=Kq_0,\qquad r_j:=D_0e^{-\lambda_*Lj},\qquad
 \rho_j:=K^{-1/4}e^{-cj},\qquad \widehat D_{j+1}:=(1-\rho_j)D_j .
\end{equation}
We seek to prove \(D_j\ge r_j\). We first continue the data to \(\Omega(\widehat D_{j+1})\) and then choose \(D_{j+1}\) according to the size of \(U_{j+1}\).
By the last assertion of Proposition~\ref{step}, we have \(\|W_0\|_{D_0}\to0\)
as \(q_0\downarrow0\) with \(K\) fixed. In particular \(\|U_0\|_{D_0}\le\delta\).
Fix a transverse disk of radius \(K'q_0\) about zero with
\(K'>K_*+\varrho+2\). Smooth convergence to the cylinder on this fixed
rescaled box places all initial sections for \(|z|\le Kq_0\) inside
\(\{|x|\le(\varrho+1)q_0\}\), with strictly convex boundary and filled interior.
By nesting, the distance of every subsequent section in the disk from
the boundary of the disk is at least
\[
 (K'-\varrho-1)q_0\ge K_*q_0\ge K_*q_j .
\]

\begin{lemma}\label{lem:radii}
For all sufficiently large \(K\) and all sufficiently small \(q_0\) depending on \(K\), the radii
\begin{equation}\label{eq:max-radius}
 D_{j+1}:=\max\{0<D\le\widehat D_{j+1}:\ \|U_{j+1}\|_D\le\delta\}
\end{equation}
are well defined and satisfy
\begin{equation}\label{eq:radius-bounds}
 D_j\ge r_j,\qquad \|W_j\|_{D_j}\le\delta_{\mathrm{in}},\qquad c_*D_j\le D_{j+1}\le\widehat D_{j+1}
\end{equation}
for some \(c_*>0\) independent of \(j\).
\end{lemma}
\begin{proof}
We argue by induction on \(j\). We first control \(a_{j+1}\) and \(V_{j+1}\) on \(\Omega(\widehat D_{j+1})\). We then estimate \(U_{j+1}\) near the origin to prove that the maximum in \eqref{eq:max-radius} exists and satisfies \eqref{eq:radius-bounds}.

\smallskip\noindent\textbf{Step 1. Estimate \(a_{j+1}\) and \(V_{j+1}\).}
Assume \(D_j\ge r_j\) and \(\|W_j\|_{D_j}\le\delta_{\mathrm{in}}\). Put \(\xi_j:=K^{-3/4}e^{-cj}\). By \eqref{eq:decay-parameters} and \eqref{eq:trial-radii},
\begin{equation}\label{eq:step-margin}
 \frac{r_j}{q_j}=K e^{\eta Lj},\qquad \frac{q_j}{\rho_jD_j}\le K^{-3/4}e^{-(\eta L-c)j} = K^{-3/4}e^{-cj}=\xi_j .
\end{equation}
Choose \(K\) so that \(\rho_0<1/4\) and \(K^{3/4}\ge2K_*\).
By \eqref{eq:step-margin}, we may apply Proposition~\ref{step} with loss \(\rho_j/2\). On the interval \(\tau_j\le\tau\le\tau_{j+1}\) write
\[
 Z_j(z,s):=\bigl(a(z,-q_j^2e^{-s}),g(\cdot,z,-q_j^2e^{-s})-\varrho\bigr),\qquad s:=\tau-\tau_j.
\]
While \(W_j(z)\) gives the initial coordinates at \(s=0\), \(Z_j(z,\cdot)\) records the solution for \(0\le s\le L\). By \eqref{eq:continuation},
\(Z_j\) has \(\Xang\)-norm at most \(\varepsilon/2\) on
\(\Omega((1-\rho_j/2)D_j)\). By \eqref{eq:margin} we may take \(h:=c_0\rho_jD_j/2\). Increasing \(K\) so that \(2K^{-3/4}\le c_0\eta_L\), we obtain from \eqref{eq:step-margin}
\[
 \frac{q_j}{h}\le\frac{2\xi_j}{c_0}\le\eta_L .
\]
Comparing with the zero solution in \eqref{loss:a} and \eqref{loss:b} of Lemma~\ref{lem:axial-error}, we obtain
\begin{equation}\label{eq:step-error}
 \|\E_j(Z_j)\|_{\Yang,\widehat D_{j+1}}+
 \|B_j(W_j,Z_j)\|_{\widehat D_{j+1}}\le C_L\xi_j.
\end{equation}
For fixed \(z\), \eqref{map} and \eqref{eq:DH} yield
\begin{equation}\label{eq:stable}
 \|\mathcal A V+H_0(a,U,V)\|
 \le \left(\|\mathcal A\|+\int_0^1\|D_VH_0(a,U,sV)\|\dd s\right)
       \|V\|\le\tfrac12\|V\|.
\end{equation}
Let \(E_j:=U_{j+1}-e^LU_j\) denote the \(U\)-component of \(B_j(W_j,Z_j)\). Combining \eqref{map}, \eqref{eq:step-error} and \eqref{eq:stable}, we obtain on
\(\Omega(\widehat D_{j+1})\)
\begin{subequations}
\begin{gather}
 |E_j|+|a_{j+1}-a_j|\le C_L K^{-3/4}e^{-cj},\label{rec:a}\\*
 \|V_{j+1}\|\le\tfrac12\|V_j\|+C_L K^{-3/4}e^{-cj}.\label{rec:b}
\end{gather}
\end{subequations}
Fix \(0<c'<\min\{c,\log2\}\). Restricting \eqref{eq:step-error}, \eqref{eq:stable}, \eqref{rec:a} and \eqref{rec:b} to this
nested domain and summing, we find
\begin{subequations}
\begin{gather}
 \|a_{j+1}\|_{\widehat D_{j+1}} \le\|a_0\|_{D_0}+\frac{C_LK^{-3/4}}{1-e^{-c}},\label{eq:stable-sums:a}\\*
 \begin{aligned} e^{c'(j+1)}\|V_{j+1}\|_{\widehat D_{j+1}}
 &\le (\tfrac12 e^{c'})^{j+1}\|V_0\|_{D_0}
 +C_L e^{c'}K^{-3/4}\sum_{i=0}^j(\tfrac12 e^{c'})^{j-i}e^{-(c-c')i}\\
 &\le\|V_0\|_{D_0}+\frac{C_Le^{c'}K^{-3/4}}{1-\tfrac12 e^{c'}}.\end{aligned}\label{eq:stable-sums:b}
\end{gather}
\end{subequations}
By \eqref{eq:stable-sums:a} and \eqref{eq:stable-sums:b}, \(\|a_{j+1}\|_{\widehat D_{j+1}}+
e^{c'(j+1)}\|V_{j+1}\|_{\widehat D_{j+1}}\) is bounded by
\(\delta_2:=C_{L,c'}(\|W_0\|_{D_0}+K^{-3/4})\).
By increasing \(K\) and then decreasing \(q_0\), we can make \(\delta_2\) arbitrarily small. In particular, take \(\delta_2<\delta_{\mathrm{in}}/4\). On any retained domain the next input
then has norm at most \(\delta+\delta_2<\delta_{\mathrm{in}}\).
Thus the bound for \(W_{j+1}\) in \eqref{eq:radius-bounds} follows once we construct \(D_{j+1}\).

\smallskip\noindent\textbf{Step 2. Estimate the displacement of the center.}
By the choice of \(q_0\) for \(j=0\) and by \eqref{eq:max-radius} for \(j\ge1\), \(|e^sU_j|\le e^L\delta<1/2\) for \(0\le s\le L\). Thus by \eqref{eq:product-radius}, the
solution of \eqref{eq:section-evolution} with \(e_a=e_g=0\) and with data \((a_j,U_j,0)\) is
\begin{equation}\label{eq:comparison-product}
 a^{\mathrm f}(s)=a_j,\qquad
 g^{\mathrm f}(s)=\sqrt{1+e^sU_j}\,G_{a_j},\qquad
 F_0(a^{\mathrm f},g^{\mathrm f})=
        -\frac{G_{a_j}}{2\sqrt{1+e^sU_j}} .
\end{equation}
Indeed \(S_{\gamma G_a}=\gamma S_{G_a}\) for scalar \(\gamma\),
and \(\partial_s\sqrt{1+e^sU_j}=(\gamma-\gamma^{-1})/2\)
for \(\gamma:=\sqrt{1+e^sU_j}\). The function
\(F_0(a^{\mathrm f},g^{\mathrm f})\) is even in \(\omega\), so its
\(P_1\)-projection vanishes.
For the solution of \eqref{eq:section-evolution}, we use \eqref{eq:step-error} to compare with \eqref{eq:comparison-product} and obtain at each \(z\)
\begin{equation}\label{eq:product-diff}
 \|Z_j-(a^{\mathrm f},g^{\mathrm f}-\varrho)\|_{\Xang}
 \le C_L\bigl(\|V_j(z)\|+\|\E_j(Z_j)(z)\|_{\Yang}\bigr).
\end{equation}
We also need the estimate before applying \(P_*\). By \eqref{eq:unprojected} in the proof of Lemma~\ref{lem:axial-error} and \eqref{eq:step-margin},
\begin{equation}\label{eq:F-diff}
 \sup_{0\le s\le L}\|F-F_0(a,g)\|_{C^0_\omega}
 \le C_L(\xi_j+\xi_j^2)\le C'_L\xi_j.
\end{equation}
The derivative of \(F_0\) is bounded on the small ball. It follows from \eqref{system:b}, \eqref{eq:product-diff} and \eqref{eq:F-diff} that
on \(\Omega(\widehat D_{j+1})\)
\begin{equation}\label{motion}
 |b_{j+1}-b_j|
 \le q_j\int_0^L e^{-s/2}|P_1F|\dd s
 \le C_L q_j\bigl(\|V_j(z)\|+K^{-3/4}e^{-cj}\bigr)
 \le C q_j e^{-c'j}.
\end{equation}

\smallskip\noindent\textbf{Step 3. Estimate the derivatives of \(U_j\) at the origin.}
For the real graph in \eqref{fast}, put
\(r(\vartheta,y):=\varrho+v(\vartheta,y,\tau_j)\). Its sectional Gauss map is
\begin{equation}\label{eq:section-normal}
 N(\vartheta,y):=
 \frac{r\vartheta-\nabla_\vartheta r}
      {(r^2+|\nabla_\vartheta r|^2)^{1/2}} .
\end{equation}
By \eqref{fast} and \eqref{eq:section-normal}, on \(|y|\le1\) we have \(\|N-\vartheta\|_{C^h}\le C_hq_j^\mu\) for
each fixed \(h\). The inverse \(\vartheta=\Theta(\omega,y)\)
obeys \(\|\Theta-\omega\|_{C^h}\le C_hq_j^\mu\), by differentiating
\(N(\Theta,y)=\omega\) and using the uniformly bounded inverse of
the tangential differential. Thus by \eqref{eq:transverse-support},
\[
 \widetilde h_j(\omega,y)
 :=q_j^{-1}h(\omega,q_j y,-q_j^2)
 =r(\Theta,y)\Theta\cdot\omega=\varrho+O_{C^h}(q_j^\mu).
\]
By \eqref{eq:section-data}, \(q_j^{-1}b_j(q_j y)=P_1\widetilde h_j\),
\(a_j(q_j y)=D_yP_1\widetilde h_j\) and
\(g_j(\omega,q_j y)=P_*\widetilde h_j\). Hence
\begin{equation}\label{eq:jets-data}
 \|a_j(q_j\,\cdot)\|_{C^2_y}
 +\|g_j(\cdot,q_j\,\cdot)-\varrho\|_{C^2_y(C^{2,\alpha}_\omega)}
 \le C q_j^\mu .
\end{equation}
Write \(T_j(y):=(a_j(q_j y),g_j(\cdot,q_j y))\). Since
\(\phase(0,\varrho)=1\) and the first two derivatives of \(\phase\) are
bounded by Proposition~\ref{clock}, \eqref{eq:jets-data} gives
\[
\begin{gathered}
 |U_j(q_j y)|=|\phase(T_j(y))-\phase(0,\varrho)|\le C q_j^\mu,\qquad |D_y(\phase\circ T_j)|\le C |D_yT_j|\le C' q_j^\mu,\\
 |D_y^2(\phase\circ T_j)|\le C\bigl(|D_yT_j|^2+|D_y^2T_j|\bigr) \le C'(q_j^{2\mu}+q_j^\mu).
\end{gathered}
\]
Using \(D_y=q_jD_z\) from \eqref{eq:time} gives
\begin{equation}\label{jets}
 \sum_{h=0}^2 q_j^h|D_z^h U_j(0)|+|a_j(0)|+q_j^{-1}|b_j(0)|\le Cq_j^\mu .
\end{equation}
For complex \(z\) these are the same derivatives at zero, by
holomorphicity and restriction to real coordinate directions.

\smallskip\noindent\textbf{Step 4. Control the Taylor remainder and choose \(D_{j+1}\).}
Define
\[
 J_j:=r_j^3\|D_z^3U_j\|_{r_j/2}.
\]
We can estimate \(J_{j+1}\) before choosing \(D_{j+1}\). Indeed, by \eqref{eq:trial-radii},
\(r_{j+1}<r_j/4\) and
\(\widehat D_{j+1}-r_{j+1}\ge r_j/2\). Applying \eqref{eq:cauchy-radius} to \(E_j\) and using \eqref{eq:decay-parameters} and \eqref{rec:a}, we obtain
\begin{equation}\label{eq:third}
\begin{gathered}
 J_{j+1} \le r_{j+1}^3\|D_z^3 U_{j+1}\|_{r_{j+1}} \le e^L(r_{j+1}/r_j)^3 J_j +C\left(\frac{r_{j+1}}{\widehat D_{j+1}-r_{j+1}}\right)^3 \|E_j\|_{\widehat D_{j+1}}\\
 \le\theta_3J_j+C_LK^{-3/4}e^{-cj} \le\theta_3^{j+1}J_0+C_LK^{-3/4}\sum_{i=0}^j\theta_3^{j-i}e^{-ci} \le C\|W_0\|_{D_0}+\frac{C_LK^{-3/4}}{1-\theta_3}.
\end{gathered}
\end{equation}
For \(0\le h\le2\), \eqref{eq:step-margin} and \eqref{jets} give
\begin{equation}\label{eq:low}
 r_j^h|D_z^hU_j(0)|
 \le C K^h q_0^\mu e^{-(\mu/2-h\eta)Lj}
 \le C K^2 q_0^\mu e^{-\mu Lj/4}.
\end{equation}
Taylor integration along \(s\mapsto sz\) for \(0\le s\le1\)
and \(|z|_A<r_{j+1}\) yields, by \eqref{eq:third} and \eqref{eq:low},
\begin{equation}\label{eq:bootstrap}
 |U_{j+1}(z)| \le e^L\left(\sum_{h=0}^2\frac{|z|^h}{h!}|D_z^hU_j(0)| +\frac{|z|^3}{6r_j^3}J_j\right)+\|E_j\|_{\widehat D_{j+1}} \le C_L\bigl(K^2q_0^\mu+\|W_0\|_{D_0}+K^{-3/4}\bigr)<\delta/2 .
\end{equation}
The last inequality in \eqref{eq:bootstrap} holds uniformly in \(j\) by first increasing
\(K\), then decreasing \(q_0\) for this fixed \(K\).

Thus \eqref{eq:bootstrap} proves that the set in \eqref{eq:max-radius} contains \(r_{j+1}\). Exhaustion by smaller
admissible domains gives the bound \(\delta\) at their supremum.
If \(D_{j+1}<\widehat D_{j+1}\), then
\(\|U_{j+1}\|_{D_{j+1}}=\delta\), since a strict inequality would
persist on a larger domain by uniform continuity on a compact
subdomain of \(\Omega(\widehat D_{j+1})\). Finally, by \eqref{eq:cauchy-radius}, \eqref{eq:trial-radii} and \eqref{rec:a},
\[
 D_j\|D_zU_{j+1}\|_{D_j/2}
 \le C\|U_{j+1}\|_{\widehat D_{j+1}}
 \le C(e^L\delta+C_LK^{-3/4})\le C'_L .
\]
Choose \(c_*:=\min\{1/2,\delta/(2C'_L)\}\). Then
\(\|U_{j+1}\|_{c_*D_j}\le |U_{j+1}(0)|+c_*C'_L\le\delta\),
so \eqref{eq:max-radius} gives \(D_{j+1}\ge c_*D_j\). This completes the induction and proves \eqref{eq:radius-bounds}. The domains
of the solutions on the intervening time intervals contain
\(\Omega(D_{j+1})\) by construction.
\end{proof}

Proposition~\ref{lem:order} applies both to holomorphic functions on \(\Omega(D)\) and to functions of one real variable on an interval. For this argument let \(B(D)\) denote either \(\Omega(D)\) or a real
interval \((-D,D)\), and take the supremum in \(\|f\|_D\) over \(B(D)\).

\begin{proposition}\label{lem:order}
Let \(\lambda\) be the upper limit in \eqref{eq:axial-rate}. Suppose \(0<\lambda<1/2\) and \(c_*D_j\le D_{j+1}\le D_j\) for some \(c_*>0\). Fix \(e^{-\lambda L}<t<1\) and
\(m:=\lfloor1/\lambda\rfloor\). Assume \(U_j\) is holomorphic on
\(\Omega(D_j)\) in the complex case and \(C^{m+1}\) on \((-D_j,D_j)\)
in the real case. Suppose that for all large \(j\),
\begin{equation}\label{hit}
 D_{j+1}<tD_j\quad\Longrightarrow\quad\|U_j\|_{tD_j}\ge c_2>0.
\end{equation}
Assume also that for some \(\alpha_1>0\),
\begin{subequations}\label{jetbounds}
\begin{gather}
 D_j^h |D_z^h U_j(0)|\le C\qquad (0\le h\le m),\label{jetbounds:a}\\*
 D_j^h\|D_z^h(U_{j+1}-e^LU_j)\|_{tD_{j+1}} \le Ce^{-\alpha_1Lj}\qquad (0\le h\le m+1).\label{jetbounds:b}
\end{gather}
\end{subequations}
Then \(m_*:=1/\lambda\) is an integer, and there are \(\alpha_2>0\)
and a nonzero homogeneous polynomial \(P\) of degree \(m_*\) such that
\begin{equation}\label{eq:order-profile}
 D_j\asymp q_j^{2/m_*},\qquad \|U_j-q_j^{-2}P\|_{tD_j}\le Ce^{-\alpha_2Lj}.
\end{equation}
\end{proposition}

\begin{proof}
We first find indices where the lower bound in \eqref{hit} holds
and the radii realize the upper rate \(\lambda\). At these indices
we compare \(q_j^2U_j\) with the limits of its Taylor coefficients.

\smallskip\noindent\textbf{Step 1. Choose a subsequence realizing the rate \(\lambda\).}
Take \(N\to\infty\) with \(d_N/(LN)\to\lambda\), and set
\(b:=\log(1/t)<\lambda L\). If only finitely many indices satisfy
\(D_{j+1}<tD_j\), then \(d_N\le C+Nb\), a contradiction.
Let \(j:=j(N)<N\) be the last such index. For large \(N\) this index
exists and \(j(N)\to\infty\). The bounds on consecutive ratios give
\begin{subequations}\label{eq:hit-time}
\begin{gather}
 0\le d_N-d_j\le\log(1/c_*)+(N-j-1)b,\\*
 0\le(\lambda L-b)(N-j) \le|\lambda LN-d_N|+(d_j-\lambda Lj)_++\log(1/c_*)=o(N).
\end{gather}
\end{subequations}
Here \((d_j-\lambda Lj)_+=o(j)\) by the definition of the upper
limit. Hence by \eqref{hit} and \eqref{eq:hit-time}, \(j/N\to1,\ d_N-d_j=o(N)\), and
\[
 d_j/(Lj)\to\lambda,\qquad \|U_j\|_{tD_j}\ge c_2.
\]

\smallskip\noindent\textbf{Step 2. Approximate the functions on the shrinking domains by a single polynomial.}
For \(p>0\), write \(m_p:=\lfloor p/\lambda\rfloor\), \(r:=m_p+1\).
We will use \(p=1\) for \(q_j^2U_j\) and \(p=1/2\) for \(b_j\).
Suppose \(f_i\) is holomorphic in the complex case and \(C^r\)
in the real case, with
\begin{equation}\label{eq:increment}
 \Delta f_i:=f_{i+1}-f_i,\qquad
 D_i^h\|D_z^h\Delta f_i\|_{tD_{i+1}}\le C e^{-(p+\alpha_1)Li}
 \qquad (0\le h\le r).
\end{equation}
The constant may be increased to include finitely many indices
since \(\overline{B(tD_{i+1})}\subset B(D_{i+1})\subseteq B(D_i)\).
Choose \(\epsilon>0\) with
\[
 4r\epsilon<\min\{\alpha_1,r\lambda-p\}.
\]
Fix a subsequence along which \(d_j/(Lj)\to\lambda\). By \eqref{eq:axial-rate}, for every \(i\) and every \(j\) in this subsequence, we have
\begin{equation}\label{eq:radius-rate}
 D_i^{-1}\le C_\epsilon e^{(\lambda+\epsilon)Li},\qquad D_j\le C_\epsilon e^{-(\lambda-\epsilon)Lj}.
\end{equation}
For \(0\le h\le m_p\), let
\(\gamma_h:=p+\alpha_1-h(\lambda+\epsilon)\ge\alpha_1-m_p\epsilon>0\).
Combining \eqref{eq:increment} and \eqref{eq:radius-rate} gives
\begin{equation}\label{eq:jet-tail}
 \sum_{i\ge j}|D_z^h\Delta f_i(0)|
 \le C_\epsilon\sum_{i\ge j}e^{-\gamma_hLi}
 =\frac{C_\epsilon e^{-\gamma_hLj}}{1-e^{-\gamma_h L}} .
\end{equation}
Denote the Taylor operator at zero through degree \(m_p\) by \(T\).
With \(D_z^h f(0)[z^h]\) denoting evaluation on \(h\) copies of \(z\),
\[
 Tf(z):=\sum_{h=0}^{m_p}\frac{D_z^hf(0)[z^h]}{h!},\qquad
 P_f:=Tf_0+\sum_{i\ge0}T\Delta f_i=\lim_{j\to\infty}Tf_j .
\]
By \eqref{eq:jet-tail}, each coefficient converges, including the coefficients of the mixed monomials when \(k>1\).

On \(B(tD_j)\) the exact decomposition is
\begin{equation}\label{eq:decomposition}
 f_j-P_f=(I-T)f_0+\sum_{i<j}(I-T)\Delta f_i
                       -\sum_{i\ge j}T\Delta f_i .
\end{equation}
For \(i<j\), the segment from zero to \(z\in B(tD_j)\) lies in
\(B(tD_{i+1})\). Applying the one-variable Taylor formula to the
real parameter \(s\mapsto f(sz)\) gives in either case
\begin{equation}\label{eq:integral-Taylor}
 (I-T)f(z)=\frac1{(r-1)!}\int_0^1(1-s)^{r-1}D_z^rf(sz)[z^r]\dd s.
\end{equation}
On the indicated subsequence, the first two terms in \eqref{eq:decomposition}, estimated using \eqref{eq:increment}, \eqref{eq:radius-rate} and \eqref{eq:integral-Taylor}, satisfy
\begin{equation}\label{eq:early}
\begin{gathered}
 \left\|(I-T)f_0+\sum_{i<j}(I-T)\Delta f_i\right\|_{tD_j} \le C D_j^r\left(1+\sum_{i<j}D_i^{-r} e^{-(p+\alpha_1)Li}\right)\\
 \le C_\epsilon e^{-r(\lambda-\epsilon)Lj} \left(1+\sum_{i<j} e^{[r(\lambda+\epsilon)-p-\alpha_1]Li}\right) \le C_\epsilon(1+j)e^{-\gamma Lj},\\
 \gamma:=\min\{r(\lambda-\epsilon),p+\alpha_1-2r\epsilon\}>p .
\end{gathered}
\end{equation}
The last sum in \eqref{eq:decomposition} uses only derivatives at zero,
even though the domains for \(i\ge j\) may be arbitrarily small.
By \eqref{eq:jet-tail} it satisfies
\begin{equation}\label{eq:late}
 \left\|\sum_{i\ge j}T\Delta f_i\right\|_{tD_j}
 \le C_\epsilon\sum_{h=0}^{m_p} D_j^h e^{-\gamma_hLj}
 \le C'_\epsilon e^{-(p+\alpha_1-2m_p\epsilon)Lj}.
\end{equation}
Taking \(0<\alpha_2<\min\{\gamma-p,\alpha_1-2m_p\epsilon\}\)
absorbs \(1+j\), and combining \eqref{eq:early} and \eqref{eq:late} gives
\begin{equation}\label{taylor}
 \|f_j-P_f\|_{tD_j}\le C e^{-(p+\alpha_2)Lj}.
\end{equation}
Thus \eqref{taylor} holds on both the complex domain and the real interval, since \eqref{eq:integral-Taylor} uses only differentiation along a real segment.

\smallskip\noindent\textbf{Step 3. Identify the first nonzero homogeneous term.}
For \(f_j:=q_j^2U_j\), the relation
\(q_{j+1}^2=e^{-L}q_j^2\) and \eqref{jetbounds:b} give
\[
 D_j^h\|D_z^h\Delta f_j\|_{tD_{j+1}}
 =q_{j+1}^2D_j^h\|D_z^h(U_{j+1}-e^LU_j)\|_{tD_{j+1}}
 \le C e^{-(1+\alpha_1)Lj}
\]
through order \(m+1\). For each integer \(0\le h<1/\lambda\)
choose \(\epsilon\) so small that \(h(\lambda+\epsilon)<1\).
Then \eqref{jetbounds:a} implies
\[
 |D_z^hf_j(0)|\le C q_j^2D_j^{-h}
 \le C_\epsilon e^{-[1-h(\lambda+\epsilon)]Lj}\to0 .
\]
On the selected indices, \eqref{hit} and \eqref{taylor} with \(p=1\)
give
\[
 q_j^{-2}\|P_f\|_{tD_j}
 \ge \|U_j\|_{tD_j}-q_j^{-2}\|f_j-P_f\|_{tD_j}
 \ge c_2-Ce^{-\alpha_2Lj}>0
\]
for large \(j\). Thus the least total degree of a nonzero monomial
of \(P_f\) satisfies
\[
 1/\lambda\le\operatorname{ord}_0P_f\le\deg P_f
 \le\lfloor1/\lambda\rfloor\le1/\lambda .
\]
All inequalities are equalities. In particular \(m_*=1/\lambda\)
is an integer at least three and \(P=P_f\) is homogeneous of degree \(m_*\).

\smallskip\noindent\textbf{Step 4. Prove \eqref{eq:order-profile}.}
We first bound \(D_j^{m_*}/q_j^2\) from above, then use \eqref{hit} to bound it away from zero.
By convergence of the order-\(m_*\) tensor and \eqref{jetbounds:a},
for every sufficiently large \(j\),
\begin{equation}\label{eq:leading}
 0<\tfrac12|D_z^{m_*}P(0)|\le |D_z^{m_*} f_j(0)|\le Cq_j^2D_j^{-m_*}.
\end{equation}
Put \(R_j:=D_j^{m_*}/q_j^2\). By \eqref{eq:leading},
\[
 R_j\le C',\qquad Lj-m_* d_j=\log(R_jq_0^2/D_0^{m_*})\le C'',
 \qquad \liminf_j d_j/(Lj)\ge1/m_*=\lambda .
\]
Consequently \eqref{taylor} holds along the full sequence.
By \eqref{taylor} and the homogeneity of \(P\),
\[
 \|U_j\|_{tD_j}\le R_j\|P\|_t+C e^{-\alpha_2Lj}.
\]
Choose \(r_*>0\) with \(r_*\|P\|_t<c_2/2\) and \(j_0\) so large
that the error is \(<c_2/2\) and \eqref{hit} holds for \(j\ge j_0\).
When \(R_j<r_*\), the contrapositive of \eqref{hit} gives
\(D_{j+1}\ge tD_j\). Hence
\[
 R_{j+1}=e^L(D_{j+1}/D_j)^{m_*} R_j
 \ge\begin{cases}
 e^Lt^{m_*} R_j,&R_j<r_*,\\
 e^Lc_*^{m_*} r_*,&R_j\ge r_* .
 \end{cases}
\]
Since \(e^Lt^{m_*}>1\), induction gives
\(\inf_{j\ge j_0}R_j\ge\min\{R_{j_0},e^Lc_*^{m_*}r_*\}>0\).
Thus \(R_j\asymp1\), which gives \(D_j\asymp q_j^{2/m_*}\). Dividing \eqref{taylor} by \(q_j^2\) now proves the approximation in \eqref{eq:order-profile}.
\end{proof}

\begin{proof}[Proof of Proposition~\ref{dich} when \(\lambda>0\)]
Assume \(\lambda>0\). By \eqref{eq:axial-rate}, \eqref{eq:trial-radii} and the bound \(D_j\ge r_j\) in \eqref{eq:radius-bounds}, we have
\(\lambda\le\lambda_*<1/2\). Fix \(e^{-\lambda L}<t<1\).
For large \(j\), \(\rho_j\le(1-t)/2\), so
\begin{equation}\label{eq:taylor-margin}
 \widehat D_{j+1}-tD_{j+1}\ge \widehat D_{j+1}-tD_j
 \ge\tfrac12(1-t)D_j .
\end{equation}
If \(D_{j+1}<tD_j\), the maximality in \eqref{eq:max-radius} of Lemma~\ref{lem:radii} and \eqref{rec:a} give
\[
 e^L\|U_j\|_{tD_j}
 \ge \|U_{j+1}\|_{tD_j}-\|E_j\|_{\widehat D_{j+1}}
 >\delta-C_L\xi_j\ge\delta/2 .
\]
This is \eqref{hit} with \(c_2:=e^{-L}\delta/2\). By Cauchy's estimate \eqref{eq:cauchy-radius} and \eqref{eq:taylor-margin}, we obtain, for each fixed \(h\),
\begin{subequations}
\begin{gather}
 D_j^h |D_z^h U_j(0)|\le C_h\|U_j\|_{D_j}\le C_h\delta,\label{eq:increments-order:a}\\*
 D_j^h\|D_z^h E_j\|_{tD_{j+1}}\le C_{h,t}\xi_j,\label{eq:increments-order:b}\\*
 D_j^h\|D_z^h(b_{j+1}-b_j)\|_{tD_{j+1}}\le C_{h,t}q_j e^{-c'j}.\label{eq:increments-order:c}
\end{gather}
\end{subequations}
Here we used \eqref{eq:max-radius}, \eqref{rec:a} and \eqref{motion} for the three estimates, respectively. By \eqref{eq:increments-order:a} and \eqref{eq:increments-order:b}, the hypotheses \eqref{jetbounds} of Proposition~\ref{lem:order} hold with
\(\alpha_1:=c'/L\). Thus \eqref{eq:order-profile} gives \(m_*,P\) and \(D_j\asymp e^{-Lj/m_*}\).
For \(p=1/2\), \eqref{eq:increments-order:c} gives the increment bound \eqref{eq:increment} for
\(f_j=b_j\). Since \(d_j/(Lj)\to1/m_*\), \eqref{taylor} in the proof of Proposition~\ref{lem:order} gives a vector
polynomial \(\beta\) of degree at most \(\lfloor m_*/2\rfloor\).
Reducing \(\alpha_2>0\) to work for both applications, we have
\begin{equation}\label{eq:joint}
 \|U_j-q_j^{-2}P\|_{tD_j}+q_j^{-1}\|b_j-\beta\|_{tD_j}
 \le C e^{-\alpha_2Lj}.
\end{equation}
Both polynomials have real coefficients because their Taylor tensors
are limits of derivatives along real directions of real data.
As \(\lfloor m_*/2\rfloor\ge1\), \eqref{jets} gives
\(\beta(0)=\lim b_j(0)=0\) and \(D\beta(0)=\lim a_j(0)=0\).
Thus by \eqref{eq:cauchy-radius} and \eqref{eq:joint},
\[
 \|a_j\|_{tD_j/2}
 \le \|D\beta\|_{tD_j/2}+C_tD_j^{-1}\|b_j-\beta\|_{tD_j}
 \le C_t\bigl(D_j+D_j^{m_*/2-1}e^{-\alpha_2Lj}\bigr).
\]
Combining this estimate with the bound \(\|V_j\|_{D_j}\le\delta_2e^{-c'j}\) from \eqref{eq:stable-sums:b} and \eqref{eq:joint}, we obtain
\eqref{degree} with \(c_1:=c_0t/4\) and any
\[
 0<\eta_0<\min\{1/2,m_*/2-1,m_*\alpha_2,m_* c'/L\}.
\]
Indeed \(e^{-\alpha_2Lj}\asymp D_j^{m_*\alpha_2}\) and
\(e^{-c'j}\asymp D_j^{m_* c'/L}\). The ball \(|z|\le c_1D_j\) lies
inside \(\Omega(tD_j/2)\) with margin comparable to \(D_j\).
Cauchy's integral formula there bounds each additional \(D_j^hD_z^h\)
by a fixed constant times the same error.
Thus we have proved Proposition~\ref{dich} when \(\lambda>0\).
\end{proof}

\subsection{A uniform lower bound for the axial radii}\label{zeroslope}
In this subsection, we treat the remaining case \(\lambda=0\) of Proposition~\ref{dich}. We show that the radii \(D_j\) are bounded away from zero.
By \eqref{eq:axial-rate}, our assumption is that \(d_j=\log(D_0/D_j)=o(j)\).
We first use the interpolation estimate in Lemma~\ref{interp} to obtain a polynomial lower bound for \(D_j\) in Lemma~\ref{lem:polyradius}.
If \(D_j\to0\), we then use Lemma~\ref{twoends} to contradict the lower bound \eqref{mark} for \(U_m\).

\begin{lemma}\label{interp}
For some integer \(b_*\) depending only on \(A_0\), if \(f\) is
holomorphic on \(\Omega(D)\) with \(\|f\|_D\le1\) and \(\|f\|_{rD}\le e^{-H}\),
\(H>0,\ 0<r<t<1\), then
\begin{equation}\label{three}
 \log\|f\|_{tD}\le -H\frac{\max\{\log(1/(b_*t)),(1-t)^{b_*}\}}{\log(2/r)} .
\end{equation}
\end{lemma}
\begin{proof}
For a complex scalar \(v=x+\mathrm i y\) set
\(|v|_A:=|x|+A_0|y|\), using the same convention as for vectors.
For \(z=u+\mathrm i w\in\CC^k\), the triangle inequality and \(A_0\ge1\) give
\[
 |vz|_A\le |x|(|u|+A_0|w|)+|y|(A_0|u|+|w|)\le |v|_A|z|_A .
\]
Choose an integer \(b_*>10A_0\) and define
\[
 h(w):=1-(1-w)^{1/b_*},\qquad |w|<1,
\]
using the logarithm on the right half-plane real on the positive axis.
Write \(1-h=\rho e^{\mathrm i\phi}\), so
\(0<\rho<2^{1/b_*}\), \(|\phi|<\pi/(2b_*)\).
We have
\begin{equation}\label{eq:angle}
 \cos\phi-A_0|\sin\phi|\ge\cos(\pi/20)-\pi/20>0,\quad
 \rho(\cos\phi+A_0|\sin\phi|)\le 2^{1/10}(1+\pi/20)<2 .
\end{equation}
It follows from \eqref{eq:angle} that
\[
 |h(w)|_A =|1-\rho\cos\phi|+A_0\rho|\sin\phi| =\max\{1-\rho(\cos\phi-A_0|\sin\phi|), \rho(\cos\phi+A_0|\sin\phi|)-1\} \le1 .
\]
For \(|w|\le r/2\),
\[
 |h'(w)|=\frac1{b_*}|1-w|^{1/b_*-1}\le 2/b_*,
 \qquad |h(w)|_A\le 2A_0|h(w)|\le 4A_0|w|/b_*\le r.
\]
Thus for each \(z\in\Omega(D)\), \(F_z(w):=f(h(w)z)\) is holomorphic
and bounded by one in the unit disk, and bounded by \(e^{-H}\)
on \(|w|\le r/2\). Put \(w_t:=1-(1-t)^{b_*}\). Then
\begin{equation}\label{eq:wt}
 h(w_t)=t,\qquad r/2<t\le w_t
    =t\sum_{i=0}^{b_*-1}(1-t)^i\le b_*t,\qquad w_t<1 .
\end{equation}
With the convention \(\log 0=-\infty\), we apply Hadamard's three-circle theorem \cite[Chapter~4, Section~6.2, Exercise~2, p.~166]{Ahl} to \(F_z\) at the radii \(r/2,w_t,\sigma\) and let \(\sigma\uparrow1\). This gives
\begin{equation}\label{eq:circles}
 \log|f(tz)|=\log|F_z(w_t)|\le -H\,\frac{\log(1/w_t)}{\log(2/r)} .
\end{equation}
By \eqref{eq:wt},
\[
 -\log w_t\ge\log(1/(b_*t)),\qquad
 -\log w_t\ge 1-w_t=(1-t)^{b_*}.
\]
Taking the supremum in \eqref{eq:circles} over \(tz\in\Omega(tD)\) proves \eqref{three}.
\end{proof}

\begin{lemma}\label{lem:polyradius}
If \(\lambda=0\), there are constants \(B,c_D>0\) such that \(D_j\ge c_D(j+2)^{-B}\) for every \(j\).
\end{lemma}
\begin{proof}
We first compare the radii at three indices. Fix large integers \(m<j<\ell\le(1+c/(2L))m\).
For \(m\le p\le\ell\), the inequalities \(D_p\le D_{i+1}\le\widehat D_{i+1}\) from \eqref{eq:radius-bounds} for \(i<p\) and the estimate \eqref{rec:a} yield
\begin{subequations}
\begin{gather}
 U_p-e^{L(p-m)}U_m=\sum_{i=m}^{p-1}e^{L(p-i-1)}E_i,\label{eq:unstable:a}\\*
 \begin{aligned}\|U_p-e^{L(p-m)}U_m\|_{D_p} &\le C_L K^{-3/4}e^{L(p-m-1)-cm} \sum_{i=m}^{p-1}e^{-(L+c)(i-m)}\\ &\le C e^{L(\ell-m)-cm}\le C e^{-cm/2}.\end{aligned}\label{eq:unstable:b}
\end{gather}
\end{subequations}
In particular, \eqref{eq:unstable:b} gives
\begin{equation}\label{eq:small-radius}
 e^{L(\ell-m)}\|U_m\|_{D_\ell}
 \le \|U_\ell\|_{D_\ell}+Ce^{-cm/2}\le\delta+Ce^{-cm/2}\le1 .
\end{equation}
If \(D_j<\widehat D_j=(1-\rho_{j-1})D_{j-1}\), maximality in \eqref{eq:max-radius} gives \(\|U_j\|_{D_j}=\delta\). Hence
\begin{equation}\label{eq:large-radius}
 e^{L(j-m)}\|U_m\|_{D_j}
 \ge\|U_j\|_{D_j}-Ce^{-cm/2}
 =\delta-Ce^{-cm/2}\ge\delta/2 .
\end{equation}
In view of \eqref{eq:small-radius}, apply \eqref{three} of Lemma~\ref{interp} to \(U_m\), with \(D=D_m\),
\(r:=D_\ell/D_m,\ t:=D_j/D_m,\ H:=L(\ell-m)\).
Using the first term in the maximum and \eqref{eq:large-radius},
\begin{equation}\label{eq:log-convex}
 L(\ell-m)\frac{d_j-d_m-\log b_*}{d_\ell-d_m+\log 2}
 \le-\log\|U_m\|_{D_j}
 \le L(j-m)+\log(2/\delta).
\end{equation}
By \eqref{eq:radius-bounds}, \(0\le d_\ell-d_m\le(\ell-m)\log(1/c_*)\). Hence \eqref{eq:log-convex} implies
\begin{align*}
 d_j-d_m-\frac{j-m}{\ell-m}(d_\ell-d_m)
 &\le\log b_*+\frac{j-m}{\ell-m}\log 2
   +\frac{\log(2/\delta)}L\frac{d_\ell-d_m+\log 2}{\ell-m}\\
 &\le\log(2b_*)+\frac{\log(2/\delta)}L\log(2/c_*) .
\end{align*}
Denote the last bound by \(C_1\).
For general \(j\), let \(p\) be the largest index in \((m,j]\) with \(D_p<\widehat D_p\),
or \(m\) if there is no such index. Using \eqref{eq:trial-radii} for the remaining indices, we obtain
\[
\begin{gathered}
 d_j=d_p+\sum_{i=p}^{j-1}[-\log(1-\rho_i)] \le d_m+\frac{p-m}{\ell-m}(d_\ell-d_m)+C_1+2\sum_{i\ge m}\rho_i\\
 \le d_m+\frac{j-m}{\ell-m}(d_\ell-d_m)+C_1+ \frac{2K^{-1/4}e^{-cm}}{1-e^{-c}} .
\end{gathered}
\]
We have proved the chord estimate with a uniform constant,
\begin{equation}\label{chord}
 d_j\le d_m+\frac{j-m}{\ell-m}(d_\ell-d_m)+C .
\end{equation}

We now apply \eqref{chord} at a sequence of geometrically increasing indices to obtain the polynomial lower bound for \(D_j\). Choose \(1<a^2<1+c/(2L)\), \(a>1\), and set
\[
 n_i:=\lfloor a^i\rfloor,\qquad
 l_i:=n_{i+1}-n_i,\qquad
 s_i:=\frac{d_{n_{i+1}}-d_{n_i}}{l_i}.
\]
For large \(i\), \(l_i\asymp_a n_i\) and
\(n_{i+2}/n_i\to a^2<1+c/(2L)\). Thus
\eqref{chord} for \((m,j,\ell)=(n_i,n_{i+1},n_{i+2})\) gives
\begin{equation}\label{eq:slopes}
 \frac{l_i l_{i+1}}{l_i+l_{i+1}}(s_i-s_{i+1}) =l_i s_i-\frac{l_i}{l_i+l_{i+1}}(l_i s_i+l_{i+1}s_{i+1}) \le C,\quad s_i-s_{i+1}\le C(l_i^{-1}+l_{i+1}^{-1})\le C_a/n_i .
\end{equation}
The hypothesis \(\lambda=0\) in \eqref{eq:axial-rate} and monotonicity imply
\(0\le s_i\le d_{n_{i+1}}/l_i=o(1)\). Consequently, by \eqref{eq:slopes},
\[
 s_i=\lim_{N\to\infty}\sum_{h=i}^{N-1}(s_h-s_{h+1})
 \le C_a\sum_{h\ge i}n_h^{-1}
 \le 2C_a\frac{a^{-i}}{1-a^{-1}}\le C'_a/n_i .
\]
Each increment \(l_i s_i\) is bounded. For \(n_i\le j<n_{i+1}\)
and fixed large \(i_0\le i\),
\[
 d_j\le d_{n_{i+1}}
 =d_{n_{i_0}}+\sum_{h=i_0}^i l_hs_h
 \le C_a(1+i)\le C'_a\log(j+2).
\]
In particular, for some \(B>0\), \(c_D>0\),
\begin{equation}\label{slope}
 s_i\le C'_a/n_i,\qquad d_j=O(\log(j+2)),\qquad
 D_j=D_0e^{-d_j}\ge c_D(j+2)^{-B}.
\end{equation}
This proves the lemma.
\end{proof}

To prove the first alternative in Proposition~\ref{dich}, suppose to the contrary that \(d_j\) is unbounded. Since \(\sum_{m\ge1}m^{-2}<\infty\),
there are arbitrarily large \(m\) with \(d_{m+1}-d_m>m^{-2}\).
For these \(m\) we have \(-\log(1-\rho_m)\le2\rho_m<m^{-2}\),
so \(D_{m+1}<\widehat D_{m+1}\). By maximality in \eqref{eq:max-radius} and \eqref{rec:a}, we obtain
\begin{equation}\label{mark}
 \|U_m\|_{D_{m+1}}
 \ge e^{-L}\bigl(\|U_{m+1}\|_{D_{m+1}}-\|E_m\|_{\widehat D_{m+1}}\bigr)
 \ge e^{-L}(\delta-C_L\xi_m)\ge e^{-L}\delta/2 .
\end{equation}
Let \(b_*\) be the integer in Lemma~\ref{interp} and set \(\ell:=m^{2b_*+2}\). By \eqref{eq:unstable:a}, iterating the equation for \(U\) from \(m\) to \(\ell\) multiplies the first error \(E_m\) by \(e^{L(\ell-m-1)}\). To avoid this growth, we prescribe \(U_\ell\) at the final time and solve for \(U\) backwards, keeping the initial values of \(a_m\) and \(V_m\) fixed.

\begin{lemma}\label{twoends}
For the indices \(m\) chosen above, set \(D':=(1-m^{-3})D_m\). There exists a holomorphic function \(f\) on \(\Omega(D')\) that
satisfies
\begin{equation}\label{eq:two-ends}
 \|f-U_m\|_{D'}=o(1),\qquad \|f\|_{D_\ell/2}\le C e^{-L(\ell-m)/2}.
\end{equation}
\end{lemma}
\begin{proof}
\textbf{Step 1. Write the equations with data at both endpoints.}
Recall that \(W_p=(a_p,U_p,V_p)\), and let \(Z_p\) denote the solution
on the interval starting at \(\tau_p\). By \eqref{map} and the definition of \(B_p\) preceding Lemma~\ref{lem:axial-error}, on \(\Omega(D_\ell)\) the
actual sequence satisfies, for \(m\le p<\ell\),
\begin{subequations}\label{triangular}
\begin{gather}
 W_{p+1}=\operatorname{diag}(I,e^L,\mathcal A)W_p+F_p(W_p,Z_p),\\*
 Z_p=\mathcal S_p(W_p,Z_p),\\*
 F_p(W,Z):=(0,0,H_0(W))+B_p(W,Z).\label{triangular:c}
\end{gather}
\end{subequations}
We prescribe \(a_m,V_m\) as initial data and
\(U_\ell\) as the terminal datum.

Given \((W,Z)\), set \(G_p:=F_p(W_p,Z_p)\) for \(m\le p<\ell\) and denote its components in the order of Proposition~\ref{clock} by \((G_p)_a,(G_p)_U,(G_p)_V\).
With initial data \((a_{\mathrm{in}},V_{\mathrm{in}})\) and terminal
datum \(\upsilon\) prescribed for \(U_\ell\), define the new sequence by
\begin{subequations}\label{iter}
\begin{gather}
 \widehat a_p:=a_{\mathrm{in}}+\sum_{s=m}^{p-1}(G_s)_a,\label{iter:a}\\*
 \widehat V_p:=\mathcal A^{p-m}V_{\mathrm{in}}+ \sum_{s=m}^{p-1}\mathcal A^{p-1-s}(G_s)_V,\label{iter:b}\\*
 \widehat U_p:=e^{-L(\ell-p)}\upsilon- \sum_{s=p}^{\ell-1}e^{-L(s-p+1)}(G_s)_U,\label{iter:c}\\*
 \widehat Z_p:=\mathcal S_p(\widehat W_p,Z_p)\qquad (p<\ell).\label{iter:d}
\end{gather}
\end{subequations}
Empty sums are zero. In particular
\(\widehat a_m=a_{\mathrm{in}}\), \(\widehat V_m=V_{\mathrm{in}}\),
\(\widehat U_\ell=\upsilon\). Subtracting consecutive expressions
for \(m\le p<\ell\) gives
\[
\begin{gathered}
 \widehat a_{p+1}-\widehat a_p=(G_p)_a,\qquad \widehat V_{p+1}-\mathcal A\widehat V_p=(G_p)_V,\\
 \widehat U_{p+1}-e^L\widehat U_p =\sum_{s=p}^{\ell-1}e^{-L(s-p)}(G_s)_U -\sum_{s=p+1}^{\ell-1}e^{-L(s-p)}(G_s)_U=(G_p)_U .
\end{gathered}
\]
These recursions uniquely determine the output \(\widehat W\) with the
specified end data. Thus the actual sequence is a fixed point for
\((a_m,V_m,U_\ell)\) on every smaller domain. Indeed
\(D_\ell\le D_{p+1}\le\widehat D_{p+1}\) for \(p<\ell\).
Restriction commutes with \eqref{iter}, since the maps in
\eqref{triangular} use only axial derivatives at the point \(z\)
and solve \eqref{eq:section-evolution} there.

\smallskip\noindent\textbf{Step 2. Estimate differences of successive iterates.}
For \(\vartheta=0\) or \(L/2\) use \(w_p:=e^{\vartheta(\ell-p)}\).
Given two input sequences on \(\Omega(D)\), write \(\Delta\)
for differences, set \(Z_\ell:=0\), and define
\[
 X_\vartheta(D):=
 \max_{m\le p\le\ell} w_p
 \bigl(\|\Delta W_p\|_D+\|\Delta Z_p\|_{\Xang,D}\bigr) .
\]
The output difference is denoted by \(\widehat X_\vartheta\).
Assume that each input has unweighted norm at most \(\varepsilon\).
For \(q_m/(c_0h)\le\eta_L\) and \(h<D\) we claim
\begin{equation}\label{weighted}
 \widehat X_\vartheta(D-h)
 \le C_L\left[w_m\big(\|\Delta a_{\mathrm{in}}\|_D+
          \|\Delta V_{\mathrm{in}}\|_D\big)+\|\Delta \upsilon\|_D\right]
 +C_L(\varepsilon+q_m/h)X_\vartheta(D).
\end{equation}
Equations \eqref{iter:a}--\eqref{iter:c} give this bound for \(\widehat W\). To apply \eqref{iter:d}, we require the individual
outputs \(\widehat W_p\) to lie in the domain of \(\mathcal S_p\),
as verified below.

Write \(X:=X_\vartheta(D)\) and denote norms on \(D-h\) by primes.
The only appearance of \(H_0\) in \(G_s\) is in its \(V\)-component.
Using \eqref{loss:b} of Lemma~\ref{lem:axial-error} and \(\|DH_0\|\le C_L\varepsilon\) from \eqref{eq:DH}, we have
\begin{equation}\label{eq:weighted-error}
 w_s\bigl(\|(\Delta G_s)_a\|'+\|(\Delta G_s)_U\|'\bigr) \le C_L(q_s/h)X,\qquad w_s\|(\Delta G_s)_V\|'\le C_L(\varepsilon+q_s/h)X .
\end{equation}
For \(s\le p\) the ratio \(w_p/w_s=e^{-\vartheta(p-s)}\le1\).
Applying \eqref{eq:weighted-error} in \eqref{iter:a} and \eqref{iter:b} gives
\begin{subequations}\label{eq:weighted-stable}
\begin{gather}
 w_p\|\Delta\widehat a_p\|' \le w_m\|\Delta a_{\mathrm{in}}\|_D +\frac{C_LX}{h}\sum_{s=m}^{p-1}e^{-\vartheta(p-s)}q_s \le w_m\|\Delta a_{\mathrm{in}}\|_D +\frac{C_L q_m}{h(1-e^{-L/2})}X,\\*
 \begin{gathered} w_p\|\Delta\widehat V_p\|' \le w_m(e^{-\vartheta}\|\mathcal A\|)^{p-m} \|\Delta V_{\mathrm{in}}\|_D +C_L e^{-\vartheta}(\varepsilon+q_m/h)X \sum_{s=m}^{p-1}(e^{-\vartheta}\|\mathcal A\|)^{p-1-s}\\ \le w_m\|\Delta V_{\mathrm{in}}\|_D+ \frac{C_L(\varepsilon+q_m/h)X}{1-e^{-\vartheta}\|\mathcal A\|}.\end{gathered}
\end{gather}
\end{subequations}
In the backward sum \(s\ge p\), so
\(e^{-L(s-p+1)}w_p/w_s=e^{-L}e^{-(L-\vartheta)(s-p)}\).
Since \(L-\vartheta\ge L/2\), this gives
\begin{equation}\label{eq:weighted-U}
 w_p\|\Delta\widehat U_p\|' \le e^{-(L-\vartheta)(\ell-p)}\|\Delta\upsilon\|_D+ C_L e^{-L}X\sum_{s=p}^{\ell-1}e^{-(L-\vartheta)(s-p)}\frac{q_s}{h} \le\|\Delta\upsilon\|_D+ \frac{C_L e^{-L}q_m}{h(1-e^{-L/2})}X .
\end{equation}
Finally \eqref{loss:c} uses the new initial data only on the smaller
domain. The axial differentiations fall on the old \(Z_p\), so
\begin{equation}\label{eq:weighted-Z}
 w_p\|\Delta\widehat Z_p\|_{\Xang,D-h}
 \le C_L\left(w_p\|\Delta\widehat W_p\|'+
           (q_p/h)w_p\|\Delta Z_p\|_{\Xang,D}\right)
 \le C_L\left(w_p\|\Delta\widehat W_p\|'+(q_m/h)X\right).
\end{equation}
The estimates \eqref{eq:weighted-stable}, \eqref{eq:weighted-U} and \eqref{eq:weighted-Z} prove \eqref{weighted} with one loss \(h\) and constants
independent of \(\ell-m\).

\smallskip\noindent\textbf{Step 3. Construct the approximation on the larger domain.}
Take \(h:=q_m^{1/2}\) and \(N:=\lceil3(1+L)(\ell-m)\rceil\).
The polynomial estimate \eqref{slope} of Lemma~\ref{lem:polyradius} implies
\begin{equation}\label{eq:iteration-margin}
 \frac{Nh}{\min\{m^{-3}D_m,D_\ell/2\}}
 \le C_L\ell e^{-Lm/4}
 \bigl(m^3(m+2)^B+(\ell+2)^B\bigr)=o(1).
\end{equation}
Here \(\ell=m^{2b_*+2}\), and \(q_m/h=q_m^{1/2}\to0\). Enlarge
\(C_L\) to work in \eqref{weighted} and in its estimate for
\(\widehat W\) alone. Our smallness choices in the induction can
be made in the order
\[
 C_L\varepsilon\le1/4,\qquad C_L\delta_2\le\varepsilon/4,
 \qquad C_L q_m/h\le1/4
\]
with only the last condition requiring \(m\) large.

Start with \(W^{(0)}=Z^{(0)}=0\) on \(\Omega(D_m)\). Perform
\(N\) iterations with the data \((a_m,V_m,0)\), retaining radius
\(D_m-ih\) after iteration \(i\). Let \(Y_i\) be the unweighted
norm at this radius. The zero sequence with all end data zero is a
fixed point. If \(Y_{i-1}\le\varepsilon\), comparison with this
fixed point using \eqref{iter:a}--\eqref{iter:c} gives
\[
 \max_p\|W_p^{(i)}\|_{D_m-ih}
 \le C_L(\|a_m\|_{D_m}+\|V_m\|_{D_m})+\tfrac12Y_{i-1}
 \le C_L\delta_2+\tfrac12\varepsilon\le3\varepsilon/4 .
\]
The maps \(\mathcal S_p\) are therefore defined. Estimate
\eqref{weighted} at \(\vartheta=0\) gives
\(Y_i\le C_L\delta_2+Y_{i-1}/2\le3\varepsilon/4\).
This inductively constructs holomorphic iterates. With terminal
datum zero, we have \((G_s)_U=(B_s(W_s,Z_s))_U\) by \eqref{triangular:c}, so only this term enters the sum in \eqref{iter:c}. Thus \eqref{loss:b} gives
\begin{equation}\label{eq:approx}
\begin{aligned}
 \|U_m^{(N)}\|_{D'}
 &\le\sum_{s=m}^{\ell-1}e^{-L(s-m+1)}
       \|B_s(W_s^{(N-1)},Z_s^{(N-1)})\|_{D_m-Nh}\\
 &\le C_L\varepsilon\sum_{s=m}^{\ell-1}e^{-L(s-m+1)}q_s/h
 \le\frac{C_L\varepsilon e^{-L}}{1-e^{-3L/2}}\frac{q_m}{h}=o(1).
\end{aligned}
\end{equation}
Here \eqref{eq:iteration-margin} gives \(D'\le D_m-Nh\).

\smallskip\noindent\textbf{Step 4. Estimate the approximation on the smaller domain.}
Compare the same iterates to the actual sequence on
\(\Omega(D_\ell-ih)\) at iteration \(i\). By \eqref{eq:continuation} and \eqref{eq:radius-bounds}, the actual sequence has unweighted
norm at most \(\delta_{\mathrm{in}}+\varepsilon/2\le\varepsilon\).
The initial data agree and the only difference in the prescribed
data is \(U_\ell\), with weight \(w_\ell=1\).
For \(\vartheta=L/2\) denote these weighted differences by \(X^{(i)}\).
Applying \eqref{weighted} at each iteration gives
\begin{subequations}
\begin{gather}
 X^{(0)}\le \varepsilon e^{L(\ell-m)/2},\label{eq:iterate-error:a}\\*
 X^{(i)}\le C_L\|U_\ell\|_{D_\ell}+\tfrac12 X^{(i-1)},\label{eq:iterate-error:b}\\*
 X^{(N)}\le 2C_L\delta+\varepsilon \exp\bigl(L(\ell-m)/2-N\log 2\bigr)\le C'_L .\label{eq:iterate-error:c}
\end{gather}
\end{subequations}
Starting from \eqref{eq:iterate-error:a}, we iterate \eqref{eq:iterate-error:b} and use \(\|U_\ell\|_{D_\ell}\le\delta\) to obtain \eqref{eq:iterate-error:c}. The exponent is nonpositive because \(3(1+L)\log 2>L/2\).
Define \(f:=U_m-U_m^{(N)}\) on \(\Omega(D')\). By \eqref{eq:approx}, we have \(\|f-U_m\|_{D'}=o(1)\). Since \(D_\ell-Nh\ge D_\ell/2\) by \eqref{eq:iteration-margin}, it follows from \eqref{eq:iterate-error:c} that
\[
 \|f\|_{D_\ell/2}\le w_m^{-1}X^{(N)}
       \le C'_L e^{-L(\ell-m)/2}.
\]
Thus we prove both estimates in \eqref{eq:two-ends}.
\end{proof}

\begin{proof}[Proof of Proposition~\ref{dich} when \(\lambda=0\)]
By \eqref{eq:max-radius} and \eqref{eq:two-ends} of Lemma~\ref{twoends}, \(\|f\|_{D'}\le\delta+o(1)\le1\).
Using the bound on the smaller domain in \eqref{eq:two-ends}, we apply \eqref{three} of Lemma~\ref{interp} to \(f\) with
\[
 r:=\frac{D_\ell}{2D'},\qquad t:=\frac{D_{m+1}}{D'},\qquad
 H:=L(\ell-m)/2-\log C'_L\ge L(\ell-m)/4 .
\]
Indeed \(0<r<t\), and for large \(m\) the choice
\(d_{m+1}-d_m>m^{-2}\) and \eqref{slope} give
\begin{subequations}
\begin{gather}
 1-t\ge\frac{1-m^{-3}-e^{-m^{-2}}}{1-m^{-3}} \ge\frac{m^{-2}-m^{-3}-m^{-4}/2}{1-m^{-3}}\ge\frac1{2m^2},\label{eq:gap:a}\\*
 \log(2/r)=\log(4D'/D_\ell) \le\log4+d_\ell-d_m\le C\log\ell .\label{eq:gap:b}
\end{gather}
\end{subequations}
The second term in the maximum in \eqref{three} together with \eqref{eq:gap:a} and \eqref{eq:gap:b} implies
\[
 \|U_m\|_{D_{m+1}}\le
 \|U_m-f\|_{D'}+\|f\|_{D_{m+1}}
 \le o(1)+\exp\!\left(-c_3\frac{(\ell-m)m^{-2b_*}}{\log\ell}\right)
 \longrightarrow0 .
\]
In fact \((\ell-m)m^{-2b_*}/\log\ell\sim
m^2/((2b_*+2)\log m)\to\infty\). This contradicts \eqref{mark}.
Thus \(\sup_j d_j<\infty\) and
\(D_\infty:=\lim_jD_j=D_0e^{-\sup_j d_j}>0\). This gives the first alternative and finishes the proof of Proposition~\ref{dich}.
\end{proof}

\section{The arrival time and its gradient under exponential decay}\label{polysec}
In this section, we assume \eqref{fast} and study the two alternatives in Proposition~\ref{dich}.
We describe the singular set in Proposition~\ref{prop:sheet} when the axial radii are bounded below. When the radii tend to zero, we derive the expansion of the arrival time in Proposition~\ref{prop:arrival} and the gradient estimate in Proposition~\ref{prop:power}.

Recall that \(D_j\) is the axial radius at time \(-q_j^2\), where \(q_j=e^{-(\tau_0+Lj)/2}\).
As in the introduction, we fix a sufficiently small \(r_0>0\) and write
\[
 \Phi(z)=\max_{|x|\le r_0}u(x,z)
\]
for the maximal arrival time on the transverse disk at height \(z\).

\subsection{The singular set as a real analytic graph}\label{tube}
In this subsection, we assume \(\inf_jD_j>0\). The centers \(b_j=P_1h(\cdot,z,-q_j^2)\) defined by \eqref{eq:section-data} are then defined on a common axial ball. In Proposition~\ref{prop:sheet} we show that their limit parametrizes the entire singular set near the origin. Rescaling about points of the limiting graph gives the normal expansion \eqref{normal}.

\begin{proposition}\label{prop:sheet}
Suppose \(D_\infty:=\inf_jD_j>0\). The centers \(b_j\) converge locally to a real analytic map \(b_\infty\). Near the origin, \(S\) coincides with the graph \(\Gamma:=\{(b_\infty(z),z)\}\) and \(u|_\Gamma=0\). For \(X\notin\Gamma\) let \(p\) be the nearest point of \(\Gamma\) and set \(q:=\sqrt{-u(X)}\). As \(X\) approaches \(\Gamma\),
\begin{equation}\label{normal}
 |X-p|=(\varrho+o(1))q,\qquad \nabla u(X)=-(X-p)/d+o(q).
\end{equation}
Every limit flow at the origin is a static plane or a shrinking round cylinder.
\end{proposition}
\begin{proof}
\textbf{Step 1. Prove convergence of the centers.}
We first estimate \(U_j\) on the fixed domain \(\Omega(D_\infty)\). Recall from the proof of Lemma~\ref{lem:radii} that \(E_j=U_{j+1}-e^LU_j\) is the error in the lifetime coordinate. Iterating \(U_j=e^{-L}(U_{j+1}-E_j)\) from \(j\) to \(N>j\) gives
\begin{equation}\label{eq:backward}
 U_j=e^{-L(N-j)}U_N-\sum_{p=j}^{N-1}e^{-L(p-j+1)}E_p .
\end{equation}
By \eqref{eq:max-radius}, the endpoint term has norm at most \(\delta e^{-L(N-j)}\).
Using \eqref{rec:a} and \eqref{eq:stable-sums:b} and letting \(N\to\infty\) in \eqref{eq:backward}, we obtain
\begin{subequations}
\begin{gather}
 U_j=-\sum_{p\ge j}e^{-L(p-j+1)}E_p,\\*
 \|U_j\|_{D_\infty} \le \frac{C_L e^{-L}K^{-3/4}}{1-e^{-(L+c)}}e^{-cj},\label{eq:infinite:b}\\*
 \|V_j\|_{D_\infty}\le\delta_2e^{-c'j}.\label{eq:infinite:c}
\end{gather}
\end{subequations}
By \eqref{motion}, \(b_\infty:=b_0+\sum_{p\ge0}(b_{p+1}-b_p)\)
is holomorphic on \(\Omega(D_\infty)\), real on its real slice, and
\begin{equation}\label{eq:center-tail}
 \|b_j-b_\infty\|_{D_\infty}
 \le C q_j e^{-c'j}\sum_{l=0}^\infty e^{-(L/2+c')l}
 =O(q_je^{-c'j})=o(q_j).
\end{equation}
Fix \(0<D<D_\infty\). By \eqref{eq:margin}, at each \(z\in\Omega(D)\) the polydisk of radius \(r:=c_0(D_\infty-D)/(2\sqrt k)\) in each coordinate lies in \(\Omega(D_\infty)\). Applying Cauchy's integral formula to the tail in \eqref{eq:center-tail}, for every multi-index \(\nu\) we have
\begin{equation}\label{eq:center-jets}
\|\partial_z^\nu(b_\infty-b_j)\|_D
 \le \nu!\,r^{-|\nu|}\sum_{p\ge j}
        \|b_{p+1}-b_p\|_{D_\infty}
 \le C_{\nu,D}q_j e^{-c'j}.
\end{equation}
Applying \eqref{eq:cauchy-radius} to \eqref{eq:infinite:b} and \eqref{eq:infinite:c} for \(U_j,V_j\) gives bounds \(C_{\nu,D}e^{-cj}\) and \(C_{\nu,D}e^{-c'j}\), respectively.
In particular
\[
 b_\infty(0)=\lim_j b_j(0)=0,\qquad
 Db_\infty(0)=\lim_j a_j(0)=0
\]
by \eqref{jets}. Write \(a_\infty:=Db_\infty\).
By \eqref{eq:initial-mean} and \eqref{eq:coordinate} in the proof of Proposition~\ref{clock}, the inverse coordinate map satisfies
\(g(a,0,0)=G_a\). Writing \(\|f\|_{C^{2,\alpha}_\omega,D}:=\sup_{z\in\Omega(D)}\|f(\cdot,z)\|_{C^{2,\alpha}(\Sph^d)}\) and using \eqref{eq:infinite:b}, \eqref{eq:infinite:c}, \eqref{eq:center-jets} and the bounded derivative of this map, we obtain
\begin{equation}\label{eq:limit-shape}
 \|g_j-G_{a_\infty}\|_{C^{2,\alpha}_\omega,D}
 \le C\bigl(\|a_j-a_\infty\|_D+\|U_j\|_D+\|V_j\|_D\bigr)
 \le C_D e^{-c'j}.
\end{equation}

\smallskip\noindent\textbf{Step 2. Identify the singular set.}
Denote the filled section in the transverse disk at real height \(z\)
and time \(-q_j^2\) by \(C_j(z)\). By \eqref{eq:transverse-support} and \eqref{eq:change:a},
\begin{equation}\label{eq:intersection}
 C_j(z)=\bigcap_{\omega\in\Sph^d}
 \{x:(x-b_j(z))\cdot\omega\le q_jg_j(\omega,z)\}.
\end{equation}
Using \eqref{eq:round-support} and \eqref{eq:limit-shape} in \eqref{eq:intersection}, we obtain
\begin{equation}\label{eq:sandwich}
 \overline B_{\varrho q_j/2}(b_j(z))\subseteq C_j(z)
 \subseteq\overline B_{2\varrho q_j}(b_j(z)).
\end{equation}
For each fixed \(z\), nesting gives \(b_l(z)\in C_l(z)\subset C_j(z)\) for \(l\ge j\). Letting \(l\to\infty\) shows \(b_\infty(z)\in C_j(z)\). Conversely, for \(x\in\bigcap_j C_j(z)\) \eqref{eq:sandwich} gives
\begin{equation}\label{eq:point}
 |x-b_\infty(z)|\le 2\varrho q_j+|b_j(z)-b_\infty(z)|\longrightarrow0.
\end{equation}
By \eqref{intro:arrival}, in the translated coordinates, membership in every \(K_{-q_j^2}\) is equivalent to \(u\ge0\). Thus by \eqref{eq:point}, restricting to the transverse disk and \(|z|<D\), we obtain
\begin{equation}\label{eq:sheet-zero}
 K_0=\bigcap_{j\ge0}K_{-q_j^2}
 =\Gamma:=\{(b_\infty(z),z):|z|<D\}.
\end{equation}
By \eqref{eq:sheet-zero}, the set \(\{u>0\}\) is open and is contained locally in \(\Gamma\),
which has empty interior. Thus \(u\le0\) in this neighborhood and
\(u=0\) on \(\Gamma\). Every point of the graph is a local maximum,
so \(\Gamma\subseteq S\). Conversely, shrink the neighborhood so that
\(u>-q_0^2\). For \(X\) off the graph the value \(u(X)\) belongs to
some \([-q_j^2,-q_{j+1}^2]\). Proposition~\ref{step} provides a smooth
family of boundaries on this interval over \(|z|<D\), so by \eqref{eq:velocity},
\(|\nabla u(X)|=1/H(X,u(X))>0\). We have proved \(S=\Gamma\)
locally, with \(\Gamma\) real analytic.

\smallskip\noindent\textbf{Step 3. Classify the limits at points of \(\Gamma\).}
To prove \eqref{normal}, we first identify the limits of rescalings centered at moving points of \(\Gamma\).
Take \(p_i:=(b_\infty(z_i),z_i)\to p:=(b_\infty(z_*),z_*)\)
in a smaller graph patch, and let \(j:=j(i)\to\infty\).
By \eqref{eq:change:a}, after rescaling about \(p_i\) by \(q_j^{-1}\) at time \(-q_j^2\), the support function at
rescaled height \(y\) is
\begin{equation}\label{eq:shift-center}
 \frac{b_j(z_i+q_j y)-b_\infty(z_i)}{q_j}\cdot\omega
             +g_j(\omega,z_i+q_j y).
\end{equation}
Putting \(a_*:=Db_\infty(z_*)\), we obtain from Taylor's formula, \eqref{eq:center-tail} and
\eqref{eq:shift-center}, uniformly on each ball \(|y|\le A\),
\begin{subequations}\label{eq:shift-limit}
\begin{gather}
 \left|\frac{b_j(z_i+q_j y)-b_\infty(z_i)}{q_j}-a_* y\right| \le C e^{-c'j}+|a_\infty(z_i)-a_*|\,|y|+Cq_j|y|^2=o(1),\\*
 \|g_j(\cdot,z_i+q_j y)-G_{a_*}\|_{C^{2,\alpha}_\omega} \le C\bigl(e^{-c'j}+|z_i-z_*|+q_j|y|\bigr)=o(1).
\end{gather}
\end{subequations}
By \eqref{eq:round-support}, \eqref{eq:limit-shape} and \eqref{eq:shift-limit}, the limiting support is \((a_* y)\cdot\omega+G_{a_*}(\omega)\).
The distance formula \eqref{eq:distance} identifies the corresponding
closed region as
\begin{equation}\label{eq:tilted}
 \{(x,y):(x-a_*y)^\top(I+a_*a_*^\top)^{-1}(x-a_*y)\le \varrho^2\}
 =\{Y:\dist(Y,L_{a_*})\le \varrho\},\qquad L_{a_*}=T_p\Gamma .
\end{equation}
The support inequalities give local convergence of the filled
regions. The parametrization in \eqref{eq:gauss-support} gives
convergence of their boundaries.

Now let \(\lambda_i\downarrow0\). Passing to a subsequence, we obtain a local Hausdorff limit of the spacetime tracks of \(K_s^{p_i,0,\lambda_i}\). By \cite[Proposition~4.3 and Corollary~4.6]{HK}, the boundary tracks converge to the boundary of the limiting track. By \cite[Corollary~4.9]{HK}, the limiting flow is smooth and convex until extinction. We claim that its slice at every \(s<0\) is the solid cylinder of radius \(\varrho\sqrt{-s}\) about \(T_p\Gamma\).
For each fixed positive integer \(A\), take \(j=j(i,A)\) with
\[
 A\lambda_i\le q_j\le e^{L/2}A\lambda_i,\qquad
 q_j/\lambda_i\longrightarrow b_A\in[A,e^{L/2}A]
\]
after passing to a further subsequence. The limit of \(K_s^{p_i,0,\lambda_i}\) is unchanged. To pass from this discrete sequence of slices to the given limit, put \(\mu_i:=q_j/\lambda_i\). By \eqref{eq:scaling:a},
\begin{equation}\label{eq:units}
 K_s^{p_i,0,\lambda_i}=\mu_i K_{s/\mu_i^2}^{p_i,0,q_j}.
\end{equation}
In the \(q_j\) units, after a fixed rotation taking \(T_p\Gamma\) to the coordinate axis, \eqref{eq:tilted} allows us to apply Proposition~\ref{round} with \(a=\varrho\) and \(T_*=-1+\varrho^2/(2d)=0\). In particular the limiting slices are regular for \(-1\le t<0\). For fixed \(-b_A^2<s<0\) we have \(s/\mu_i^2\to s/b_A^2\in(-1,0)\). Smooth convergence in \eqref{eq:limit-slices} on a compact time interval containing \(s/b_A^2\) together with \eqref{eq:units} identifies the slice in the \(\lambda_i\) units as
\begin{equation}\label{eq:graph-cylinder}
 \left\{Y:\dist(Y,T_p\Gamma)^2
       \le b_A^2\,2d\left(-\frac{s}{b_A^2}\right)\right\}
 =\{Y:\dist(Y,T_p\Gamma)^2\le-2ds\}.
\end{equation}
For any \(s<0\) choose \(A>\sqrt{-s}\). The preceding argument used only a further subsequence of the given convergent sequence, so \eqref{eq:graph-cylinder} holds for the original limit at every negative time. Applying \eqref{eq:round-limit} of Proposition~\ref{round} at time \(-1\), we obtain the axis at time zero and the empty set at every later time.

\smallskip\noindent\textbf{Step 4. Prove the asymptotics \eqref{normal}.}
For \(X=(x,z)\) off the graph and tending to a compact subpatch of
\(\Gamma\), let \(p\) be the nearest point in the graph. It is unique
in a sufficiently small tubular neighborhood and \(X-p\perp T_p\Gamma\).
Put \(q:=\sqrt{-u(X)}\), and choose \(j\) so that
\(q_{j+1}<q\le q_j\). By nesting, \(x\in C_j(z)\). Hence \eqref{eq:center-tail} and \eqref{eq:sandwich} give
\[
 |X-p|\le|x-b_\infty(z)|
 \le |x-b_j(z)|+|b_j(z)-b_\infty(z)|
 \le (2\varrho+o(1))q_j\le C_Lq .
\]
For any such sequence \(X_i\), pass to a subsequence with
\(p_i\to p_*\) and \(Y_i:=(X_i-p_i)/q_i'\to Y\), where
\(q_i':=\sqrt{-u(X_i)}\). Then \(Y\perp T_{p_*}\Gamma\).
The points \(Y_i\) lie on the rescaled boundaries at time \(-1\)
in the flows centered at \((p_i,0)\) with scales \(q_i'\).
By smooth convergence in \eqref{eq:limit-slices} and \eqref{eq:graph-cylinder} at \(s=-1\),
\begin{equation}\label{eq:unit-normal}
 |Y|=\dist(Y,T_{p_*}\Gamma)=\varrho,\qquad
 \nu(X_i,u(X_i))\to Y/\varrho,\qquad q_i'H(X_i,u(X_i))\to d/\varrho .
\end{equation}
Every convergent subsequence gives \eqref{eq:unit-normal}. In particular,
uniformly on smaller tubes,
\begin{equation}\label{eq:asymptotics}
 \nu(X,u(X))=\frac{X-p}{\varrho q}+o(1),\qquad \frac1{H(X,u(X))}=\frac{\varrho q}{d}+o(q).
\end{equation}
By \eqref{eq:unit-normal}, we have \(|X-p|=(\varrho+o(1))q\). Substituting \eqref{eq:asymptotics} into \eqref{eq:velocity} gives the gradient expansion in \eqref{normal}.
Consequently
\[
 \dist(X,S)+|u(X)|^{1/2}
 =(\varrho+1+o(1))q
 \le C|\nabla u(X)|,\qquad
 |\nabla u(X)|=(\varrho/d+o(1))q .
\]
Both sides of the inequality vanish on \(\Gamma\). For \(k=1\)
this proves \eqref{eq:arc-gradient}.

\smallskip\noindent\textbf{Step 5. Classify the limits at points off \(\Gamma\).}
Finally consider scales \(\lambda_i\to0\) at
\((X_i,u(X_i))\) off the graph. If \(\lambda_i/q_i'\to0\),
the graph estimate \eqref{eq:plane-zoom} from the proof of Proposition~\ref{exit}, with \(a_i=\lambda_i/q_i'\), gives a static plane by smooth convergence at time \(-1\).
If \(\lambda_i\gtrsim q_i'\),
by \eqref{eq:scaling:a} the change from center \((p_i,0)\) in the \(\lambda_i\) units is
\[
 \left(\frac{X_i-p_i}{\lambda_i},
          -\frac{(q_i')^2}{\lambda_i^2}\right)=O(1)
\]
by \eqref{normal}. Pass to a subsequence such that \(q_i'/\lambda_i\to a\) and \((X_i-p_i)/\lambda_i\to V\). Then \(V\perp T_{p_*}\Gamma\) and \(|V|=\varrho a\). Since
\[
 K_s^{X_i,u(X_i),\lambda_i}
 =K_{s-(q_i'/\lambda_i)^2}^{p_i,0,\lambda_i}
      -(X_i-p_i)/\lambda_i ,
\]
the limit is the shrinking cylinder with axis \(T_{p_*}\Gamma-V\) and extinction time \(a^2\). The identity \(\dist(0,T_{p_*}\Gamma-V)^2=|V|^2=2da^2\) confirms that the origin lies on the boundary of the limiting region at time zero.
This completes the proof.
\end{proof}

\subsection{The leading polynomial and the gradient of the arrival time}
In this subsection, we assume \(D_j\to0\). We first show in Proposition~\ref{prop:arrival} that the polynomial \(P\) in the expansion of the extinction time is also the leading term of the maximal arrival time \(\Phi\). We then identify the axial linear term of the recentered graph in Proposition~\ref{lem:linear-mode} and use it to bound \(|\nabla u|\) from below in Proposition~\ref{prop:power}.
Recall from \eqref{degree} that \(D_j\asymp q_j^{2/m_*}\) and that, for \(|z|\le c_1D_j\),
\[
 q_j^2U_j(z)=P(z)+O(q_j^2D_j^{\eta_0}),\qquad
 b_j(z)=\beta(z)+O(q_jD_j^{\eta_0}).
\]
Here \(P\) is homogeneous of degree \(m_*\ge3\) and \(\beta\) is a vector polynomial of degree at most \(\lfloor m_*/2\rfloor\).

\begin{proposition}\label{prop:arrival}
Suppose \(D_j\to0\) and let \(m_*,P,\beta\) be as in Proposition~\ref{dich}. Then
\begin{subequations}
\begin{gather}
 u(x,z)=P(z)-\frac{|x-\beta(z)|^2}{2d} +o\bigl(|z|^{m_*}+|x-\beta(z)|^2\bigr),\label{physical:a}\\*
 \Phi(z)=P(z)+o(|z|^{m_*}).\label{physical:b}
\end{gather}
\end{subequations}
Neither exponent in \eqref{poly:b} can be decreased in a neighborhood of the origin.
\end{proposition}
\begin{proof}
\textbf{Step 1. Choose the scale of comparison.}
By \eqref{degree:a}, we can fix constants
\(c_D,C_D>0\) such that
\[
 c_D q_j^{2/m_*}\le D_j\le C_D q_j^{2/m_*},\qquad
 P_0:=\max_{|v|=1}|P(v)|.
\]
For a sequence \(X_i=(x_i,z_i)\to0\), \(X_i\ne0\), choose the last
index \(j=j(i)\) for which \(q_j^2\ge K_1 A_i\), where
\begin{equation}\label{choose}
 A_i:=|z_i|^{m_*}+|x_i-\beta(z_i)|^2,\qquad
 K_1 A_i\le q_j^2\le e^L K_1 A_i .
\end{equation}
Indeed, \(A_i>0\), \(A_i\to0\) and \(q_{j+1}^2=e^{-L}q_j^2\).
Take \(K_1\) fixed so large that
\begin{equation}\label{eq:large-K}
 c_D^{-1}K_1^{-1/m_*}\le c_1/2,\qquad
 P_0/K_1\le1/4,\qquad K_1^{-1/2}<\varrho/2 .
\end{equation}
Writing \(q:=q_j\), \(D:=D_j\), \(\zeta:=q/D\), we obtain from \eqref{degree:a}, \eqref{choose} and \eqref{eq:large-K}
\begin{equation}\label{eq:relative-scale}
 |z_i|\le K_1^{-1/m_*}q^{2/m_*}\le c_1D/2,\qquad
 \zeta\asymp D^{m_*/2-1}=o(D^{\eta_0}).
\end{equation}
Set
\[
 B_i:=\frac{x_i-b_j(z_i)}q,\qquad
 t_i:=u(X_i),\qquad T_i:=\frac{t_i}{q^2},\qquad U_i^*:=U_j(z_i).
\]
By \eqref{degree:b}, \eqref{choose} and the homogeneity of \(P\),
\begin{subequations}\label{eq:offset}
\begin{gather}
 |B_i|\le q^{-1}|x_i-\beta(z_i)|+CD^{\eta_0} \le K_1^{-1/2}+CD^{\eta_0},\label{eq:offset:a}\\*
 |U_i^*|\le q^{-2}P_0|z_i|^{m_*}+CD^{\eta_0} \le P_0/K_1+CD^{\eta_0}.\label{eq:offset:b}
\end{gather}
\end{subequations}
Pass to a subsequence with \(B_i\to B\), \(U_i^*\to U_*\). By \eqref{eq:large-K} and \eqref{eq:offset},
\(|B|<\varrho\sqrt{1+U_*}\).

\smallskip\noindent\textbf{Step 2. Prove the expansion \eqref{physical:a}.}
In units of \(q\) about \((b_j(z_i),z_i)\), write \(\hat x:=(x-b_j(z_i))/q\) and \(\hat y:=(z-z_i)/q\). At rescaled time \(-1\) the filled section at height \(\hat y\) is
\[
 \widehat C_i(\hat y):=q^{-1}\bigl(C(z_i+q\hat y,-q^2)-b_j(z_i)\bigr).
\]
By \eqref{eq:section-data} and \eqref{eq:change:a}, its support function in the direction \(\xi\in\Sph^d\) is
\begin{equation}\label{eq:section-shift}
 \widehat h_i(\xi,\hat y)
 :=\frac{h(\xi,z_i+q\hat y,-q^2)-b_j(z_i)\cdot\xi}{q}
 =\int_0^1(a_j(z_i+\lambda q\hat y)\hat y)\cdot\xi\dd\lambda
       +g_j(\xi,z_i+q\hat y).
\end{equation}
For bounded \(\hat y\), the segment in this integral lies in
\(|z|\le3c_1D/4\) for all large \(i\). On this ball the scaled derivative bounds in \eqref{degree:a} and \eqref{degree:b} give
\[
 D\|D_z U_j\|_\infty\le C(q^{-2}D^{m_*}+D^{\eta_0})\le C,\qquad
 |U_j(z_i+q\hat y)-U_i^*|\le C\zeta|\hat y|.
\]
Let \(g(a,U,V)\) denote the inverse coordinate for the support in
Proposition~\ref{clock}. By \eqref{eq:initial-mean} and \eqref{eq:coordinate}, \(g(0,U,0)=\varrho\sqrt{1+U}\). Substituting into \eqref{eq:section-shift} and using \eqref{degree:b}, we obtain
\begin{equation}\label{eq:support-limit}
 \|\widehat h_i(\cdot,\hat y)-\varrho\sqrt{1+U_i^*}\|_{C^{2,\alpha}} \le C\bigl(D^{\eta_0} |\hat y|+D^{\eta_0}+\zeta|\hat y|\bigr)\to0 .
\end{equation}
We check the two convergence assumptions of Proposition~\ref{round}. Write \(a:=\varrho\sqrt{1+U_*}\). For fixed \(A\), put \(\epsilon_i:=\sup_{|\hat y|\le A}\|\widehat h_i(\cdot,\hat y)-a\|_\infty\). By \eqref{eq:support-limit}, \(\epsilon_i\to0\). Intersecting the supporting half-spaces gives
\begin{equation}\label{eq:trapping}
 \overline B_{a-\epsilon_i}\subset\widehat C_i(\hat y)
       \subset\overline B_{a+\epsilon_i}\qquad (|\hat y|\le A).
\end{equation}
By \eqref{eq:trapping}, every boundary point of the section lies in the intervening annulus. Conversely each ray from the origin meets the boundary at distance at most \(\epsilon_i\) from the corresponding point of \(\partial B_a\). Since the sections vary smoothly and are separated from the boundary of the transverse disk, these are precisely the boundary points of the region in the interior of the slab. Letting \(i\to\infty\) and then increasing \(A\) gives local convergence of the regions and their boundaries. Moreover, by \eqref{eq:offset},
\[
 |B|\le K_1^{-1/2}<\varrho/2<\varrho\sqrt{3/4}\le a.
\]
Thus at time \(-1\) the limiting point lies strictly inside the solid cylinder, even when \(B=0\).
The arrival time formula \eqref{roundtime} of Proposition~\ref{round} yields
\begin{subequations}
\begin{gather}
 T_i\longrightarrow -1+\frac{\varrho^2(1+U_*)}{2d}-\frac{|B|^2}{2d} =U_*-\frac{|B|^2}{2d},\\*
 t_i=q^2U_i^*-\frac{|x_i-b_j(z_i)|^2}{2d}+o(q^2).\label{eq:arrival-limit:b}
\end{gather}
\end{subequations}
We now estimate the two leading terms in \eqref{eq:arrival-limit:b}. By \eqref{degree:b}, we have
\begin{subequations}
\begin{gather}
 |q^2U_i^*-P(z_i)|\le Cq^2D^{\eta_0},\label{eq:arrival-error:a}\\*
 \bigl||x_i-b_j(z_i)|^2-|x_i-\beta(z_i)|^2\bigr| \le |b_j(z_i)-\beta(z_i)|\bigl(q|B_i|+|x_i-\beta(z_i)|\bigr) \le Cq^2D^{\eta_0} .\label{eq:arrival-error:b}
\end{gather}
\end{subequations}
Since \(q^2\asymp A_i\) by \eqref{choose}, \eqref{eq:arrival-limit:b}, \eqref{eq:arrival-error:a} and \eqref{eq:arrival-error:b} show that the error divided by \(A_i\) tends to zero
on a further subsequence of every subsequence. This proves \eqref{physical:a}.

\smallskip\noindent\textbf{Step 3. Maximize over each transverse disk.}
Choose \(r_0>0\) so small that \eqref{Hess} gives
\(u(x,0)\le-|x|^2/(4d)\) for \(|x|\le r_0\).
Let \(x_z\) be any maximizer on this disk at height \(z\).
If \(z_l\to0\) and \(x_{z_l}\to x_*\), continuity gives
\[
 -|x_*|^2/(4d)\ge u(x_*,0)
 =\lim_l u(x_{z_l},z_l)\ge\lim_l u(0,z_l)=0 .
\]
Thus \(x_z\to0\) uniformly over the choices of maximizer.
Also \(\beta(z)\to0\). For any \(0<\varepsilon<1/(4d)\), the expansion of \(u\) in \eqref{physical:a} gives, for all sufficiently small \(|z|\),
\[
 P(z)-\varepsilon|z|^{m_*}
 \le u(\beta(z),z)\le\Phi(z)=u(x_z,z)
 \le P(z)+\varepsilon|z|^{m_*}
       -\bigl((2d)^{-1}-\varepsilon\bigr)|x_z-\beta(z)|^2 .
\]
In particular \(|\Phi(z)-P(z)|\le\varepsilon|z|^{m_*}\) and
\(|x_z-\beta(z)|^2\le 8d\varepsilon|z|^{m_*}\). This proves \eqref{physical:b}.

\smallskip\noindent\textbf{Step 4. Prove sharpness of the exponents.}
To prove sharpness in \eqref{poly:b}, we construct points \(X_r\) with \(|X_r|\ge c r\), \(|u(X_r)|\ge c r^{m_*}\) and \(|\nabla u(X_r)|\le C r^{m_*-1}\).
Choose \(|v|=1\) with \(P(v)\ne0\) and \(0<\delta<1/2\) such that
\[
 E_v:=\overline B_\delta(v),\qquad m_{E_v}:=\min_{E_v} |P|>0 .
\]
By \eqref{physical:b} and the homogeneity of \(P\), we have
\begin{equation}\label{eq:uniform}
 \epsilon_r:=\sup_{w\in {E_v}}|r^{-m_*}\Phi(rw)-P(w)|
 \le (1+\delta)^{m_*}\!
 \sup_{0<|z|\le(1+\delta)r}\frac{|\Phi(z)-P(z)|}{|z|^{m_*}}\to0 .
\end{equation}
Fix \(A>0\) with \(A\delta^2>\max_{E_v} P-\min_{E_v} P+1\).
Let \((x_r,z_r)\) maximize
\begin{equation}\label{eq:penalty}
 F_r(x,z):=u(x,z)-Ar^{m_*-2}|z-rv|^2
 \quad\text{on }\overline B_{r_0}^{\,d+1}\times rE_v .
\end{equation}
For \(w\in\partial {E_v}\) and \(|x|\le r_0\) \eqref{eq:uniform} and \eqref{eq:penalty} give
\[
 r^{-m_*}F_r(x,rw) \le P(w)+\epsilon_r-A\delta^2 < P(v)-1+\epsilon_r <P(v)-\epsilon_r\le r^{-m_*}\Phi(rv) =r^{-m_*}\max_{|x'|\le r_0}F_r(x',rv)
\]
when \(2\epsilon_r<1\). Hence \(z_r\in r\operatorname{int}{E_v}\).
Since \(u(x_r,z_r)=\Phi(z_r)\), we also have \(|x_r|<r_0\).
By \eqref{eq:uniform}, \eqref{eq:penalty} and \(\nabla F_r(x_r,z_r)=0\), we obtain
\begin{subequations}
\begin{gather}
 \nabla u(X_r)=(0,2Ar^{m_*-2}(z_r-rv)),\qquad X_r:=(x_r,z_r),\\*
 |\nabla u(X_r)|\le 2A\delta r^{m_*-1},\qquad |X_r|\ge |z_r|\ge (1-\delta)r,\label{eq:critical:b}\\*
 (m_{E_v}-\epsilon_r)r^{m_*}\le |u(X_r)|\le (\max_{E_v}|P|+\epsilon_r)r^{m_*} .\label{eq:critical:c}
\end{gather}
\end{subequations}
Thus by \eqref{eq:critical:b} and \eqref{eq:critical:c}, for \(0\le b<m_*-1\) and \(0\le\theta<1-1/m_*\),
\[
 \frac{|\nabla u(X_r)|}{|X_r|^b}\le C r^{m_*-1-b}\to0,\qquad
 \frac{|\nabla u(X_r)|}{|u(X_r)|^\theta}
       \le C r^{m_*-1-m_*\theta}\to0 .
\]
Thus neither exponent can be decreased, even if we omit the other summand.
\end{proof}

We next estimate the positive modes after recentering. For \(X_i=(x_i,z_i)\to0\), \(X_i\ne0\), use the notation of Proposition~\ref{prop:arrival} and its proof. In particular, choose \(j=j(i)\) by \eqref{choose} and write
\begin{equation}\label{eq:center-variables}
 q:=q_j,\qquad D:=D_j,\qquad \zeta:=q/D,\qquad
 B_i:=\frac{x_i-b_j(z_i)}q,\qquad t_i:=u(X_i),\qquad T_i:=\frac{t_i}{q^2}.
\end{equation}
By \eqref{eq:offset:a} and \eqref{eq:offset:b}, \(B_i\) and \(U_j(z_i)\) are bounded. Thus after passing to a subsequence we have \(B_i\to B\) and \(U_i^*:=U_j(z_i)\to U_*\).

\begin{proposition}\label{lem:linear-mode}
Suppose \(B=0\). Put
\[
 s_i:=\sqrt{1+U_i^*},\qquad h_i:=\sqrt{1+T_i},\qquad
 r_i:=qh_i,\qquad \bar a_i:=a_j(z_i),\qquad L_i:=\frac{\varrho q}{2s_i}\nabla_z U_j(z_i).
\]
Here \(\bar a_i\) is the slope of the center graph at \(z_i\), and \(L_i\) is the gradient at \(z_i\) of the radius \(z\mapsto\varrho q\sqrt{1+U_j(z)}\) of the round cylinder with the prescribed lifetime.
At scale \(r_i\) about \((X_i,u(X_i))\), there are rotations \(O_i\to I\), product solutions satisfying \eqref{ref} and transverse displacement vectors \(C_i\in\R^{d+1}\) with \(C_i\to0\) such that, for
\(\delta_i:=|s_i/h_i-1|+|C_i|+|L_i|\), the localized difference \(f_i:=w_i-\psi_i\) of \eqref{eq:cutoff} and \eqref{eq:linear-error} satisfies at logarithmic time \(s=0\) in \eqref{eq:slices}
\begin{equation}\label{positive}
 f_i(0)=\varrho(s_i/h_i-1)-C_i\cdot\omega/h_i+L_i\cdot y
          +o_{L^2_\gamma}(\delta_i)+O_{L^2_\gamma}(\zeta D^{\eta_0}).
\end{equation}
The rescaled regions at time \(-1\) converge to the solid cylinder of radius \(\varrho\), with smooth local convergence of the boundaries.
\end{proposition}
\begin{proof}
\textbf{Step 1. Expand the support function in the axial variables.}
Since \(B=0\), we obtain from \eqref{degree:b}, \eqref{eq:arrival-limit:b} and \eqref{eq:center-variables}
\begin{equation}\label{eq:mode-scales}
 T_i-U_i^*\to0,\qquad s_i,h_i\to\sqrt{1+U_*}>0,\qquad
 |L_i|\le Cq/D=C\zeta .
\end{equation}
We separate the change of center from the variation of the lifetime in \eqref{eq:section-shift}. Writing \(\mathcal E_i\) for the remainder, we have
\begin{equation}\label{section}
 \widehat h_i(\xi,\hat y)
 =(\bar a_i\hat y)\cdot\xi+g_j(\xi,z_i)+L_i\cdot\hat y+\mathcal E_i(\xi,\hat y).
\end{equation}
By \eqref{eq:relative-scale}, for fixed \(A>0\) and \(|\hat y|\le A\sqrt j\), we have
\[
 |z_i+q\hat y|/D\le c_1/2+A\zeta\sqrt j\le 3c_1/4
\]
for large \(j\), since \(D\asymp e^{-Lj/m_*}\) by \eqref{degree:a}.
Use angular \(C^{2,\alpha}\) norms for support functions below.
By the derivative bounds in \eqref{degree:b}, for \(l=1,2\),
\[
 q^l\bigl(|D_z^la_j|+\|D_z^lV_j\|\bigr)\le C\zeta^lD^{\eta_0},
 \qquad q^l|D_z^l U_j|\le C\zeta^l .
\]
We write \(g_a,g_U,g_V\) for the partial derivatives of the inverse coordinate map \(g(a,U,V)\) in \eqref{eq:coordinate}. At \(W_j=(a_j,U_j,V_j)\), the chain rule and \eqref{eq:gU} give
\begin{subequations}
\begin{gather}
 \left\|g_U(W_j)-\frac{\varrho}{2\sqrt{1+U_j}}\right\| =\|g_U(W_j)-g_U(0,U_j,0)\|\le CD^{\eta_0},\\*
 \begin{aligned}qD_zg_j &=g_a(W_j)[qD_za_j]+g_U(W_j)qD_z U_j+g_V(W_j)[qD_z V_j]\\ &=\frac{\varrho q}{2\sqrt{1+U_j}}D_zU_j+O(\zeta D^{\eta_0}),\end{aligned}\label{eq:g-jets:b}\\*
 q^2\|D_z^2g_j\| \le C\bigl(q^2\|D_z^2 W_j\|+q^2\|D_zW_j\|^2\bigr)\le C\zeta^2.\label{eq:g-jets:c}
\end{gather}
\end{subequations}
Set \(z(\lambda):=z_i+\lambda q\hat y\). Taylor's formula for \(b_j\)
and \(g_j\) now gives
\begin{equation}\label{eq:section-error}
\begin{aligned}
 \mathcal E_i(\xi,\hat y)
 &=q\int_0^1(1-\lambda)
       \bigl(D_za_j(z(\lambda))[\hat y]\hat y\bigr)\cdot\xi\dd\lambda\\
 &\quad+\bigl(q\nabla_z g_j(\xi,z_i)-L_i\bigr)\cdot\hat y
     +q^2\int_0^1(1-\lambda)D_z^2g_j(\xi,z(\lambda))[\hat y,\hat y]\dd\lambda .
\end{aligned}
\end{equation}
Differentiating \eqref{section} with respect to \(\hat y\), we obtain from \eqref{eq:g-jets:b}, \eqref{eq:g-jets:c} and \eqref{eq:section-error}
\begin{subequations}\label{eq:jet-error}
\begin{gather}
 \|\mathcal E_i\|\le C\zeta D^{\eta_0}(|\hat y|+|\hat y|^2)+C\zeta^2|\hat y|^2,\\*
 \|D_{\hat y}\mathcal E_i\| \le C|a_j(z(1))-\bar a_i|+\|q\nabla_zg_j(\cdot,z(1))-L_i\| \le C\zeta D^{\eta_0}(1+|\hat y|)+C\zeta^2|\hat y|,\\*
 \|D_{\hat y}^2\mathcal E_i\| \le Cq|D_za_j(z(1))|+q^2\|D_z^2g_j(\cdot,z(1))\| \le C(\zeta D^{\eta_0}+\zeta^2).
\end{gather}
\end{subequations}
Since \(\zeta=o(D^{\eta_0})\) by \eqref{eq:relative-scale}, the estimates in \eqref{eq:jet-error} imply
\begin{equation}\label{eq:section-remainder}
 \|D_{\hat y}^l\mathcal E_i(\cdot,\hat y)\|_{C^{2,\alpha}}
 \le C\zeta D^{\eta_0}(1+|\hat y|)^{2-l}\qquad(0\le l\le2).
\end{equation}

\smallskip\noindent\textbf{Step 2. Rotate the axis and recenter the sections.}
The normalized section \(\widehat C_i(0)\) at \(z_i\) has support function \(g_j(\cdot,z_i)\).
The first two terms of \eqref{section} give exactly the sections of
\((\widehat C_i(0)\times\{0\})+L_{\bar a_i}\).
For the rotation onto the coordinate axes take
\begin{equation}\label{eq:align-axis}
 A_i^\perp:=(I+\bar a_i \bar a_i^\top)^{-1/2},\qquad
 A_i^\parallel:=(I+\bar a_i^\top \bar a_i)^{-1/2},\qquad
 O_i:=\begin{pmatrix}
 A_i^\perp&-A_i^\perp \bar a_i\\
 A_i^\parallel \bar a_i^\top&A_i^\parallel
 \end{pmatrix}.
\end{equation}
Multiplication gives \(O_i O_i^\top=I\),
\(O_i(\bar a_i y,y)=(0,(A_i^\parallel)^{-1}y)\) and
\(\|O_i-I\|\le C|\bar a_i|\to0\).
The rotated product has normal section \(\Sigma_i:=A_i^\perp\widehat C_i(0)\).
For \(\xi\in\Sph^d\) let \(\vartheta\in\Sph^d\) be the transverse unit normal after rotation, so that
\begin{equation}\label{eq:rotation}
 O_i(\xi,-\bar a_i^\top\xi)=(m_i\vartheta,0),\qquad
 m_i:=|(A_i^\perp)^{-1}\xi|=\sqrt{1+|\bar a_i^\top\xi|^2},
 \qquad \xi=\frac{A_i^\perp\vartheta}{|A_i^\perp\vartheta|}.
\end{equation}
These maps of the sphere converge smoothly to the identity.
By Proposition~\ref{clock}, \(\Sigma_i\) has lifetime \(1+U_i^*=s_i^2\).
Let \(c_i\) be its extinction point and \(\mathfrak h_i\) the support of
\((\Sigma_i-c_i)/s_i\). By \eqref{eq:rotation},
\begin{equation}\label{eq:product-support}
 g_j(\xi,z_i) =\max_{x\in\widehat C_i(0)}x\cdot\xi =m_i\max_{x\in\widehat C_i(0)}(A_i^\perp x)\cdot\vartheta =m_i\bigl(s_i \mathfrak h_i(\vartheta)+c_i\cdot\vartheta\bigr).
\end{equation}
By \eqref{eq:support-limit} and Proposition~\ref{round}, smooth convergence at time \(-1\) gives
\(\Sigma_i\to\overline B_{\varrho\sqrt{1+U_*}}\) smoothly at the boundary.
Applying \eqref{eq:product-center} at height \(z_i\) and using \eqref{degree:b}, we obtain
\[
 |c_i|\le C_L\|V_j(z_i)\|_{C^{2,\alpha}}\le C D^{\eta_0} .
\]
Since \(s_i\to\sqrt{1+U_*}>0\), the support functions \(\mathfrak h_i\) therefore converge smoothly to \(\varrho\). Lemma~\ref{lem:normal-decay} gives \eqref{ref} for the normalized radial heights \(\psi_i\).

By \eqref{eq:center-variables} and the definition of \(h_i\), we have \(r_i^2=q^2(1+T_i)=q^2+t_i\). With \(\pi\) the
transverse projection, put
\[
 C_i:=\pi O_i(B_i,0)-c_i,\qquad
 \delta_i=|s_i/h_i-1|+|C_i|+|L_i|\to0.
\]
For a point \((\rho\omega,y)\) in units \(r_i\) about \(X_i\) after
rotation (see Figure~\ref{fig:recenter-product}), \eqref{eq:align-axis} gives
\begin{equation}\label{eq:rotated-coordinates}
\begin{gathered}
 (\hat x,\hat y)=(B_i,0)+h_iO_i^\top(\rho\omega,y),\qquad \hat y/h_i=A_i^\parallel y-\bar a_i^\top A_i^\perp\rho\omega,\\
 |\hat y/h_i-y|\le C(|\bar a_i|^2|y|+|\bar a_i|\rho),\qquad |\partial_\rho\hat y|\le C|\bar a_i|.
\end{gathered}
\end{equation}
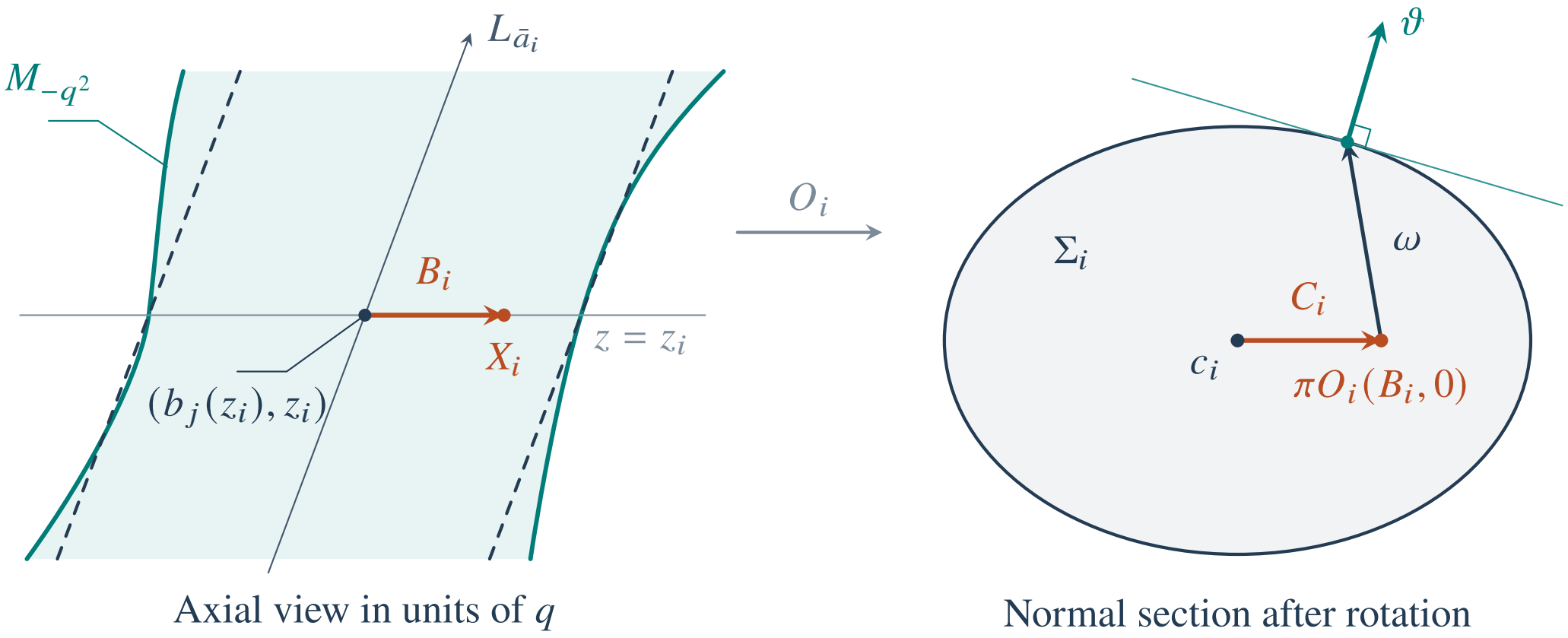
\begin{figure}[!ht]
\centering
\definecolor{sectionink}{HTML}{233C54}
\definecolor{sectionteal}{HTML}{007D79}
\definecolor{sectiongold}{HTML}{B94C21}
\begin{tikzpicture}[font=\small,>=stealth,draw=sectionink,text=sectionink,
  line cap=round,line join=round]
% Axial view, before applying the orthogonal map.
\begin{scope}[shift={(-3.76,0)}]
  \def\actualneck{(-2.94,-2.12) .. controls (-2.38,-1.35) and (-1.94,-.49) .. (-1.88,0)
    .. controls (-1.78,.82) and (-1.76,1.46) .. (-1.58,2.12)
    --(3.12,2.12) .. controls (2.45,1.45) and (2.16,.93) .. (1.88,0)
    .. controls (1.68,-.68) and (1.51,-1.65) .. (1.44,-2.12)}
  \fill[sectionteal!9] \actualneck--cycle;
  \draw[sectionteal,line width=1.1pt] (-2.94,-2.12)
    .. controls (-2.38,-1.35) and (-1.94,-.49) .. (-1.88,0)
    .. controls (-1.78,.82) and (-1.76,1.46) .. (-1.58,2.12)
    (3.12,2.12) .. controls (2.45,1.45) and (2.16,.93) .. (1.88,0)
    .. controls (1.68,-.68) and (1.51,-1.65) .. (1.44,-2.12);
  \foreach \x in {-1.88,1.88}
    \draw[sectionink,dashed,thick] (\x-.795,-2.12)--(\x+.795,2.12);
  \draw[sectionink!85,->] (-.84,-2.24)--(.92,2.453) node[right]{\(L_{\bar a_i}\)};
  \draw[sectionink!58] (-3,0)--(2.96,0) node[below left]{\(z=z_i\)};
  \draw[sectiongold,line width=1.2pt,->] (0,0)--(1.21,0)
    node[midway,above=2pt,text=sectiongold]{\(B_i\)};
  \fill[sectionink] (0,0) circle (1.6pt);
  \draw[sectionink] (0,0)--(-.68,-.49)--(-1.11,-.49)
    node[below]{\((b_j(z_i),z_i)\)};
  \fill[sectiongold] (1.21,0) circle (1.65pt) node[below=3pt,text=sectiongold]{\(X_i\)};
  \draw[sectionteal] (-1.72,1.29)--(-2.32,1.69)--(-2.75,1.69)
    node[above,text=sectionteal]{\(M_{-q^2}\)};
  \node at (0,-2.59) {Axial view in units of \(q\)};
\end{scope}
\draw[sectionink!60,->,thick] (-.52,.72)--(.74,.72) node[midway,above]{\(O_i\)};
% Transverse view of the product. The normal is computed from the ellipse.
\begin{scope}[shift={(3.83,-.22)}]
  \filldraw[fill=sectionink!6,draw=sectionink,thick] (0,0) ellipse (2.55 and 1.86);
  \node at (-1.44,.76) {\(\Sigma_i\)};
  \coordinate (P) at (.95525,1.72456);
  \coordinate (D) at (1.25,0);
  \draw[sectionteal!80] (P)++(-1.87,.551)--++(3.74,-1.102);
  \draw[sectionteal,very thick,->] (P)--++(.31,1.052)
    node[right,text=sectionteal]{\(\vartheta\)};
  \draw[sectionteal] (P)++(.156,-.046)--++(.046,.156)--++(-.156,.046);
  \draw[sectiongold,line width=1.15pt,->] (0,0)--(D)
    node[midway,above=2pt,text=sectiongold]{\(C_i\)};
  \draw[sectionink,line width=.95pt,->] (D)--(P)
    node[midway,right=3pt]{\(\omega\)};
  \fill[sectionink] (0,0) circle (1.7pt) node[below left]{\(c_i\)};
  \fill[sectiongold] (D) circle (1.7pt) node[below=3pt,text=sectiongold]{\(\pi O_i(B_i,0)\)};
  \fill[sectionteal] (P) circle (1.65pt);
  \node at (0,-2.37) {Normal section after rotation};
\end{scope}
\end{tikzpicture}
\caption{Rotation and recentering in Proposition~\ref{lem:linear-mode}, illustrated for \(d=k=1\). On the left, the dashed lines represent the product through the section at \(z_i\). On the right, \(C_i\) joins the extinction point \(c_i\) to the projected center of rescaling. The ray in direction \(\omega\) meets \(\partial\Sigma_i\) at a point with outward unit normal \(\vartheta\).}
\label{fig:recenter-product}
\end{figure}
In particular \(|y|\le A\sqrt j\) and \(0\le\rho\le2\varrho\) imply
\(|\hat y|\le A'\sqrt j\) for a fixed \(A'\). In these coordinates,
by \eqref{section}, \eqref{eq:rotation} and \eqref{eq:rotated-coordinates}, membership in the section is equivalent to the simultaneous inequalities
\begin{equation}\label{eq:membership}
m_i\bigl(\pi O_i(B_i,0)+h_i\rho\omega\bigr)\cdot\vartheta
 =(\hat x,\hat y)\cdot(\xi,-\bar a_i^\top\xi)
 \le g_j(\xi,z_i)+L_i\cdot\hat y+\mathcal E_i(\xi,\hat y).
\end{equation}
Dividing by \(m_i h_i\) and using \eqref{eq:product-support} in \eqref{eq:membership} yields, for every \(\vartheta\in\Sph^d\),
\begin{equation}\label{planes}
 \rho\,\omega\cdot\vartheta\le \mathfrak h_i(\vartheta)+\Delta_i(\vartheta) ,\quad \Delta_i(\vartheta) :=\left(\frac{s_i}{h_i}-1\right)\mathfrak h_i(\vartheta) -\frac{C_i\cdot\vartheta}{h_i} +\frac{L_i\cdot\hat y+\mathcal E_i(\xi,\hat y)}{m_i h_i}.
\end{equation}
In comparing the contact radii, we must account for the dependence of \(\Delta_i\) on \((\rho,\omega,y)\) through \(\hat y\).

\smallskip\noindent\textbf{Step 3. Obtain a radial graph on the expanding cylinder.}
For \(0\le\rho\le2\varrho\), \(|y|\le A\sqrt j\), we compare the supporting inequalities with those of the round cylinder. Put
\[
 F_i(\rho,\omega,y,\vartheta)
 :=\rho\omega\cdot\vartheta-\mathfrak h_i(\vartheta)-\Delta_i(\vartheta),\qquad
 F_{\rm cyl}:=\rho\omega\cdot\vartheta-\varrho .
\]
By \eqref{eq:rotated-coordinates}, the first and second derivatives of \(\hat y\) are uniformly bounded.
Using \eqref{eq:mode-scales}, \eqref{eq:section-remainder} and \eqref{eq:rotation} in \eqref{planes}, we obtain
\begin{equation}\label{eq:max-error}
 \|F_i-F_{\rm cyl}\|_{C^2} \le C\bigl(\|\mathfrak h_i-\varrho\|_{C^2}+|s_i/h_i-1|+|C_i|\bigr) +C_A\bigl(|L_i|(1+\sqrt j)+\zeta D^{\eta_0}(1+j)\bigr)=o(1).
\end{equation}
On \(\varrho/2\le\rho\le 3\varrho/2\), let \(G_i(\rho,\omega,y):=\max_\vartheta F_i\).
At a maximizer \(\vartheta_i\), comparison with \(\vartheta=\omega\) and \eqref{eq:max-error} give
\[
 \tfrac12\rho|\omega-\vartheta_i|^2
 =\rho(1-\omega\cdot\vartheta_i)\le2\|F_i-F_{\rm cyl}\|_\infty=o(1).
\]
Throughout the cap \(\omega\cdot\vartheta>3/4\) the angular Hessian obeys
\begin{equation}\label{eq:hess-max}
 \nabla_\vartheta^2F_i
 =-\rho(\omega\cdot\vartheta)\,g_{\Sph^d}+o(1)
 \le-\tfrac \varrho4 g_{\Sph^d},
\end{equation}
where \(g_{\Sph^d}\) is the unit sphere metric. The cap is geodesically
convex, so the maximizer is unique. For \(w:=(\rho,\omega,y)\),
differentiating \(D_\vartheta F_i(w,\vartheta_i(w))=0\) gives
\begin{equation}\label{eq:envelope}
D_wG_i=D_w F_i,
 \qquad D_w^2G_i=D_w^2F_i
    -D^2_{w\vartheta}F_i(D^2_{\vartheta\vartheta}F_i)^{-1}
          D^2_{\vartheta w}F_i
 \quad\text{at }(w,\vartheta_i(w)).
\end{equation}
For \(F_{\rm cyl}\) the identities in \eqref{eq:envelope} give the derivatives of \(\rho-\varrho\).
The estimate \(\vartheta_i=\omega+o(1)\) from \eqref{eq:max-error} and the uniform invertibility of the angular Hessian in \eqref{eq:hess-max} therefore imply
\begin{equation}\label{eq:implicit-radius}
 \|G_i-(\rho-\varrho)\|_{C^2}=o(1),\qquad \partial_\rho G_i\ge1/2 .
\end{equation}
By \eqref{eq:max-error}, the inequalities in \eqref{planes} hold strictly for \(\rho\le \varrho/2\), and
\(G_i(3\varrho/2,\omega,y)>0\). Thus there is exactly one boundary radius
in the annulus, say \(\rho=\rho_i(\omega,y)=\varrho+o(1)\).
For \(a,b\) denoting angular or axial derivatives, implicit differentiation is justified by \eqref{eq:implicit-radius} and gives
\[
 (\rho_i)_a=-\frac{(G_i)_a}{(G_i)_\rho},\qquad
 (\rho_i)_{ab}=-\frac{(G_i)_{ab}+(G_i)_{a\rho}(\rho_i)_b
    +(G_i)_{b\rho}(\rho_i)_a+(G_i)_{\rho\rho}(\rho_i)_a(\rho_i)_b}
 {(G_i)_\rho}.
\]
It follows that \(J(\rho_i-\varrho)=o(1)\) uniformly on \(|y|\le A\sqrt j\).
The cutoff in \eqref{eq:cutoff} equals one there. On compact sets the
smooth convergence required in Proposition~\ref{exit} also follows by
recentering the limiting slice, since \(B_i\to0\), \(O_i\to I\) and
\(r_i/q\to\sqrt{1+U_*}\).
This proves the asserted convergence of the rescaled regions and their boundaries.

\smallskip\noindent\textbf{Step 4. Prove the Gaussian estimate \eqref{positive}.}
Write \(\rho:=\rho_i(\omega,y)\), \(\rho_0:=\varrho+\psi_i(\omega,0)\)
and let \(\vartheta_1,\vartheta_0\) be the actual and reference contact
directions. Both tend uniformly to \(\omega\), the second by
\(\rho_0\to \varrho\) and \(\mathfrak h_i\to \varrho\).
Evaluate \(\Delta_i\) at the actual radius \(\rho\) in both directions.
Using \eqref{planes} for the actual body and the support \(\mathfrak h_i\) for the
reference body gives
\begin{subequations}
\begin{gather}
 \rho\omega\cdot\vartheta_1 =\mathfrak h_i(\vartheta_1)+\Delta_i(\vartheta_1) \ge\rho_0\omega\cdot\vartheta_1+\Delta_i(\vartheta_1),\label{eq:contacts:a}\\*
 \rho\omega\cdot\vartheta_0 \le \mathfrak h_i(\vartheta_0)+\Delta_i(\vartheta_0) =\rho_0\omega\cdot\vartheta_0+\Delta_i(\vartheta_0).\label{eq:contacts:b}
\end{gather}
\end{subequations}
Since \(\omega\cdot\vartheta_l=1+o(1)>0\) for \(l=0,1\), we obtain from \eqref{eq:contacts:a} and \eqref{eq:contacts:b}
\begin{equation}\label{eq:two-sided}
 \frac{\Delta_i(\vartheta_1)}{\omega\cdot\vartheta_1}
 \le\rho-\rho_0\le
 \frac{\Delta_i(\vartheta_0)}{\omega\cdot\vartheta_0}.
\end{equation}
Put
\[
 Q_i(\omega,y):=\varrho(s_i/h_i-1)-C_i\cdot\omega/h_i+L_i\cdot y .
\]
For either direction \(\vartheta=\vartheta_l\), set \(b:=\omega\cdot\vartheta\).
Subtracting \(Q_i\) from \(\Delta_i(\vartheta)/b\) in \eqref{planes}, we obtain
\begin{equation}\label{eq:subtract}
\frac{\Delta_i(\vartheta)}{b}-Q_i
 =\left(\frac{s_i}{h_i}-1\right)\left(\frac{\mathfrak h_i(\vartheta)}{b}-\varrho\right)
   -\frac{C_i}{h_i}\cdot\left(\frac{\vartheta}{b}-\omega\right)
 +L_i\cdot\left(\frac{\hat y}{m_i h_i b}-y\right)
   +\frac{\mathcal E_i(\xi,\hat y)}{m_i h_i b}.
\end{equation}
By \eqref{eq:rotation}, \(m_i=1+O(|\bar a_i|^2)\). Thus \eqref{eq:rotated-coordinates} gives
\begin{equation}\label{eq:axial-error}
 \left|\frac{\hat y}{m_i h_i b}-y\right|
 \le C\bigl((|1-b|+|\bar a_i|^2)|y|+|\bar a_i|\bigr)=o(1)(1+|y|).
\end{equation}
Thus \eqref{eq:section-remainder}, \eqref{eq:subtract} and \eqref{eq:axial-error} give the same error for both bounds in \eqref{eq:two-sided}. On \(|y|\le A\sqrt j\)
the localized difference satisfies
\begin{equation}\label{eq:point-error}
 |f_i(0)-Q_i|=|\rho-\rho_0-Q_i|
 \le o(1)\delta_i(1+|y|)+C\zeta D^{\eta_0}(1+|y|^2).
\end{equation}
On the complement, \(|f_i(0)|\le C\) by \eqref{eq:cutoff} and \eqref{eq:linear-error} and
\(|Q_i|\le C(1+|y|)\). Splitting the Gaussian density in \eqref{eq:measure} into two equal
factors gives
\begin{subequations}
\begin{gather}
 \int_{|y|>A\sqrt j}(1+|y|^2)^2\dd\gamma \le |\Sph^d|e^{-A^2j/8} \int_{\R^k}(1+|y|^2)^2e^{-|y|^2/8}\dd y,\label{eq:gauss-tail:a}\\*
 \zeta D^{\eta_0}\asymp\exp\bigl(-L(m_*/2-1+\eta_0)j/m_*\bigr).\label{eq:gauss-tail:b}
\end{gather}
\end{subequations}
Choose \(A^2/16>L(m_*/2-1+\eta_0)/m_*\). Taking square roots and combining \eqref{eq:point-error} with \eqref{eq:gauss-tail:a} and \eqref{eq:gauss-tail:b} proves \eqref{positive}.
\end{proof}

\begin{proposition}\label{prop:power}
Under the assumptions of Proposition~\ref{prop:arrival}, fix \(c>0\) and \(0\le\sigma<\eta_0\). Near the origin,
\begin{equation}\label{grad}
 |\nabla P(z)|\ge c|z|^{m_*-1+\sigma}
 \quad\Longrightarrow\quad
 |X|^{m_*-1+\sigma}+|u|^{(m_*-1+\sigma)/m_*}\le C|\nabla u|.
\end{equation}
Every limit flow based at centers satisfying the hypothesis in \eqref{grad} is self-similar.
\end{proposition}
\begin{proof}
We first prove \eqref{grad}. Let \(X_i\to0\) be a sequence of nonzero points satisfying the hypothesis in \eqref{grad}. Choose \(j\) by \eqref{choose} and use \eqref{eq:center-variables}. Since \(\beta(0)=D\beta(0)=0\), we obtain from \eqref{degree:a}, \eqref{physical:a} and \eqref{eq:relative-scale}
\begin{subequations}
\begin{gather}
 |X_i|\le |z_i|+C|z_i|^2+|x_i-\beta(z_i)|\le C(D+D^2+q)\le CD,\qquad |t_i|\le C A_i\le Cq^2\le CD^{m_*},\label{eq:arrival-scale:a}\\*
 |X_i|^{m_*-1+\sigma}+|t_i|^{(m_*-1+\sigma)/m_*}\le C D^{m_*-1+\sigma}.\label{eq:arrival-scale:b}
\end{gather}
\end{subequations}
If \(B\ne0\), the convergence in \eqref{eq:trapping} allows us to apply Proposition~\ref{round}. The gradient limit in Proposition~\ref{round} and the scale relation \eqref{degree:a} give
\begin{equation}\label{eq:nonzero}
 q^{-1}|\nabla u(X_i)|\to |B|/d>0,\qquad D^{m_*-1+\sigma}/q\asymp D^{m_*/2-1+\sigma}\to0 .
\end{equation}
As in \eqref{eq:plane-zoom}, smooth convergence at the regular crossing gives a static plane at scales
\(o(q)\). Suppose now that \(B=0\). By \eqref{degree:b}, \eqref{physical:a} and \eqref{choose}, we have
\begin{subequations}
\begin{gather}
 T_i-U_i^*\to0,\qquad q^{-1}|x_i-\beta(z_i)|\le |B_i|+CD^{\eta_0}\to0,\label{eq:axial-scale:a}\\*
 e^{-L}K_1^{-1}-o(1)\le q^{-2}|z_i|^{m_*}\le K_1^{-1},\qquad |z_i|\asymp D .\label{eq:axial-scale:b}
\end{gather}
\end{subequations}
Indeed, \eqref{eq:axial-scale:a} gives \(q^{-2}|z_i|^{m_*}=q^{-2}A_i-o(1)\). The relation \(q^2\asymp D^{m_*}\) in \eqref{degree:a} and the two bounds in \eqref{choose} then imply \eqref{eq:axial-scale:b}.
As in the proof of Proposition~\ref{lem:linear-mode}, denote the sum of the three leading terms in \eqref{positive} by
\[
 Q_i=\varrho(s_i/h_i-1)-C_i\cdot\omega/h_i+L_i\cdot y .
\]
By \eqref{eq:eigen}, the three summands in \(Q_i\) have eigenvalues \(1,1/2,1/2\)
under \(\LL\). The spherical and Gaussian second moments in \eqref{eq:moments} give
\begin{equation}\label{eq:positive-norm}
 \frac{\Gnorm{Q_i}^2}{|\Sph^d|(4\pi)^{k/2}}
 =\varrho^2(s_i/h_i-1)^2+\frac{|C_i|^2}{(d+1)h_i^2}+2|L_i|^2
 \asymp\delta_i^2 .
\end{equation}
The derivative bound in \eqref{degree:b} and the hypothesis of
\eqref{grad} give, by \eqref{eq:axial-scale:b},
\begin{equation}\label{eq:delta-lower}
\delta_i\ge |L_i|
 \ge \frac{\varrho}{2s_i q}|\nabla P(z_i)|-C\zeta D^{\eta_0}
 \ge c' q^{-1}D^{m_*-1+\sigma}-C\zeta D^{\eta_0}
 \ge c''\zeta D^\sigma-C\zeta D^{\eta_0}
 \ge \tfrac12 c''\zeta D^\sigma .
\end{equation}
Here \(D^{m_*}\asymp q^2\) by \eqref{degree:a} and \(\sigma<\eta_0\). Combining \eqref{positive}, \eqref{eq:positive-norm} and \eqref{eq:delta-lower} gives
\begin{subequations}
\begin{gather}
 \Gnorm{f_i(0)-Q_i}=o(\delta_i),\label{eq:exit-data:a}\\*
 p_i:=\Gnorm{\Pi f_i(0)}\asymp\delta_i,\label{eq:exit-data:b}\\*
 \Gnorm{(1-\Pi)f_i(0)}=o(\delta_i)\le p_i/4\label{eq:exit-data:c}
\end{gather}
\end{subequations}
for large \(i\). Indeed, since \(\Pi Q_i=Q_i\), \eqref{eq:exit-data:a} gives
\[
 |p_i-\Gnorm{Q_i}|\le\Gnorm{\Pi(f_i(0)-Q_i)}\le\Gnorm{f_i(0)-Q_i},\qquad
 \Gnorm{(1-\Pi)f_i(0)}\le\Gnorm{f_i(0)-Q_i}.
\]
Thus \eqref{eq:exit-data:b} and \eqref{eq:exit-data:c} verify \eqref{eq:dominant}, and \eqref{eq:exit-gradient} of Proposition~\ref{exit} gives
\begin{equation}\label{eq:axial-gradient}
 |\nabla u(X_i)|\gtrsim r_i p_i\gtrsim q\zeta D^\sigma
 =q^2D^{\sigma-1}\asymp D^{m_*-1+\sigma}.
\end{equation}
Combining \eqref{eq:arrival-scale:b} with \eqref{eq:nonzero} when \(B\ne0\) and \eqref{eq:axial-gradient} when \(B=0\), we obtain the desired bound along the chosen subsequence. If no uniform constant existed, we could start with a sequence on which the left-hand side of \eqref{grad} exceeds \(i|\nabla u(X_i)|\), a contradiction. Thus we prove \eqref{grad}.
For \(k=1\), \(P(z)=\kappa z^{m_*}\) and
\(|P'(z)|=m_*|\kappa||z|^{m_*-1}\). Taking \(\sigma=0\) in \eqref{grad} proves
\eqref{poly:b} and isolates the critical point.

We next classify the limit flows according to the size of the rescaling parameter relative to \(q\). At scales \(o(q)\) the limit is a plane when \(B\ne0\), as shown after \eqref{eq:nonzero}. When \(B=0\), the limit \(r_i/q\to\sqrt{1+U_*}>0\) in \eqref{eq:mode-scales} and the bounds \eqref{eq:exit-data:b} and \eqref{eq:exit-data:c} allow us to apply Proposition~\ref{exit}. It remains to consider scales bounded below by a positive multiple of \(q\).
Fix a convergent sequence of rescaled flows with
\(\lambda_i\to0\) and \(q\le C_0\lambda_i\). For each large
integer \(A>C_0\), choose \(p:=p(i)\le j\) so that
\[
 A\lambda_i\le q_p\le e^{L/2}A\lambda_i .
\]
By \eqref{eq:radius-bounds} and \eqref{eq:relative-scale}, \(p\to\infty\), \(D_p\ge D_j\), \(|z_i|\le c_1D_p/2\) and
\[
 |x_i-b_p(z_i)|\le |x_i-\beta(z_i)|+Cq_pD_p^{\eta_0}\le Cq_p,
 \qquad |t_i|\le Cq^2\le CC_0^2\lambda_i^2 .
\]
These estimates and \eqref{degree} allow us to pass to a further subsequence such that
\[
 q_p/\lambda_i\to b_A,\qquad t_i/\lambda_i^2\to T_A,\qquad
 (x_i-b_p(z_i))/q_p\to B_A,\qquad U_p(z_i)\to U_A .
\]
We identify the cylinder in the \(\lambda_i\) units, keeping track of both translations. Since \(q_p\ge q\), we obtain from \eqref{degree:b}, \eqref{choose} and \eqref{eq:large-K}
\[
 |B_A|\le K_1^{-1/2},\qquad |U_A|\le P_0/K_1\le1/4 .
\]
In the \(q_p\) units about \(P_i:=(b_p(z_i),z_i)\) at time zero, the limiting slice at time \(-1\) is the solid cylinder of radius \(\varrho\sqrt{1+U_A}\). Indeed the argument for \eqref{eq:support-limit} uses only \(|z_i|\le c_1D_p/2\), \(q_p/D_p\to0\) and \eqref{degree:b}. By \eqref{roundtime} of Proposition~\ref{round} and \(|B_A|<\varrho\sqrt{1+U_A}\),
\begin{equation}\label{eq:time-shift}
 \frac{T_A}{b_A^2}=\lim_i\frac{t_i}{q_p^2}
     =U_A-\frac{|B_A|^2}{2d}.
\end{equation}
Writing \(\mu_i:=q_p/\lambda_i\), the exact change of center is
\begin{equation}\label{eq:space-shift}
 K_s^{X_i,t_i,\lambda_i}
 =\mu_i K^{P_i,0,q_p}_{(s+t_i/\lambda_i^2)/\mu_i^2}
   -\left(\frac{x_i-b_p(z_i)}{\lambda_i},0\right).
\end{equation}
By \eqref{eq:space-shift}, the slice at \(s_A:=-b_A^2-T_A\) has transverse center \(-b_AB_A\) and radius \(b_A\varrho\sqrt{1+U_A}\). Here we used smooth convergence near time \(-1\) in the \(q_p\) units, since \((s_A+t_i/\lambda_i^2)/\mu_i^2\to-1\). By \eqref{eq:time-shift} its extinction time in the new units is
\[
 s_A+\frac{b_A^2\varrho^2(1+U_A)}{2d}
 =b_A^2 U_A-T_A=\frac{|b_AB_A|^2}{2d}.
\]
Each subsequence refines the same convergent sequence and \(s_A\le-A^2+CC_0^2\to-\infty\). Corollary~\ref{cor:recognition} identifies the entire limit with one shrinking cylinder.
\end{proof}

\begin{corollary}\label{cor:exceptional}
Let \(P,m_*,\eta_0\) be as in \eqref{degree}. Suppose \(D_j\to0\) and \(X_i=(x_i,z_i)\to0\). If \(t_i:=u(X_i)\ne0\) and
\[
 |\nabla u(X_i)|=o(|t_i|^{1-\varepsilon})\qquad(\text{for every }0<\varepsilon<1/2),
\]
then \(z_i\ne0\) for all large \(i\) and
\begin{equation}\label{eq:exceptional}
 |\nabla P(z_i/|z_i|)|\le C|z_i|^{\eta_0},\qquad |t_i|\le C|z_i|^{m_*+\eta_0}.
\end{equation}
\end{corollary}
\begin{proof}
Choose \(j\) by \eqref{choose} and use \eqref{eq:center-variables}. After passing to a subsequence, we may assume that the normalized transverse displacements \(B_i\) converge to \(B\).
If \(B\ne0\), then \eqref{eq:arrival-scale:a} and \eqref{eq:nonzero} would give
\(q\lesssim|\nabla u(X_i)|=o(q^{2-2\varepsilon})\)
for \(0<\varepsilon<1/2\), a contradiction. Thus \(B=0\) and \eqref{eq:axial-scale:b} gives \(|z_i|\asymp D\).
If \(\delta_i/(\zeta D^{\eta_0})\to\infty\) on a subsequence, then
\eqref{positive} and \eqref{eq:positive-norm} give \(p_i:=\Gnorm{\Pi f_i(0)}\asymp\delta_i\) and
\(\Gnorm{(1-\Pi)f_i(0)}=o(p_i)\). Choosing
\(0<\varepsilon<(1-\eta_0)/m_*\), we would obtain from \eqref{eq:exit-gradient} of Proposition~\ref{exit} and \eqref{degree:a}
\[
 D^{m_*-1+\eta_0}\asymp q\zeta D^{\eta_0}\lesssim q\delta_i
 \lesssim |\nabla u(X_i)|=o(D^{m_*(1-\varepsilon)})
 =o(D^{m_*-1+\eta_0}),
\]
a contradiction. Thus \(\delta_i=O(\zeta D^{\eta_0})\). By \eqref{degree:b},
\begin{subequations}
\begin{gather}
 |\nabla P(z_i)| \le q^2|\nabla U_j(z_i)|+Cq^2D^{\eta_0-1} \le Cq|L_i|+Cq^2D^{\eta_0-1}\le CD^{m_*-1+\eta_0},\label{eq:poly-error:a}\\*
 |t_i-P(z_i)| \le q^2|h_i^2-s_i^2|+Cq^2D^{\eta_0} \le Cq^2\bigl(|s_i/h_i-1|+D^{\eta_0}\bigr)\le CD^{m_*+\eta_0}.\label{eq:poly-error:b}
\end{gather}
\end{subequations}
By homogeneity and \eqref{eq:poly-error:a},
\[
 |\nabla P(z_i/|z_i|)|=|z_i|^{1-m_*}|\nabla P(z_i)|\le C|z_i|^{\eta_0}.
\]
Since \(m_* P(z_i)=z_i\cdot\nabla P(z_i)\), combining \eqref{eq:poly-error:a} and \eqref{eq:poly-error:b} gives
\[
 |t_i|\le |t_i-P(z_i)|+m_*^{-1}|z_i\cdot\nabla P(z_i)|\le C|z_i|^{m_*+\eta_0},
\]
which is precisely \eqref{eq:exceptional}.
\end{proof}

\section{The gradient inequality and the structure of the singular set}\label{sing}
Combining all results from previous sections, now we can prove Theorems~\ref{main} and~\ref{global}. At a neck we apply Proposition~\ref{prop:quadratic} under \eqref{swx} and Propositions~\ref{prop:sheet}, \ref{prop:arrival} and~\ref{prop:power} under \eqref{fast}.
We also give directional estimates for higher-dimensional axes in Proposition~\ref{regimes} and discuss the consequences of \eqref{goal} alone in Remark~\ref{LIonly}.

Recall from \cite[Corollary~2.2]{CMu} that \(S=\{X\in\operatorname{Int}K_0:\nabla u(X)=0\}\). In the local arguments we translate the singular point and its arrival time to the origin. In \eqref{intro:cylinder}, the cases \(k=0\) and \(k=1\) correspond to a spherical singularity and a neck, respectively.

\begin{proof}[Proof of Theorem~\ref{main}]
For \(k=0\), \eqref{eq:Taylor-origin} and \eqref{eq:cone} with \(\varepsilon=1\) imply, for \(0<|X|<r_1\),
\[
 \frac{|X|^2}{4n}\le -u(X)\le\frac{|X|^2}n,\qquad
 \frac{|X|}{2n}\le|\nabla u(X)|\le\frac{2|X|}n .
\]
Thus \(0\) is isolated and \eqref{goal} holds with \(\theta=1/2\), since \(|u|^{1/2}\le 2\sqrt n|\nabla u|\).

Suppose now that \(k=1\). By \cite[Theorem~1.4]{SWX}, either \eqref{swx} or \eqref{fast} holds. In \eqref{swx}, the nonzero subspace \(E\) must satisfy \(E=\R\). Thus \(|\pr_E z|=|z|\), and Proposition~\ref{prop:quadratic} gives \eqref{log} throughout a neighborhood of the origin. To deduce \eqref{goal}, fix any \(\theta\in(1/2,1)\) and observe that
\[
 \sup_{0<s<e^{-1}}s^{\theta-1/2}\sqrt{\Lambda(s)}
 =\sup_{a>1}e^{-(\theta-1/2)a}\sqrt a<\infty ,
 \qquad |u|^\theta\lesssim_\theta
 \sqrt{|u|/\Lambda(|u|)}\lesssim|\nabla u|.
\]
This proves \eqref{goal} in the quadratic case.
Under \eqref{fast}, Proposition~\ref{dich} gives two possibilities. If \(\inf_jD_j>0\), Proposition~\ref{prop:sheet} identifies \(S\) near the origin with a real analytic arc \(\Gamma\) on which \(u=0\). By \eqref{normal}, we have
\[
 \frac{\dist(X,S)+\sqrt{|u(X)|}}{|\nabla u(X)|}
 =\frac{\varrho+1+o(1)}{\varrho/d+o(1)}\qquad(X\notin\Gamma,\ X\to0).
\]
Thus we prove \eqref{eq:arc-gradient}, since both sides vanish on \(\Gamma\). This is alternative \textup{(i)}.

If \(D_j\to0\), the polynomial \(P\) in \eqref{degree:b} of Proposition~\ref{dich} is homogeneous of degree \(m_*\ge3\). Since \(k=1\), for some \(\kappa\ne0\) we have
\begin{equation}\label{eq:neck-polynomial}
 P(z)=\kappa z^{m_*},\qquad |P'(z)|=m_*|\kappa|\,|z|^{m_*-1}.
\end{equation}
By \eqref{eq:neck-polynomial}, the hypothesis of \eqref{grad} in Proposition~\ref{prop:power} holds with \(\sigma=0\) and \(c=m_*|\kappa|\).
By \eqref{physical:b} in Proposition~\ref{prop:arrival}, we obtain \eqref{poly:a}. Estimate \eqref{grad} gives \eqref{poly:b}, and the sharpness of both exponents follows from Proposition~\ref{prop:arrival}.
Finally, both \eqref{log} and \eqref{poly:b} imply isolation. Indeed,
\[
 X\in S\quad\Longrightarrow\quad
 0=|\nabla u(X)|\gtrsim
 \begin{cases}
 |X|/\Lambda(|X|),&\text{under \eqref{log}},\\
 |X|^{m_*-1},&\text{under \eqref{poly:b}}
 \end{cases}
 \quad\Longrightarrow\quad X=0 .
\]
This proves isolation in alternatives \textup{(ii)} and \textup{(iii)} and completes the proof.
\end{proof}

\begin{proof}[Proof of Theorem~\ref{global}]
We first show that \(S\) has finitely many connected components and that \(u\) is constant on each of them. Since the flow is smooth for a short time, \eqref{intro:arrival} gives \(S\subset K_{t_0}\subset\operatorname{Int}K_0\) for some \(t_0>0\).
Since \(\nabla u\) is continuous in \(\operatorname{Int}K_0\) by \cite[Corollary~2.2]{CMu},
\(S=K_{t_0}\cap(\nabla u)^{-1}(0)\) is compact.
For every \(p\in S\), Theorem~\ref{main} gives a relatively open connected
neighborhood \(V_p\) in \(S\), either a singleton or an analytic open arc.
In both cases \(u|_{V_p}=u(p)\). Choose a finite subcover with centers \(p^{(1)},\ldots,p^{(N)}\) and write \(\pi_0(S)\) for the set of connected components of \(S\). Then
\begin{equation}\label{eq:singular-cover}
 S=\bigcup_{i=1}^N V_{p^{(i)}},\qquad
 \#\pi_0(S)\le N,\qquad u(S)=\{u(p^{(i)}):1\le i\le N\}.
\end{equation}
Every component is closed and is relatively open by the same local
description. A nonsingleton component contains no isolated point,
so it is a compact connected embedded analytic one-manifold without
boundary and hence diffeomorphic to \(\Sph^1\). By \eqref{intro:arrival} and local constancy of \(u\) on \(S\),
the spacetime singular set is
\[
 \mathcal S:=\{(p_i,u(p_i))\}_{i=1}^a\sqcup
       \bigsqcup_{j=1}^b(\Gamma_j\times\{T_j\}),
\]
where \(p_1,\ldots,p_a\) are the isolated points, \(\Gamma_1,\ldots,\Gamma_b\) are the circle components and \(T_j\) is the common arrival time on \(\Gamma_j\).
Thus we prove \eqref{eq:components} and the finiteness of the singular times.

We next identify the limit flows. At a spherical point translated to the origin, let \(X_i\to0\), set \(\rho_i:=|X_i|\), \(t_i:=u(X_i)\) and
let \(\lambda_i\downarrow0\) be the length scales. If
\(\lambda_i=o(\rho_i)\), then by \eqref{Hess} with \(d=n\), after passing to a subsequence we have
\[
 (X_i/\rho_i,t_i/\rho_i^2)\longrightarrow
 (\omega_*,-1/(2n)),\qquad |\omega_*|=1.
\]
This point lies on the sphere in \eqref{intro:cylinder} with \(k=0\) at a negative time. By \eqref{eq:limit-slices}, the convergence is smooth
in a fixed neighborhood of this point in \(\rho_i\) units. Hence on compact
sets in \(\lambda_i\) units,
\[
 \lambda_i^{l+1}|\nabla^l A|\le C_l(\lambda_i/\rho_i)^{l+1}\to0 .
\]
Applying the local graph estimate \eqref{eq:plane-zoom} from the proof of Proposition~\ref{exit} with \(a_i=\lambda_i/\rho_i\), we obtain a static plane of multiplicity one.
In the remaining case we pass to a subsequence with \(\rho_i=O(\lambda_i)\), including the case
\(X_i=0\). For \(X_i/\lambda_i\to b\), \eqref{Hess} gives
\(t_i/\lambda_i^2\to-|b|^2/(2n)\).
By \eqref{eq:scaling:a}, the rescaled regions satisfy
\begin{equation}\label{eq:sphere-shift}
 K^{X_i,t_i,\lambda_i}_s
 = K^{0,0,\lambda_i}_{s+t_i/\lambda_i^2}-X_i/\lambda_i .
\end{equation}
For each fixed \(s<0\), the unshifted time in \eqref{eq:sphere-shift} tends to \(s-|b|^2/(2n)<0\). By convergence to the tangent sphere in \eqref{intro:cylinder}, we have
\[
 K^{X_i,t_i,\lambda_i}_s\longrightarrow
 \left\{Y:|Y+b|^2\le -2n\left(s-\frac{|b|^2}{2n}\right)\right\}
 =\overline B_{\sqrt{|b|^2-2ns}}(-b).
\]
Applying \eqref{eq:round-limit} of Proposition~\ref{round} at \(s=-1\) after translating the center to the origin, we obtain the shrinking sphere with center \(-b\) and extinction time \(|b|^2/(2n)\).

At a neck, Proposition~\ref{prop:quadratic} applies under \eqref{swx} since \(E=\R\). Under \eqref{fast}, we consider the two cases of Proposition~\ref{dich}. If \(\inf_jD_j>0\), we apply Proposition~\ref{prop:sheet}. If \(D_j\to0\), then the hypothesis of \eqref{grad} follows from \eqref{eq:neck-polynomial} with \(\sigma=0\) for every center. Thus Proposition~\ref{prop:power} gives self-similarity in the remaining case.

Finally, we describe the component collapsing onto each singular circle. Fix a singular circle \(\Gamma\) with \(u|_\Gamma=T\).
Let \(N^1\Gamma\) be the unit normal bundle of \(\Gamma\), given by \(N^1\Gamma:=\{(p,\xi):p\in\Gamma,\ \xi\perp T_p\Gamma,\ |\xi|=1\}\).
Use the tubular neighborhood map \(F(p,\rho,\xi):=p+\rho\xi\).
A finite cover by the tubes in Proposition~\ref{prop:sheet} makes the errors in
\eqref{normal} uniform for \((p,\xi)\in N^1\Gamma\).
With \(d=n-1\) and \(q:=\sqrt{T-u(F(p,\rho,\xi))}\), we obtain
\begin{equation}\label{eq:radial}
 \rho=(\varrho+o(1))q,\quad T-u(F)=\frac{\rho^2}{2d}+o(\rho^2),\qquad \partial_\rho u(F)=\ip{\nabla u(F)}{\xi} =-\frac{\rho}{d}+o(\rho).
\end{equation}
By \eqref{eq:radial}, choose \(\rho_0\) below the tubular radius so that for
\(0<\rho\le\rho_0\),
\begin{equation}\label{eq:monotone}
 -\frac{2\rho}d\le\partial_\rho u(F)\le-\frac{\rho}{2d},\qquad \frac{\rho^2}{4d}\le T-u(F)\le\frac{\rho^2}d.
\end{equation}
For \(T-\rho_0^2/(4d)<t<T\), the equation \(u(F)=t\)
has precisely one solution \(\rho_t(p,\xi)\) on each normal ray,
and \eqref{eq:monotone} gives
\begin{equation}\label{eq:radius-bound}
 \sqrt{d(T-t)}\le\rho_t(p,\xi)\le2\sqrt{d(T-t)}<\rho_0 .
\end{equation}
Since \(\partial_\rho u(F)<0\) by \eqref{eq:monotone}, the crossing is regular and \(\rho_t\) is smooth by the implicit
function theorem. By \eqref{intro:arrival}, \eqref{eq:monotone} and \eqref{eq:radius-bound}, with \(U:=\{X:\dist(X,\Gamma)<\rho_0\}\),
\begin{subequations}
\begin{gather}
 M_t\cap U=\{p+\rho_t(p,\xi)\xi:(p,\xi)\in N^1\Gamma\}, \quad M_t\cap\partial U=\varnothing,\label{eq:tube-component:a}\\*
 d_{\rm H}(M_t\cap U,\Gamma)\le2\sqrt{d(T-t)} .\label{eq:tube-component:b}
\end{gather}
\end{subequations}
Here \(d_{\rm H}\) denotes Hausdorff distance. By \eqref{eq:tube-component:a}, \(M_t\cap U\) is relatively open and compact in \(M_t\). It is connected
because the base is connected and the fibers are \(\Sph^{n-1}\) with
\(n\ge2\). Thus \(M_t\cap U\) is a connected component of \(M_t\) and, by \eqref{eq:tube-component:b}, converges to \(\Gamma\) as \(t\nearrow T\).

The normal bundle of \(\Gamma\simeq\Sph^1\) is orientable by the orientations of \(\Gamma\) and the ambient space. An orientable real vector bundle over a circle is trivial \cite[p.~74]{Hat}. Choosing a smooth orthonormal trivialization, we conclude from \eqref{eq:tube-component:a} that
\[
 M_t\cap U\simeq N^1\Gamma\simeq\Sph^1\times\Sph^{n-1}.
\]
When \(n=2\), the only possibilities in \eqref{intro:cylinder} are \(k=0\) and \(k=1\). The component approaching each singular circle is then a torus.
Thus we conclude the proof of Theorem~\ref{global}.
\end{proof}

\begin{remark}
At a neck in any dimension \(n\ge2\), local mean convexity suffices for the conclusions of Theorem~\ref{main}. More precisely, let \(\mathcal M\) be a unit-regular integral Brakke flow of finite entropy in \(\R^{n+1}\). Suppose that a tangent flow at an interior point \((p,T)\) is a multiplicity-one shrinking cylinder whose time \(-1\) slice is
\[
 \Sph^{n-1}\bigl(\sqrt{2(n-1)}\bigr)\times\R.
\]
By Bamler and Lai \cite[Theorem~1.11]{BLneighborhood}, there is a \textbf{local arrival time} \(u\) on a neighborhood \(U\) of \(p\), such that \((\operatorname{spt}\mathcal M)_t\cap U=\{X\in U:u(X)=t\}\) for \(t\) close to \(T\). Here \((\operatorname{spt}\mathcal M)_t\) denotes the time \(t\) slice of the spacetime support.
By localizing the argument above, we can obtain \(u\in C^{1,1}_{\rm loc}(U)\) after shrinking \(U\), as well as \eqref{goal} at \(p\). Exactly one of the three alternatives of Theorem~\ref{main} holds, with sharp exponents in case \textup{(iii)}. Every limit flow at \((p,T)\) is self-similar.
\end{remark}

\begin{proposition}\label{regimes}
Let \(1<k<n\) and fix \(c>0\). The following estimates hold near the origin.
\begin{enumerate}
\item Under \eqref{swx}, estimate \eqref{log} holds where \(|\pr_E z|\ge c|z|\).
\item Under \eqref{fast}, either \(S\) is locally a real analytic graph over the \(k\)-dimensional axis, with \(u=0\) on the graph and \eqref{eq:arc-gradient} valid near the origin, or \(\Phi\)
has a nonzero homogeneous leading term \(P\) of degree \(m_*\ge3\).
The expansion holds in every direction. The inequality in \eqref{poly:b}
holds where \(|\nabla P(z)|\ge c|z|^{m_*-1}\).
\end{enumerate}
All limit flows based at centers satisfying the indicated conditions are self-similar.
\end{proposition}
\begin{proof}
Proposition~\ref{prop:quadratic} proves the first assertion, including self-similarity. Under \eqref{fast}, we apply Proposition~\ref{dich}. If \(\inf_j D_j>0\), Proposition~\ref{prop:sheet} gives the graph and classifies the limit flows. By \eqref{normal}, as \(X\) approaches the graph from its complement,
\[
 \dist(X,S)+|u(X)|^{1/2}=(\varrho+1+o(1))\sqrt{-u(X)},\qquad
 |\nabla u(X)|=(\varrho/d+o(1))\sqrt{-u(X)}.
\]
This proves \eqref{eq:arc-gradient}. If \(D_j\to0\), then \eqref{physical:b} of Proposition~\ref{prop:arrival} gives \(\Phi(z)=P(z)+o(|z|^{m_*})\). Taking \(\sigma=0\) in \eqref{grad} of Proposition~\ref{prop:power} proves the gradient estimate in the indicated directions and the assertion about limit flows.
\end{proof}

Let \(\lambda_1\le\cdots\le\lambda_n\) denote the principal curvatures of \(M_t\) at a regular point. We say that the flow is \textbf{two-convex} if \(\lambda_1+\lambda_2>0\) at every regular point. We say that it is \textbf{uniformly two-convex} if, in addition, there exists a constant \(\beta_0>0\) such that
\begin{equation}\label{eq:two-convexity}
 \lambda_1+\lambda_2\ge\beta_0 H
\end{equation}
at every regular point.

\begin{corollary}\label{cor:twoconvex}
The conclusions of Theorem~\ref{global} hold for uniformly two-convex flows. More generally, suppose that at each singularity with \(k>1\) either the critical set is locally a real analytic graph as in Proposition~\ref{prop:sheet}, or the corresponding lower bound in Proposition~\ref{regimes} holds in every axial direction with some \(c>0\). Then \(S\) is a finite disjoint union of isolated points and compact connected real analytic submanifolds. Every limit flow is self-similar.
\end{corollary}
\begin{proof}
By Haslhofer and Kleiner \cite[Section~1.7, refinement of Theorem~1.11]{HK}, every cylindrical tangent flow of a uniformly two-convex flow satisfies \eqref{eq:two-convexity}. If \(k\ge2\), then on the cylinder in \eqref{intro:cylinder} we have \(\lambda_1+\lambda_2=0<\beta_0 H\), a contradiction. Thus Theorem~\ref{global} proves the first assertion.

For the second assertion, if the conditions
in Proposition~\ref{regimes} cover the whole unit sphere at every
higher-dimensional axis, the relevant lower bounds follow from
\[
 \min_{|v|=1}|\pr_Ev|>0\quad\text{or}\quad
 \min_{|v|=1}|\nabla P(v)|>0
\]
by homogeneity. In these cases \eqref{log} or \eqref{poly:b} implies isolation, as in the proof of Theorem~\ref{main}. When \(\inf_jD_j>0\),
Proposition~\ref{prop:sheet} identifies the critical set locally with a real analytic graph. Its dimension is locally
constant by the graph description. The finite-cover argument leading to \eqref{eq:singular-cover}
then gives finitely many isolated points and compact connected
analytic submanifolds, and the local arguments in the proof of Theorem~\ref{global} give self-similarity at spherical points and necks. At the remaining points we apply Proposition~\ref{regimes}.
This proves the corollary.
\end{proof}

\begin{remark}\label{LIonly}
Several conclusions of Theorem~\ref{global} follow from the spatial \L{}ojasiewicz inequality alone. Suppose that \eqref{goal} holds at every singular point, with no restriction on the dimension of the axis of a tangent cylinder. For \(p\in S\), \eqref{goal} gives \(u(X)=u(p)\) for all \(X\in S\cap B_{r_p}(p)\) with \(r_p>0\) sufficiently small. Compactness of \(S\) therefore gives finitely many singular times. Fix a singular time \(T\) and choose \(\delta>0\) so that the flow is smooth on \([T-\delta,T)\). Each spherical singularity at \(T\) is the extinction point of a distinct component, by smooth convergence to the tangent sphere. Their number is thus bounded by \(\#\pi_0(M_{T-\delta})\). In particular, by Choi, Haslhofer, and Hershkovits \cite[Theorems~1.3 and~1.5]{CHH}, every limit flow is self-similar when \(n=2\), and in any dimension an ancient oval cannot occur as a limit flow at a neck.
\end{remark}

Hanbing Fang, Department of Mathematics, The Chinese University of Hong
	Kong, Shatin, N.T., Hong Kong; E-mail: hanbingfang@cuhk.edu.hk\\

Yongheng Han, Institute of Mathematics, Academy of Mathematics and Systems Science,
	Chinese Academy of Sciences, Beijing 100190, China; E-mail: hyh98@amss.ac.cn\\
	
Zhen Wang, The Institute of Geometry and Physics, University of Science and Technology of China,
Hefei, Anhui 230026, China;
Email address: wz1854@ustc.edu.cn

% Author addresses and funding information may be added here.
\end{document}